\documentclass[10pt,a4paper,reqno]{amsart}

\usepackage[a4paper,margin=30mm]{geometry}
\usepackage[T1]{fontenc}
\usepackage[utf8]{inputenc}
\usepackage{lmodern}
\usepackage{microtype}
\usepackage{amsmath,amssymb,amsthm,mathtools,mathrsfs}
\usepackage{xcolor}
\colorlet{BLUE}{blue}
\colorlet{RED}{red}
\usepackage[colorlinks=true,linkcolor=blue!55!black,citecolor=blue!55!black,urlcolor=blue!55!black]{hyperref}
\usepackage{bm}          
\usepackage[T1]{fontenc}
\usepackage{pgfplots}
\usepgfplotslibrary{groupplots}
\usetikzlibrary{arrows.meta,calc}
\pgfplotsset{compat=1.17}
\usepackage{comment}
\newcommand{\eps}{\varepsilon}
\allowdisplaybreaks
\numberwithin{equation}{section}

\newtheorem{theorem}{Theorem}[section]
\newtheorem{proposition}[theorem]{Proposition}
\newtheorem{lemma}[theorem]{Lemma}
\newtheorem{corollary}[theorem]{Corollary}
\theoremstyle{definition}
\newtheorem{definition}[theorem]{Definition}
\theoremstyle{remark}
\newtheorem{remark}[theorem]{Remark}

\newcommand{\norm}[1]{\left\lVert#1\right\rVert}
\newcommand{\R}{\mathbb R}
\newcommand{\Z}{\mathbb Z}
\newcommand{\N}{\mathbb N}
\newcommand{\ip}[2]{\left\langle #1,#2\right\rangle_\lambda}
\newcommand{\norml}[1]{\left\lVert #1\right\rVert_\lambda}
\newcommand{\norminf}[1]{\left\lVert #1\right\rVert_\infty}
\newcommand{\Dplus}{D_\lambda^+}
\newcommand{\Dl}{\Delta_\lambda}
\newcommand{\Fop}{\mathcal F_{\varepsilon,\lambda}}
\newcommand{\bh}{\boldsymbol h}
\newcommand{\bg}{\boldsymbol g}
\newcommand{\tB}{\widetilde B}

\title[Metastable layer motion and pinning for discrete Allen--Cahn]{Metastable layer motion and pinning\\
	for the spatially discrete Allen--Cahn equation}
\author[Marco Cicalese]{Marco Cicalese}
\address[Marco Cicalese]{Scuola Superiore Meridionale, Universitá di Napoli Federico II Largo
	San Marcellino 10, 80138 Naples, Italy.}
\email{m.cicalese@ssmeridionale.it}

\author[Nicola Pio Melillo]{Nicola Pio Melillo}
\address[Nicola Pio Melillo]{ Scuola Superiore Meridionale, Universitá di Napoli Federico II Largo
	San Marcellino 10, 80138 Naples, Italy.}
\email{n.melillo@ssmeridionale.it}
\author[Francesco Solombrino]{Francesco Solombrino}
\address[Francesco Solombrino]{Dipartimento di Scienze e Tecnologie Biologiche ed Ambientali, Universit\`a del Salento\\
	Via per Monteroni, 73100 Lecce, Italy}
\email{francesco.solombrino@unisalento.it}
\date{\today}

\subjclass[2020]{Primary 34A33; Secondary 37L60, 35B25, 35K57}

\keywords{Discrete Allen--Cahn equation, metastability,
	transition layers, slow motion, layer annihilation,
	lattice pinning, singular perturbations}

\begin{document}
	\maketitle
	
	\begin{abstract}
		
		We study the slow motion of transition layers for the spatially discrete
		Allen--Cahn equation on an interval, with lattice spacing \(\lambda\),
		layer width \(\varepsilon\) and Neumann boundary conditions. In
		the continuum, the layers move because of their exponentially small
		interaction. On a lattice, this force has to be compared with a
		discretization error which is only algebraically small in
		\(\lambda/\varepsilon\), and which may be much larger. This mismatch of
		scales makes the analysis delicate and allows for phenomena, such as
		pinning, which are not observed in the continuum. We study two
		regimes. If \(\lambda/\varepsilon\) tends to zero faster than some positive
		power of \(\varepsilon\), the layers move as in the continuum. More
		precisely, we consider initial data close to a multi-layer profile, in
		which the distances between neighbouring layers, and between the layers
		and the endpoints, are much larger than \(\varepsilon\), the smallest one
		being at most of order \(\varepsilon\log(1/\varepsilon)\). After a short
		relaxation, the positions of the layers obey the law of motion of Carr and
		Pego, as long as they have moved by less than a small multiple of
		\(\varepsilon\). Moreover, if one of these distances is sufficiently
		smaller than the others, the law holds until it has shrunk to a large
		multiple of \(\varepsilon\); then the layers involved disappear in a time
		of order one. The solution returns to a neighbourhood of the profiles with
		fewer layers, or of a constant state, and the law of motion applies again
		if the new distances satisfy an analogous assumption. If instead
		\(\lambda/\varepsilon>3\) is fixed, the layers can be pinned: we give a
		simple proof of the existence of stable stationary configurations with two
		layers at distance of order \(\varepsilon\log(1/\varepsilon)\).

	\end{abstract}
	
	\tableofcontents
	
\section{Introduction}

Phase separation in a binary system is commonly described, at the continuum
level, by the Allen--Cahn equation \cite{AllenCahn1979}
\[
u_t=\varepsilon^2u_{xx}-f(u),\qquad f=V',
\]
where \(V\) is a double-well potential with minima at \(\pm1\) and
\(\varepsilon>0\) is a small parameter proportional to the width of the
transition layers between the two phases. The equation is the gradient flow
of the energy \(\int\bigl(\frac{\varepsilon^2}2|u_x|^2+V(u)\bigr)\,dx\), whose
asymptotic behaviour as \(\varepsilon\to0\) is the prototype of a
phase-transition limit: by the classical result of Modica and
Mortola~\cite{ModicaMortola1977}, in one space dimension the energy scaled by
\(\varepsilon^{-1}\) \(\Gamma\)-converges to a constant multiple of the number of transitions
between \(-1\) and \(1\). This has a striking dynamical counterpart. Since the
limit energy does not depend on the position of the transitions, no force of order
one acts on a layer, and a pattern of well-separated layers evolves only
through the exponentially small interaction between the tails of neighbouring
layers. The resulting motion is \emph{metastable}:
the layers stay almost still for times which are exponentially long in
\(1/\varepsilon\), until two of them approach each other and annihilate in a
time of order one; the process then starts again with two fewer layers.
This picture was made rigorous by Carr and Pego~\cite{CarrPego1989} and by Fusco and
Hale~\cite{FuscoHale1989}, who constructed a manifold of approximately
stationary multi-layer states and derived the system of ordinary
differential equations governing the positions of the layers (see also
\cite{CarrPego1990} for the relation with the unstable manifolds of the
equilibria). By a simpler, purely energetic argument, Bronsard and
Kohn~\cite{BronsardKohn1990} proved that the layers move more slowly than any power
of \(\varepsilon\), without deriving an equation for their positions.
The whole evolution, from the generation of the layers to their
annihilation, was later described by Chen~\cite{Chen2004} for the equation on
the line, and the mechanism
behind the slow motion was recast in terms of general gradient flows by Otto
and Reznikoff~\cite{OttoReznikoff2007} and extended to systems by Bethuel,
Orlandi and Smets~\cite{BethuelOrlandiSmets2011}.
The aim of this paper is to understand when this picture survives a
spatial discretization.

In many situations the natural model is in fact discrete. The order parameter
may be defined on the nodes of a lattice, as in spin systems or atomistic
models, or the lattice may be introduced by a numerical scheme, as in
finite-difference approximations. The passage from lattice energies to
continuum ones has been studied intensively over the last two decades, mostly
within the framework of \(\Gamma\)-convergence~\cite{Braides2002}. When the
system has two or more ground states, the lattice leaves a trace in the
continuum limit. If the ground states are finitely many, this trace typically
takes the form of an anisotropic interfacial
energy~\cite{AlicandroBraidesCicalese2006}; see also the
monograph~\cite{AlicandroBraidesCicaleseSolci2023}. In other cases the effect of
the discreteness is more complex: the limit functionals may depend on
additional parameters describing textures or modulated
phases, as in~\cite{BraidesCicalese2017}, and a more precise description may
require a higher-order analysis~\cite{BraidesTruskinovsky2008}.

The role of the lattice is even more delicate when a second small parameter is
present in the model. This parameter may be related to the period of the energy
in the space variable, to an interaction length (which in the present paper is
the width of the transition layers), to topological or geometric properties of
the set of values of the order parameter, or to a time step. In all
these cases the continuum limit depends on how the additional parameter compares
with the lattice spacing.
Static examples, both on lattices and in continuum models, are the homogenization
of ferromagnetic spin systems~\cite{BraidesPiatnitski2013}, topological
singularities in periodic media~\cite{AlicandroBraidesCicaleseDeLucaPiatnitski2022},
and the \(N\)-clock
model~\cite{CicaleseOrlandoRuf2022CPAM,CicaleseOrlandoRuf2022ARMA}.

For evolution problems one has to specify, in addition, how time is treated. In
the approach by minimizing movements, time is discrete, and the time step plays
the role of the second parameter in the discussion above.
The paradigmatic
example in this context is the result of Braides, Gelli and
Novaga~\cite{BraidesGelliNovaga2010} on the motion of interfaces in
ferromagnetic lattice systems obtained by minimizing movements. If the
lattice spacing is small with respect to the time step, one recovers the
motion predicted by the continuum limit energy; in the opposite regime every
interface is \emph{pinned}. At the critical scaling the motion feels the
lattice through a discontinuous dependence of the velocity on the curvature
and through the pinning of sufficiently large sets. The same approach has
since been applied to interfaces in periodic media~\cite{BraidesScilla2013}, to
nucleation and growth of lattice crystals~\cite{BraidesScillaTribuzio2021}, to interfaces between
patterns in antiferromagnetic systems~\cite{BraidesCicaleseYip2016}, to
area-preserving motions~\cite{CicaleseKubin2024}, and to more complex discrete
geometric
evolutions~\cite{CicaleseFuscoSavare2025,CicaleseFuscoSavare2025b};
see also the monograph~\cite{BraidesSolci2021}. The alternative between
pinning and effective motion has been observed in many of these cases, and also
for the dynamics of discrete topological
singularities~\cite{AlicandroDeLucaGarroniPonsiglione2014}.

In the present paper, instead, time is continuous. For every lattice spacing we
consider a system of ordinary differential equations, and the parameter which
competes with the lattice spacing is the width of the layers. The corresponding
time-discrete problem, in which the time step would be a third parameter, may
also be of interest, but it is beyond our scope here.

For lattice differential
equations of bistable type, in which time is continuous as well, the
phenomenon analogous to pinning is known as propagation
failure, and goes back to
Keener~\cite{Keener1987}; see also
\cite{MalletParet1999,BatesChenChmaj2003,CarpioBonilla2003} and the
survey~\cite{HupkesEtAl2020}. The common message of these works is that the
evolution on a lattice need not be close to the evolution driven by the
continuum limit of the energies: the lattice creates a multitude of local
minimizers, and whether the dynamics is trapped by them is a quantitative
question.

In this paper we address this question for the spatially discrete
Allen--Cahn equation in the metastable regime described above. We consider
a lattice of spacing \(\lambda=1/n\) in the interval \((0,1)\), with
nodes \(x_i=(i-\frac12)\lambda\), \(1\leq i\leq n\), and we denote by \(u_i(t)\)
the value of the order parameter at the node \(x_i\) and at time \(t\). The
evolution is described by the system of ordinary differential
equations
\begin{equation}\label{eq:intro-lattice}
	\dot u_i=\frac{\varepsilon^2}{\lambda^2}\,(u_{i+1}-2u_i+u_{i-1})-f(u_i),
	\qquad 1\leq i\leq n,
\end{equation}
where \(f=V'\) with the model potential \(V(s)=\frac14(1-s^2)^2\). In the
equations for \(i=1\) and \(i=n\) we set \(u_0:=u_1\) and \(u_{n+1}:=u_n\), which
is the discrete counterpart of the homogeneous Neumann conditions at the
endpoints. Equation \eqref{eq:intro-lattice} is
obtained from the continuum equation by replacing the second derivative
with the second difference quotient. Equivalently, it is the gradient flow,
with respect to the inner product \(\lambda\sum_iu_iv_i\), of the lattice energy
\[
\frac{\varepsilon^2}2\sum_{i=1}^{n-1}\lambda
\Bigl|\frac{u_{i+1}-u_i}{\lambda}\Bigr|^2+\sum_{i=1}^{n}\lambda V(u_i),
\]
which is the finite-difference discretization of the Modica--Mortola energy
\(\int\bigl(\frac{\varepsilon^2}2|u_x|^2+V(u)\bigr)\,dx\) considered above. As
for the static problem, Braides and
Yip~\cite{BraidesYip2012} computed the \(\Gamma\)-limit of this energy, after
scaling by \(\varepsilon^{-1}\), and showed that it depends on the ratio
\(\eta=\lambda/\varepsilon\) between the lattice spacing and the width of
the layers, the continuum picture being recovered when \(\eta\to0\). They
also pointed to the analysis of the corresponding evolution as an open
issue. The dynamical problem is of a different nature. The continuum
metastable motion is driven by a force which is exponentially small, of
order \(e^{-\sqrt2\,\ell/\varepsilon}\) if \(\ell\) is the distance between
two neighbouring layers. In what follows we call \(\ell\) the \emph{gap}
between the two layers, and \(e^{-\sqrt2\,\ell/\varepsilon}\) their
\emph{interaction}. The lattice, instead, perturbs the equation by an
amount which is only algebraically small in \(\eta\). Moreover, on a
lattice the invariance under translations is lost: a stationary layer is in
general not available at every position, so that there is no manifold of
translates on which to base the analysis, and a layer has to overcome an
energy barrier in order to move from one lattice cell to the next. It is
therefore not clear a priori whether the layers move at all, and, if they
do, whether they follow the law of the continuum equation. The
available results concern the \emph{slowness} of the motion. Grant and
Van~Vleck~\cite{GrantVanVleck1995} adapted the energy method of Bronsard and
Kohn to the lattice equation \eqref{eq:intro-lattice} and to its
Cahn--Hilliard analogue, and proved that, for suitable initial data with
\(N\) layers at mutual distance of order one, the time needed for the
layers to move by a fixed amount is at least
\[
\frac{1}{C_1\varepsilon}\,\bigl(1+C_2\eta\bigr)^{C_3/\lambda-C_4}
\]
for all \(\lambda\leq\lambda_0\) and \(\varepsilon\leq\varepsilon_0\),
with no relation imposed between \(\lambda\) and \(\varepsilon\). The
constants depend on \(N\) and on
the distances between the layers. This time is exponentially long in
\(1/\varepsilon\) when \(\eta\to0\), and
exponentially long in \(1/\lambda\) when \(\eta\) is bounded away from
zero. By the same
energy method, Estep~\cite{Estep1994} proved that for fully discrete finite
element schemes which preserve the Lyapunov functional the layers move very
little on time intervals of length \(\varepsilon^{-l}\), for every \(l\),
provided the space and time steps are smaller than a constant depending on
\(\varepsilon\) and \(l\). On the other hand, when \(\eta\) is larger than a
suitable constant, that is, when the lattice spacing is large with respect to the width of the
layers, the lattice equation has a stable
equilibrium for every assignment of the values \(\pm1\) to the nodes.
For a fixed number of nodes and Dirichlet boundary conditions this was proved by
Elliott and Stuart~\cite{ElliottStuart1993} by the implicit function theorem.
An explicit threshold, which is uniform with respect to the number of nodes, was
obtained for general networks of weakly coupled bistable units by MacKay and
Sepulchre~\cite{MacKaySepulchre1995}; see also
\cite{CahnChowVanVleck1995,SanderWanner2016} for the structure of the set
of equilibria. In this regime the metastable patterns of the continuum
equation are stabilized by the discretization, and the layers cannot move
from one lattice cell to the next.
The results on the dynamics quoted above bound the speed of the layers from
above. They do not say whether the layers move, in which direction, or how
fast. Moreover, it is observed in \cite{Estep1994} that the approach of Carr
and Pego and of Fusco and Hale is harder to carry over to discretizations,
because it requires the solution to be exponentially close to a given
profile, whereas a discretization is accurate only to a polynomial order in
the mesh size. This is precisely the difficulty that we address here.

Our results can be summarized as follows. Assume that
\(\eta=o(\varepsilon^\alpha)\) for some \(\alpha>0\), that is, the lattice
spacing is smaller than the width of the layers by a power of \(\varepsilon\).
We consider configurations whose smallest gap \(\ell\) is much larger than
\(\varepsilon\) and at most a multiple of \(\varepsilon\log(1/\varepsilon)\), so
that the strongest interaction \(e^{-\sqrt2\,\ell/\varepsilon}\) is at least
\(\varepsilon^K\) for some \(K>0\). Here, because of the Neumann conditions, the
gaps include the distance between the first or the last layer and its mirror
image with respect to the nearest endpoint. A solution starting close to such a
multi-layer configuration relaxes, in a time at most of order
\(\log(1/\varepsilon)\), to a narrow neighbourhood of a family of approximately
stationary lattice profiles. Then the positions of its layers obey the system of
Carr and Pego up to an error which is small with respect to the leading term, at
least until one of them has moved by a small multiple of \(\varepsilon\)
(Theorem~\ref{thm:main-introduction}). If, in addition, one gap is sufficiently smaller than the others, so that the
corresponding interaction exceeds the other ones by a large fixed factor, we say
that this gap is \emph{dominant}. In this case the description persists, with an
error which is a small multiple of the leading term, until the dominant gap has
shrunk to a large multiple of \(\varepsilon\). This happens within a time at
most of order \(\varepsilon^{-K}\). We then follow the solution beyond this
threshold. The two layers which bound the dominant gap annihilate in a time of
order one; if the dominant gap is the first or the last one, a single layer
disappears at the corresponding endpoint. After a further time of order one the
solution is again close to a profile with fewer layers, in the energy norm, or
to a constant state, in the supremum norm, if no layer survives. The positions of the layers of this
profile differ from those of the surviving layers, at the time at which the
threshold is reached, by a small multiple of \(\varepsilon\), which can be made
arbitrarily small by the choice of the threshold
(Theorem~\ref{thm:annihilation-introduction}). The description of the motion can
then be restarted, provided that the strongest interaction between the remaining
layers is still not smaller than a suitable power of \(\varepsilon\). This is
not always the case, for instance if all the remaining gaps are of order one.

Some smallness of \(\eta\) is necessary for these results. Indeed, if
\(\eta>3\) there are stable stationary states with two layers at distance of
order \(\varepsilon\log(1/\varepsilon)\), which never annihilate: along such
configurations the law of Carr and Pego fails. We prove this in
Section~\ref{section6} by an elementary argument, which revisits the regime of
large \(\eta\) recalled above and gives the explicit sufficient condition
\(\eta>3\), invariant regions and a rate of convergence. We do not know whether
the algebraic condition \(\eta=o(\varepsilon^\alpha)\) is necessary. The
intermediate regimes, in which \(\eta\) is small but fixed or tends to zero more
slowly than any power of \(\varepsilon\), and the case of layers at distance of
order one, whose interaction is smaller than any power of \(\varepsilon\), are
not covered by our analysis and are left for future work.

The proof of the motion law follows the scheme of Carr and Pego. The main new
ingredient is the approximate slow manifold: since exact lattice equilibria
cannot be translated, we replace them by profiles which solve the stationary
lattice equation up to an error of arbitrarily high order in \(\eta\), uniformly
with respect to their position relative to the lattice. The annihilation stage,
in which the solution is far from the manifold, is treated instead by comparison
arguments. The strategy is described in detail in
Subsection~\ref{subsec:strategy}, after the notation has been fixed in the next
subsection.

\subsection{\texorpdfstring{Setting and notation}{Setting and notation}}\label{subsec:setting}

Before describing the strategy of the proof, we fix the notation which is used
in the statements of the main results. Throughout the paper
\(V(s)=\frac14(1-s^2)^2\) and \(f(s)=V'(s)=s^3-s\), the parameter
\(\varepsilon\) belongs to \((0,1]\), and \(\lambda=1/n\), with \(n\in\N\), is
the lattice spacing, which may depend on \(\varepsilon\). The nodes \(x_i\) and
the values \(u_i(t)\) are those introduced before \eqref{eq:intro-lattice}. For
every function \(u\) defined on the lattice we use the convention
\begin{equation}\label{eqNeumanncondition}
	u_0=u_1,
	\qquad
	u_{n+1}=u_n,
\end{equation}
which encodes the homogeneous Neumann boundary conditions, and we define the
discrete Laplacian
\[
(\Dl u)_i:=
\frac{u_{i+1}-2u_i+u_{i-1}}{\lambda^2},
\qquad 1\leq i\leq n.
\]
With this notation, the evolution equation \eqref{eq:intro-lattice} reads
\begin{equation}\label{eq:lattice-flow}
	\dot u_i=\varepsilon^2(\Dl u)_i-f(u_i),
	\qquad 1\leq i\leq n.
\end{equation}
We recall that
\begin{equation}\label{eq:eta}
	\eta:=\frac{\lambda}{\varepsilon}
\end{equation}
is the ratio between the lattice spacing and the width of the layers.

The construction of the approximate lattice layers starts from the profile of
a single layer of the continuum equation on the line, that is,
\[
q(y):=\tanh(y/\sqrt2),
\]
which satisfies
\[
q''-f(q)=0,
\qquad
\lim_{y\to\pm\infty}q(y)=\pm1.
\]

Let us now introduce the notation for the positions of the layers and for the
approximate multi-layer states. Let \(N\geq1\) be fixed and let
\(\bh=(h_1,\ldots,h_N)\) be a vector with \(0<h_1<\dots<h_N<1\), whose components
will be the positions of the layers. We introduce the gaps
\[
\ell_1:=2h_1,
\qquad
\ell_j:=h_j-h_{j-1}\quad(2\leq j\leq N),
\qquad
\ell_{N+1}:=2(1-h_N).
\]
Thus \(\ell_1\) and \(\ell_{N+1}\) are the distances of the first and
of the last layer from their mirror images with respect to the endpoints \(0\)
and \(1\). The corresponding interactions are
\[
b_j:=e^{-\sqrt2\ell_j/\varepsilon},
\qquad
b_*:=\max_{1\leq j\leq N+1}b_j,
\]
and we also write
\[
\ell_{\min}:=\min_{1\leq j\leq N+1}\ell_j,
\qquad
L_*:=\frac{\ell_{\min}}{\varepsilon},
\]
so that \(b_*=e^{-\sqrt2L_*}\); more generally, we set
\(L_j:=\ell_j/\varepsilon\). For \(\rho>0\), we define

\begin{equation}\label{eq:Omega}
	\Omega_\rho :=
	\Bigl\{
	\bh\in\R^N:\
	0<h_1<\cdots<h_N<1,\quad
	\ell_j>\frac{\varepsilon}{\rho}
	\ \text{for every }1\leq j\leq N+1
	\Bigr\}.
\end{equation}
The motion law will be proved for interactions which are not smaller than a
prescribed power of \(\varepsilon\): we fix an arbitrary \(K>0\) and consider initial configurations
whose smallest gap satisfies
\begin{equation}\label{eq:HK}
	b_*=\,e^{-\sqrt2\,\ell_{\min}/\varepsilon}\ \geq\ \varepsilon^K,
	\qquad\text{that is,}\qquad
	\ell_{\min}
	\leq
	\frac{K}{\sqrt2}\,
	\varepsilon\log(1/\varepsilon).
\end{equation}
Assumption \eqref{eq:HK} is imposed on the initial configuration only;
it is not part of the definition of \(\Omega_\rho\).

The approximate multi-layer states depend on an integer \(m\geq0\), which we
call the \emph{correction order}: it is the number of corrections that we add to
the profile \(q\) in order to adapt it to the lattice, and the corrected
one-layer profile solves the stationary lattice equation up to an error of order
\(\eta^{2m+2}\) (see
Subsection~\ref{subsec:strategy}). Given \(m\) and \(\bh\in\Omega_\rho\), in
Subsection~\ref{sectionconstruction} we extend the layer positions by reflection
and periodicity and we define a smooth profile \(\mathcal W_{\lambda,m}^{\bh}\).
Denoting by \(\mathcal S_\lambda\) the sampling operator, defined by
\((\mathcal S_\lambda z)_i:=z(x_i)\) for every function \(z\) on \(\R\), the
approximate multi-layer state with layers at \(\bh\) is the lattice function
\[
W_{\lambda,m}^{\bh}:=\mathcal S_\lambda \mathcal W_{\lambda,m}^{\bh},
\]
which satisfies the Neumann conditions \eqref{eqNeumanncondition} exactly. With
our convention, \(W_{\lambda,m}^{\bh}\) is close to \(-1\) between \(0\) and \(h_1\), and
it passes from one phase to the other across each \(h_j\). We
also write \((\Fop(u))_i:=\varepsilon^2(\Dl u)_i-f(u_i)\) for the right-hand side
of \eqref{eq:lattice-flow}, and we denote by
\(T_j^{\bh}:=\partial_{h_j}W_{\lambda,m}^{\bh}\), \(1\leq j\leq N\), the derivatives
of the profile with respect to the positions of the layers.
For a given \(\rho\), the sampled profiles form the family
\[
\mathcal M_{\lambda,m}
:=
\left\{
W_{\lambda,m}^{\bh}:\bh\in\Omega_\rho
\right\}.
\]
We refer to this family as the approximate slow manifold. We do not claim that
it is invariant under the evolution.

To describe solutions near this family, we use the weighted
inner product
\[
\langle v,w\rangle_\lambda
:=
\lambda\sum_{i=1}^{n}v_iw_i,
\qquad
\|v\|_\lambda^2:=\langle v,v\rangle_\lambda,
\]
and the discrete energy norm
\[
\|v\|_{E,\varepsilon}^2
:=
\|v\|_\lambda^2
+
\varepsilon^2\lambda
\sum_{i=1}^{n-1}
\left|
\frac{v_{i+1}-v_i}{\lambda}
\right|^2.
\]
We also write \(\|v\|_\infty:=\max_{1\leq i\leq n}|v_i|\) for the supremum norm.

In the results on the motion of the layers we assume that
\(\eta=o(\varepsilon^\alpha)\) for some fixed \(\alpha>0\), and we choose the
correction order \(m=m(\alpha,K)\) so that \((2m+2)\alpha>K\). In this way
\(\eta^{2m+2}=o(\varepsilon^K)\), and by \eqref{eq:HK} the error of the profiles
is negligible with respect to the largest interaction.

Throughout, the number \(N\) of layers is fixed.
The letters \(C\) and \(c\) denote positive constants which may change from
line to line and may depend on \(N\), but are independent of \(\varepsilon\),
\(\lambda\) and of the positions of the layers. Further dependences are
indicated by subscripts; in particular, a subscript \(m\) indicates a dependence
on the correction order.
We write \(A\asymp B\) if \(cB\le A\le CB\) for two such positive constants.
When \(\bh=\bh(t)\) depends on time, we write \(b_*(t)\) for \(b_*(\bh(t))\),
and similarly for \(b_j\), \(\ell_j\), \(\ell_{\min}\) and \(L_*\).

\subsection{\texorpdfstring{Strategy of the proof and organization of the paper}{Strategy of the proof and organization of the paper}}\label{subsec:strategy}

We now describe the content of the following sections and the way in which the
results stated in Subsection~\ref{subsec:main-results} are obtained.

In Section~\ref{sec:discrete-calculus} we collect the elementary properties of the lattice equation:
the summation by parts formula, the gradient structure and the global existence
of the solutions. We also prove a lemma on invariant rectangles, that is,
products of intervals which the solutions cannot leave, which is used again in
Section~\ref{section6}, and a discrete inequality which bounds the supremum norm in terms
of the energy norm.

Section~\ref{sec:all-orders} is devoted to the approximate slow manifold. For
each fixed integer \(m\geq0\) we construct a corrected profile of the form
\[
Q_{\eta,m}(y)
=
q(y)+\sum_{r=1}^{m}\eta^{2r}q_r(y),
\]
where the functions \(q_r\) are odd and are determined recursively (see
Lemma~\ref{lem:odd-inverse} and Proposition~\ref{prop:high-order-kink} in
Subsection~\ref{subsec:corrected-profile}). In the variable rescaled by
\(\varepsilon\), this profile solves the stationary lattice equation up to an
error of order \(\eta^{2m+2}\). This error decays exponentially away from the
centre of the layer and is bounded
uniformly with respect to the position of the profile relative to the lattice.
Superposing copies of this profile, centred at the points of the reflected and
periodic extension of \(\bh\), and sampling the
result on the lattice, we obtain the profiles \(W^{\bh}_{\lambda,m}\)
(Subsection~\ref{sectionconstruction}). These are the approximate multi-layer
states of Subsection~\ref{subsec:setting}: they have \(N\) layers at the
prescribed positions \(\bh\), and the solutions will be described as small
perturbations of them. Let us explain why the corrections are
needed. The second difference quotient differs from the second derivative by a
term whose leading part is \(\frac{\lambda^2}{12}\partial_x^4\); therefore the
sampled continuum profile of Carr and Pego would solve the stationary lattice
equation only up to an error of order \(\eta^2\). Such an error is negligible
with respect to the interactions allowed by \eqref{eq:HK} only if
\(\eta^2=o(\varepsilon^K)\), that is, \(\lambda=o(\varepsilon^{1+K/2})\): the
admissible lattice spacings would depend on the exponent \(K\).
With the corrected profiles the error is of order \(\eta^{2m+2}\), and the order
\(m\) can be chosen after \(K\), under the sole assumption
\(\eta=o(\varepsilon^\alpha)\). 

In the rest of the section we prove three
facts. First, we estimate the
\emph{residual} \(\Fop(W^{\bh}_{\lambda,m})\), which measures how far the
profile is from being stationary, and its inner products with the derivatives
\(T_j^{\bh}\). Up to a small error, these inner products are
equal to \(16(b_{j+1}-b_j)\), which gives the leading term of
\eqref{eq:intro-law} below
(Proposition~\ref{prop:multilayer-force}). Second, we prove that
every lattice function
which is close, in the supremum norm, to a profile \(W^{\bh_0}_{\lambda,m}\) with
\(\bh_0\in\Omega_\rho\) can be written in a locally unique way as
\[
u=W_{\lambda,m}^{\bh}+v,
\qquad
\bigl\langle v,T_j^{\bh}\bigr\rangle_\lambda=0,
\qquad 1\leq j\leq N,
\]
with \(\bh\in\Omega_{2\rho}\) (Theorem~\ref{thm:train-tube}); this defines
the positions \(\bh\) of its layers. Third, we linearize
the right-hand side \(\Fop\) of \eqref{eq:lattice-flow} about the profile
\(W^{\bh}_{\lambda,m}\). We show that the quadratic form of the resulting linear
operator, with the sign changed,
is bounded from below by a multiple of \(\|v\|_{E,\varepsilon}^2\) for
every \(v\) which satisfies these orthogonality conditions. The bound is
uniform with respect to the position of the layers relative to the lattice
(Theorem~\ref{thm:multilayer-coercivity}).

In Section~\ref{section4} we write a solution close to the family as
\(u(t)=W_{\lambda,m}^{\bh(t)}+v(t)\), we
insert this decomposition in \eqref{eq:lattice-flow}, and we take the inner
product with each \(T_j^{\bh(t)}\). This gives the differential
equations for \(\bh(t)\), whose leading terms are the inner products above. The
lower bound of
Theorem~\ref{thm:multilayer-coercivity} gives the exponential
decay of \(v(t)\), down to the size of the residual
(Theorem~\ref{thm:train-dynamics}). As a
consequence, a solution for which \(\|v(0)\|_{E,\varepsilon}\) is at most a small
multiple of \(\varepsilon^{1/2}\) enters, in a time at most of order
\(\log(1/\varepsilon)\), a narrower neighbourhood of the family, whose width is
controlled by \(\eta^{2m+2}\) and by the interactions. Following the terminology
which is customary in the literature originating from \cite{CarrPego1989}, we
call this neighbourhood the \emph{slow channel}, or simply the \emph{channel};
its precise definition is given after Theorem~\ref{thm:general-K-final}. In the channel the
positions of the layers satisfy the system of Carr and Pego, in the form
\eqref{eq:intro-law} below,
as long as the layers have moved by less than a small multiple of
\(\varepsilon\) (Theorem~\ref{thm:general-K-final},
which contains Theorem~\ref{thm:main-introduction}). If one gap is dominant, we
prove in addition that it remains dominant and that the solution stays in the
channel until this gap reaches the threshold \(\varepsilon/\rho\), where
\(\rho>0\) is a small parameter. Up to this time the law of motion holds with a
remainder bounded by a multiple of \(\varepsilon b_*\) which is small if
\(\rho\) and \(\varepsilon\) are small, and the threshold is
reached within a time at most of
order
\(\varepsilon^{-K}\).

In Section~\ref{sec:discrete-relaxation-picture} we treat the stage that
follows the arrival at the threshold, and we prove
Theorem~\ref{thm:annihilation-introduction}. At that time the bound
\eqref{eq:intro-channel} still holds, but the two layers which bound the dominant gap are at
distance \(\varepsilon/\rho\). The analysis of
Section~\ref{section4} requires all the gaps to be larger than
\(\varepsilon/\rho\), and it cannot describe their collision.
We replace it by the comparison principle for the lattice
equation, combined with
the global stability of the constant states for the
continuum equation on the line (see \cite[Proposition~3.1]{Chen2004}, which goes back
to \cite{FifeMcLeod1977}). By this result, a bounded solution converges
uniformly to a phase
if, outside a bounded interval, its initial datum has the sign of that phase
and is bounded away from zero. In this way we prove that this pair of layers
disappears in a time of order one (Theorem~\ref{sec5:thm:step}). If no layer
survives, the solution becomes close to a constant state
(Corollary~\ref{sec5:cor:step}).
When some layers survive, we show that the solution returns to a neighbourhood
of the profiles with fewer layers, of the size required by
Theorem~\ref{thm:general-K-final}, while the other layers move by
a small multiple of \(\varepsilon\) at most
(Theorem~\ref{sec5:thm:reentry}). To this end we compare it with the solution
whose initial datum is obtained by removing the pair. The latter stays close to
the profiles with fewer layers on
bounded time intervals, by the estimates of Section~\ref{section4}. The
difference of the two solutions is
localized near the collision. Once the pair has disappeared, it decays
exponentially in the norm \(\|\cdot\|_\lambda\), up to a remainder which is small
with respect to its initial size, and its discrete gradient is controlled in
time average.

Finally, in Section~\ref{section6} we consider a fixed ratio \(\eta>3\). We prove
the existence and the exponential stability of an equilibrium in each rectangle
determined by a prescribed pattern of signs on the nodes
(Theorem~\ref{thm:pinning}). We deduce the existence of stable stationary
configurations with two layers whose gap is
\(c\,\varepsilon\log(1/\varepsilon)+O(\varepsilon)\), for every prescribed \(c>0\)
(Corollary~\ref{cor:log}). In that section the decomposition of
Theorem~\ref{thm:train-tube} is not available, and the positions of the layers
are the zeros of the piecewise affine interpolant of the solution. The two appendices contain the Euler--Maclaurin
formulas and the estimates on products of tails of the profiles
\(Q_{\eta,m}\) which are used in the proofs.

\subsection{\texorpdfstring{Main results}{Main results}}\label{subsec:main-results}

Throughout the paper we adopt the following convention. All asymptotic
statements refer to a family indexed by \(\varepsilon\in(0,\varepsilon_0]\): a lattice spacing
\(\lambda=\lambda(\varepsilon)=1/n(\varepsilon)\) and an initial datum
\(u^\varepsilon(0)\) with coordinates \(\bh^\varepsilon(0)\). The symbols
\(\eta=o(\varepsilon^\alpha)\) and \(L_*(\bh(0))\to\infty\) mean that there
are functions \(\omega_1,\omega_2\), fixed once and for all, with
\(\omega_1(\varepsilon)\to0\) and \(\omega_2(\varepsilon)\to\infty\) as
\(\varepsilon\to0\), such that
\[
\eta\leq\omega_1(\varepsilon)\,\varepsilon^\alpha,
\qquad
L_*(\bh^\varepsilon(0))\geq\omega_2(\varepsilon).
\]
``For sufficiently small \(\varepsilon\)'' means for
\(\varepsilon\leq\varepsilon_1\), where \(\varepsilon_1\) depends only on
\(N,m,\alpha,K\), on the constants named in the statement, and on
\(\omega_1,\omega_2\). A quantity is \(o(g)\) if it is bounded by
\(\omega(\varepsilon)g\), with \(\omega(\varepsilon)\to0\) depending only on
the same data; in particular, the remainders are uniform with respect to
\(j\), to the position of the layers relative to the lattice, and to \(t\) in the stated
time interval.

The metastable layer motion is described by the following result.

\begin{theorem}[Metastable layer motion]
	\label{thm:main-introduction}
	
	Let \(N\geq1\), let \(\alpha,K>0\), and let \(m\geq0\) be an integer such that
	\((2m+2)\alpha>K\). There is a constant \(\delta_{0,m}>0\), depending only on
	\(m\) and \(N\), with the following property. Assume that
	\(\eta=o(\varepsilon^\alpha)\), and let \(u\) be the solution of
	\eqref{eq:lattice-flow} with initial datum
	\[
	u(0)=W_{\lambda,m}^{\bh(0)}+v(0),
	\qquad
	\langle v(0),T_j^{\bh(0)}\rangle_\lambda=0
	\quad(1\leq j\leq N),
	\]
	where
	\[
	L_*(\bh(0))\to\infty,
	\qquad
	b_*(\bh(0))\geq\varepsilon^K,
	\qquad
	\|v(0)\|_{E,\varepsilon}\leq\delta_{0,m}\,\varepsilon^{1/2}.
	\]
	Then, for sufficiently small \(\varepsilon\), the following holds.
	\begin{enumerate}
		\item[\textup{(i)}] \textup{(Relaxation.)} There is a time
		\(t_{\mathrm{rel}}\in[0,C_{m,K}(1+\log(1/\varepsilon))]\) such that for
		every \(t\in[0,t_{\mathrm{rel}}]\)
		\begin{equation}\label{eq:intro-decomposition}
			u(t)=W_{\lambda,m}^{\bh(t)}+v(t),
			\qquad
			\langle v(t),T_j^{\bh(t)}\rangle_\lambda=0
			\quad(1\leq j\leq N),
		\end{equation}
		where \(\bh(t)\) is of class \(C^1\). Moreover, at the time
		\(t_{\mathrm{rel}}\) we have
		\begin{equation}\label{eq:intro-entry}
			\|v(t_{\mathrm{rel}})\|_{E,\varepsilon}
			\leq C_m\,\varepsilon^{1/2}\Bigl[\eta^{2m+2}
			+(1+L_*(\bh(t_{\mathrm{rel}})))^{1/2}b_*(\bh(t_{\mathrm{rel}}))\Bigr].
		\end{equation}
		\item[\textup{(ii)}] \textup{(Motion.)} Let \(\kappa>0\) be fixed and
		sufficiently small, and let \(T_\kappa\in(0,+\infty]\) be the first
		elapsed time after \(t_{\mathrm{rel}}\) at which a layer has moved by
		\(\kappa\varepsilon\), that is,
		\(\max_j|h_j(t_{\mathrm{rel}}+T_\kappa)-h_j(t_{\mathrm{rel}})|=\kappa\varepsilon\).
		Then
		\[
		T_\kappa\geq\frac{c_\kappa}{b_*(\bh(t_{\mathrm{rel}}))},
		\]
		the decomposition \eqref{eq:intro-decomposition} persists for
		\(t_{\mathrm{rel}}\leq t\leq t_{\mathrm{rel}}+T_\kappa\), and for these
		times
		\begin{equation}\label{eq:intro-channel}
			\|v(t)\|_{E,\varepsilon}
			\leq C_{m,\kappa}\,\varepsilon^{1/2}\Bigl[\eta^{2m+2}
			+(1+L_*(\bh(t)))^{1/2}b_*(\bh(t))\Bigr],
		\end{equation}
		\begin{equation}\label{eq:intro-law}
			\dot h_j(t)
			=
			12\sqrt2\,\varepsilon
			\bigl(b_{j+1}(\bh(t))-b_j(\bh(t))\bigr)
			+o\bigl(\varepsilon b_*(\bh(t))\bigr)
			\qquad(1\leq j\leq N).
		\end{equation}
		\item[\textup{(iii)}] \textup{(Dominant gap.)} There are \(M_0>4\) and
		\(\rho_0>0\) with the following property. Let \(M\geq M_0\) and
		\(0<\rho\leq\rho_0\), and assume in addition that
		\[
		b_i(\bh(0))\geq 2M\max_{k\ne i}b_k(\bh(0))
		\qquad\text{for some }i\in\{1,\ldots,N+1\};
		\]
		in this case we say that the gap \(\ell_i\) is \emph{dominant}. Let
		\[
		T_\rho:=\inf\Bigl\{t\geq t_{\mathrm{rel}}:\
		\ell_{\min}(\bh(t))=\frac\varepsilon\rho\Bigr\}.
		\]
		Then \(T_\rho\) is finite,
		\(\ell_i(\bh(T_\rho))=\ell_{\min}(\bh(T_\rho))=\varepsilon/\rho\), and
		\[
		T_\rho-t_{\mathrm{rel}}
		\leq\frac{C_{M,\rho}}{b_i(\bh(t_{\mathrm{rel}}))}
		\leq C_{m,K,M,\rho}\,\varepsilon^{-K}.
		\]
		Moreover, for \(t_{\mathrm{rel}}\leq t<T_\rho\) the decomposition
		\eqref{eq:intro-decomposition} persists, \(\bh(t)\in\Omega_\rho\), the gap
		\(\ell_i(\bh(t))\) is nonincreasing,
		\(b_i(\bh(t))\geq\frac M2\max_{k\ne i}b_k(\bh(t))\), the bound \eqref{eq:intro-channel}
		holds with a constant which depends only on \(m\) and \(N\), and
		\[
		\dot h_j(t)
		=
		12\sqrt2\,\varepsilon
		\bigl(b_{j+1}(\bh(t))-b_j(\bh(t))\bigr)+r_j(t),
		\qquad |r_j(t)|\le C_m\bigl(\vartheta_m(\rho)+o(1)\bigr)\varepsilon b_*(\bh(t)),
		\]
		where
		\(\vartheta_m(\rho):=\sup_{L\geq1/\rho}(1+L)^{3m+1}e^{-L/\sqrt2}\)
		tends to zero as \(\rho\to0\).
	\end{enumerate}
	
\end{theorem}

Given a solution \(u\) as in the theorem, we call the vector \(\bh(t)\) in
\eqref{eq:intro-decomposition} the \emph{coordinates} of \(u(t)\), and its
components the \emph{positions of the layers} of \(u(t)\). Theorem~\ref{thm:main-introduction} is
contained in Theorem~\ref{thm:general-K-final}, which gives in addition a more
precise bound on \(t_{\mathrm{rel}}\) and a bound on the displacement of the
layers during the relaxation; see \eqref{eq:relaxation-time} and
\eqref{eq:entry-displacement}. There, the interactions in the bounds on \(v\)
are multiplied by the factor \(P_m^2\), where
\(P_m:=\sum_{r=0}^m\{\eta^2(1+L_*)\}^r\). In the proof of
Theorem~\ref{thm:general-K-final} we show that \(P_m=1+o(1)\) on the time
intervals considered here, so that this factor has been absorbed in the
constants of \eqref{eq:intro-entry} and \eqref{eq:intro-channel}.

The second result concerns what happens after the time \(T_\rho\) at which the
dominant gap \(\ell_i\) has reached the threshold \(\varepsilon/\rho\). If
\(2\le i\le N\), the layers at \(h_{i-1}\) and \(h_i\) collide; if \(i=1\) or
\(i=N+1\), the first or the last layer collides with its mirror image. In both cases we
refer to the two colliding layers as the \emph{dominant pair}. We denote
by \(N'\) the number of the surviving layers and by \(\bh'_0\) the vector of
their positions at the time \(T_\rho\), that is,
\[
(N',\bh'_0):=
\begin{cases}
	\bigl(N-2,\ (h_1,\dots,h_{i-2},h_{i+1},\dots,h_N)\bigr)&\text{if }2\le i\le N,\\
	\bigl(N-1,\ (h_2,\dots,h_N)\bigr)&\text{if }i=1,\\
	\bigl(N-1,\ (h_1,\dots,h_{N-1})\bigr)&\text{if }i=N+1,
\end{cases}
\qquad h_j=h_j(T_\rho).
\]
When the first layer disappears, the phase near \(x=0\) changes from \(-1\) to
\(1\). Since our profiles are close to \(-1\) near \(x=0\), in this case we
describe \(-u\) instead of \(u\): we set \(s':=-1\) if \(i=1\) and \(s':=1\)
otherwise.

\begin{theorem}[Annihilation of a dominant pair and re-entry]
	\label{thm:annihilation-introduction}
	
	Let the assumptions of Theorem~\ref{thm:main-introduction}\textup{(iii)} hold, with \(M_0\)
	replaced, if necessary, by a larger constant (see Lemma~\ref{sec5:lem:state}),
	and let \(T_\rho\) be the time defined there.
	\begin{enumerate}
		\item[\textup{(a)}] Let \(N'\ge1\), and let \(\delta_{0,m}(N')\) be the
		constant of Theorem~\ref{thm:main-introduction} for \(N'\) layers. For
		every \(\delta_*\in(0,\delta_{0,m}(N')]\)
		there is \(\rho_*\in(0,\rho_0]\), depending only on \(\delta_*\), \(m\),
		\(N\) and \(M\), with the following property:
		for every \(\rho\in(0,\rho_*]\) there is \(T_*=T_*(\rho,\delta_*)\),
		independent of \(\varepsilon\) and \(\lambda\), such that for all
		sufficiently small \(\varepsilon\) there are \(t_2\in[T_\rho,T_\rho+T_*]\) and
		\(\bh''\in\R^{N'}\) with
		\[
		s'u(t_2)=W_{\lambda,m}^{\bh''}+v'',\qquad
		\langle v'',T_j^{\bh''}\rangle_\lambda=0
		\quad(1\leq j\leq N'),
		\]
		\[
		\|v''\|_{E,\varepsilon}\leq\delta_*\varepsilon^{1/2},\qquad
		|\bh''-\bh'_0|\leq\delta_*\varepsilon .
		\]
		Moreover \(L_*(\bh'')\to\infty\) as \(\varepsilon\to0\). Consequently, if
		\(b_*(\bh'')\geq\varepsilon^{K'}\) for some \(K'>0\) with
		\((2m+2)\alpha>K'\), then
		Theorem~\ref{thm:main-introduction} applies to \(s'u\), with
		\(N'\) layers, \(K'\) in place of \(K\), and initial time \(t_2\).
		\item[\textup{(b)}] Let \(N'=0\), that is, \(N=2\) and \(i=2\), or
		\(N=1\). Let \(s_{\rm ext}:=(-1)^{i+1}\) be the phase which surrounds the colliding
		layers, which we call the \emph{outer phase}. If \(\rho>0\) is sufficiently small, then
		for every \(\delta\in(0,1)\) there is
		\(C_\delta=C_\delta(\rho)\), independent of \(\varepsilon\) and
		\(\lambda\), such that, for all sufficiently small \(\varepsilon\),
		\[
		\|u(t)-s_{\rm ext}\|_\infty\leq\delta
		\qquad\text{for all }t\geq T_\rho+C_\delta .
		\]
	\end{enumerate}
	
\end{theorem}

Statement (a) is proved in Section~\ref{sec:discrete-relaxation-picture}
(Theorem~\ref{sec5:thm:reentry}), and statement (b) is
Corollary~\ref{sec5:cor:step}. Let us comment on them. In (a) the time \(T_*\) needed
to return close to the profiles with \(N'\) layers does not depend on \(\varepsilon\), but the precision
\(\delta_*\) is obtained only if \(\rho\) is small in terms of
\(\delta_*\). Statement (a) describes the solution by means of a profile with
\(N'\) layers and an error which is small in the energy norm. It does not
assert, for instance, that the piecewise affine interpolant of \(u(t_2)\) has
exactly \(N'\) zeros, since a perturbation which is small in the energy norm may
create additional zeros near a layer. We also stress that no further condition
on the other gaps is needed besides the dominance of \(\ell_i\). In order to
iterate the procedure one needs a new dominant gap and the bound
\(b_*(\bh'')\geq\varepsilon^{K'}\). Since \(m\) is fixed from the beginning,
the procedure can be repeated only a number of times which is fixed in advance
(Remark~\ref{sec5:rem:scope}). The cases of simultaneous collisions
and of clusters of three or more layers, which are treated by Chen
\cite[Section~7]{Chen2004} for the continuum equation on the line, are not
covered by our analysis. Finally, for two layers the dominance assumption is
automatically satisfied if the two boundary gaps are bounded from below by a
constant independent of \(\varepsilon\)
(Corollary~\ref{sec5:cor:time-to-equilibrium}); in this case (b), together with
Theorem~\ref{thm:main-introduction}\textup{(iii)}, gives that
the two layers annihilate and that the solution enters any prescribed
neighbourhood of the phase \(s_{\rm ext}\) not later than the time
\(t_{\mathrm{rel}}+C_{m,K,\rho}\,\varepsilon^{-K}+C_\delta\).

	\section{Discrete calculus and the gradient flow}\label{sec:discrete-calculus}
	
	Set
	\[
	\ip uv:=\lambda\sum_{i=1}^n u_iv_i,
	\qquad
	\norml u^2:=\ip uu,
	\qquad
	(\Dplus u)_i:=\frac{u_{i+1}-u_i}{\lambda}.
	\]
	In the following, we prove some preliminary lemmas we will use later on.
	\begin{lemma}[summation by parts]\label{lem:sbp}
		For lattice functions satisfying the Neumann conditions \eqref{eqNeumanncondition},
		\begin{equation}\label{eq:sbp}
			\ip{-\Dl u}{v}
			=\lambda\sum_{i=1}^{n-1}(\Dplus u)_i(\Dplus v)_i.
		\end{equation}
		In particular, \(-\Dl\) is self-adjoint and non-negative.
	\end{lemma}
	
	\begin{proof}
		Multiplying by \(\lambda v_i\) and telescoping gives
		\[
		\lambda\sum_{i=1}^n(\Dl u)_iv_i
		=-\lambda\sum_{i=1}^{n-1}(\Dplus u)_i(\Dplus v)_i
		+\frac{u_{n+1}-u_n}{\lambda}v_n
		-\frac{u_1-u_0}{\lambda}v_1.
		\]
		The last two terms vanish by the Neumann conditions \eqref{eqNeumanncondition}.
	\end{proof}
	
	We define
	\begin{equation}\label{eq:discrete-energy}
		E_{\varepsilon,\lambda}(u)
		:=\frac{\varepsilon^2\lambda}{2}
		\sum_{i=1}^{n-1}|\Dplus u_i|^2
		+\lambda\sum_{i=1}^nV(u_i).
	\end{equation}
	
	\begin{lemma}[invariant rectangles]\label{lem:box}
		
		Let \(F:\R^n\to\R^n\) be locally Lipschitz and let
		\(\Pi=\prod_{i=1}^n[\alpha_i,\beta_i]\), with \(\alpha_i<\beta_i\).
		Assume that, for every \(u\in \Pi\) and every \(i\),
		\[
		F_i(u)\geq0\ \text{ if }u_i=\alpha_i,
		\qquad
		F_i(u)\leq0\ \text{ if }u_i=\beta_i .
		\]
		Then every solution of \(\dot u=F(u)\) with \(u(0)\in \Pi\) exists for
		all \(t\geq0\) and stays in \(\Pi\).
	
	\end{lemma}
	
	\begin{proof}
		
		Let \(c_i:=(\alpha_i+\beta_i)/2\) and, for \(\delta>0\),
		\(F^\delta(u):=F(u)-\delta(u-c)\). On the faces of \(\Pi\) the
		inequalities become strict:
		\(F_i^\delta(u)\geq\delta(\beta_i-\alpha_i)/2>0\) if \(u_i=\alpha_i\),
		and \(F_i^\delta(u)\leq-\delta(\beta_i-\alpha_i)/2<0\) if
		\(u_i=\beta_i\). Let \(u^\delta\) be the maximal solution of
		\(\dot u=F^\delta(u)\) with \(u^\delta(0)=u(0)\), and let
		\(t^*:=\sup\{t:\ u^\delta([0,t])\subset \Pi\}\). Suppose that \(t^*\) is
		smaller than the maximal existence time. Since \(\Pi\) is closed,
		\(u^\delta(t^*)\in \Pi\). If
		\(u_i^\delta(t^*)\in(\alpha_i,\beta_i)\), then
		\(u_i^\delta(t)\in(\alpha_i,\beta_i)\) for \(t\) close to \(t^*\), by
		continuity. If \(u^\delta_i(t^*)=\alpha_i\), then
		\(\dot u_i^\delta(t^*)>0\), so that
		\(u_i^\delta(t)\in(\alpha_i,\beta_i)\) for \(t>t^*\) close to
		\(t^*\); similarly if \(u_i^\delta(t^*)=\beta_i\). Hence
		\(u^\delta(t)\in \Pi\) in a right neighbourhood of \(t^*\), which
		contradicts the definition of \(t^*\). Thus \(u^\delta\) stays in the
		compact set \(\Pi\), and is therefore global. Let \(\Lambda_\Pi\) be a
		Lipschitz constant of \(F\) on \(\Pi\) and
		\(D:=\max_{u\in \Pi}|u-c|\). For \(0<\delta'<\delta\),
		\[
		\frac{d}{dt}|u^\delta-u^{\delta'}|
		\leq\Lambda_\Pi|u^\delta-u^{\delta'}|+2\delta D
		\qquad\text{for a.e. }t,
		\]
		where we used that \(t\mapsto|u^\delta-u^{\delta'}|\) is locally
		Lipschitz, hence differentiable almost everywhere; so that, by Gronwall's lemma, \((u^\delta)\) is a Cauchy family in
		\(C([0,T];\R^n)\) as \(\delta\to0\), for every \(T>0\). Its limit
		takes values in \(\Pi\) and solves \(\dot u=F(u)\) with initial datum
		\(u(0)\); by uniqueness it is the given solution.
	
	\end{proof}
	
	\begin{proposition}[gradient structure and global existence]\label{prop:gradient}
		Equation~\eqref{eq:lattice-flow} is the negative gradient flow of
		\eqref{eq:discrete-energy} with respect to the inner product
		\(\langle\cdot,\cdot\rangle_\lambda\).  Its solution exists for all
		positive times and satisfies
		\begin{equation}\label{eq:energy-identity}
			\frac{d}{dt}E_{\varepsilon,\lambda}(u(t))
			=-\norml{\dot u(t)}^2.
		\end{equation}
		Moreover, if \(|u_i(0)|\leq1\) for every \(i\), then
		\(|u_i(t)|\leq1\) for every \(i\) and \(t\geq0\).
	\end{proposition}
	
	\begin{proof}
		By Lemma~\ref{lem:sbp}, the differential of the energy is
		\[
		DE_{\varepsilon,\lambda}(u)[v]
		=\ip{-\varepsilon^2\Dl u+f(u)}v.
		\]
		This proves the gradient identity and then
		\eqref{eq:energy-identity}.  Since the right-hand side of the finite system is
		locally Lipschitz, a maximal solution exists.  On the rectangle
		\([-1,1]^n\), at a point with \(u_i=1\) we have \((\Dl u)_i\leq0\)
		(also at the boundary nodes, by \eqref{eqNeumanncondition}) and
		\(f(1)=0\), hence \(\varepsilon^2(\Dl u)_i-f(u_i)\leq0\);
		symmetrically, \(\varepsilon^2(\Dl u)_i-f(u_i)\geq0\) at a point
		with \(u_i=-1\). By Lemma~\ref{lem:box}, a solution starting in
		\([-1,1]^n\) stays in \([-1,1]^n\) and is global.  For general
		initial data, the quartic energy and \eqref{eq:energy-identity} give a uniform
		bound on every component on finite time intervals, which gives the same
		conclusion.
	\end{proof}
	
	\begin{lemma}[discrete $L^\infty$ inequality]\label{lem:max-agmon}
		For the cell-centred lattice on \([0,1]\), every \(\varepsilon\in(0,1]\) and every lattice function \(v\),
		\begin{equation}\label{eq:agmon}
			\varepsilon\norminf v^2
			\leq C\left(
			\norml v^2+\varepsilon^2\lambda
			\sum_{i=1}^{n-1}|\Dplus v_i|^2
			\right).
		\end{equation}
	\end{lemma}
	
	\begin{proof}
		Let \(I_nv\) be constant on the two boundary half-cells and
		affine between consecutive cell centres, that is:
		
		\begin{itemize}
			\item $I_nv=v_1$ for $x \in [0,\lambda/2]$;
			\item $I_nv$ affine on $[x_i, x_{i+1}]$ from $v_i$ to $v_{i+1}$ for $1\le i \le n-1$;
			\item $I_nv=v_n$ for $x \in [1-\lambda/2,1]$.
		\end{itemize}

		Direct integration gives
		\begin{equation}\label{eq:interpolation-identities}
			\int_0^1 |(I_nv)'|^2
			=\lambda\sum_{i=1}^{n-1}|\Dplus v_i|^2,
			\qquad
			\norml v^2
			=\int_0^1|I_nv|^2+\frac{\lambda^2}{6}
			\int_0^1|(I_nv)'|^2.
		\end{equation}
		The one-dimensional inequality
		\(\varepsilon\|w\|_\infty^2
		\leq C(\|w\|_2^2+\varepsilon^2\|w'\|_2^2)\), which holds for
		\(w\in W^{1,2}(0,1)\) and \(\varepsilon\le1\) with \(C=2\), applied to \(I_nv\), and
		\eqref{eq:interpolation-identities} imply \eqref{eq:agmon}.
	\end{proof}
	
	\section{Construction of the approximate slow manifold}\label{sec:all-orders}
	
	In this section, we construct a family of approximate lattice
	multi-layer profiles and derive the estimates needed to describe
	their slow evolution.
	Sampling the continuum heteroclinic profile \(q\) produces a residual of order
	\(\eta^2\), which may exceed the interaction scale of interest.
	We reduce this residual to order \(\eta^{2m+2}\) by adding finitely
	many correction terms, while retaining smooth dependence on the
	translation parameter.
	The manifold is constructed relying on Proposition \ref{prop:high-order-kink}, where we show how to enhance $q$ with suitable correctors.
	We establish residual, coercivity, and coordinate estimates in Subsection \ref{subsectionresidual} and \ref{subsectioncoercivity}.
	The correction order \(m\) is chosen according to the prescribed
	algebraic interaction scale \(K\) and the mesh scaling.
	
	In this section
	\[
	(\mathcal D_\eta z)(y):=
	\frac{z(y+\eta)-2z(y)+z(y-\eta)}{\eta^2}.
	\]
	We fix once and for all a number \(0<\beta<\sqrt{2}\).
	For a lattice function \(z\), we write
	\begin{equation}\label{eq:energy-norm-final}
		\|z\|_{E,\varepsilon}^2:=
		\|z\|_\lambda^2+\varepsilon^2\lambda
		\sum_{i=1}^{n-1}|D_\lambda^+z_i|^2.
	\end{equation}
	\subsection{The corrected continuum profile}\label{subsec:corrected-profile}
	We shall use two elementary approximation formulas: a centred Taylor expansion of the second difference quotient \(\mathcal D_\eta\), and an Euler--Maclaurin formula for shifted and periodic trapezoidal sums, which is uniform with respect to the position of the nodes. They are stated in Lemma~\ref{lem:two-approx} and proved, together with the properties of the periodic Bernoulli functions on which the proof relies, in Appendix~\ref{app:EM}.

	In this subsection we construct the corrected profile
	\(Q_{\eta,m}\) (Proposition~\ref{prop:high-order-kink}) and we compute the
	interaction between two such profiles at distance \(L\)
	(Lemma~\ref{lem:two-layer-force}). The first result is the basis of the
	construction of the multi-layer profiles in
	Subsection~\ref{sectionconstruction}; the second one gives the leading term
	\(16e^{-\sqrt2L}\) of the projected force in
	Proposition~\ref{prop:multilayer-force}, and hence the constant in the
	motion law.

	Let
	\[
	\mathcal L_0z:=z''-f'(q)z.
	\]
	be the linearized operator.
	\begin{lemma}[inversion on the odd subspace]\label{lem:odd-inverse}
		If \(g\) is odd and
		\(g\in C^s(\R)\) and \(\sup_y e^{\beta|y|}|\partial_y^ag(y)|<\infty\) for
		\(0\leq a\leq s\), then there is a unique bounded odd solution \(z\) of
		\(\mathcal L_0z=g\), and it satisfies
		\[
		\sup_y e^{\beta|y|}|\partial_y^az(y)|
		\leq C_{\beta,s}\max_{0\leq b\leq s}
		\sup_y e^{\beta|y|}|\partial_y^bg(y)|
		\qquad(0\leq a\leq s+2).
		\]
	\end{lemma}
	
	\begin{proof}
		On \([0,\infty)\), set
		\[
		u(y):=q'(y),\qquad
		w(y):=q'(y)\int_0^y\frac{ds}{q'(s)^2},
		\]
		which form a basis of the solution space of the associated homogeneous equation.
		Then \(u\) decays like \(e^{-\sqrt{2}y}\), \(w(0)=0\), \(w\) grows like
		\(e^{\sqrt{2}y}\), and their Wronskian is one. By the method of variation of constants, the solution of  \(\mathcal L_0z=g\) is given by
		\begin{equation}\label{eqgreenformula}
			z(y)=-u(y)\int_0^yw(s)g(s)\,ds
			-w(y)\int_y^\infty u(s)g(s)\,ds,
		\end{equation}
		which gives \(z(0)=0\), \(z''(0)=f'(q(0))z(0)+g(0)=0\), because \(g\) is odd, and the asserted
		\(e^{-\beta y}\) bound because \(\beta<\sqrt{2}\).  Since \(f'(q)\) is even and \(g\) is odd, the odd reflection is a \(C^2\)
		solution on \(\R\), which belongs to \(C^{s+2}(\R)\) by the equation. As each solution of homogeneous equation $\mathcal L_0u=0$ is a linear combination of $u$ and $w$, a homogeneous odd solution that decays at both ends
		would be a multiple of the even function \(q'\), and is therefore zero.
		The same argument shows uniqueness in the class of bounded odd
		solutions: a bounded solution of the homogeneous equation on
		\([0,\infty)\) has no component along \(w\), hence it is a multiple of \(u=q'\),
		which is even.

		It remains to prove the bounds on the derivatives. For \(a=1\) we
		differentiate \eqref{eqgreenformula}: the two terms coming from the
		differentiation of the integrals give
		\(-u(y)w(y)g(y)+w(y)u(y)g(y)=0\), so that
		\[
		z'(y)=-u'(y)\int_0^yw(s)g(s)\,ds-w'(y)\int_y^\infty u(s)g(s)\,ds ,
		\]
		and, since \(u'\) and \(w'\) satisfy the same exponential bounds as \(u\)
		and \(w\), the weighted bound for \(z'\) follows as for \(z\). For
		\(a=2\) we use the equation, \(z''=f'(q)z+g\), and for \(a\ge3\) we
		differentiate it \(a-2\) times: \(\partial_y^az\) is a combination of
		\(\partial_y^{b}z\), \(b\le a-2\), with bounded coefficients (the
		derivatives of \(f'(q)\)), and of \(\partial_y^{a-2}g\). The weighted bounds
		follow by induction on \(a\), up to \(a=s+2\).
	\end{proof}
	
	\begin{proposition}[an arbitrary-order approximate transition layer from \(-1\) to \(1\)]
		\label{prop:high-order-kink}
		There are odd smooth functions \(q_1,q_2,\ldots\), independent of
		\(\eta\), such that, for every \(m\in\N_0\),
		\begin{equation}\label{eq:Qm}
			Q_{\eta,m}(y):=q(y)+\sum_{r=1}^m\eta^{2r}q_r(y)
		\end{equation}
		satisfies, uniformly for \(0<\eta\leq1\) and for every \(a\in\N_0\),
		\begin{equation}\label{eq:Qm-residual}
			\left|\partial_y^a\{\mathcal D_\eta Q_{\eta,m}
			-f(Q_{\eta,m})\}(y)\right|
			\leq C_{m,a}\eta^{2m+2}e^{-\beta|y|}.
		\end{equation}
		Moreover,
		\begin{equation}\label{eq:qr-tail}
			|\partial_y^a q_r(y)|
			\leq C_{r,a}(1+|y|)^r e^{-\sqrt{2}|y|}
			\qquad(|y|\geq1,\ 1\leq r\leq m),
		\end{equation}
		and hence
		\begin{equation}\label{eq:Qm-tail}
			\partial_y^a\{1-Q_{\eta,m}\}(y)
			=(-\sqrt2)^a\,2e^{-\sqrt{2}y}\{1+\theta_a(y)\},
			\qquad
			|\theta_a(y)|\leq C_{m,a}\Bigl(e^{-\sqrt{2}y}+
			\sum_{r=1}^m\eta^{2r}(1+y)^r\Bigr)
		\end{equation}
		for \(y\geq1\) and $a\ge 0$, with an analogous result for $y\le -1$.  Finally,
		\[
		S_{\eta,m}:=\int_\R |Q'_{\eta,m}|^2\,dy
		=S_0+O_m(\eta^2),
		\qquad\text{where}\qquad
		S_0:=\int_\R |q'(y)|^2\,dy=\frac{2\sqrt2}{3}.
		\]
	\end{proposition}
	
	Let us explain the idea of the proof. We expand \(\mathcal D_\eta\) in
	powers of \(\eta^2\) by \eqref{eq:centered-expansion}, insert the ansatz
	\eqref{eq:Qm} and require that the coefficients of \(\eta^2,\dots,\eta^{2m}\)
	vanish. At each order this gives an equation \(\mathcal L_0q_r=-G_r\), where
	\(G_r\) depends only on the previous correctors; since \(G_r\) is odd, it can
	be solved in the class of odd exponentially decaying functions by
	Lemma~\ref{lem:odd-inverse}. The residual estimate \eqref{eq:Qm-residual}
	then follows by comparing the truncated expansion with the exact one, and
	the tail estimate \eqref{eq:qr-tail} is proved by induction on \(r\) by means
	of the representation formula \eqref{eqgreenformula}.

	\begin{proof}
		To explain the recursive construction, we first determine \(q_1\).
		Set
		\[
		Q_{\eta,1}:=q+\eta^2q_1,
		\qquad
		\mathcal L_0:=\partial_y^2-f'(q)
		=\partial_y^2-(3q^2-1).
		\]
		Taylor expansion of the discrete operator gives
		\[
		\mathcal D_\eta q
		=
		q''+\frac{\eta^2}{12}q^{(4)}+O(\eta^4),
		\qquad
		\eta^2\mathcal D_\eta q_1
		=
		\eta^2q_1''+O(\eta^4).
		\]
		Since \(f(s)=s^3-s\), we also have the exact identity
		\[
		f(q+\eta^2q_1)
		=
		f(q)+\eta^2f'(q)q_1
		+3\eta^4q q_1^2+\eta^6q_1^3.
		\]
		Using \(q''=f(q)\), we obtain
		\[
		\mathcal D_\eta Q_{\eta,1}-f(Q_{\eta,1})
		=
		\eta^2\left(
		\mathcal L_0q_1+\frac1{12}q^{(4)}
		\right)
		+O(\eta^4).
		\]
		Thus cancellation of the coefficient of \(\eta^2\) requires
		\begin{equation}\label{eq:first-profile-correction}
			\mathcal L_0q_1=-\frac1{12}q^{(4)}.
		\end{equation}
		
		Let us now put \(t=\eta^2\) and \(c_\ell=2/(2\ell+2)!\). Suppose that
		\(q_1,\ldots,q_{r-1}\) have been chosen and insert
		\(q+\sum_{a=1}^{r}t^aq_a\) into the formal expression
		\[
		\sum_{\ell\geq0}c_\ell t^\ell
		\partial_y^{2\ell+2}Q-f(Q).
		\]
		Set \(q_0=q\).  Its coefficient of \(t^r\) is
		\(\mathcal L_0q_r+G_r\), where explicitly
		\begin{equation}\label{eq:explicit-Gr}
			G_r=\sum_{\ell=1}^r c_\ell
			\partial_y^{2\ell+2}q_{r-\ell}
			-\!\sum_{\substack{a+b+c=r\\0\leq a,b,c\leq r-1}}q_aq_bq_c.
		\end{equation}
		Thus \(G_r\) depends only on \(q_0,\ldots,q_{r-1}\).  We can notice that each term in the summation is odd.
		Lemma~\ref{lem:odd-inverse} therefore gives a unique odd exponentially
		decaying \(q_r\) such that
		\begin{equation}\label{eq:recursion-qr}
			\mathcal L_0q_r=-G_r.
		\end{equation}
		Induction cancels every coefficient through \(t^m\). By
		Lemma~\ref{lem:odd-inverse}, applied with every \(s\), each \(q_r\),
		\(r\ge1\), is smooth and all its derivatives satisfy
		\(|\partial_y^aq_r(y)|\le C_{r,a}e^{-\beta|y|}\).

		Let us now prove \eqref{eq:Qm-residual}; we write
		\(Q=Q_{\eta,m}=\sum_{r=0}^mt^rq_r\). For each \(0\le r\le m\) we apply
		\eqref{eq:centered-expansion} to \(q_r\), with \(m-r\) in place of \(r\):
		\[
		\mathcal D_\eta q_r=\sum_{\ell=0}^{m-r}c_\ell t^\ell q_r^{(2\ell+2)}
		+t^{m-r+1}\mathcal R_{m-r,\eta}q_r .
		\]
		Multiplying by \(t^r\) and summing over \(r\), we get
		\[
		\mathcal D_\eta Q=\sum_{k=0}^mt^k\sum_{\ell+r=k}c_\ell q_r^{(2\ell+2)}
		+t^{m+1}\sum_{r=0}^m\mathcal R_{m-r,\eta}q_r .
		\]
		On the other hand, since \(f(Q)=Q^3-Q\),
		\[
		f(Q)=\sum_{k=0}^{m}t^k\Bigl(\sum_{a+b+c=k}q_aq_bq_c-q_k\Bigr)
		+\sum_{k=m+1}^{3m}t^k\sum_{\substack{a+b+c=k\\0\le a,b,c\le m}}q_aq_bq_c .
		\]
		By construction, for \(0\le k\le m\) the coefficients of \(t^k\) in the
		two expansions coincide: for \(k=0\) this is \(q''=f(q)\), and for
		\(k\ge1\) it is \eqref{eq:recursion-qr}. Therefore
		\[
		\mathcal D_\eta Q-f(Q)
		=t^{m+1}\sum_{r=0}^m\mathcal R_{m-r,\eta}q_r
		-\sum_{k=m+1}^{3m}t^k\sum_{\substack{a+b+c=k\\0\le a,b,c\le m}}q_aq_bq_c .
		\]
		We estimate the two sums. In the second one, \(t^k\le t^{m+1}\) since
		\(t=\eta^2\le1\), and every product contains at least one factor \(q_a\)
		with \(a\ge1\), because \(k\ge m+1\ge1\); the other factors are bounded
		together with their derivatives. Hence the \(a\)-th derivative of the
		second sum is bounded by \(C_{m,a}t^{m+1}e^{-\beta|y|}\). In the first sum,
		by the bound on \(\mathcal R_{r,\eta}\) in Lemma~\ref{lem:two-approx},
		\[
		|\partial_y^a\mathcal R_{m-r,\eta}q_r(y)|
		\le C_{m,a}\sup_{|s-y|\le\eta}|q_r^{(2(m-r)+4+a)}(s)|
		\le C_{m,a}\sup_{|s-y|\le\eta}e^{-\beta|s|}
		\le C_{m,a}e^{\beta}e^{-\beta|y|},
		\]
		where for \(r=0\) we used that all the derivatives of \(q\) of positive
		order decay like \(e^{-\sqrt2|y|}\), and in the last step that
		\(\eta\le1\). This proves \eqref{eq:Qm-residual}, with constants depending
		on \(m\), \(a\) and \(\beta\).
		
		For \eqref{eq:qr-tail}, assume inductively that
		\(|\partial^a q_s(y)|\leq C(1+y)^s e^{-\sqrt{2}y}\) for \(1\leq s<r\), \(a\geq0\) and \(y\geq1\); for
		\(s=0\) the same bound holds for \(a\geq1\).
		Every term in \(G_r\) is either a derivative of one preceding \(q_s\), or a
		product containing at least two exponentially decaying factors.  Hence
		\[
		|\partial^aG_r(y)|\leq C_{r,a}(1+y)^{r-1}e^{-\sqrt{2}y}.
		\]
		In \eqref{eqgreenformula}, the term containing
		\(u(y)\int_0^ywG_r\) is bounded by \(C(1+y)^re^{-\sqrt{2}y}\), because
		\(u(y)w(s)\leq Ce^{-\sqrt2(y-s)}\) for \(1\leq s\leq y\) and \(w\), \(G_r\) are
		bounded on \([0,1]\).  The other term has
		the same bound since
		\[
		w(y)\int_y^\infty u(s)(1+s)^{r-1}e^{-\sqrt{2}s}\,ds
		\leq C(1+y)^{r-1}e^{-\sqrt{2}y}.
		\]
		Differentiating \eqref{eqgreenformula}, where the two boundary terms cancel,
		gives the same estimate for \(a=1\), and differentiating \eqref{eq:recursion-qr} gives it for \(a\geq2\).  Odd reflection handles \(y\leq-1\), proving
		\eqref{eq:qr-tail}.  Since
		\(1-q(y)=2e^{-\sqrt{2}y}+O(e^{-2\sqrt{2}y})\), this proves
		\eqref{eq:Qm-tail}.  The formula for \(S_{\eta,m}\) follows from
		\eqref{eq:Qm}, exponential decay, and
		\(\int_\R q'^2=S_0\).
	\end{proof}
	
	\begin{lemma}[two-layer interaction with a quantitative remainder]
		\label{lem:two-layer-force}
		Fix \(m\), put \(Q=Q_{\eta,m}\), and, for \(L>2\), define the
		bump pulse
		\[
		\Upsilon_L(y):=Q(y)-Q(y-L)-1,
		\qquad
		\mathcal I_{\eta,m}(L):=
		\int_{\R}\{\mathcal D_\eta \Upsilon_L-f(\Upsilon_L)\}(-Q'(y))\,dy.
		\]
		There are \(\eta_m,\underline L_m,C_m>0\) such that, whenever
		\(0<\eta\leq\eta_m\) and \(L\geq \underline L_m\),
		\begin{equation}\label{eq:two-layer-force}
			\mathcal I_{\eta,m}(L)=16e^{-\sqrt{2}L}+\mathcal E_{\eta,m}(L),
		\end{equation}
		where, with
		\(\mathscr P_m(L)=\sum_{r=0}^m\{\eta^2(1+L)\}^r\),
		\begin{equation}\label{eq:two-layer-force-error}
			|\mathcal E_{\eta,m}(L)|
			\leq C_m\left[
			\eta^{2m+2}
			+\eta^2(1+L)^m e^{-\sqrt2L}
			+\mathscr P_m(L)^3(1+L)^m e^{-3\sqrt2 L/2}
			\right].
		\end{equation}
		The same estimate, with the opposite sign, holds for the interaction with
		the left neighbour $\Upsilon^-_L(y):=Q(y)-Q(y+L)+1$.
	\end{lemma}
	
	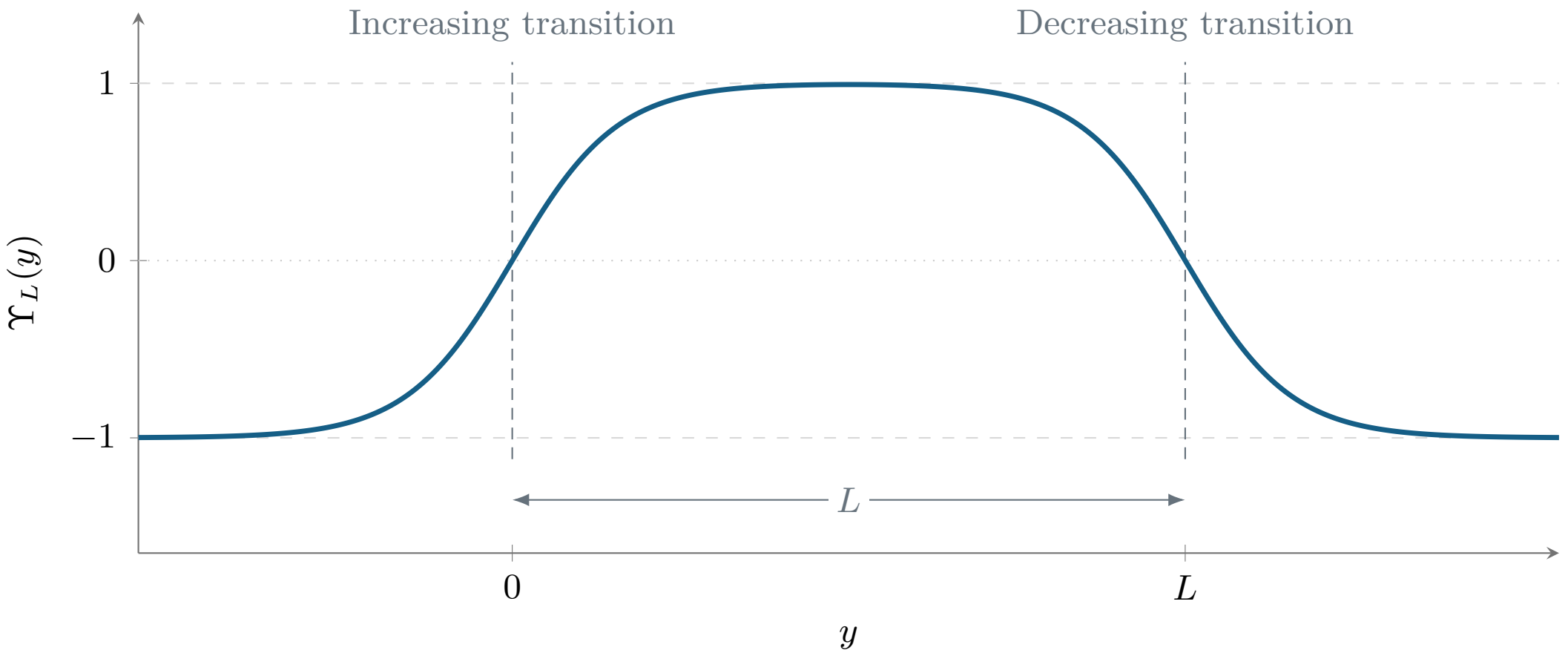
\begin{figure}[htbp]
		\centering
		\begin{tikzpicture}
			\definecolor{cpblue}{HTML}{155E86}
			\definecolor{cpgray}{HTML}{66727C}
			
			\def\cpbL{9}
			\def\cpbeta{0.2}
			
			\begin{axis}[
				width=0.95\textwidth,
				height=6.4cm,
				xmin=-5, xmax=14,
				ymin=-1.65, ymax=1.40,
				axis lines=left,
				axis line style={black!55},
				tick style={black!55},
				xtick={0,\cpbL},
				xticklabels={$0$,$L$},
				ytick={-1,0,1},
				xlabel={$y$},
				ylabel={$\Upsilon_L(y)$},
				label style={font=\small},
				tick label style={font=\small},
				clip=false,
				declare function={
					cpbq(\t) = 1 - 2/(exp(sqrt(2)*\t) + 1);
					cpbQ(\t) = cpbq(\t)
					+ \cpbeta^2*(1 - cpbq(\t)^2)
					*(cpbq(\t)/6 - \t/(12*sqrt(2)));
				},
				]
				
				\addplot[black!15,dashed]
				coordinates {(-5,-1) (14,-1)};
				\addplot[black!15,dashed]
				coordinates {(-5,1) (14,1)};
				\addplot[black!20,dotted]
				coordinates {(-5,0) (14,0)};
				
				\draw[cpgray,densely dashed]
				(axis cs:0,-1.12)--(axis cs:0,1.12);
				\draw[cpgray,densely dashed]
				(axis cs:\cpbL,-1.12)--(axis cs:\cpbL,1.12);
				
				\addplot[
				cpblue,
				line width=1.3pt,
				no marks,
				domain=-5:14,
				samples=401,
				]
				{cpbQ(x)-cpbQ(x-\cpbL)-1};
				
				\node[
				font=\small,
				text=cpgray,
				anchor=south
				] at (axis cs:0,1.16)
				{Increasing transition};
				
				\node[
				font=\small,
				text=cpgray,
				anchor=south
				] at (axis cs:\cpbL,1.16)
				{Decreasing transition};
				
				\draw[
				{Latex[length=1.5mm]}-{Latex[length=1.5mm]},
				cpgray
				]
				(axis cs:0,-1.35)
				--node[fill=white,inner sep=2pt,font=\small]
				{$L$}
				(axis cs:\cpbL,-1.35);
				
			\end{axis}
		\end{tikzpicture}
		\caption{The two-layer profile
			\(\Upsilon_L(y)=Q(y)-Q(y-L)-1\), with \(Q=Q_{\eta,1}\),
			\(\eta=0.2\), and \(L=9\).
			An increasing transition centred at \(0\) and a decreasing
			transition centred at \(L\) enclose a region close to \(+1\),
			while \(\Upsilon_L(y)\to-1\) as \(y\to\pm\infty\).
			The dashed lines mark the centres of the generating profiles,
			which need not coincide exactly with the zeros of \(\Upsilon_L\).}
		\label{fig:two-layer-pulse}
	\end{figure}
	
	\begin{proof}
		Throughout, \(Q=Q_{\eta,m}\), \(P(s)=\mathscr P_m(s)\), and \(C_m\) denotes a
		constant depending only on \(m\) and \(\beta\), whose value may change from line
		to line.
		
		\textit{Step 1: exact decomposition.}
		In order to simplify calculations, we write
		\[
		\delta(y):=Q(y-L)+1,\qquad E(y):=\mathcal D_\eta Q(y)-f(Q(y)),
		\]
		so that \(\Upsilon_L=Q-\delta\). Since \(\mathcal D_\eta\) is linear, commutes with
		translations and annihilates constants,
		\(\mathcal D_\eta \Upsilon_L(y)=\mathcal D_\eta Q(y)-(\mathcal D_\eta Q)(y-L)\).
		Writing \(\mathcal D_\eta Q=E+f(Q)\) at \(y\) and at \(y-L\), and using
		\(Q(y-L)=-1+\delta\), we obtain the exact decomposition
		\begin{equation}\label{eq:two-layer-decomposition}
			\mathcal D_\eta \Upsilon_L-f(\Upsilon_L)=E(y)-E(y-L)+\mathcal N(Q,\delta),
			\qquad
			\mathcal N(Q,\delta):=f(Q)-f(-1+\delta)-f(Q-\delta).
		\end{equation}
		Since \(f(s)=s^3-s\) is a cubic polynomial, a direct computation gives
		\(f(Q)-f(Q-\delta)=3Q^2\delta-3Q\delta^2+\delta^3-\delta\) and
		\(f(-1+\delta)=2\delta-3\delta^2+\delta^3\). Subtracting, and using
		\(f'(Q)-2=3(Q^2-1)\),
		\begin{equation}\label{eq:N-expansion}
			\mathcal N(Q,\delta)=\{f'(Q)-2\}\delta+3(1-Q)\delta^2
			=3(1-Q)\,\delta\,\bigl(\delta-(1+Q)\bigr).
		\end{equation}
		Multiplying \eqref{eq:two-layer-decomposition} by \(-Q'\) and integrating, we have 
		\begin{equation}\label{eq:I-split}
		\mathcal I_{\eta,m}(L)=-\int_{\R}E\,Q'\,dy+\int_{\R}E(y-L)\,Q'(y)\,dy+J(L),
			\qquad
			J(L):=-\int_{\R}\mathcal N(Q,\delta)\,Q'\,dy .
		\end{equation}
		All three integrals converge absolutely, since \(Q'\in L^1(\R)\) and
		\(E\), \(\mathcal N(Q,\delta)\) are bounded.
		
		\textit{Step 2: the first two terms of $\mathcal I_{\eta,m}$}
		For the first term, we notice
		\begin{equation}\label{eq:isolated-zero}
			\int_{\R}E(y)\,Q'(y)\,dy=0.
		\end{equation}
		Indeed, \(\int_{\R}f(Q)Q'\,dy=V(1)-V(-1)=0\). Moreover
		\(\int_{\R}QQ'\,dy=\tfrac12[Q^2]_{-\infty}^{\infty}=0\), and, substituting
		\(y\mapsto y+\eta\) in the term containing \(Q(y-\eta)\),
		\[
		\eta^2\int_{\R}\mathcal D_\eta Q\,Q'\,dy
		=\int_{\R}\bigl\{Q(y+\eta)Q'(y)+Q(y)Q'(y+\eta)\bigr\}\,dy
		=\int_{\R}\frac{d}{dy}\bigl[Q(y)Q(y+\eta)\bigr]dy=1-1=0 .
		\]
		
		For the second one, \eqref{eq:Qm-residual} gives
		\(|E(y-L)|\le C_m\eta^{2m+2}e^{-\beta|y-L|}\), and \eqref{eq:Qm-tail} gives
		\(|Q'(y)|\le C_mP(|y|)e^{-\sqrt2|y|}\le C_me^{-\beta|y|}\), because \(\beta<\sqrt2\).
		On \(y\le L/2\) we have \(|y-L|\ge L/2\), so
		\(|E(y-L)|\le C_m\eta^{2m+2}e^{-\beta L/2}\), while \(\int_{\R}|Q'|\le C_m\).
		On \(y\ge L/2\) we have \(|Q'(y)|\le C_me^{-\beta L/2}\), while
		\(\int_{\R}|E(y-L)|\,dy\le C_m\eta^{2m+2}\). Hence
		\begin{equation}\label{eq:Eshift-bound}
			\left|\int_{\R}E(y-L)\,Q'(y)\,dy\right|\le C_m\eta^{2m+2}e^{-\beta L/2}.
		\end{equation}
		By \eqref{eq:I-split}--\eqref{eq:Eshift-bound}, it remains to show
		\begin{equation}\label{eq:J-goal}
			\bigl|J(L)-16e^{-\sqrt2 L}\bigr|
			\le C_m\Bigl[\eta^2(1+L)^me^{-\sqrt2 L}+P(L)^3(1+L)^me^{-3\sqrt2 L/2}\Bigr].
		\end{equation}
		
		\textit{Step 3: preliminary estimates.}
		In order to prove \eqref{eq:J-goal}, we need some preliminary estimates. We begin by observing some further properties of $Q$ and $\delta$.
		Firstly, by \eqref{eq:Qm-tail} and oddness of \(Q\), and by the boundedness of
		\(Q\) and of its derivatives on \([-1,1]\), uniformly in \(\eta\le1\), for all
		\(y\in\R\), \(s\ge0\) and \(k\in\{0,1\}\),
		\begin{equation}\label{eq:profile-envelopes}
			\begin{aligned}
				|Q'(y)|&\le C_mP(|y|)e^{-\sqrt2|y|},\qquad
				|1-Q(s)|\,|Q'(s)|\le C_mP(s)^2e^{-2\sqrt2s},\\
				|\partial_y^k(Q-q)(y)|&\le C_m\eta^2(1+|y|)^me^{-\sqrt2|y|}.
			\end{aligned}
		\end{equation}

		Regarding $\delta$, by oddness, \(\delta(y)=1-Q(L-y)\). Hence
		\eqref{eq:Qm-tail}, together with the boundedness of \(Q\), gives
		\begin{equation}\label{eq:delta-envelope}
			|\delta(y)|\le C_mP(L-y)e^{-\sqrt2(L-y)}\quad(y\le L),\qquad
			|\delta(y)|\le C_m\quad(y\in\R).
		\end{equation}
		For \(y\le L/2\) we have \(L-y\ge L/2\ge1\), and the tail
		expansion \eqref{eq:Qm-tail} at the point \(L-y\) gives
		\begin{equation}\label{eq:delta-leading}
			\delta(y)=2e^{-\sqrt2 L}e^{\sqrt2 y}\{1+\vartheta_L(y)\},\qquad
			|\vartheta_L(y)|\le C_m\Bigl[e^{-\sqrt2(L-y)}+\sum_{r=1}^m\eta^{2r}(1+L-y)^r\Bigr].
		\end{equation}
		Let us consider \(\delta_0(y):=2e^{-\sqrt2 L}e^{\sqrt2 y}\). Since \(\eta\le1\),
		\(\sum_{r=1}^m\eta^{2r}(1+L-y)^r\le m\,\eta^2(1+L-y)^m\), and
		\eqref{eq:delta-leading} yields, for \(y\le L/2\),
		\begin{equation}\label{eq:delta-error}
			|\delta(y)-\delta_0(y)|
			\le C_m\Bigl[e^{-2\sqrt2(L-y)}+\eta^2(1+L-y)^me^{-\sqrt2(L-y)}\Bigr].
		\end{equation}

		We now introduce two quantities that will be needed in order to simplify what follows. We put
		\[
		H_Q:=\{f'(Q)-2\}Q'=-3(1-Q)(1+Q)Q',\qquad H_q:=\{f'(q)-2\}q'.
		\]
		Using \eqref{eq:profile-envelopes} on the side where \(1-Q\), respectively
		\(1+Q\), decays, and the explicit form of \(q\),
		\begin{equation}\label{eq:HQ-bound}
			|H_Q(y)|\le C_mP(|y|)^2e^{-2\sqrt2|y|},\qquad
			|H_q(y)|\le Ce^{-2\sqrt2|y|}.
		\end{equation}
		Moreover
		\(H_Q-H_q=3\bigl[(Q-q)(Q+q)Q'+(q^2-1)(Q'-q')\bigr]\); each term contains a factor
		\(Q-q\) or \(Q'-q'\), bounded by \eqref{eq:profile-envelopes}, times a factor
		decaying like \((1+|y|)^me^{-\sqrt2|y|}\). Hence
		\begin{equation}\label{eq:HQ-comparison}
			|H_Q(y)-H_q(y)|\le C_m\eta^2(1+|y|)^{2m}e^{-2\sqrt2|y|}.
		\end{equation}

		\textit{Step 4: splitting \(J\).}
		By \eqref{eq:N-expansion},
		\(-\mathcal N(Q,\delta)Q'=-H_Q\,\delta-3(1-Q)Q'\delta^2\). We split
		\(J=J_1+J_2+J_3\), where
		\[
		J_1:=-\int_{-\infty}^{L/2}H_Q\,\delta\,dy,\qquad
		J_2:=-3\int_{-\infty}^{L/2}(1-Q)Q'\delta^2\,dy,\qquad
		J_3:=-\int_{L/2}^{\infty}\mathcal N(Q,\delta)\,Q'\,dy .
		\]

		\textit{Step 5: the leading term in $J_1$.}
		We have
		\begin{equation}\label{eq:constant-sixteen}
			-2e^{-\sqrt2 L}\int_{\R}H_q(y)\,e^{\sqrt2 y}\,dy=16e^{-\sqrt2 L}.
		\end{equation}
		In fact, the integral converges by \eqref{eq:HQ-bound}. Furthermore, substituting \(z=q(y)\), so that
		\(dz=q'\,dy\), \(e^{\sqrt2 y}=(1+z)/(1-z)\) and \(f'(q)-2=3(z^2-1)\),
		\[
		\int_{\R}H_q\,e^{\sqrt2 y}\,dy=\int_{-1}^{1}3(z^2-1)\frac{1+z}{1-z}\,dz
		=-3\int_{-1}^{1}(1+z)^2\,dz=-8 .
		\]
		Writing \(\delta=\delta_0+(\delta-\delta_0)\) and \(H_Q=H_q+(H_Q-H_q)\) in \(J_1\),
		and using \eqref{eq:constant-sixteen},
		\[
		J_1-16e^{-\sqrt2 L}
		=\underbrace{2e^{-\sqrt2 L}\!\int_{L/2}^{\infty}\!H_qe^{\sqrt2 y}\,dy}_{=:T_c}
		\;-\;\underbrace{2e^{-\sqrt2 L}\!\int_{-\infty}^{L/2}\!(H_Q-H_q)e^{\sqrt2 y}\,dy}_{=:T_b}
		\;-\;\underbrace{\int_{-\infty}^{L/2}\!H_Q\,(\delta-\delta_0)\,dy}_{=:T_a}.
		\]
		The three terms are the costs of replacing \(\delta\) by \(\delta_0\) (\(T_a\)),
		\(H_Q\) by \(H_q\) (\(T_b\)), and of extending the integral from
		\((-\infty,L/2]\) to \(\R\) (\(T_c\)).
		
		\textit{Step 6: the errors in \(J_1\).}
		For $T_a$, we combine \eqref{eq:HQ-bound} with \eqref{eq:delta-error} and split at
		\(y=0\). For the first term of \eqref{eq:delta-error}: on \(y\le0\) the product is at
		most \(C_me^{-2\sqrt2 L}P(|y|)^2e^{-4\sqrt2|y|}\), with integral \(\le C_me^{-2\sqrt2 L}\); on
		\([0,L/2]\) the exponentials cancel,
		\(e^{-2\sqrt2 y}e^{-2\sqrt2(L-y)}=e^{-2\sqrt2 L}\), so by monotonicity of \(P\) the product is at most
		\(C_mP(L)^2e^{-2\sqrt2 L}\) on an interval of length \(L/2\). For the second term: on
		\(y\le0\) use \(1+L-y\le(1+L)(1+|y|)\), so the product is at most
		\(C_m\eta^2(1+L)^me^{-\sqrt2 L}(1+|y|)^{3m}e^{-3\sqrt2|y|}\); on \([0,L/2]\) we use
		\(1+L-y\le1+L\), so it is at most \(C_m\eta^2(1+L)^me^{-\sqrt2 L}(1+y)^{2m}e^{-\sqrt2 y}\). Both
		are integrable with integral \(\le C_m\eta^2(1+L)^me^{-\sqrt2 L}\). Hence
		\begin{equation}\label{eq:Ta}
			|T_a|\le C_m\Bigl[\eta^2(1+L)^me^{-\sqrt2 L}+(1+L)P(L)^2e^{-2\sqrt2 L}\Bigr].
		\end{equation}
		
		For $T_b$, by \eqref{eq:HQ-comparison}, and expanding \(e^{\sqrt2 y-2\sqrt2|y|}\) on \(y\ge0\) and \(y\le0\),
		\begin{equation}\label{eq:Tb}
			|T_b|\le C_m\eta^2e^{-\sqrt2 L}\int_{\R}(1+|y|)^{2m}e^{\sqrt2 y-2\sqrt2|y|}\,dy\le C_m\eta^2e^{-\sqrt2 L}.
		\end{equation}
		
		At last, by \eqref{eq:HQ-bound},
		\begin{equation}\label{eq:Tc}
			|T_c|\le Ce^{-\sqrt2 L}\int_{L/2}^{\infty}e^{-\sqrt2 y}\,dy\le Ce^{-3\sqrt2 L/2}.
		\end{equation}
		
		\textit{Step 7: the quadratic term \(J_2\).}
		By \eqref{eq:delta-envelope}, \(\delta(y)^2\le C_mP(L-y)^2e^{-2\sqrt2(L-y)}\) for
		\(y\le L/2\). On \(y\le0\), we use \(|1-Q|\le C_m\), the bound on \(Q'\) in
		\eqref{eq:profile-envelopes}, and \(P(L-y)\le P(L)(1+|y|)^m\) from
		\eqref{eq:polynomial-tail-shift}: the integrand is then at most
		\(C_mP(L)^2e^{-2\sqrt2 L}(1+|y|)^{3m}e^{-3\sqrt2|y|}\). On \([0,L/2]\), we use the bound on
		\(|1-Q||Q'|\) in \eqref{eq:profile-envelopes} and monotonicity of \(P\): the
		exponentials cancel again, and the integrand is at most \(C_mP(L)^4e^{-2\sqrt2 L}\).
		Therefore
		\begin{equation}\label{eq:J2}
			|J_2|\le C_m(1+L)P(L)^4e^{-2\sqrt2 L}.
		\end{equation}
		
		\textit{Step 8: the right half \(J_3\).}
		By the factored form in
		\eqref{eq:N-expansion} and the boundedness of \(Q\) and \(\delta\),
		\[
		|\mathcal N(Q,\delta)\,Q'|\le C_m|1-Q|\,|Q'|\,|\delta| .
		\]
		For \(L/2\le y\le L\), \eqref{eq:profile-envelopes}, \eqref{eq:delta-envelope} and
		monotonicity of \(P\) bound the right-hand side by
		\[
		C_mP(L)^3e^{-\sqrt2 L}e^{-\sqrt2 y}.
		\]
		For \(y\ge L\), we have \(|\delta|\le C_m\) and the rest is at most
		\(C_mP(y)^2e^{-2\sqrt2 y}\). Integrating, with \eqref{eq:polynomial-tail-integral} in the
		second case,
		\begin{equation}\label{eq:J3}
			|J_3|\le C_m\Bigl[P(L)^3e^{-3\sqrt2 L/2}+P(L)^2e^{-2\sqrt2 L}\Bigr].
		\end{equation}
		
		\textit{Step 9: conclusion.}
		By Step~5 and \eqref{eq:Ta}--\eqref{eq:J3},
		\[
		|J(L)-16e^{-\sqrt2 L}|\le C_m\Bigl[\eta^2(1+L)^me^{-\sqrt2 L}+e^{-3\sqrt2 L/2}+P(L)^3e^{-3\sqrt2 L/2}
		+(1+L)P(L)^4e^{-2\sqrt2 L}\Bigr],
		\]
		where we used \(P\ge1\) to absorb \(\eta^2e^{-\sqrt2 L}\),
		\((1+L)P(L)^2e^{-2\sqrt2 L}\) and \(P(L)^2e^{-2\sqrt2 L}\). Enlarging \(\underline L_m\) so that
		\((1+L)e^{-\sqrt2 L/2}\le1\) for \(L\ge \underline L_m\), and using \(P(L)\le C_m(1+L)^m\) from
		\eqref{eq:polynomial-tail-shift},
		\[
		(1+L)P(L)^4e^{-2\sqrt2 L}
		=P(L)^3\cdot P(L)\cdot(1+L)e^{-\sqrt2 L/2}\cdot e^{-3\sqrt2 L/2}
		\le C_mP(L)^3(1+L)^me^{-3\sqrt2 L/2},
		\]
		while \(e^{-3\sqrt2 L/2}+P(L)^3e^{-3\sqrt2 L/2}\le2P(L)^3(1+L)^me^{-3\sqrt2 L/2}\). This proves
		\eqref{eq:J-goal}. Together with \eqref{eq:I-split}, \eqref{eq:isolated-zero} and
		\eqref{eq:Eshift-bound}, it proves
		\eqref{eq:two-layer-force}--\eqref{eq:two-layer-force-error}.
		Finally, the left-neighbour formula follows by reflection: since
		\(\Upsilon^-_L(y)=-\Upsilon_L(-y)\) and \(Q'\) is even, the corresponding integral is the
		opposite of the one computed above.
	\end{proof}
	
	In the sequel we repeatedly estimate products of tails of the profile \(Q_{\eta,m}\) centred at different points, and we use some elementary properties of the polynomial \(P=\mathscr P_m\), namely the geometric summation \textup{(G)}, the monotonicity \textup{(M)} and the sampling property \textup{(S)}. These estimates are collected in Lemma~\ref{lem:tail-products} and Remark~\ref{rem:tail-props} in Appendix~\ref{app:tails}. We stress that in \textup{(M)} a number \(\underline L_m\ge1\) is fixed, and that the threshold \(\rho_m\) appearing below always satisfies \(\rho_m\le1/\underline L_m\).

	\subsection{The multi-layer metastable profile }\label{sectionconstruction}
	
	For \(\bh\in\Omega_\rho\), we define a strictly increasing sequence
	\((\xi_\nu)_{\nu\in\Z}\) by
	\begin{align*}
		\xi_j&=h_j &&(1\leq j\leq N),\\
		\xi_{N+r}&=2-h_{N+1-r} &&(1\leq r\leq N),\\
		\xi_{\nu+2N}&=\xi_\nu+2,
	\end{align*}
	and put \(\sigma_\nu=(-1)^{\nu+1}\).  Let \(s_{\bh}\) be the
	\(2\)-periodic step function equal to \(-1\) on \((-h_1,h_1)\) and
	having jump \(2\sigma_\nu\) at \(\xi_\nu\).  Define
	\begin{equation}\label{eq:reflected-train}
		\mathcal W_{\lambda,m}^{\bh}(x):=
		s_{\bh}(x)+\sum_{\nu\in\Z}\sigma_\nu
		\left[
		Q_{\eta,m}\!\left(\frac{x-\xi_\nu}{\varepsilon}\right)
		-\operatorname{sgn}(x-\xi_\nu)
		\right].
	\end{equation}
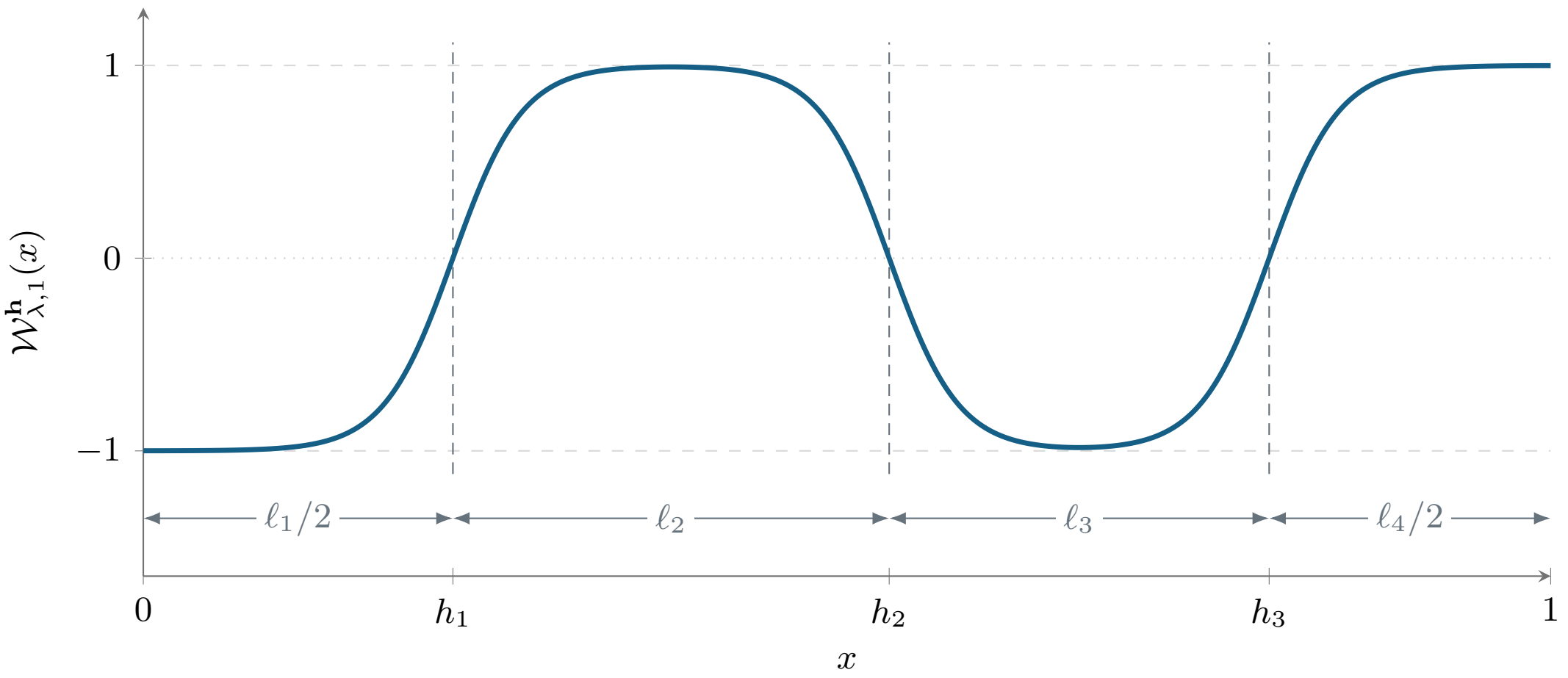
\begin{figure}[htbp]
	\centering
	\begin{tikzpicture}
		\definecolor{cpblue}{HTML}{155E86}
		\definecolor{cpgray}{HTML}{66727C}
		
		\def\cpeps{0.035}
		\def\cpeta{0.2}
		\def\cpha{0.22}
		\def\cphb{0.53}
		\def\cphc{0.80}
		
		\begin{axis}[
			width=0.95\textwidth,
			height=6.7cm,
			xmin=0, xmax=1,
			ymin=-1.65, ymax=1.30,
			axis lines=left,
			axis line style={black!55},
			tick style={black!55},
			xtick={0,\cpha,\cphb,\cphc,1},
			xticklabels={$0$,$h_1$,$h_2$,$h_3$,$1$},
			ytick={-1,0,1},
			xlabel={$x$},
			ylabel={$\mathcal W_{\lambda,1}^{\mathbf h}(x)$},
			label style={font=\small},
			tick label style={font=\small},
			clip=false,
			declare function={
				cpq(\t) = 1 - 2/(exp(sqrt(2)*\t) + 1);
				cpQ(\t) = cpq(\t)
				+ \cpeta^2*(1 - cpq(\t)^2)
				*(cpq(\t)/6 - \t/(12*sqrt(2)));
				cpperiod(\s) =
				cpQ((\s-\cpha)/\cpeps)
				- cpQ((\s-\cphb)/\cpeps)
				+ cpQ((\s-\cphc)/\cpeps)
				- cpQ((\s-2+\cphc)/\cpeps)
				+ cpQ((\s-2+\cphb)/\cpeps)
				- cpQ((\s-2+\cpha)/\cpeps);
			},
			]
			
			\addplot[black!15,dashed]
			coordinates {(0,-1) (1,-1)};
			\addplot[black!15,dashed]
			coordinates {(0,1) (1,1)};
			\addplot[black!20,dotted]
			coordinates {(0,0) (1,0)};
			
			\draw[cpgray,densely dashed]
			(axis cs:\cpha,-1.12)--(axis cs:\cpha,1.12);
			\draw[cpgray,densely dashed]
			(axis cs:\cphb,-1.12)--(axis cs:\cphb,1.12);
			\draw[cpgray,densely dashed]
			(axis cs:\cphc,-1.12)--(axis cs:\cphc,1.12);
			
			\addplot[
			cpblue,
			line width=1.3pt,
			no marks,
			domain=0:1,
			samples=401,
			]
			{-1+cpperiod(x+2)+cpperiod(x)+cpperiod(x-2)};
			
			\draw[
			{Latex[length=1.5mm]}-{Latex[length=1.5mm]},
			cpgray
			]
			(axis cs:0,-1.35)
			--node[fill=white,inner sep=2pt,font=\small]
			{$\ell_1/2$}
			(axis cs:\cpha,-1.35);
			
			\draw[
			{Latex[length=1.5mm]}-{Latex[length=1.5mm]},
			cpgray
			]
			(axis cs:\cpha,-1.35)
			--node[fill=white,inner sep=2pt,font=\small]
			{$\ell_2$}
			(axis cs:\cphb,-1.35);
			
			\draw[
			{Latex[length=1.5mm]}-{Latex[length=1.5mm]},
			cpgray
			]
			(axis cs:\cphb,-1.35)
			--node[fill=white,inner sep=2pt,font=\small]
			{$\ell_3$}
			(axis cs:\cphc,-1.35);
			
			\draw[
			{Latex[length=1.5mm]}-{Latex[length=1.5mm]},
			cpgray
			]
			(axis cs:\cphc,-1.35)
			--node[fill=white,inner sep=2pt,font=\small]
			{$\ell_4/2$}
			(axis cs:1,-1.35);
			
		\end{axis}
	\end{tikzpicture}
		\caption{A corrected reflected profile with three transition
			layers and phase \(-1\) near \(x=0\).
			The dashed lines indicate the parameter centres
			\(h_1,h_2,h_3\).
			The boundary distances are
			\(\ell_1/2=h_1\) and \(\ell_4/2=1-h_3\), while
			\(\ell_2=h_2-h_1\) and \(\ell_3=h_3-h_2\).
			The plot uses \(m=1\), \(\varepsilon=0.035\), and \(\eta=0.2\);
			the reflected series is truncated to three periods.}
		\label{fig:three-layer-profile}
	\end{figure}
	Set \(\operatorname{sgn}(0)=0\) and give \(s_{\bh}\) its midpoint value
	at each jump.  Away from the centres, the tail series and its derivatives
	converge locally uniformly.  Near a centre, if one first combines \(s_{\bh}\)
	with the corresponding sign term, their jumps cancel and leave a constant.
	The remaining tails have locally uniformly convergent derivatives.
	Thus \(\mathcal W_{\lambda,m}^{\bh}\) is smooth also at the centres. 	From now on, given $\mathcal W_{\lambda,m}^{\bh}(x)$, we call the points $\xi_\nu$ the \textit{centres} of the profile; the layer positions are the \(h_j\), and the other centres are their reflected images.
	We now show some important properties on $\mathcal W_{\lambda,m}^{\bh}$
	\begin{lemma}[Reflection symmetries and exact Neumann conditions]
		\label{lem:reflected-profile-symmetry}
		The reflected multi-layer profile satisfies
		\[
		\mathcal W_{\lambda,m}^{\bh}(x+2)
		=
		\mathcal W_{\lambda,m}^{\bh}(x),
		\qquad
		\mathcal W_{\lambda,m}^{\bh}(-x)
		=
		\mathcal W_{\lambda,m}^{\bh}(x),
		\qquad 
		\mathcal W_{\lambda,m}^{\bh}(2-x)
		=
		\mathcal W_{\lambda,m}^{\bh}(x),
		\qquad x\in\R.
		\]
		In particular, its lattice samples satisfy the
		Neumann conditions exactly.
	\end{lemma}
	
	\begin{proof}
	We write \(Q:=Q_{\eta,m}\) as before and
		\[
		a_\nu(x)
		:=
		\sigma_\nu
		\left[
		Q\left(\frac{x-\xi_\nu}{\varepsilon}\right)
		-
		\operatorname{sgn}(x-\xi_\nu)
		\right],
		\]
		so that
		\[
		\mathcal W_{\lambda,m}^{\bh}(x)
		=
		s_{\bh}(x)+\sum_{\nu\in\Z}a_\nu(x).
		\]
		The exponential tail estimates imply absolute convergence
		of this series, so the reindexings below are justified.
		
		\textit{Symmetries of the centres and orientations.}
		By construction,
		\[
		\xi_{\nu+2N}=\xi_\nu+2,
		\qquad
		\sigma_{\nu+2N}=\sigma_\nu.
		\]
		Moreover,
		\[
		\xi_{1-\nu}=-\xi_\nu,
		\qquad
		\sigma_{1-\nu}=-\sigma_\nu.
		\]
		Indeed, for \(1\leq j\leq N\),
		\[
		\xi_{2N+1-j}=2-h_j,
		\]
		and therefore
		\[
		\xi_{1-j}
		=
		\xi_{2N+1-j}-2
		=
		-h_j
		=
		-\xi_j.
		\]
		The same identity follows for the remaining indices by
		reflection and the periodic extension of the centres.
		The orientation identity follows directly from
		\(\sigma_\nu=(-1)^{\nu+1}\).
		
		\textit{Symmetries of the step function.}
		The function \(s_{\bh}\) is \(2\)-periodic by definition.
		To verify its evenness, let us consider \(x\mapsto s_{\bh}(-x)\).
		At \(x=\xi_\nu\), this function has jump
		\[
		-2\sigma_{1-\nu}=2\sigma_\nu,
		\]
		which is the jump of \(s_{\bh}\) at the same point.
		Both functions equal \(-1\) on \((-h_1,h_1)\).
		They therefore agree on every interval between consecutive
		centres. The midpoint convention at the jumps gives
		\[
		s_{\bh}(-x)=s_{\bh}(x)
		\qquad\text{for every }x\in\R.
		\]
		
		\textit{Symmetries of the correction terms.}
		Since both \(Q\) and \(\operatorname{sgn}\) are odd,
		\[
		\begin{aligned}
			a_\nu(-x)
			&=
			-\sigma_\nu
			\left[
			Q\left(\frac{x+\xi_\nu}{\varepsilon}\right)
			-
			\operatorname{sgn}(x+\xi_\nu)
			\right] \\
			&=
			a_{1-\nu}(x).
		\end{aligned}
		\]
		Here the identity also holds at the centres because
		\(Q(0)=\operatorname{sgn}(0)=0\).
		Reindexing the absolutely convergent series yields
		\[
		\begin{aligned}
			\mathcal W_{\lambda,m}^{\bh}(-x)
			&=
			s_{\bh}(-x)+\sum_{\nu\in\Z}a_\nu(-x) \\
			&=
			s_{\bh}(x)+\sum_{\nu\in\Z}a_{1-\nu}(x)
			=
			\mathcal W_{\lambda,m}^{\bh}(x).
		\end{aligned}
		\]
		Similarly, the identities for the periodically extended
		centres and orientations give
		\[
		a_\nu(x+2)=a_{\nu-2N}(x).
		\]
		Together with the periodicity of \(s_{\bh}\), this proves
		\[
		\mathcal W_{\lambda,m}^{\bh}(x+2)
		=
		\mathcal W_{\lambda,m}^{\bh}(x).
		\]
		Combining periodicity and evenness, we obtain
		\[
		\mathcal W_{\lambda,m}^{\bh}(2-x)
		=
		\mathcal W_{\lambda,m}^{\bh}(-x)
		=
		\mathcal W_{\lambda,m}^{\bh}(x).
		\]
		
		\textit{The boundary conditions.}
		For the cell-centred grid,
		\[
		x_0=-\frac{\lambda}{2}=-x_1,
		\qquad
		x_{n+1}=1+\frac{\lambda}{2}=2-x_n.
		\]
		Thus, writing
		\[
		W_i:=\mathcal W_{\lambda,m}^{\bh}(x_i),
		\qquad 0\leq i\leq n+1,
		\]
		the two reflection identities give
		\[
		W_0=W_1,
		\qquad
		W_{n+1}=W_n.
		\]
		These are precisely the discrete Neumann conditions.
	\end{proof}

	\subsection{Estimates for the multi-layer profile}\label{subsectionestimates}
	
	Fix a nonnegative integer \(m\). Throughout this discussion,
	\(0<\eta\leq\eta_m\leq1\), \(0<\rho\leq\rho_m\), and
	\(\bh\in\Omega_\rho\), unless a statement specifies otherwise.
	The positive thresholds \(\eta_m,\rho_m\) may be decreased finitely
	many times. Taking their final values gives a common parameter range
	for all the results below. 
	
	In the following, we use the abbreviations
	\[
	\mathcal W:=\mathcal W_{\lambda,m}^{\bh},\qquad
	W:=W_{\lambda,m}^{\bh}=\mathcal S_\lambda\mathcal W.
	\]
	Recall that
	\[
	L_j:=\frac{\ell_j}{\varepsilon},\qquad
	L_*:=\min_j L_j,\qquad b_j:=e^{-\sqrt2 L_j},\qquad
	b_*:=e^{-\sqrt2 L_*},\qquad P_m:=P(L_*).
	\]
	The lattice residual, parameter tangents, and linearized operator are
	\[
	R_m(\bh):=\Fop(W),\qquad
	T_j^{\bh}:=\partial_{h_j}W,\qquad
	L_{\lambda,m}^{\bh}:=-\varepsilon^2\Delta_\lambda+f'(W).
	\]
	We suppress the superscript \(\bh\) on the tangents when convenient.
	Their smooth counterparts are
	\[
	\mathcal T_j:=\partial_{h_j}\mathcal W,\qquad
	\mathcal R:=\mathfrak D_{\varepsilon,\lambda}\mathcal W-f(\mathcal W),
	\]
	where
	\[
	(\mathfrak D_{\varepsilon,\lambda}z)(x)
	:=\frac{\varepsilon^2}{\lambda^2}
	\{z(x+\lambda)-2z(x)+z(x-\lambda)\}.
	\]
	Sampling commutes with parameter differentiation, so that
	\(T_j=\mathcal S_\lambda\mathcal T_j\).
	In the variable \(y=(x-\xi)/\varepsilon\), the operator
	\(\mathfrak D_{\varepsilon,\lambda}\) acts as \(\mathcal D_\eta\).
	For translated profiles, a prime denotes differentiation of the
	inner argument; for example,
	\(Q_\nu'(x):=Q'((x-\xi_\nu)/\varepsilon)\).
	
	\begin{remark}\label{rem:spacing-tails}
		We record some properties of the distances between layer
		centres, the individual tails, and their sums.
		
		Consecutive centres satisfy
		\[
		\xi_{\nu+1}-\xi_\nu
		\in\{\ell_1,\ldots,\ell_{N+1}\}.
		\]
		Indeed,
		\[
		\xi_1-\xi_0=2h_1=\ell_1,
		\qquad
		\xi_{N+1}-\xi_N=2-2h_N=\ell_{N+1},
		\]
		the reflected centres reproduce the gaps in reverse order,
		and the pattern repeats with period \(2N\). Hence
		\begin{equation}\label{eq:spacing}
			|\xi_\nu-\xi_\mu|
			\geq|\nu-\mu|\,\varepsilon L_*,
			\qquad \nu,\mu\in\Z.
		\end{equation}
		Since \(\bh\in\Omega_\rho\), we have
		\(L_*\geq1/\rho\geq1/\rho_m\).
		
		One then can set
		\[
		Q_\nu(x):=Q\left(\frac{x-\xi_\nu}{\varepsilon}\right),
		\qquad
		E_\nu(x):=E\left(\frac{x-\xi_\nu}{\varepsilon}\right),
		\qquad
		\tau_\nu(x):=\sigma_\nu\operatorname{sgn}(x-\xi_\nu),
		\]
		and write \(s:=s_{\bh}\). Recalling that
		\[
		a_\nu(x)
		:=
		\sigma_\nu
		\left\{
		Q_\nu(x)-\operatorname{sgn}(x-\xi_\nu)
		\right\},
		\]
		then
		\[
		\sigma_\nu Q_\nu=\tau_\nu+a_\nu,
		\qquad
		\mathcal W=s+\sum_{\nu\in\Z}a_\nu.
		\]
		By the bound \(|p_{\sigma,a}(s)|\leq C_{m,a}\mathscr P_m(s)e^{-\sqrt2s}\), \(s\geq0\),
		established in the proof of Lemma~\ref{lem:tail-products}, for every integer \(a\geq0\),
		\[
		|\partial_x^a a_\nu(x)|
		\leq
		C_{m,a}\varepsilon^{-a}
		P\left(\frac{|x-\xi_\nu|}{\varepsilon}\right)
		e^{-\sqrt2|x-\xi_\nu|/\varepsilon},
		\qquad x\ne\xi_\nu,
		\]
		and
		\[
		\left|
		\partial_x^a
		\left[
		Q'\left(\frac{x-\xi_\nu}{\varepsilon}\right)
		\right]
		\right|
		\leq
		C_{m,a}\varepsilon^{-a}
		P\left(\frac{|x-\xi_\nu|}{\varepsilon}\right)
		e^{-\sqrt2|x-\xi_\nu|/\varepsilon},
		\qquad x\in\R.
		\]
		By \eqref{eq:spacing}, on each side of \(x\), the scaled
		distances \(|x-\xi_\nu|/\varepsilon\), arranged in increasing
		order, have consecutive differences at least \(L_*\geq1\).
		The geometric summation estimate \textup{(G)} therefore gives
		\begin{equation}\label{eq:tail-sum-bounded}
			\begin{aligned}
				\sum_{\nu\in\Z}
				P\left(\frac{|x-\xi_\nu|}{\varepsilon}\right)
				e^{-\sqrt2|x-\xi_\nu|/\varepsilon}
				&\leq C_m,\\
				\sum_{\nu\in\Z}
				e^{-\beta|x-\xi_\nu|/\varepsilon}
				&\leq C_m.
			\end{aligned}
		\end{equation}
		Two further facts will be used repeatedly.
		
		\emph{(a) Plateau values.}
		The jump of \(s\) at \(\xi_\nu\) is \(2\sigma_\nu\), and
		\(s=\pm1\) away from the centres. Thus
		\[
		s=-\sigma_\nu
		\quad\text{on }(\xi_{\nu-1},\xi_\nu),
		\qquad
		s=\sigma_\nu
		\quad\text{on }(\xi_\nu,\xi_{\nu+1}),
		\]
		and consequently
		\begin{equation}\label{eq:plateau-values}
			\tau_\nu=s
			\quad\text{on }
			(\xi_{\nu-1},\xi_{\nu+1})\setminus\{\xi_\nu\}.
		\end{equation}
		
		\emph{(b) Local form near a layer.}
		Let \(J_\nu\) be the interval of \(\xi_\nu\), bounded
		by the midpoints to its neighbouring centres.
		By \eqref{eq:plateau-values} and cancellation of the jumps
		at \(\xi_\nu\),
		\[
		\mathcal W=\sigma_\nu Q_\nu+r_\nu
		\quad\text{on }J_\nu,
		\qquad
		r_\nu:=\sum_{\mu\ne\nu}a_\mu.
		\]
		For every \(x\in J_\nu\) and \(\mu\ne\nu\),
		\[
		\frac{|x-\xi_\mu|}{\varepsilon}\geq\frac{L_*}{2}.
		\]
		The differentiated tail estimates therefore give
		\begin{equation}\label{eq:remote-tail}
			|\partial_x^a r_\nu(x)|
			\leq
			C_{m,a}\varepsilon^{-a}
			\sum_{\mu\ne\nu}
			P\left(\frac{|x-\xi_\mu|}{\varepsilon}\right)
			e^{-\sqrt2|x-\xi_\mu|/\varepsilon},
			\qquad x\in J_\nu.
		\end{equation}
		Together with \eqref{eq:tail-sum-bounded}, this implies
		\[
		\|\partial_x^a\mathcal W\|_{L^\infty(\R)}
		\leq C_{m,a}\varepsilon^{-a},
		\qquad a\geq0.
		\]
		In particular, \(\|\mathcal W\|_{L^\infty(\R)}\leq C_m\).
	\end{remark}
	We now derive some preliminary estimates on the configuration of the residual associated on the approximate slow manifold.
	\begin{lemma}[Exact residual identities]
		\label{lem:multilayer-residual-identities}
		Let \(\rho\leq\rho_m\), \(\eta\leq\eta_m\) and \(\bh\in\Omega_\rho\). The smooth residual admits the exact identities
		\begin{equation}\label{eq:exact-train-difference}
			\mathfrak D_{\varepsilon,\lambda}\mathcal W_{\lambda,m}^{\bh}(x)
			=\sum_{\nu\in\Z}\sigma_\nu(\mathcal D_\eta Q)\Bigl(\frac{x-\xi_\nu}{\varepsilon}\Bigr),
		\end{equation}
		\begin{equation}\label{eq:residual-split}
			\mathcal R=\sum_\nu\sigma_\nu E_\nu+H,\qquad
			H:=\sum_\nu f(\sigma_\nu Q_\nu)-f(\mathcal W),
		\end{equation}
		
		The series and their spatial derivatives converge absolutely and
		locally uniformly. Moreover,
		\begin{equation}\label{eq:residual-sampled}
			R_m(\bh)=\mathcal S_\lambda\mathcal R,
		\end{equation}
		
		where \(\mathcal R\) is smooth, \(2\)-periodic, and even about
		\(0\) and \(1\). Off the layer centres, its interaction term satisfies
		\begin{equation}\label{eq:exact-cubic-train-expansion}
			H=3\sum_\nu(\tau_\nu-s)a_\nu^2-6s\sum_{\nu<\mu}a_\nu a_\mu
			-3\sum_{\nu\ne\mu}a_\nu^2a_\mu-6\sum_{\nu<\mu<\kappa}a_\nu a_\mu a_\kappa .
		\end{equation}
	\end{lemma}
	
	\begin{proof}
		We first prove \eqref{eq:exact-train-difference}.
		
		Let \(x\) be fixed. The value \(\mathfrak D_{\varepsilon,\lambda}\mathcal W(x)\) is a linear
		combination of \(\mathcal W(x)\) and \(\mathcal W(x\pm\lambda)\), and the series
		\eqref{eq:reflected-train} converges absolutely at each of these three points. Hence
		\[
		\mathfrak D_{\varepsilon,\lambda}\mathcal W(x)
		=\sum_\nu\sigma_\nu(\mathcal D_\eta Q)\Bigl(\frac{x-\xi_\nu}{\varepsilon}\Bigr)
		+\mathfrak D_{\varepsilon,\lambda}\Bigl[s-\sum_{\nu\in F_x}\sigma_\nu\operatorname{sgn}(\cdot-\xi_\nu)\Bigr](x),
		\]
		where \(F_x:=\{\nu:\xi_\nu\in[x-\lambda,x+\lambda]\}\) is finite; for \(\nu\notin F_x\) the
		function \(\operatorname{sgn}(\cdot-\xi_\nu)\) is constant on \([x-\lambda,x+\lambda]\) and is
		annihilated by \(\mathfrak D_{\varepsilon,\lambda}\). On \([x-\lambda,x+\lambda]\), the function
		\(s-\sum_{\nu\in F_x}\sigma_\nu\operatorname{sgn}(\cdot-\xi_\nu)\) has no jumps (each jump
		\(2\sigma_\nu\) of \(s\) is cancelled), and by the midpoint conventions it is constant,
		including at the centres. So the last term vanishes. Absolute convergence of
		\eqref{eq:exact-train-difference} and of its derivatives follows from
		\(\mathcal D_\eta Q=E+f(Q)\), from \eqref{eq:Qm-residual}, from
		\(|\partial^a_yf(Q(y))|\le C_{m,a}\mathscr P_m(|y|)e^{-\sqrt2|y|}\) (since \(f(\pm1)=0\)), and
		from \eqref{eq:tail-sum-bounded}.
		
		Since \(f\) is odd, \(\sigma_\nu f(Q_\nu)=f(\sigma_\nu Q_\nu)\), and therefore \eqref{eq:residual-split} follows, with absolutely convergent series.
		Because \(\mathcal W\) is even about \(0\), we have
		\(\mathcal W(x_0)=\mathcal W(-\lambda/2)=\mathcal W(x_1)\), and similarly at \(x_{n+1}\). Hence
		\(\varepsilon^2(\Delta_\lambda W_{\lambda,m}^{\bh})_i=\mathfrak D_{\varepsilon,\lambda}\mathcal W(x_i)\)
		for every \(1\le i\le n\), and \eqref{eq:residual-sampled} follows.
		Thus the lattice residual is the sample of a smooth, \(2\)-periodic function that is even
		about \(0\) and \(1\), with no separate boundary error.
		
		Let us now come to the proof of \eqref{eq:exact-cubic-train-expansion}.
		Off the centres, \(\sigma_\nu Q_\nu=\tau_\nu+a_\nu\) with \(\tau_\nu=\pm1\), and
		\(\mathcal W=s+\Sigma_\nu a_\nu\) with \(s=\pm1\). For \(\tau=\pm1\),
		\(f(\tau+a)=2a+3\tau a^2+a^3\). Using this for every \(\nu\) and for \(f(s+\Sigma_\nu a_\nu)\), and
		expanding \((\Sigma_\nu a_\nu)^2\) and \((\Sigma_\nu a_\nu)^3\) (all sums converge absolutely by
		\eqref{eq:tail-sum-bounded}), the linear terms and the pure cubes cancel and
		we obtain \eqref{eq:exact-cubic-train-expansion}.
		In the simplest case of a plateau of sign \(s\) carrying two tails \(a,b\), this reads
		\begin{equation}\label{eq:cubic-interaction}
			f(s+a)+f(s+b)-f(s+a+b)=-3ab(2s+a+b):
		\end{equation}
		the linear terms cancel, so two first-order tails leave a residual of the order of
		their product, not of each tail.
	\end{proof}
	
	\subsection{Residual and tangent estimates}\label{subsectionresidual}
	We here give an estimate on the residual for every configuration of the approximate slow manifold and as well on its tangential derivatives.
	\begin{proposition}[Residual estimates]
		\label{prop:multilayer-residual}
		\label{prop:train-estimates}
		For each fixed \(m\), there exist \(\rho_m,\eta_m,C_m>0\)
		such that, whenever \(0<\rho\leq\rho_m\), \(0<\eta\leq\eta_m\),
		and \(\bh\in\Omega_\rho\), uniformly for \(1\leq j\leq N\),
		\begin{align}
			\|R_m(\bh)\|_\infty
			&\leq C_m\{\eta^{2m+2}+P_m^2b_*\},
			\label{eq:train-res-inf}\\
			\|R_m(\bh)\|_\lambda
			&\leq C_m\varepsilon^{1/2}
			\{\eta^{2m+2}+P_m^2(1+L_*)^{1/2}b_*\},
			\label{eq:train-res-l2}\\
			\|\partial_{h_j}R_m(\bh)\|_\lambda
			&\leq C_m\varepsilon^{-1/2}
			\{\eta^{2m+2}+P_m^2(1+L_*)^{1/2}b_*\}.
			\label{eq:train-dres}
		\end{align}
	\end{proposition}
	
	\begin{proof}
		We first estimate the interaction term on each gap, then control
		the residual and its parameter derivatives.
		
		\textit{A localized bound for \(H\).}
		Let \(G=[\xi_\nu,\xi_{\nu+1}]\) have inner length \(L_G\geq L_*\).
		We claim that
		\begin{equation}\label{eq:H-gap-bound}
			|H(x)|\leq C_m\bigl[
			P(L_G)^2e^{-\sqrt2L_G}
			+P_m^2b_*\bigl(e^{-|x-\xi_\nu|/\varepsilon}
			+e^{-|x-\xi_{\nu+1}|/\varepsilon}\bigr)\bigr],
			\qquad x\in G.
		\end{equation}
		Call \(\nu,\nu+1\) the adjacent indices and all others outer indices,
		and put
		\(\Sigma_{\rm out}(x):=\sum_{\mu\notin\{\nu,\nu+1\}}
		P(|x-\xi_\mu|/\varepsilon)e^{-\sqrt2|x-\xi_\mu|/\varepsilon}\).
		For \(\mu\leq\nu-1\), we have
		\(|x-\xi_\mu|=|x-\xi_\nu|+|\xi_\nu-\xi_\mu|\).
		The scaled distances therefore start at least at
		\(|x-\xi_\nu|/\varepsilon+L_*\) and have consecutive differences
		at least \(L_*\). By \textup{(G)} and \textup{(M)},
		\[
		\begin{aligned}
			\sum_{\mu\leq\nu-1}
			P(|x-\xi_\mu|/\varepsilon)e^{-\sqrt2|x-\xi_\mu|/\varepsilon}
			&\leq C P(L_*)(1+|x-\xi_\nu|/\varepsilon)^m
			e^{-\sqrt2|x-\xi_\nu|/\varepsilon}b_*\\
			&\leq CP_mb_*e^{-|x-\xi_\nu|/\varepsilon}.
		\end{aligned}
		\]
		The analogous estimate on the right gives
		\begin{equation}\label{eq:outer-sum}
			\Sigma_{\rm out}(x)\leq C_mP_mb_*
			\bigl(e^{-|x-\xi_\nu|/\varepsilon}
			+e^{-|x-\xi_{\nu+1}|/\varepsilon}\bigr),
			\qquad x\in G.
		\end{equation}
		We estimate \eqref{eq:exact-cubic-train-expansion} using
		\(|a_\mu(x)|\leq CP(|x-\xi_\mu|/\varepsilon)
		e^{-\sqrt2|x-\xi_\mu|/\varepsilon}\) and
		\eqref{eq:tail-sum-bounded}:
		\begin{itemize}
			\item The adjacent pair satisfies
			\[
			|a_\nu a_{\nu+1}|
			\leq CP(|x-\xi_\nu|/\varepsilon)
			P(|x-\xi_{\nu+1}|/\varepsilon)e^{-\sqrt2L_G}
			\leq CP(L_G)^2e^{-\sqrt2L_G},
			\]
			since \(|x-\xi_\nu|+|x-\xi_{\nu+1}|=\varepsilon L_G\).
			
			\item The adjacent mixed cubes are bounded by
			\(C|a_\nu a_{\nu+1}|\). Every other mixed pair and every
			triple with distinct indices contains an outer index;
			their total is bounded by \(C\Sigma_{\rm out}\).
			
			\item The squares with adjacent index vanish in the interior
			of \(G\) by \eqref{eq:plateau-values}; those with outer index
			contribute at most \(C\Sigma_{\rm out}\).
		\end{itemize}
		Using \eqref{eq:outer-sum} and \(P_m\leq P_m^2\) proves
		\eqref{eq:H-gap-bound} off the centres, and continuity gives
		the estimate everywhere on \(G\).
		
		\textit{Proof of \eqref{eq:train-res-inf}.}
		By \eqref{eq:Qm-residual} and \eqref{eq:tail-sum-bounded},
		\(\bigl|\sum_\nu\sigma_\nu E_\nu(x)\bigr|
		\leq C\eta^{2m+2}\sum_\nu e^{-\beta|x-\xi_\nu|/\varepsilon}
		\leq C\eta^{2m+2}\).
		Moreover, \eqref{eq:H-gap-bound} and \textup{(M)} give
		\(|H|\leq CP_m^2b_*\).
		Together with \eqref{eq:residual-split} and
		\eqref{eq:residual-sampled}, this proves \eqref{eq:train-res-inf}.
		
		\textit{Proof of \eqref{eq:train-res-l2}.}
		By \eqref{eq:residual-sampled},
		\(\|R_m\|_\lambda^2\leq
		2\lambda\sum_i|\sum_\nu\sigma_\nu E_\nu(x_i)|^2
		+2\lambda\sum_iH(x_i)^2\).
		
		For the first term, the uniform bound
		\(\sum_\nu e^{-\beta|x-\xi_\nu|/\varepsilon}\leq C\)
		implies
		\[
		\Bigl|\sum_\nu\sigma_\nu E_\nu(x)\Bigr|^2
		\leq C\eta^{4m+4}\sum_\nu e^{-\beta|x-\xi_\nu|/\varepsilon}.
		\]
		For each \(\nu\), \textup{(S)} gives
		\[
		\lambda\sum_{i=1}^ne^{-\beta|x_i-\xi_\nu|/\varepsilon}
		\leq C\varepsilon e^{-\beta\delta_\nu/(2\varepsilon)},
		\qquad
		\delta_\nu:=\operatorname{dist}(\xi_\nu,[0,1]).
		\]
		There are \(N\) centres in \([0,1]\), and the scaled distances
		of the others form two sequences with gaps at least \(L_*\).
		Summing over \(\nu\) therefore bounds the defect contribution
		by \(C\varepsilon\eta^{4m+4}\).
		
		For the second term, the \(N+1\) gaps \([\xi_\nu,\xi_{\nu+1}]\), \(0\leq\nu\leq N\),
		cover \([0,1]\). On each gap \(G\), square
		\eqref{eq:H-gap-bound}. Since there are at most
		\(\varepsilon L_G/\lambda+1\) nodes in \(G\), the constant
		term contributes at most
		\((\varepsilon L_G+\lambda)P(L_G)^4e^{-2\sqrt2L_G}\).
		Also, \textup{(S)} gives
		\(\lambda\sum_i e^{-2|x_i-\xi_\nu|/\varepsilon}
		\leq C\varepsilon\). Using \(\lambda\leq\varepsilon\)
		and \textup{(M)}, we obtain
		\[
		\lambda\sum_{x_i\in G}H(x_i)^2
		\leq C\varepsilon\bigl[
		(1+L_G)P(L_G)^4e^{-2\sqrt2L_G}+P_m^4b_*^2\bigr]
		\leq C\varepsilon(1+L_*)P_m^4b_*^2.
		\]
		Summing over the gaps yields
		\[
		\|R_m\|_\lambda^2
		\leq C\varepsilon
		\{\eta^{4m+4}+(1+L_*)P_m^4b_*^2\}
		\leq C\varepsilon
		\{\eta^{2m+2}+P_m^2(1+L_*)^{1/2}b_*\}^2,
		\]
		which proves \eqref{eq:train-res-l2}.
		
		\textit{Proof of \eqref{eq:train-dres}.}
		The parameter \(h_j\) enters only through the centres of its
		family \(F_j:=\{\mu:\xi_\mu=\pm h_j+2k,\ k\in\Z\}\), with
		\(\partial_{h_j}\xi_\mu=\pm1\).
		Away from the centres, moving \(\xi_\mu\) slightly changes
		neither \(s(x)\) nor \(\operatorname{sgn}(x-\xi_\mu)\), so
		\(\partial_{\xi_\mu}\mathcal W
		=-\varepsilon^{-1}\sigma_\mu Q_\mu'\);
		this identity extends everywhere by smoothness.
		Here primes denote derivatives of the inner argument.
		Differentiating \eqref{eq:residual-split},
		\[
		\partial_{\xi_\mu}\mathcal R
		=-\varepsilon^{-1}\sigma_\mu E_\mu'
		-\varepsilon^{-1}\sigma_\mu Q_\mu'
		\{f'(\sigma_\mu Q_\mu)-f'(\mathcal W)\}.
		\]
		The first terms (the defect terms) are treated as above, with an additional
		factor \(\varepsilon^{-1}\).
		For the second terms (the interaction terms), use
		\(f'(\mathcal W)-f'(\sigma_\mu Q_\mu)
		=3(\mathcal W-\sigma_\mu Q_\mu)
		(\mathcal W+\sigma_\mu Q_\mu)\).
		
		On \(G=[\xi_\nu,\xi_{\nu+1}]\), if
		\(\mu\in\{\nu,\nu+1\}\), then
		\(\mathcal W-\sigma_\mu Q_\mu=\sum_{p\ne\mu}a_p\)
		by \eqref{eq:plateau-values}. Writing \(\mu'\) for the
		other adjacent index, the corresponding term is bounded by
		\[
		\begin{aligned}
			&C\varepsilon^{-1}
			P(|x-\xi_\mu|/\varepsilon)e^{-\sqrt2|x-\xi_\mu|/\varepsilon}
			\bigl[
			P(|x-\xi_{\mu'}|/\varepsilon)
			e^{-\sqrt2|x-\xi_{\mu'}|/\varepsilon}
			+\Sigma_{\rm out}(x)\bigr]\\
			&\qquad\leq
			C\varepsilon^{-1}
			\bigl[P(L_G)^2e^{-\sqrt2L_G}+\Sigma_{\rm out}(x)\bigr].
		\end{aligned}
		\]
		If \(\mu\) is outer, its contribution is at most
		\(C\varepsilon^{-1}P(|x-\xi_\mu|/\varepsilon)
		e^{-\sqrt2|x-\xi_\mu|/\varepsilon}\);
		summing gives \(C\varepsilon^{-1}\Sigma_{\rm out}(x)\).
		Thus \(\varepsilon|\partial_{h_j}H|\) satisfies the bound
		\eqref{eq:H-gap-bound}, and the preceding \(L^2\) computation gives
		\[
		\|\partial_{h_j}R_m\|_\lambda
		\leq C\varepsilon^{-1/2}
		\{\eta^{2m+2}+P_m^2(1+L_*)^{1/2}b_*\}.
		\]
	\end{proof}
	We now deduce some estimates on the parameter tangents defined in the beginning of Subsection \ref{subsectionestimates}.
	\begin{proposition}[Tangent and Gram-matrix estimates]
		\label{prop:multilayer-tangents}
		For each fixed \(m\), there exist \(\rho_m,\eta_m,C_m>0\)
		such that the following estimates hold whenever
		\(0<\rho\leq\rho_m\), \(0<\eta\leq\eta_m\), and
		\(\bh\in\Omega_\rho\).
		Uniformly for \(1\leq j,k\leq N\),
		\begin{equation}\label{eq:train-tangent-bounds}
			\|T_j\|_\infty\leq C_m\varepsilon^{-1},\quad
			\|T_j\|_\lambda\leq C_m\varepsilon^{-1/2},\quad
			\lambda\sum_i|T_{j,i}|\leq C_m,\quad
			\lambda\sum_i|\partial_{h_k}T_{j,i}|\leq C_m\varepsilon^{-1}
		\end{equation}
		and, with \(S_{\eta,m}:=\int_\R|Q'|^2\,dy\),
		\begin{equation}\label{eq:train-Gram}
			\langle T_k,T_j\rangle_\lambda
			=\frac{S_{\eta,m}}{\varepsilon}\delta_{jk}
			+O_m\!\left(\frac{\eta^{2m+2}
				+P_m^2(1+L_*)b_*}{\varepsilon}\right).
		\end{equation}
		The parameter tangents also satisfy the exact identity
		\begin{equation}\label{eq:train-exact-tangent}
			L_{\lambda,m}^{\bh}T_j^{\bh}=-\partial_{h_j}R_m(\bh).
		\end{equation}
	\end{proposition}
	
	\begin{proof}
		We compute the parameter tangents explicitly and estimate their inner products.
		
		\textit{The tangent.}
		The centres \(h_j+2k\) have orientation \(\sigma_j\) and move with \(h_j\);
		the centres \(-h_j+2k=\xi_{1-j}+2k\) have orientation
		\(\sigma_{1-j}=-\sigma_j\) and move with \(-h_j\).
		Differentiating the translated profiles shows that both families have
		the same coefficient:
		\begin{equation}\label{eq:tangent-formula}
			\mathcal T_j(x)=-\frac{\sigma_j}{\varepsilon}\sum_{k\in\Z}
			\Bigl[
			Q'\Bigl(\frac{x-h_j-2k}{\varepsilon}\Bigr)
			+Q'\Bigl(\frac{x+h_j-2k}{\varepsilon}\Bigr)
			\Bigr].
		\end{equation}
		The function \(\mathcal T_j\) is \(2\)-periodic and even about \(0\)
		and \(1\), because \(\mathcal W\) has these properties for every \(\bh\).
		
		\textit{Proof of \eqref{eq:train-tangent-bounds}.}
		By \eqref{eq:tail-sum-bounded},
		\(|\mathcal T_j(x)|\leq C\varepsilon^{-1}
		\sum_\nu P(|x-\xi_\nu|/\varepsilon)
		e^{-\sqrt2|x-\xi_\nu|/\varepsilon}
		\leq C\varepsilon^{-1}\).
		For the sums, we use reflection and expand the calculations: if \(g\) is
		\(2\)-periodic and even about \(0\) and \(1\), then
		\(x_{2n+1-i}=2-x_i\) gives
		\begin{equation}\label{eq:reflect-sum}
			\lambda\sum_{i=1}^ng(x_i)
			=\frac12\lambda\sum_{i=1}^{2n}g(x_i).
		\end{equation}
		Extending \(x_i=(i-\frac12)\lambda\) to \(i\in\Z\) and using
		\(2=2n\lambda\), we also have
		\(\lambda\sum_{i=1}^{2n}\sum_k\phi(x_i-2k)
		=\lambda\sum_{i\in\Z}\phi(x_i)\).
		Applied to \(|\mathcal T_j|\), together with \textup{(S)}, this yields
		\(\lambda\sum_{i=1}^n|T_{j,i}|
		\leq\varepsilon^{-1}\lambda\sum_{i\in\Z}
		[|Q'((x_i-h_j)/\varepsilon)|+|Q'((x_i+h_j)/\varepsilon)|]
		\leq C\).
		The bound \(\|T_j\|_\lambda\leq C\varepsilon^{-1/2}\) follows from
		\eqref{eq:train-Gram} below.
		Finally, \(\partial_{h_k}\mathcal T_j=0\) for \(k\ne j\), while
		differentiating \eqref{eq:tangent-formula} with respect to \(h_j\)
		replaces each \(\varepsilon^{-1}Q'\) by
		\(\pm\varepsilon^{-2}Q''\). The same computation therefore gives
		\(\lambda\sum_i|\partial_{h_j}T_{j,i}|\leq C\varepsilon^{-1}\).
		
		\textit{Proof of \eqref{eq:train-Gram}.}
		The product \(\mathcal T_k\mathcal T_j\) is \(2\)-periodic and even
		about \(0\) and \(1\), so \eqref{eq:reflect-sum} gives
		\[
		\langle T_k,T_j\rangle_\lambda
		=\frac12\lambda\sum_{i=1}^{2n}
		\mathcal T_k(x_i)\mathcal T_j(x_i).
		\]
		We expand the product using \eqref{eq:tangent-formula}.
		
	Let us examine the diagonal terms first (\(k=j\), same centre).
		The squares of the single terms in \eqref{eq:tangent-formula}, summed over \(k\in\Z\) and over \(1\leq i\leq2n\), unfold to sums over \(i\in\Z\) by the identity following \eqref{eq:reflect-sum}. Thus, before multiplication by \(\frac12\), these are
		\(\varepsilon^{-2}\lambda\sum_{i\in\Z}
		[Q'((x_i-h_j)/\varepsilon)^2+Q'((x_i+h_j)/\varepsilon)^2]\).
		Since \((x_i\mp h_j)/\varepsilon=\eta(i+\theta_\pm)\) for suitable
		phases \(\theta_\pm\), \eqref{eq:shifted-trapezoid} with \(r=2m+2\)
		and \(g=Q'^2\), whose \(r\)-th derivative is uniformly integrable, gives
		\(\lambda\sum_{i\in\Z}Q'((x_i\mp h_j)/\varepsilon)^2
		=\varepsilon\{S_{\eta,m}+O_m(\eta^{2m+2})\}\).
		Including the factor \(\frac12\), the diagonal contribution is
		\(\varepsilon^{-1}S_{\eta,m}
		+O_m(\varepsilon^{-1}\eta^{2m+2})\).
		
		We consider the cross terms (distinct centres \(c\ne c'\), in the same
		or in different families).
		By periodicity, it suffices to sum over \(c\) in a set of
		representatives and over all \(c'\).
		With \(D=|c-c'|/\varepsilon\geq L_*\), \textup{(S)} gives
		\begin{align*}
			\varepsilon^{-2}\lambda\sum_{i\in\Z}
			\Bigl|
			Q'\Bigl(\frac{x_i-c}{\varepsilon}\Bigr)
			Q'\Bigl(\frac{x_i-c'}{\varepsilon}\Bigr)
			\Bigr|
			&\leq C\varepsilon^{-1}
			\int_\R P(|y|)P(|y-D|)
			e^{-\sqrt2(|y|+|y-D|)}\,dy\\
			&\leq C\varepsilon^{-1}(1+D)P(D)^2e^{-\sqrt2D}.
		\end{align*}
		Indeed, on \([0,D]\) the integrand is bounded by
		\(P(D)^2e^{-\sqrt2D}\), and outside this interval it is bounded
		by the same quantity times a uniformly integrable factor.
		By \eqref{eq:spacing}, \textup{(G)}, and \textup{(M)}, summing
		over \(c'\) gives at most
		\(C\varepsilon^{-1}(1+L_*)P_m^2b_*\).
		This proves \eqref{eq:train-Gram}.
		
		\textit{The linearization identity.}
		Since \(R_m(\bh)=\Fop(W_{\lambda,m}^{\bh})\) and
		\(\bh\mapsto W_{\lambda,m}^{\bh}\) is smooth, the chain rule gives
		\(\partial_{h_j}R_m
		=D\Fop(W_{\lambda,m}^{\bh})[T_j]
		=\varepsilon^2\Delta_\lambda T_j
		-f'(W_{\lambda,m}^{\bh})T_j
		=-L_{\lambda,m}^{\bh}T_j\).
	\end{proof}
	Using the preceding Proposition, we can prove the following local
	coordinate estimate. Note that the layer positions are allowed to vary
	in the larger set \(\Omega_{2\rho}\).
	
	\begin{theorem}[Coordinates near the multi-layer profiles]
		\label{thm:train-tube}
	
		Fix \(m\).  There are \(\rho_m,\eta_m,\varsigma_m,C_m>0\) such that the
		following holds for \(0<\rho\leq\rho_m/2\) and
		\(0<\eta\leq\eta_m\). Let \(\bh_0\in\Omega_\rho\) and let \(u\) be a
		lattice function with
		\[
		d:=\|u-W_{\lambda,m}^{\bh_0}\|_\infty\leq\varsigma_m.
		\]
		Then the closed ball
		\(\overline B:=\{\bh:\ |\bh-\bh_0|\leq C_m\varepsilon\varsigma_m\}\) is
		contained in \(\Omega_{2\rho}\), and there is exactly one
		\(\bh\in\overline B\) such that
		\begin{equation}\label{eq:train-tube-decomposition}
			u=W_{\lambda,m}^{\bh}+v,
			\qquad \langle v,T_j^{\bh}\rangle_\lambda=0
			\quad(1\leq j\leq N).
		\end{equation}
		Moreover, \(\bh\) is a \(C^1\) function of \(u\), and
		\begin{equation}\label{eq:train-tube-bound}
			|\bh-\bh_0|\leq C_m\varepsilon\,d,
			\qquad
			\|v\|_\infty\leq C_m\,d.
		\end{equation}
	
	\end{theorem}
	
	\begin{proof}
	
		The estimates of Subsection~\ref{subsectionestimates} hold on
		\(\Omega_{2\rho}\), since \(2\rho\leq\rho_m\). In this proof \(C\)
		denotes a constant depending only on \(m\) and \(N\). Set
		\(S=S_{\eta,m}\) and, for \(\bh\in\Omega_{2\rho}\),
		\[
		\Gamma_j(\bh):=
		\langle u-W_{\lambda,m}^{\bh},T_j^{\bh}\rangle_\lambda,
		\qquad
		\Phi(\bh):=\bh+\frac{\varepsilon}{S}\,\Gamma(\bh).
		\]
		The orthogonality conditions in \eqref{eq:train-tube-decomposition}
		are equivalent to \(\Phi(\bh)=\bh\). Since
		\(\partial_{h_k}W_{\lambda,m}^{\bh}=T_k^{\bh}\),
		\[
		\partial_{h_k}\Gamma_j=-G_{jk}+B_{jk},
		\qquad
		G_{jk}:=\langle T_k,T_j\rangle_\lambda,
		\quad
		B_{jk}:=\langle u-W_{\lambda,m}^{\bh},
		\partial_{h_k}T_j\rangle_\lambda,
		\]
		so that
		\(D\Phi=\bigl(I-\frac\varepsilon SG\bigr)+\frac\varepsilon SB\).
		
		\textit{Step 1.} By the third bound in
		\eqref{eq:train-tangent-bounds}, \(|\Gamma(\bh_0)|\leq Cd\), hence
		\(|\Phi(\bh_0)-\bh_0|\leq C_2\varepsilon d\) for some \(C_2\), after decreasing \(\eta_m\)
		so that \(S_{\eta,m}\geq S_0/2\). Put
		\(C_m:=2C_2\) and take \(\varsigma_m\) so small that
		\(2C_m\varsigma_m\leq1\). If \(\bh\in\overline B\), every gap \(\ell_j\)
		differs from its value at \(\bh_0\) by at most
		\(2C_m\varepsilon\varsigma_m\leq\varepsilon\leq\varepsilon/(2\rho)\), because \(\rho\leq1/2\);
		since the gaps at \(\bh_0\) exceed \(\varepsilon/\rho\), we get
		\(\overline B\subset\Omega_{2\rho}\).
		
		\textit{Step 2.} For \(\bh\in\overline B\), the mean value theorem
		and \(\|T_k\|_\infty\leq C/\varepsilon\) give
		\(\|u-W_{\lambda,m}^{\bh}\|_\infty
		\leq d+C\varepsilon^{-1}|\bh-\bh_0|\leq C\varsigma_m\), and therefore,
		by the last bound in \eqref{eq:train-tangent-bounds},
		\(\frac\varepsilon S|B|\leq C\varsigma_m\). By \eqref{eq:train-Gram}
		and \textup{(M)},
		\[
		\Bigl|I-\frac\varepsilon SG\Bigr|
		\leq C\Bigl\{\eta^{2m+2}
		+\sup_{L\geq1/\rho_m}\mathscr P_m(L)^2(1+L)e^{-\sqrt2L}\Bigr\}.
		\]
		After decreasing \(\rho_m,\eta_m\), and then \(\varsigma_m\), we obtain
		\(|D\Phi|\leq\frac12\) on \(\overline B\).
		
		\textit{Step 3.} Let \(d\leq d'\leq\varsigma_m\) and
		\(\overline B':=\{|\bh-\bh_0|\leq C_m\varepsilon d'\}
		\subset\overline B\). For \(\bh\in\overline B'\),
		\[
		|\Phi(\bh)-\bh_0|
		\leq\tfrac12|\bh-\bh_0|+|\Phi(\bh_0)-\bh_0|
		\leq\tfrac12C_m\varepsilon d'+C_2\varepsilon d
		\leq C_m\varepsilon d'.
		\]
		Thus \(\Phi\) is a contraction of \(\overline B'\) into itself.
		With \(d'=\varsigma_m\) this gives existence and uniqueness of the
		fixed point in \(\overline B\); with \(d'=d\) it gives the first
		estimate in \eqref{eq:train-tube-bound}. The second one follows from
		\(\|v\|_\infty\leq d+C\varepsilon^{-1}|\bh-\bh_0|\).
		
		\textit{Step 4.} The map \((\bh,u)\mapsto\Gamma\) is \(C^1\), and
		\(D_{\bh}\Gamma=-\frac S\varepsilon(I-D\Phi)\) is invertible on
		\(\overline B\). By the implicit function theorem, the equation \(\Gamma=0\) defines locally a
		\(C^1\) function of \(u\). Since the fixed point of the uniform contraction
		\(\Phi\) depends continuously on \(u\), it coincides with this function by the
		uniqueness in \(\overline B\). Hence \(\bh\) is a
		\(C^1\) function of \(u\).
	
	\end{proof}
	
	\begin{remark}[continuation of the coordinates]\label{rem:continuation}
		
		Let \(u(t)\) be a solution of \eqref{eq:lattice-flow} which admits
		the decomposition \eqref{eq:train-tube-decomposition} at some time
		\(t_1\), with \(\bh(t_1)\in\Omega_\rho\), \(\rho\leq\rho_m/2\), and
		\(\|v(t_1)\|_\infty<\varsigma_m/2\).
		
		We continue the coordinates along a single branch. Let
		\(\Gamma_j(\bh,u):=\langle u-W_{\lambda,m}^{\bh},T_j^{\bh}\rangle_\lambda\),
		\(1\le j\le N\), so that the decomposition holds if and only if
		\(\Gamma(\bh,u)=0\). As in the proof of Theorem~\ref{thm:train-tube},
		\(D_{\bh}\Gamma=-G+B\), with \(G_{jk}=\langle T_k,T_j\rangle_\lambda\) and
		\(B_{jk}=\langle v,\partial_{h_k}T_j\rangle_\lambda\); by \eqref{eq:train-Gram}
		and \eqref{eq:train-tangent-bounds} we have \(\|G^{-1}\|\le C_m\varepsilon\)
		and \(\|G^{-1}B\|\le C_m\|v\|_\infty\), so that \(G-B\) is invertible, with
		\(\|(G-B)^{-1}\|\le2C_m\varepsilon\), whenever \(\bh\in\Omega_{2\rho}\) and
		\(\|v\|_\infty\le\varsigma_m/2\), provided \(\varsigma_m\) is small. By the implicit
		function theorem there is a unique \(C^1\) curve \(\bh(t)\), defined for
		\(t\) close to \(t_1\), such that \(\Gamma(\bh(t),u(t))=0\) and
		\(\bh(t_1)\) is the given vector; by the uniqueness part of
		Theorem~\ref{thm:train-tube}, it coincides with the coordinates given by
		that theorem with base point \(\bh(t_1)\).

		Let \([t_1,t^*)\) be the maximal interval on which this curve can be
		continued in such a way that \(\bh(t)\in\Omega_\rho\) and
		\(\|v(t)\|_\infty<\varsigma_m/2\), where \(v(t):=u(t)-W_{\lambda,m}^{\bh(t)}\), and
		assume that \(t^*<\infty\). Differentiating \(\Gamma(\bh(t),u(t))=0\) we get
		\[
		(G-B)\dot{\bh}=\bigl(\langle\dot u,T_j^{\bh}\rangle_\lambda\bigr)_{j=1}^N,
		\qquad\text{hence}\qquad
		|\dot{\bh}|\le C_m\varepsilon\,\|\dot u\|_\infty\max_j\lambda\sum_i|T^{\bh}_{j,i}|
		\le C_m\varepsilon\,\|\dot u\|_\infty ,
		\]
		since \(\lambda\sum_i|T_{j,i}|\le C_m\) by \eqref{eq:tangent-formula} and the
		sampling property \textup{(S)}. The solution \(u\) is global and bounded
		on \([t_1,t^*]\) (Proposition~\ref{prop:gradient}), so that \(\dot u\) is
		bounded there, and \(\bh(t)\) has a limit \(\bh^*\) as \(t\uparrow t^*\), which belongs to
		\(\Omega_{2\rho}\) because its gaps are at least \(\varepsilon/\rho\); then
		\(v(t)\to v^*:=u(t^*)-W^{\bh^*}_{\lambda,m}\) and \(\Gamma(\bh^*,u(t^*))=0\). If
		\(\bh^*\in\Omega_\rho\) and \(\|v^*\|_\infty<\varsigma_m/2\), the implicit function
		theorem applied at \((\bh^*,u(t^*))\) gives a \(C^1\) curve on a
		neighbourhood of \(t^*\), which coincides with \(\bh(t)\) for \(t<t^*\) by
		local uniqueness; this contradicts the maximality of \(t^*\).
		Hence the coordinates can cease to exist only if \(\bh\) leaves
		\(\Omega_\rho\) or \(\|v\|_\infty\) reaches \(\varsigma_m/2\).
		
		This is
		the form in which the coordinate theorem is used in the continuity
		arguments of Section~\ref{section4}.
	
	\end{remark}
	
	\subsection{The projected interaction force}
	The goal of this subsection is to estimate the tangential components of the residual (see the beginning of Subsection \ref{subsectionestimates}). This is the object of the next lemma.
	\begin{lemma}
		\label{lem:multilayer-force-reduction}
		Let \(\rho\leq\rho_m\), \(\eta\leq\eta_m\) and \(\bh\in\Omega_\rho\), and let \(\mathcal G_j:=\mathcal R\mathcal T_j\).
	The continuous projection can be unfolded as
		\begin{equation}\label{eq:unfolded-force-repaired}
			\int_0^1\mathcal G_j(x)\,dx=-\sigma_j\int_\R\mathcal R(h_j+\varepsilon y)\,Q'(y)\,dy .
		\end{equation}
		Furthermore, setting \(r:=2m+2\), uniformly in
		\(1\leq j\leq N\) and in the position of the layers relative to the lattice,
		\begin{equation}\label{eq:force-quadrature}
			\Bigl|\lambda\sum_{i=1}^n\mathcal G_j(x_i)-\int_0^1\mathcal G_j(x)\,dx\Bigr|\le C_m\lambda^r\varepsilon^{-r}
			=C_m\eta^{2m+2}.
		\end{equation}
	\end{lemma}
	
	\begin{proof}
		We first compare the lattice sum with an integral and then expand the reflected copies.
		
		\textit{Quadrature.}
		Let \(\mathcal G_j:=\mathcal R\,\mathcal T_j\). By \eqref{eq:residual-sampled},
		\(\langle R_m,T_j\rangle_\lambda=\lambda\sum_{i=1}^n\mathcal G_j(x_i)\). \(\mathcal G_j\) is smooth,
		\(2\)-periodic and even about \(0\) and \(1\). We put \(r=2m+2\). Differentiating
		\eqref{eq:exact-train-difference} termwise (each \(x\)-derivative costs \(\varepsilon^{-1}\),
		and the derivatives of \(\mathcal D_\eta Q=E+f(Q)\) are bounded by
		\(C\,e^{-\beta|y|}\)), and using the preliminary tail bounds for \(f(\mathcal W)\),
		\begin{equation}\label{eq:residual-derivative-uniform}
			\|\partial_x^a\mathcal R\|_{L^\infty(0,2)}\le C_{m,a}\varepsilon^{-a}\qquad(0\le a\le r).
		\end{equation}
		From
		\eqref{eq:tangent-formula}, each derivative costs \(\varepsilon^{-1}\) and the periodic sum
		unfolds over one period, so
		\begin{equation}\label{eq:T-W1-bound}
			\|\partial_x^a\mathcal T_j\|_{L^1(0,2)}\le2\varepsilon^{-a}\|Q^{(a+1)}\|_{L^1(\R)}\le C_{m,a}\varepsilon^{-a}.
		\end{equation}
		Leibniz' rule gives
		\begin{equation}\label{eq:G-Wr1-bound}
			\|\partial_x^r\mathcal G_j\|_{L^1(0,2)}\le\sum_{a=0}^r\binom ra\|\partial_x^a\mathcal R\|_\infty
			\|\partial_x^{r-a}\mathcal T_j\|_{L^1(0,2)}\le C_m\varepsilon^{-r}.
		\end{equation} 
		Since \(\mathcal G_j\) is \(2\)-periodic and \(2=2n\lambda\), we can apply
		\eqref{eq:periodic-trapezoid} with step \(\lambda\) in place of \(\eta\), period
		\(\mathfrak p=2\), \(M=2n\) and phase \(\theta=\frac12\), so that the nodes
		\(\lambda(k+\frac12)\), \(0\le k\le 2n-1\), are exactly \(x_1,\dots,x_{2n}\); then \eqref{eq:reflect-sum} and \(\int_0^2\mathcal G_j=2\int_0^1\mathcal G_j\):
		we obtain \eqref{eq:force-quadrature}.
		The bound is uniform with respect to the position of the layers relative to the lattice, and no node has to coincide with a centre.
		
		\textit{Expansion}
	We then insert \eqref{eq:tangent-formula} into \(\int_0^2\mathcal G_j\). By periodicity of \(\mathcal R\), one family (the direct family) unfolds to
		\[
		-\frac{\sigma_j}{\varepsilon}\int_\R\mathcal R(x)
		Q'\Bigl(\frac{x-h_j}{\varepsilon}\Bigr)\,dx,
		\]
		while the other one (the mirror family) unfolds to the same expression with \(x+h_j\); substituting \(x\mapsto-x\) and using that
		\(\mathcal R\) and \(Q'\) are even shows that the two are equal. Absolute convergence (\(\mathcal R\)
		is bounded and \(Q'\in L^1\)) justifies these operations. Dividing by two and putting
		\(x=h_j+\varepsilon y\),
		we obtain \eqref{eq:unfolded-force-repaired}.
	\end{proof}
	
	\begin{proposition}[Expansion of the projected interaction force]
		\label{prop:multilayer-force}
		For each fixed \(m\), there exist \(\rho_m,\eta_m,C_m>0\)
		such that the following estimates hold whenever
		\(0<\rho\leq\rho_m\), \(0<\eta\leq\eta_m\), and
		\(\bh\in\Omega_\rho\).
		Uniformly for \(1\leq j\leq N\),
		\begin{equation}\label{eq:train-force}
			\langle R_m(\bh),T_j^{\bh}\rangle_\lambda
			=16(b_{j+1}-b_j)+\mathcal E_{j,m},
		\end{equation}
		where
		\begin{equation}\label{eq:train-force-error}
			|\mathcal E_{j,m}|
			\leq C_m\left[
			\eta^{2m+2}
			+\eta^2(1+L_*)^m b_*
			+P_m^3(1+L_*)^{3m+1} b_*^{3/2}\right].
		\end{equation}
		In particular, under
		\begin{equation}\label{eq:train-asymptotic-regime}
			L_*\longrightarrow\infty,\qquad
			\eta^2(1+L_*)^m\longrightarrow0 \qquad \text{as }\varepsilon \to 0.
		\end{equation}
		
		we have \(P_m\le m+1\) for \(\varepsilon\) small, and the error satisfies
		\[
		\mathcal E_{j,m}=O_m(\eta^{2m+2})+o(b_*).
		\]
		If, in addition, \(\eta^{2m+2}=o(b_*)\), then
		\(\mathcal E_{j,m}=o(b_*)\), uniformly in \(j\).
	\end{proposition}
	
	\begin{proof}
		By Lemma~\ref{lem:multilayer-force-reduction}, it suffices to evaluate
		the unfolded continuous projection.
		
		\textit{The inner variables.}
		Let us relabel the centres as \(c_n:=(\xi_{j+n}-h_j)/\varepsilon\), \(n\in\Z\),
		so \(c_0=0\), \(c_1=L_{j+1}\), \(c_{-1}=-L_j\) (at the endpoints these
		are the reflected gaps), and \(c_{n+1}-c_n\geq L_*\).
		We have \(\sigma_{j+n}=\sigma_j(-1)^n\), and we put
		\(a_n(y)=\sigma_{j+n}\{Q(y-c_n)-\operatorname{sgn}(y-c_n)\}\),
		\(\tau_n(y)=\sigma_{j+n}\operatorname{sgn}(y-c_n)\), and
		\(s(y)=s_{\bh}(h_j+\varepsilon y)\).
		Since \(\mathfrak D_{\varepsilon,\lambda}\) acts as \(\mathcal D_\eta\)
		in this variable, \eqref{eq:residual-split} becomes
		\[
		\mathcal R(h_j+\varepsilon y)=\sum_n\sigma_{j+n}E(y-c_n)+H(y),
		\qquad
		H(y)=\sum_nf(\sigma_{j+n}Q(y-c_n))
		-f\Bigl(s+\sum_na_n\Bigr),
		\]
		and \(H\) has the expansion \eqref{eq:exact-cubic-train-expansion}
		with \(\tau_n,s,a_n\).
		
		\textit{The two adjacent two-layer profiles.}
		We want to prove
		\begin{equation}\label{eq:pulse-forces}
			-\sigma_j\int_\R
			\{\mathcal D_\eta \Upsilon^+-f(\Upsilon^+)\}Q'\,dy
			=16b_{j+1}+\mathcal R^+,\qquad 
			-\sigma_j\int_\R
			\{\mathcal D_\eta \Upsilon^--f(\Upsilon^-)\}Q'\,dy
			=-16b_j+\mathcal R^-,
		\end{equation}
		where
		\[
		\Upsilon^+(y):=\sigma_j\{Q(y)-Q(y-c_1)-1\},
		\qquad
		\Upsilon^-(y):=\sigma_j\{Q(y)-Q(y-c_{-1})+1\}.
		\]
		The remainders \(\mathcal R^+\) and \(\mathcal R^-\) satisfy the estimate 
		\eqref{eq:two-layer-force-error} at \(L=L_{j+1}\) and \(L=L_j\),
		respectively. By \textup{(M)}, each term in that bound is controlled
		by its value at \(L_*\).
		Then we notice that \(\Upsilon^+=s^++a_0+a_1\) and \(\Upsilon^-=s^-+a_{-1}+a_0\), where
		\(s^+=\sigma_j\) on \((0,c_1)\) and \(s^+=-\sigma_j\) elsewhere,
		while \(s^-=-\sigma_j\) on \((c_{-1},0)\) and \(s^-=\sigma_j\)
		elsewhere, with midpoint values at the jumps.
		By \eqref{eq:plateau-values},
		\begin{equation}\label{eq:step-agreement}
			s=s^+\ \text{on }(c_{-1},c_2),
			\qquad
			s=s^-\ \text{on }(c_{-2},c_1).
		\end{equation}
		As in Lemma~\ref{lem:multilayer-residual-identities}, we obtain
		\begin{align*}
			\mathcal D_\eta \Upsilon^+(y)-f(\Upsilon^+(y))
			&=\sigma_jE(y)+\sigma_{j+1}E(y-c_1)+H^+(y),\\
			\mathcal D_\eta \Upsilon^-(y)-f(\Upsilon^-(y))
			&=\sigma_jE(y)+\sigma_{j-1}E(y-c_{-1})+H^-(y),
		\end{align*}
		where
		\begin{align*}
			H^+(y)
			&:=f(\sigma_jQ(y))+f(\sigma_{j+1}Q(y-c_1))-f(\Upsilon^+(y)),\\
			H^-(y)
			&:=f(\sigma_jQ(y))+f(\sigma_{j-1}Q(y-c_{-1}))-f(\Upsilon^-(y)).
		\end{align*}
		The functions \(H^\pm\) have the expansion
		\eqref{eq:exact-cubic-train-expansion} with indices \(\{0,1\}\)
		and \(\{-1,0\}\), respectively, and with \(s^\pm\) in place of \(s\).
		Since \(\Upsilon^+=\sigma_j\Upsilon_{L_{j+1}}\), \(\Upsilon^-=\sigma_j\Upsilon^-_{L_j}\),
		\(f\) is odd, and \(\sigma_j^2=1\), Lemma~\ref{lem:two-layer-force} gives \eqref{eq:pulse-forces}.

		\textit{The single-layer defects.}
		The two-layer residuals together contain
		\(2\sigma_jE(y)+\sigma_{j+1}E(y-c_1)+\sigma_{j-1}E(y-c_{-1})\),
		whereas the full residual contains \(\sum_n\sigma_{j+n}E(y-c_n)\).
		Their difference is
		\(-\sigma_jE(y)+\sum_{|n|\geq2}\sigma_{j+n}E(y-c_n)\).
		The first term has zero projection onto \(Q'\), since \(E\) is odd
		and \(Q'\) is even. The remaining sum is bounded by
		\(C\eta^{2m+2}\), by \eqref{eq:Qm-residual} and
		\eqref{eq:tail-sum-bounded}. Since \(\|Q'\|_{L^1}\leq C\), we obtain
		\begin{equation}\label{eq:force-split}
			\begin{aligned}
				-\sigma_j\int_\R\mathcal R(h_j+\varepsilon y)Q'\,dy
				&=16(b_{j+1}-b_j)+\mathcal R^++\mathcal R^-\\
				&\quad-\sigma_j\int_\R(H-H^+-H^-)Q'\,dy
				+O_m(\eta^{2m+2}).
			\end{aligned}
		\end{equation}
		
		\textit{The remaining interaction.}
		We show that
		\begin{equation}\label{eq:train-pair-remainder-repaired}
			\Bigl|\int_\R(H-H^+-H^-)Q'(y)\,dy\Bigr|
			\leq C_m(1+L_*)^{3m+1}e^{-2\sqrt2L_*}.
		\end{equation}
		Put \(L=L_*\). The idea is that, after reducing the cubic terms as we will see
		below, we estimate products of two tails, times \(Q'\), which is
		centred at \(0\), and a bounded coefficient.
		By Lemma~\ref{lem:tail-products}, each tail centred at \(c_n\)
		is bounded by \(CP(|y-c_n|)e^{-\sqrt2|y-c_n|}\).
		Estimate \eqref{eq:general-tail} of Lemma~\ref{lem:tail-products}, applied
		with at most three centres counted with multiplicity (the factor
		\(Q'\) is bounded by the tail of a profile centred at \(0\)), therefore
		bounds the integral over an interval \(I\) by
		\(C(1+S_I)^{3m+1}e^{-\sqrt2S_I}\), where \(S_I\) is the infimum
		on \(I\) of the sum of the distances to the centres involved,
		counted with multiplicity. When the relevant set is the union of two
		half-lines, we apply this bound to each of them.
		By \textup{(M)}, it suffices to bound \(S_I\) from below.
		We repeatedly use \(|c_n-c_p|\geq|n-p|L\) and the fact that the
		sum of distances from \(y\) is at least the distance between
		the two extreme centres. We now consider several cases, based on all the possible combination of coefficients:
		\begin{itemize}
			\item The coefficient \(\tau_n-s\) of \(a_n^2\) in \(H\) vanishes on
			\((c_{n-1},c_{n+1})\), so \(|y-c_n|\geq L\) on its support.
			Including \(Q'\), the distance sum is \(2|y-c_n|+|y|\).
			For \(n=0\), this is \(3|y|\geq3L\); for \(n\ne0\), it is at
			least \(2L\) and at least \(|c_n|\geq|n|L\).
			The squares in \(H^\pm\) satisfy analogous bounds:
			\(\tau_0-s^+\) vanishes on \((-\infty,c_1)\), and
			\(\tau_1-s^+\) vanishes on \((0,\infty)\).
			Thus \(a_0^2\) appears in \(H^+\) only where \(|y|\geq L\),
			giving distance sum \(3|y|\geq3L\), and \(a_1^2\) only where
			\(|y-c_1|\geq L\), giving distance sum at least \(2L\).
			Summing over \(n\),
			\[
			\sum_n C(1+\max(2,|n|)L)^{3m+1}
			e^{-\sqrt2\max(2,|n|)L}
			\leq C(1+L)^{3m+1}e^{-2\sqrt2L}.
			\]
			\item 
			The cubic terms \(a_0^2a_1+a_1^2a_0\) occur identically in
			\(H\) and \(H^+\), and therefore they cancel; likewise for the left pair.
			The quadratic terms leave \(-6(s-s^+)a_0a_1\) and
			\(-6(s-s^-)a_{-1}a_0\).
			By \eqref{eq:step-agreement}, the first vanishes on
			\((c_{-1},c_2)\). For \(y\leq c_{-1}\), we have
			\(|y|\geq L\) and \(|y-c_1|\geq2L\); for \(y\geq c_2\),
			we have \(|y|\geq2L\).
			In either case, \(2|y|+|y-c_1|\geq4L\).
			The left pair is treated symmetrically.
			\item 
			For \(\{n,p\}\ne\{0,1\},\{-1,0\}\), the term
			\(-6s\,a_na_pQ'\) has distance sum at least
			\(\max(0,c_n,c_p)-\min(0,c_n,c_p)\geq D_{np}L\), where
			\(D_{np}:=\max(0,n,p)-\min(0,n,p)\).
			Here \(D_{np}\geq2\), since \(D_{np}=1\) only for $\{0,1\},\{-1,0\}$, which we will later denote as \textit{retained pairs}. There are at most \(C(k+1)^2\) pairs with
			\(D_{np}=k\), so their total contribution is bounded by
			\[
			C\sum_{k\geq2}(k+1)^2(1+kL)^{3m+1}e^{-\sqrt2kL}
			\leq C(1+L)^{3m+1}e^{-2\sqrt2L}.
			\]
			
			\item
			A term \(a_n^2a_p\) with \(\{n,p\}\) not retained is bounded
			by \(C|a_na_p|\), and is therefore covered by the previous steps.
			Every triple of distinct indices contains a non-retained pair:
			both retained pairs contain \(0\), and the only triple containing
			both is \(\{-1,0,1\}\), which also contains \(\{-1,1\}\).
			Assigning such a pair to each triple and using
			\(\sum_q|a_q|\leq C\), the total is bounded by \(C\) times
			the sum in the previous item.
			This proves \eqref{eq:train-pair-remainder-repaired}.
		\end{itemize}
		\textit{Conclusion.}
		By \eqref{eq:force-quadrature}, \eqref{eq:unfolded-force-repaired},
		\eqref{eq:force-split}, \eqref{eq:pulse-forces}, and
		\eqref{eq:train-pair-remainder-repaired},
		\(\langle R_m,T_j\rangle_\lambda
		=16(b_{j+1}-b_j)+\mathcal E_{j,m}\), where
		\[
		|\mathcal E_{j,m}|
		\leq C\bigl[
		\eta^{2m+2}+\eta^2(1+L_*)^mb_*
		+P_m^3(1+L_*)^mb_*^{3/2}
		+(1+L_*)^{3m+1}b_*^2\bigr].
		\]
		Since \(P_m\geq1\) and \(b_*^2\leq b_*^{3/2}\), this gives
		\eqref{eq:train-force-error}.
		Under \eqref{eq:train-asymptotic-regime}, every term other than
		the truncation error is \(o(b_*)\).
	\end{proof}
	
	\subsection{Energy estimate for the transverse part}\label{subsectioncoercivity}
	We now turn our attention to the energy behaviour of transverse components. The goal of this section is to determine the estimate \eqref{eq:train-coercivity} in the orthogonal direction to the manifold. Its role is estimating the whole energy in terms of the linear term. This is natural because the tangent space to the manifold is close to the kernel of the linearized operator.
	By summation by parts,
	\[
	\mathfrak q(v):=\langle v,L_{\lambda,m}^{\bh}v\rangle_\lambda
	=\varepsilon^2\lambda\sum_{i=1}^{n-1}|D_\lambda^+v_i|^2+\lambda\sum_{i=1}^nf'(W_i)v_i^2,
	\qquad W_i=\mathcal W(x_i).
	\]
	The theorem we want to prove is the following: 
	
	\begin{theorem}[Uniform transverse coercivity]
		\label{thm:multilayer-coercivity}
		For each fixed \(m\), there exist \(\rho_m,\eta_m,c_m>0\)
		such that, whenever \(0<\rho\leq\rho_m\), \(0<\eta\leq\eta_m\),
		and \(\bh\in\Omega_\rho\),
		\begin{equation}\label{eq:train-coercivity}
			\langle v,L_{\lambda,m}^{\bh}v\rangle_\lambda
			\geq c_m\|v\|_{E,\varepsilon}^2
		\end{equation}
		
		for every lattice function \(v\) satisfying
		\[
		\langle v,T_j^{\bh}\rangle_\lambda=0,
		\qquad 1\leq j\leq N.
		\]
		The coercivity constant is independent of the position of the layers relative to the lattice.
	\end{theorem}
	In order to do so, we need some preliminary lemmas.
	The proof is based on a localization argument. By a discrete
	partition of unity we split \(v\) into a part near each layer and a part on
	the plateaus. On the plateaus \(f'(W)\geq1\), and the quadratic form is
	coercive without any orthogonality condition. Near a layer, the discrete
	form is compared with the continuum form
	\(\int\{|z'|^2+f'(q)z^2\}\,dy\), which is coercive on the orthogonal
	complement of \(q'\) (Lemma~\ref{lem:multilayer-continuum-coercivity}); the
	comparison, carried out in Lemma~\ref{lem:multilayer-local-coercivity}, costs
	an error of order \(\eta+e^{-cR}\). Finally, the orthogonality of \(v\) to the
	tangents \(T_j\) implies that each localized piece is almost orthogonal to
	the corresponding localized \(q'\), and this allows us to conclude.

	\begin{lemma}[Coercivity about the continuum transition profile]
		\label{lem:multilayer-continuum-coercivity}
		There exist constants \(c_*,C_*>0\) such that
		\begin{equation}\label{eq:continuum-one-kink-gap}
			\int_\R\{|z'|^2+f'(q)z^2\}\,dy\ge c_*\|z\|_{H^1(\R)}^2-C_*\Bigl|\int_\R zq'\,dy\Bigr|^2
			\qquad(z\in H^1(\R)).
		\end{equation}
	\end{lemma}
	
	\begin{proof}
		Let \(B(z):=\int_\R\{|z'|^2+f'(q)z^2\}\,dy\). Since \(q'>0\), the function
		\(\alpha:=q''/q'=-\sqrt2q\) is bounded, and \(\alpha'+\alpha^2=q'''/q'=f'(q)\).
		 Integrating by parts, for \(z\in H^1(\R)\),
		\[
		B(z)=\int_\R|z'-\alpha z|^2\,dy=\int_\R q'^2\Bigl|\Bigl(\frac z{q'}\Bigr)'\Bigr|^2dy\ge0,
		\]
		with equality exactly for \(z\in\R q'\). Since \(f'(q)-2=-3(1-q^2)\) decays exponentially,
		\(-\partial_y^2+f'(q)\) is a relatively compact perturbation of \(-\partial_y^2+2\), so its
		essential spectrum is \([2,\infty)\), by Weyl's theorem. Hence \(0\) is an isolated simple eigenvalue, and
		there is \(\gamma>0\) with \(B(z)\ge\gamma\|z\|_{L^2}^2\) whenever \(\int zq'=0\). Since
		\(f'(q)\ge-1\), also \(B(z)\ge\|z'\|^2-\|z\|^2\); the convex combination with weight
		\(\theta=\gamma/(2+\gamma)\) gives \(B(z)\ge\theta\|z\|_{H^1}^2\) for \(z\perp q'\). For general
		\(z\), one can write \(z=z_\perp+tq'\) with \(t=\int zq'/S_0\); since \(B\) vanishes on \(q'\) and the
		cross term is \(\langle z_\perp,(-\partial^2+f'(q))q'\rangle=0\), we get
		\(B(z)=B(z_\perp)\ge\theta\|z_\perp\|_{H^1}^2\ge\frac\theta2\|z\|_{H^1}^2-\theta t^2\|q'\|_{H^1}^2\).
		This proves \eqref{eq:continuum-one-kink-gap} after adjusting the constants.
	\end{proof}
	
	\begin{lemma}[Local discrete coercivity near a single layer]
		\label{lem:multilayer-local-coercivity}
		Let \(R\ge1\) and \(0<\eta\le1\). Assume that consecutive layers
		are separated by at least \(8R\varepsilon\), and that the first
		and last layers are at least \(4R\varepsilon\) from the boundary:
		\[
		h_{k+1}-h_k\ge8R\varepsilon\quad(1\le k<N),
		\qquad h_1\ge4R\varepsilon,\qquad 1-h_N\ge4R\varepsilon.
		\]
		Fix \(h=h_j\), put \(I=(h-3R\varepsilon,h+3R\varepsilon)\), and
		let \(w\) satisfy \(w_i=0\) whenever \(|x_i-h|\ge2R\varepsilon\).
		Denote by \(\mathfrak q_I\) and \(\|\cdot\|_{E,\varepsilon;I}\) the restrictions
		of \(\mathfrak q\) and the norm \eqref{eq:energy-norm-final} to the nodes and
		bonds in \(I\). For such \(w\), these coincide with \(\mathfrak q(w)\) and
		\(\|w\|_{E,\varepsilon}\), respectively. Set
		\(\psi_i=\varepsilon^{-1}Q'((x_i-h)/\varepsilon)\).
		There exist constants \(c_0,C_0,c>0\), independent of
		\(R,\varepsilon,\lambda\) and \(\bh\), such that
		\begin{equation}\label{eq:local-kink-gap}
			\mathfrak q_I(w)\ge c_0\|w\|_{E,\varepsilon;I}^2
			-C_0\varepsilon|\langle w,\psi\rangle_{\lambda,I}|^2
			-C_0(\eta+e^{-cR})\|w\|_{E,\varepsilon;I}^2.
		\end{equation}
	\end{lemma}
	
	\begin{proof}
		By construction, if $w_{i+1}-w_i\ne 0$, then necessarily $x_i,x_{i+1}\in I$ (recall that $\lambda\le\varepsilon\le R\varepsilon$, since $\eta\le1\le R$). Since \(h_1=\ell_1/2\ge4R\varepsilon\) and similarly at
		\(x=1\), \(I\subset(0,1)\); every other image centre is at least \(5R\varepsilon\) from \(I\).
		
		\emph{Norms.} Let \(\widetilde w(y)=(I_nw)(h+\varepsilon y)\), where \(I_nw\) is the interpolant of
		the zero extension of \(w\); then \(\widetilde w\in H^1(\R)\), \(\widetilde w(y_i)=w_i\) with
		\(y_i=(x_i-h)/\varepsilon\), and \(\widetilde w\) vanishes for \(|y|\ge2R+\eta\). By
		\eqref{eq:interpolation-identities} and \(\lambda=\varepsilon\eta\),
		\[
		\varepsilon^2\lambda\sum|D_\lambda^+w_i|^2=\varepsilon\int|\widetilde w'|^2,\qquad
		\|w\|_\lambda^2=\varepsilon\int|\widetilde w|^2+\frac{\varepsilon\eta^2}6\int|\widetilde w'|^2,
		\]
		hence
		\begin{equation}\label{eq:norm-comparison}
			\varepsilon\|\widetilde w\|_{H^1}^2\le\|w\|_{E,\varepsilon;I}^2\le2\varepsilon\|\widetilde w\|_{H^1}^2 .
		\end{equation}
		
		\emph{The form.} Let \(V(y)=f'(\mathcal W(h+\varepsilon y))\), so that
		\(\mathfrak q_I(w)=\varepsilon\int|\widetilde w'|^2+\varepsilon\,\eta\sum_iV(y_i)w_i^2\). By the bounds on
		\(\mathcal W\) and \(\partial_x\mathcal W\) in Remark~\ref{rem:spacing-tails},
		\(\|V\|_\infty+\|V'\|_\infty\le C\). Let \(J_i=[y_i-\eta/2,y_i+\eta/2]\). For \(y\in J_i\),
		\(|\widetilde w(y)^2-w_i^2|\le2\int_{J_i}|\widetilde w||\widetilde w'|\le\int_{J_i}(\widetilde w^2+\widetilde w'^2)\),
		and \(|V(y)-V(y_i)|\le C\eta\). Hence
		\[
		\Bigl|\eta V(y_i)w_i^2-\int_{J_i}V\widetilde w^2\Bigr|\le C\eta\int_{J_i}(\widetilde w^2+\widetilde w'^2),
		\]
		and summing over \(i\),
		\(|\eta\sum_iV(y_i)w_i^2-\int V\widetilde w^2|\le C\eta\|\widetilde w\|_{H^1}^2\). On the support of
		\(\widetilde w\), which lies in \(I\), \eqref{eq:plateau-values} gives
		\(\mathcal W-\sigma_jQ_j=\sum_{p\ne j}a_p\), and all other centres are at inner distance at least
		\(5R\), so \(|\mathcal W-\sigma_jQ_j|\le C\,P(5R)e^{-5\sqrt2R}\le Ce^{-cR}\) by (G). Since \(f'\) is
		even, \(f'(\sigma_jQ)=f'(Q)\), and \(|f'(Q)-f'(q)|\le C\eta^2\). Hence
		\(|V-f'(q)|\le C(e^{-cR}+\eta^2)\) on the support, and with \eqref{eq:norm-comparison}
		\begin{equation}\label{eq:local-form-comparison-expanded}
			\Bigl|\mathfrak q_I(w)-\varepsilon\int\{|\widetilde w'|^2+f'(q)|\widetilde w|^2\}\,dy\Bigr|
			\le C_m(\eta+e^{-cR})\|w\|_{E,\varepsilon;I}^2 .
		\end{equation}
		
		\emph{The projection.} In the $y$ variable, \(\langle w,\psi\rangle_{\lambda,I}=\eta\sum_iw_iQ'(y_i)\).
		On \(J_i\), \(|\int_{J_i}(\widetilde w-w_i)Q'|\le s_i\eta^{3/2}\|\widetilde w'\|_{L^2(J_i)}\) with
		\(s_i=\sup_{J_i}|Q'|\), and \(|w_i\int_{J_i}(Q'-Q'(y_i))|\le t_i\eta\cdot\eta|w_i|\) with
		\(t_i=\sup_{J_i}|Q''|\), where \(\eta|w_i|\le2\eta^{1/2}\|\widetilde w\|_{H^1(J_i)}\). By
		Cauchy--Schwarz and (S), \(\sum_i\eta(s_i^2+t_i^2)\le C\), so
		\(|\int\widetilde wQ'-\langle w,\psi\rangle_{\lambda,I}|\le C\eta\|\widetilde w\|_{H^1}\). Replacing
		\(Q'\) by \(q'\) costs \(C\eta^2\|\widetilde w\|_{L^2}\). With \eqref{eq:norm-comparison},
		\begin{equation}\label{eq:local-projection-comparison}
			\Bigl|\int\widetilde wq'\,dy-\langle w,\psi\rangle_{\lambda,I}\Bigr|
			\le C_m\eta\,\varepsilon^{-1/2}\|w\|_{E,\varepsilon;I}.
		\end{equation}
		
		\emph{Conclusion.} We then apply \eqref{eq:continuum-one-kink-gap} to \(z=\widetilde w\) and multiply by
		\(\varepsilon\). By \eqref{eq:local-form-comparison-expanded} the left side is at most
		\(\mathfrak q_I(w)+C(\eta+e^{-cR})\|w\|_{E,\varepsilon;I}^2\); by \eqref{eq:norm-comparison},
		\(c_*\varepsilon\|\widetilde w\|_{H^1}^2\ge\frac{c_*}2\|w\|_{E,\varepsilon;I}^2\); and by
		\eqref{eq:local-projection-comparison},
		\(\varepsilon|\int\widetilde wq'|^2\le2\varepsilon|\langle w,\psi\rangle_{\lambda,I}|^2
		+C\eta^2\|w\|_{E,\varepsilon;I}^2\). This gives \eqref{eq:local-kink-gap} with
		\(c_0=c_*/2\), uniformly with respect to the position of the layer relative to the lattice.
	\end{proof}
	
	We are now ready to prove Theorem \ref{thm:multilayer-coercivity}.
	
	\begin{proof}[Proof of Theorem \ref{thm:multilayer-coercivity}]
		The idea is to localize the quadratic form near the layers and on the intervening plateaux.
		
		\textit{Partition of unity and discrete localization.}
		
		Take \(\rho_m\leq1/8\) and set \(R=(8\rho_m)^{-1}\), which does not depend on \(\rho\); the
		constants of Lemma~\ref{lem:multilayer-local-coercivity} do not depend on \(R\). Since \(L_*\ge1/\rho_m=8R\), every reflected gap is at least
		\(8R\varepsilon\), and \(\lambda=\varepsilon\eta\le R\varepsilon\). Choose a smooth
		\(\theta:[0,\infty)\to[0,\pi/2]\), equal to \(0\) on \([0,1]\) and to \(\pi/2\) on \([2,\infty)\).
		Let \(\chi_j\) be the samples of \(\cos\theta(|x-h_j|/(R\varepsilon))\), \(1\le j\le N\), and let
		\(\chi_0\) be the samples of \(\sin\theta(|x-h_j|/(R\varepsilon))\) within \(2R\varepsilon\) of
		\(h_j\) and of \(1\) elsewhere. The \(\chi_j\) have disjoint supports,
		\(\sum_{l=0}^N\chi_{l,i}^2=1\) at every node, at most two \(\chi_l\) are nonconstant on any bond,
		and \(|\chi_{l,i+1}-\chi_{l,i}|\le C\lambda\rho_m/\varepsilon\). Moreover \(w=\chi_jv\) satisfies
		the support condition of Lemma~\ref{lem:multilayer-local-coercivity}.
		
		Expanding and using
		\(\sum_l\chi_{l,i}^2=\sum_l\chi_{l,i+1}^2=1\) twice gives the exact identity
		\[
		\sum_l|\chi_{l,i+1}v_{i+1}-\chi_{l,i}v_i|^2-|v_{i+1}-v_i|^2
		=v_iv_{i+1}\sum_l|\chi_{l,i+1}-\chi_{l,i}|^2 .
		\]
		We can then multiply by \(\varepsilon^2/\lambda\) and sum. The zeroth-order parts localize exactly, since
		\(\sum_l\chi_l^2=1\); in particular \(\sum_l\|\chi_lv\|_\lambda^2=\|v\|_\lambda^2\), while the error we commit is at
		most \(\frac{\varepsilon^2}\lambda\sum_i|v_iv_{i+1}|\cdot C\lambda^2\rho_m^2/\varepsilon^2
		\le C\rho_m^2\|v\|_\lambda^2\), using \(2|v_iv_{i+1}|\le v_i^2+v_{i+1}^2\). Hence
		\begin{equation}\label{eq:discrete-ims}
			\Bigl|\mathfrak q(v)-\sum_l\mathfrak q(\chi_lv)\Bigr|\le C\rho_m^2\|v\|_\lambda^2,
		\end{equation}
		\begin{equation}\label{eq:localized-norm-comparison}
			\Bigl|\sum_l\|\chi_lv\|_{E,\varepsilon}^2-\|v\|_{E,\varepsilon}^2\Bigr|\le C\rho_m^2\|v\|_\lambda^2 .
		\end{equation}
		
		\textit{The $\chi_0$ part}
		On the support of \(\chi_0\), the distance to every \(h_j\) is at least \(R\varepsilon\), and the
		distance to every other image centre is at least \(\min(h_1,1-h_N)\ge4R\varepsilon\). Hence all
		\(|x-\xi_\nu|/\varepsilon\ge R\), and \(|\mathcal W-s|\le\sum_\nu|a_\nu|\le C\,P(R)e^{-\sqrt2R}\le Ce^{-cR}\) by (G).
		After decreasing \(\rho_m\) (so that \(R\) is large), \(f'(\mathcal W)=3\mathcal W^2-1\ge1\) there,
		and therefore 
		
	\begin{equation}\label{eq:plateau-estimate}
	\mathfrak q(\chi_0v)\ge\|\chi_0v\|_{E,\varepsilon}^2.
\end{equation}
		
		\textit{The other parts and orthogonality.}
		Orient \(\psi_{j,i}:=-\sigma_j\varepsilon^{-1}Q'((x_i-h_j)/\varepsilon)\); this does not affect
		\eqref{eq:local-kink-gap}, and by \eqref{eq:tangent-formula} \(\psi_j\) is the sample of the
		principal part of \(\mathcal T_j\). Write \(T_j=\psi_j+\tau_j\), where \(\tau_j\) collects the
		images \(c\in\{\pm h_j+2k\}\setminus\{h_j\}\). For \(x\in(0,1)\), each such \(c\) is at inner
		distance at least \(L_*/2\) from \(x\) (the nearest are \(-h_j\) and \(2-h_j\), and
		\(h_j\ge\ell_1/2\), \(1-h_j\ge\ell_{N+1}/2\)), so by (G) and (S)
		\(\|\tau_j\|_\lambda^2\le C\varepsilon^{-1}\int_{L_*/2-1}^\infty P(y)^2e^{-2\sqrt2y}dy\le
		C\varepsilon^{-1}P_m^2b_*\). Also \((\chi_j-1)\psi_j\) is supported where \(|y|\ge R\), so
		\(\|(\chi_j-1)\psi_j\|_\lambda^2\le C\varepsilon^{-1}e^{-2cR}\). Therefore
		\begin{equation}\label{eq:tangent-localization-expanded}
			\|\chi_j\psi_j-T_j\|_\lambda\le C_m\varepsilon^{-1/2}\{e^{-cR}+P_me^{-\sqrt2L_*/2}\}.
		\end{equation}
		Since \(\langle v,T_j\rangle_\lambda=0\),
		\(\langle\chi_jv,\psi_j\rangle_\lambda=\langle v,\chi_j\psi_j-T_j\rangle_\lambda\), and
		Cauchy--Schwarz with \(\|v\|_\lambda\le\|v\|_{E,\varepsilon}\) gives
		\begin{equation}\label{eq:localized-orthogonality-expanded}
			\varepsilon|\langle\chi_jv,\psi_j\rangle_\lambda|^2\le C_m\{e^{-2cR}+P_m^2b_*\}\|v\|_{E,\varepsilon}^2 .
		\end{equation}
		
		\textit{Assembly.}
		Let \(c_*':=\min(c_0,1)\). By \eqref{eq:discrete-ims}, \eqref{eq:plateau-estimate}, \eqref{eq:local-kink-gap} and
		\eqref{eq:localized-orthogonality-expanded},
		\[
		\mathfrak q(v)\ge\bigl(c_*'-C(\eta+e^{-cR})\bigr)\sum_l\|\chi_lv\|_{E,\varepsilon}^2
		-C\{e^{-2cR}+P_m^2b_*\}\|v\|_{E,\varepsilon}^2-C\rho_m^2\|v\|_\lambda^2 .
		\]
		By \eqref{eq:localized-norm-comparison},
		\(\|v\|_{E,\varepsilon}^2-C\rho_m^2\|v\|_\lambda^2\le\sum_l\|\chi_lv\|_{E,\varepsilon}^2\le2\|v\|_{E,\varepsilon}^2\)
		for \(\rho_m\) small. With \(e^{-cR}=e^{-c/(8\rho_m)}\) and
		\[
		e_m:=C_m\{\rho_m^2+\eta+e^{-c/\rho_m}+P_m^2b_*\},
		\]
		we obtain
		\begin{equation}\label{eq:coercivity-absorption-expanded}
			\langle v,L_{\lambda,m}^{\bh}v\rangle_\lambda\ge(c_*'-e_m)\|v\|_{E,\varepsilon}^2 .
		\end{equation}
		Since \(L_*\ge1/\rho_m\), (M) gives
		\(P_m^2b_*\le C(1+1/\rho_m)^{2m}e^{-\sqrt2/\rho_m}\), uniformly in all admissible gaps. Choose
		first \(\rho_m\), then \(\eta_m\), so that \(e_m\le c_*'/2\). This proves
		\eqref{eq:train-coercivity} with \(c_m=c_*'/2\).
	\end{proof}

	\section{Characterization of the dynamics close to the approximate slow manifold}\label{section4}
	This section contains the proof of Theorem~\ref{thm:main-introduction}.
	
	It is organised as follows. In Subsection~\ref{subsec:modulation} we
	project the equation onto the tangent space of the family
	\(\mathcal M_{\lambda,m}\) and onto its orthogonal complement: this gives
	the equations for the positions of the layers and the exponential decay
	of the transverse component, as long as the solution stays close to the
	family (Theorem~\ref{thm:train-dynamics}). In
	Subsection~\ref{subsec:statement} we state the result on relaxation,
	motion and persistence (Theorem~\ref{thm:general-K-final}), which
	contains Theorem~\ref{thm:main-introduction}. Its proof, a continuity
	argument based on Theorem~\ref{thm:train-dynamics} and on the coordinate
	theorem, is given in Subsection~\ref{subsec:proof-main}.

	\subsection{\texorpdfstring{Modulation equations and decay of the transverse component}{Modulation equations and decay of the transverse component}}\label{subsec:modulation}
	The exact energy identity
	\begin{equation}\label{eq:train-energy-identity}
		\langle R_m(\bh),T_j^{\bh}\rangle_\lambda
		=-\partial_{h_j}E_{\varepsilon,\lambda}
		(W_{\lambda,m}^{\bh})
	\end{equation}
	follows from Proposition~\ref{prop:gradient}.  Thus the calculation above is
	an expansion of the actual discrete energy derivative, not of a modified
	flux.
	
	\begin{theorem}[Squeezing and motion for the corrected multi-layer profile]
		\label{thm:train-dynamics}
		Fix \(m\). There are \(\rho_m,\eta_m,\delta_m>0\), depending only on \(m\) and
		\(N\), such that the following holds for \(0<\rho\le\rho_m\),
		\(0<\eta\le\eta_m\) and \(0<\delta\le\delta_m\), with constants \(C_m,c_m\)
		independent of \(\rho\) and \(\delta\). Let
		\[
		u(t)=W_{\lambda,m}^{\bh(t)}+v(t),\qquad
		\langle v(t),T_j^{\bh(t)}\rangle_\lambda=0,
		\]
		be a solution of \eqref{eq:lattice-flow}, with \(\bh\) of class \(C^1\), while \(\bh(t)\in\Omega_\rho\) and
		\begin{equation}\label{eq:train-energy-tube}
			\|v(t)\|_{E,\varepsilon}\leq\delta\varepsilon^{1/2}.
		\end{equation}
		Set
		\(\Xi_t=\sup_{0\leq s\leq t}
		\{\eta^{2m+2}+P_m(s)^2(1+L_*(s))^{1/2}b_*(s)\}\),
		where the quantities inside the supremum are evaluated at \(\bh(s)\).
		Then
		\begin{equation}\label{eq:train-squeezing}
			\|v(t)\|_{E,\varepsilon}^2
			\leq C_me^{-c_mt}\|v(0)\|_{E,\varepsilon}^2
			+C_m\varepsilon \Xi_t^2.
		\end{equation}
		Throughout the same fixed parameter range
		\begin{equation}\label{eq:train-motion-law}
			\dot h_j=\frac{16\varepsilon}{S_{\eta,m}}(b_{j+1}-b_j)
			+r_{j,m},
		\end{equation}
		where
		\begin{align}
			|r_{j,m}|
			&\leq C_m\varepsilon\left[
			\eta^{2m+2}+\eta^2(1+L_*)^mb_*
			+P_m^3(1+L_*)^{3m+1}b_*^{3/2}
			+\|v\|_\infty^2+b_*\|v\|_\infty\right]\notag\\
			&\quad+C_m\varepsilon^{1/2}
			\{\eta^{2m+2}+P_m^2(1+L_*)^{1/2}b_*\}\|v\|_\lambda
			\notag\\
			&\quad+C_m\varepsilon
			\{\eta^{2m+2}+P_m^2(1+L_*)b_*\}b_*.
			\label{eq:train-motion-error}
		\end{align}
	\end{theorem}
	
	\begin{proof}
		Write \(G_{jk}=\langle T_k,T_j\rangle_\lambda\) and
		\(B_{jk}=\langle v,\partial_{h_k}T_j\rangle_\lambda\).
		Formula \eqref{eq:train-Gram} gives, after decreasing \(\rho_m\) and \(\eta_m\),
		\(\|G^{-1}\|\leq C_m\varepsilon\), and
		\eqref{eq:train-tangent-bounds} gives
		\(\|G^{-1}B\|\leq C_m\|v\|_\infty\).
		Since \(\|v\|_\infty\le C\delta\) by Lemma~\ref{lem:max-agmon} and
		\eqref{eq:train-energy-tube}, \(G-B\) is invertible after decreasing \(\delta\), and its
		inverse has norm at most \(C_m\varepsilon\).
		Differentiating the orthogonality conditions gives
		\[
		\sum_k\{\langle T_k,T_j\rangle_\lambda
		-\langle v,\partial_{h_k}T_j\rangle_\lambda\}\dot h_k
		=\langle\Fop(W+v),T_j\rangle_\lambda.
		\]
		Taylor expansion gives
		\(\Fop(W+v)=R_m-L_{\lambda,m}^{\bh}v+\mathcal N(v)\), with
		\begin{equation}\label{eq:N-bounds}
			|\mathcal N(v)|\leq C|v|^2.
		\end{equation}
		Self-adjointness and \eqref{eq:train-exact-tangent} imply
		\begin{equation}\label{eq:Lv-T}
			\begin{aligned}
				|\langle L_{\lambda,m}^{\bh}v,T_j\rangle_\lambda|
				&\leq C_m\varepsilon^{-1/2}
				\{\eta^{2m+2}+P_m^2(1+L_*)^{1/2}b_*\}\|v\|_\lambda,\\
				|\langle \mathcal N(v),T_j\rangle_\lambda|
				&\leq C_m\|v\|_\infty^2.
			\end{aligned}
		\end{equation}
		We can then insert these bounds and \eqref{eq:train-force} in the projected system.
		Furthermore, we write the projected system as \((G-B)\dot{\bh}=F^{(0)}+\mathfrak r\), where
		\(F_j^{(0)}=16(b_{j+1}-b_j)\) and the vector \(\mathfrak r\) contains the force remainder
		and the terms involving \(\mathsf Lv\) and \(\mathcal N(v)\), where \(\mathsf L:=L_{\lambda,m}^{\bh(t)}\). Then
		\[
		\dot{\bh}
		=\frac{\varepsilon}{S_{\eta,m}}F^{(0)}
		+\bigl[(G-B)^{-1}-G^{-1}\bigr]F^{(0)}
		+\bigl[G^{-1}-(\varepsilon/S_{\eta,m})I\bigr]F^{(0)}
		+(G-B)^{-1}\mathfrak r.
		\]
		The first term is the leading velocity in
		\eqref{eq:train-motion-law}. The next two terms account for the
		errors in approximating the inverse matrix.
		
		For the term involving \(B\), the identity
		\((G-B)^{-1}-G^{-1}=(G-B)^{-1}BG^{-1}\) gives
		\(\|(G-B)^{-1}-G^{-1}\|\le C_m\varepsilon\|v\|_\infty\).
		For the term involving \(G\), \eqref{eq:train-Gram} gives
		\[
		\left\|\frac{\varepsilon}{S_{\eta,m}}G-I\right\|
		\le C_m\{\eta^{2m+2}+P_m^2(1+L_*)b_*\},
		\]
		so a Neumann-series inversion yields
		\(\|G^{-1}-(\varepsilon/S_{\eta,m})I\|
		\le C_m\varepsilon\{\eta^{2m+2}+P_m^2(1+L_*)b_*\}\).
		Since \(|F^{(0)}|\le Cb_*\), the corresponding velocity errors
		are bounded, respectively, by
		\[
		C_m\varepsilon b_*\|v\|_\infty,
		\qquad
		C_m\varepsilon\{\eta^{2m+2}+P_m^2(1+L_*)b_*\}b_*.
		\]
		Finally, applying \(\|(G-B)^{-1}\|\le C_m\varepsilon\) to the
		previous estimates for \(\mathfrak r\) gives the remaining terms in
		\eqref{eq:train-motion-error}.
		
		For the subsequent estimates, it suffices to bound the full projected
		system using \(\|(G-B)^{-1}\|\le C_m\varepsilon\).
		Together with the force and nonlinear estimates, this gives
		\begin{equation}\label{eq:crude-velocity}
			|\dot{\bh}|\leq C_m\Bigl[
			\varepsilon\{\eta^{2m+2}+(1+L_*)^mb_*\}
			+\varepsilon\|v\|_\infty^2
			+\varepsilon^{1/2}
			\{\eta^{2m+2}+P_m^2(1+L_*)^{1/2}b_*\}\|v\|_\lambda
			\Bigr].
		\end{equation}
		Here we used \(b_*\le(1+L_*)^mb_*\), \(\eta\le1\) and
		\(P_m^3(1+L_*)^{2m+1}b_*^{1/2}\le C_m\).
		
		We now estimate the decay of the transverse remainder.
		Differentiating \(u=W_{\lambda,m}^{\bh(t)}+v\) gives
		\(\dot u=\sum_kT_k\dot h_k+\dot v\). Substituting the evolution equation
		and the Taylor expansion of \(\Fop(W+v)\), we obtain
		\begin{equation}\label{eq:v-equation}
			\dot v=R_m-L_{\lambda,m}^{\bh}v+\mathcal N(v)-\sum_kT_k\dot h_k.
		\end{equation}
		The last term accounts for the motion of the reference profile
		and has zero inner product with \(v\) by the orthogonality conditions.
		Moreover, Lemma \ref{lem:max-agmon} and \eqref{eq:train-energy-tube} give
		\begin{equation}\label{eq:v-sup-small}
			\|v\|_\infty\leq C\delta.
		\end{equation}
		Pairing with \(v\), using \eqref{eq:train-coercivity},
		\eqref{eq:train-res-l2}, and Young's inequality, and then decreasing
		\(\delta\), gives
		\[
		\frac d{dt}\|v\|_\lambda^2+c_m\|v\|_{E,\varepsilon}^2
		\leq C_m\varepsilon
		\{\eta^{2m+2}+P_m^2(1+L_*)^{1/2}b_*\}^2.
		\]
		It remains to control the discrete gradient.
		
		Put \(\mathcal Q(t):=\langle v,\mathsf Lv\rangle_\lambda\). By Lemma~\ref{lem:sbp},
		\(\mathcal Q=\varepsilon^2\lambda\sum|D_\lambda^+v_i|^2
		+\lambda\sum f'(W_i)v_i^2\), so with \eqref{eq:train-coercivity},
		\begin{equation}\label{eq:Q-equivalence}
			c_m\|v\|_{E,\varepsilon}^2
			\le \mathcal Q\le C\|v\|_{E,\varepsilon}^2.
		\end{equation}
		Consequently, by Lemma~\ref{lem:max-agmon} and
		\eqref{eq:train-energy-tube},
		\begin{equation}\label{eq:Q-dictionary}
			\|v\|_\lambda^2\le C\mathcal Q,\qquad
			\|v\|_\infty^2\le C\varepsilon^{-1}\mathcal Q,\qquad
			\mathcal Q^{1/2}\le C\delta\varepsilon^{1/2}.
		\end{equation}
		Finally, \(\mathcal Q=\langle v,\mathsf Lv\rangle_\lambda
		\le\|v\|_\lambda\|\mathsf Lv\|_\lambda\) implies
		\begin{equation}\label{eq:Lv-lower}
			\|\mathsf Lv\|_\lambda^2\ge c\mathcal Q.
		\end{equation}
		
		\(\mathsf L(t)\) is symmetric and \(C^1\), with
		\(\dot{\mathsf L}=\operatorname{diag}
		(f''(W)\sum_kT_k\dot h_k)\). Hence, by
		\eqref{eq:train-tangent-bounds},
		\begin{equation}\label{eq:Ldot}
			\|\dot{\mathsf L}\|_{\ell^\infty\to\ell^\infty}
			\le C\varepsilon^{-1}|\dot{\bh}|,\qquad
			|\langle v,\dot{\mathsf L}v\rangle_\lambda|
			\le C\varepsilon^{-1}|\dot{\bh}|\,\|v\|_\lambda^2.
		\end{equation}
		Using
		\(\dot{\mathcal Q}=2\langle\dot v,\mathsf Lv\rangle_\lambda
		+\langle v,\dot{\mathsf L}v\rangle_\lambda\)
		and \eqref{eq:v-equation},
		\[
		\tfrac12\dot{\mathcal Q}=-\|\mathsf Lv\|_\lambda^2
		+\langle R_m,\mathsf Lv\rangle_\lambda
		+\langle \mathcal N(v),\mathsf Lv\rangle_\lambda
		-\sum_j\dot h_j\langle T_j,\mathsf Lv\rangle_\lambda
		+\tfrac12\langle v,\dot{\mathsf L}v\rangle_\lambda.
		\]
		We estimate the four remaining terms.
		
		\emph{(a) Residual.}
		By Young's inequality and \eqref{eq:train-res-l2},
		\(|\langle R_m,\mathsf Lv\rangle_\lambda|
		\le\frac18\|\mathsf Lv\|_\lambda^2+2\|R_m\|_\lambda^2
		\le\frac18\|\mathsf Lv\|_\lambda^2
		+C\varepsilon\{\eta^{2m+2}+P_m^2(1+L_*)^{1/2}b_*\}^2\).
		
		\emph{(b) Nonlinearity.}
		By \eqref{eq:N-bounds}, \eqref{eq:v-sup-small} and
		\eqref{eq:Q-dictionary},
		\(|\langle \mathcal N(v),\mathsf Lv\rangle_\lambda|
		\le\frac18\|\mathsf Lv\|_\lambda^2
		+C\|v\|_\infty^2\|v\|_\lambda^2
		\le\frac18\|\mathsf Lv\|_\lambda^2+C\delta^2\mathcal Q\).
		
		\emph{(c) Moving tangent.}
		By \eqref{eq:Lv-T} and \eqref{eq:Q-dictionary},
		\(|\langle T_j,\mathsf Lv\rangle_\lambda|
		\le C\varepsilon^{-1/2}
		\{\eta^{2m+2}+P_m^2(1+L_*)^{1/2}b_*\}\mathcal Q^{1/2}\).
		Combining this with \eqref{eq:crude-velocity} and
		\eqref{eq:Q-dictionary} gives
		\[
		\begin{aligned}
			\Bigl|\sum_j\dot h_j\langle T_j,\mathsf Lv\rangle_\lambda\Bigr|
			&\le C\varepsilon^{1/2}
			\{\eta^{2m+2}+(1+L_*)^mb_*\}
			\{\eta^{2m+2}+P_m^2(1+L_*)^{1/2}b_*\}\mathcal Q^{1/2}\\
			&\quad+C\varepsilon^{-1/2}
			\{\eta^{2m+2}+P_m^2(1+L_*)^{1/2}b_*\}\mathcal Q^{3/2}\\
			&\quad+C
			\{\eta^{2m+2}+P_m^2(1+L_*)^{1/2}b_*\}^2\mathcal Q.
		\end{aligned}
		\]
		By Young's inequality and
		\(\eta^{2m+2}+(1+L_*)^mb_*\le C_m\), the first term is at most
		\(\frac c8\mathcal Q+C\varepsilon
		\{\eta^{2m+2}+P_m^2(1+L_*)^{1/2}b_*\}^2\).
		In the second, we use
		\(\varepsilon^{-1/2}\mathcal Q^{1/2}\le C\delta\).
		Thus the whole expression is bounded by
		\[
		\frac c8\mathcal Q+C\varepsilon
		\{\eta^{2m+2}+P_m^2(1+L_*)^{1/2}b_*\}^2
		+C\Bigl[
		\delta\{\eta^{2m+2}+P_m^2(1+L_*)^{1/2}b_*\}
		+\{\eta^{2m+2}+P_m^2(1+L_*)^{1/2}b_*\}^2
		\Bigr]\mathcal Q.
		\]
		
		\emph{(d) Moving linearization.}
		By \eqref{eq:Ldot}, \eqref{eq:crude-velocity} and
		\eqref{eq:Q-dictionary},
		\[
		\begin{aligned}
			|\langle v,\dot{\mathsf L}v\rangle_\lambda|
			&\le C\varepsilon^{-1}|\dot{\bh}|\,\mathcal Q\\
			&\le C\Bigl[
			\eta^{2m+2}+(1+L_*)^mb_*+\frac{\mathcal Q}\varepsilon
			+\varepsilon^{-1/2}
			\{\eta^{2m+2}+P_m^2(1+L_*)^{1/2}b_*\}\mathcal Q^{1/2}
			\Bigr]\mathcal Q\\
			&\le C\Bigl[
			\eta^{2m+2}+(1+L_*)^mb_*+\delta^2
			+\delta\{\eta^{2m+2}+P_m^2(1+L_*)^{1/2}b_*\}
			\Bigr]\mathcal Q.
		\end{aligned}
		\]
		
		\emph{Conclusion.}
		Collecting (a)--(d) and using \eqref{eq:Lv-lower},
		\[
		\begin{aligned}
			\tfrac12\dot{\mathcal Q}
			&\le-\Bigl(\tfrac{3c}4-\tfrac c8\Bigr)\mathcal Q
			+C\varepsilon
			\{\eta^{2m+2}+P_m^2(1+L_*)^{1/2}b_*\}^2\\
			&\quad+C\Bigl[
			\delta^2+\delta\{\eta^{2m+2}+P_m^2(1+L_*)^{1/2}b_*\}
			+\{\eta^{2m+2}+P_m^2(1+L_*)^{1/2}b_*\}^2\\
			&\qquad\quad+\eta^{2m+2}+(1+L_*)^mb_*
			\Bigr]\mathcal Q.
		\end{aligned}
		\]
		For sufficiently small \(\rho,\eta,\delta\), the last bracket
		is uniformly small and can be absorbed. Hence
		\begin{equation}\label{eq:Q-inequality}
			\dot{\mathcal Q}+c_m\mathcal Q
			\le C_m\varepsilon
			\{\eta^{2m+2}+P_m^2(1+L_*)^{1/2}b_*\}^2
			\le C_m\varepsilon \Xi_t^2.
		\end{equation}
		Integration and \eqref{eq:Q-equivalence} yield
		\eqref{eq:train-squeezing}.
	\end{proof}
	
	\subsection{\texorpdfstring{Relaxation, motion law and persistence}{Relaxation, motion law and persistence}}\label{subsec:statement}
	We now derive quantitative persistence estimates
	for solutions of the discrete Allen--Cahn equation.
	We  use the modulation and transverse-decay estimates
	established above to obtain a lower bound on the time required
	for a layer to move a prescribed small multiple of \(\varepsilon\).
	Under the additional assumption that one gap has a sufficiently
	dominant interaction, we prove that this dominance persists
	and derive an upper bound on the time needed for that gap to
	reach the separation threshold \(\varepsilon/\rho\).
	These estimates describe the persistence and contraction of
	well-separated configurations up to that threshold. 
	
	\begin{theorem}[Relaxation, layer motion and persistence]
		\label{thm:general-K-final}
		Fix \(\alpha,K>0\), assume
		\(\eta=\lambda/\varepsilon=o(\varepsilon^\alpha)\), and choose \(m\) so that
		\begin{equation}\label{eq:choose-m-final}
			(2m+2)\alpha>K.
		\end{equation}
		Suppose that
		\begin{equation}\label{eq:K-gap-final}
			L_*(0)\longrightarrow\infty,
			\qquad
			b_*(0)\geq\varepsilon^K,
		\end{equation}
		and that the initial datum admits the decomposition
		\begin{equation}\label{eq:fixed-tube-final}
			u(0)=W_{\lambda,m}^{\bh(0)}+v(0),\qquad
			\langle v(0),T_j^{\bh(0)}\rangle_\lambda=0,\qquad
			\|v(0)\|_{E,\varepsilon}\le\delta_{0,m}\varepsilon^{1/2},
		\end{equation}
		where \(\delta_{0,m}>0\) is a sufficiently small constant, depending only on
		\(m\) and \(N\).
		For sufficiently small \(\varepsilon\), the following conclusions hold.
		
		\smallskip
		\noindent\textup{(i) Relaxation.}
		The orthogonal coordinates persist throughout an initial relaxation
		interval \([0,t_{\rm rel}]\), where
		\begin{equation}\label{eq:relaxation-time}
			0\le t_{\rm rel}\le C_m\left(
			1+\left|\log\!\left[
			\eta^{2m+2}+P_m(0)^2(1+L_*(0))^{1/2}b_*(0)
			\right]\right|\right)
			=O_{m,K}(\log(1/\varepsilon)).
		\end{equation}
		At its endpoint,
		\begin{equation}\label{eq:entry-channel}
			\|v(t_{\rm rel})\|_{E,\varepsilon}
			\le C_m\varepsilon^{1/2}
			\left[
			\eta^{2m+2}
			+P_m(t_{\rm rel})^2(1+L_*(t_{\rm rel}))^{1/2}
			b_*(t_{\rm rel})
			\right].
		\end{equation}
		Moreover,
		\begin{equation}\label{eq:entry-displacement}
			\begin{aligned}
				\sup_{0\le t\le t_{\rm rel}}|\bh(t)-\bh(0)|
				\le C_m\varepsilon\Bigl\{
				&\delta_{0,m}^2
				+\bigl[\eta^{2m+2}
				+(1+L_*(0))^{m}b_*(0)\bigr]\\
				&\times\Bigl(1+\bigl|\log[
				\eta^{2m+2}+P_m(0)^2(1+L_*(0))^{1/2}b_*(0)]
				\bigr|\Bigr)\Bigr\}.
			\end{aligned}
		\end{equation}
		In particular \(|\bh(t)-\bh(0)|\le\kappa_m\varepsilon\) for
		\(0\le t\le t_{\rm rel}\), where \(\kappa_m\in(0,\log2/(4\sqrt2)]\) depends only on
		\(m\) and \(N\).
		If the bound \eqref{eq:entry-channel} already holds initially,
		one may take \(t_{\rm rel}=0\).
		
		\smallskip
		\noindent\textup{(ii) Motion and persistence.}
		For any fixed sufficiently small \(\kappa>0\), let \(T_\kappa\)
		be the first elapsed time after \(t_{\rm rel}\) at which
		\(\max_j|h_j(t_{\rm rel}+T_\kappa)-h_j(t_{\rm rel})|
		=\kappa\varepsilon\), with \(T_\kappa=+\infty\) if this never occurs.
		Then
		\begin{equation}\label{eq:persistence-lower}
			T_\kappa\ge\frac{c_\kappa}{b_*(t_{\rm rel})}.
		\end{equation}
		The coordinates and the bound
		\begin{equation}\label{eq:merged-channel}
			\|v(t)\|_{E,\varepsilon}
			\le C_{m,\kappa}\varepsilon^{1/2}
			\left[\eta^{2m+2}
			+P_m(t)^2(1+L_*(t))^{1/2}b_*(t)\right]
		\end{equation}
		persist on \([t_{\rm rel},t_{\rm rel}+T_\kappa]\).
		Uniformly on this interval,
		\begin{equation}\label{eq:general-K-final-law}
			\dot h_j=\frac{16\varepsilon}{S_0}
			(b_{j+1}-b_j)
			+o(\varepsilon b_*),
		\end{equation}
		with an additive remainder uniform in the velocity-vector norm. Here \(S_0=2\sqrt2/3\) is the constant of
		Proposition~\ref{prop:high-order-kink}, so that \(16/S_0=12\sqrt2\).
		
		\smallskip
		\noindent\textup{(iii) A dominant gap and the separation threshold.}
		
		There exist \(M_0>4\) and \(\rho_0\in(0,\rho_m/2]\) with the
		following property. Let \(M\ge M_0\) and \(0<\rho\le\rho_0\), and
		assume in addition that
		\begin{equation}\label{eq:dominant-gap}
			b_i(0)\ge2M\max_{k\ne i}b_k(0)
			\qquad\text{for some }i\in\{1,\ldots,N+1\}.
		\end{equation}
		Let
		\[
		T_\rho:=\inf\{t\ge t_{\rm rel}:
		\ell_{\min}(t)=\varepsilon/\rho\},
		\qquad
		\vartheta_m(\rho):=\sup_{L\ge1/\rho}(1+L)^{3m+1}e^{-L/\sqrt2}.
		\]
		Then, for all sufficiently small \(\varepsilon\), the following
		holds.
		\begin{enumerate}
			\item[\textup{(a)}] For \(t_{\rm rel}\le t<T_\rho\) we have
			\(\bh(t)\in\Omega_\rho\), the orthogonal decomposition persists,
			and
			\begin{equation}\label{eq:channel-dominant}
				\|v(t)\|_{E,\varepsilon}
				\le C_m^\sharp\,\varepsilon^{1/2}
				\left[\eta^{2m+2}
				+P_m(t)^2(1+L_*(t))^{1/2}b_*(t)\right],
			\end{equation}
			where the constant \(C_m^\sharp\) depends only on \(m\) (and on
			\(N\)); in particular it depends neither on \(M\) nor on
			\(\rho\).
			\item[\textup{(b)}] On \([t_{\rm rel},T_\rho)\) the gap
			\(\ell_i\) is nonincreasing,
			\(b_i\ge\frac M2\max_{k\ne i}b_k\), and
			\[
			\dot h_j=\frac{16\varepsilon}{S_0}(b_{j+1}-b_j)+r_j,
			\qquad
			|r_j|\le C_m\bigl(\vartheta_m(\rho)+o(1)\bigr)\varepsilon b_* .
			\]
			\item[\textup{(c)}] \(T_\rho\) is finite, and
			\begin{equation}\label{eq:persistence-upper}
				\ell_i(T_\rho)=\ell_{\min}(T_\rho)=\frac{\varepsilon}{\rho},
				\qquad
				T_\rho-t_{\rm rel}
				\le\frac{C_{M,\rho}}{b_i(t_{\rm rel})}
				\le C_{m,K,M,\rho}\varepsilon^{-K}.
			\end{equation}
		\end{enumerate}
		In particular, \(T_\rho\) is the first exit time of \(\bh\) from
		\(\Omega_\rho\). The decomposition, the bound \eqref{eq:channel-dominant} and
		the inequality \(b_i\ge\frac M2\max_{k\ne i}b_k\) hold also at \(t=T_\rho\),
		where \(\bh(T_\rho):=\lim_{t\uparrow T_\rho}\bh(t)\in\Omega_{2\rho}\).
	
	\end{theorem}

	The set of the states \(u=W_{\lambda,m}^{\bh}+v\), with
	\(\bh\in\Omega_\rho\) and \(v\) orthogonal to the tangents
	\(T_j^{\bh}\), which satisfy the bound \eqref{eq:merged-channel} is
	the \emph{slow channel} mentioned in the Introduction: the theorem says
	that the solution enters it at time \(t_{\rm rel}\) and stays in it at
	least until \(t_{\rm rel}+T_\kappa\), or until \(T_\rho\) if one
	gap is dominant.

	\subsection{\texorpdfstring{Proof of Theorem~\ref{thm:general-K-final}}{Proof of the main theorem}}\label{subsec:proof-main}
	
	Let us explain the strategy. All three parts are continuity
	(bootstrap) arguments based on Theorem~\ref{thm:train-dynamics}, which
	applies as long as \(\bh\in\Omega_\rho\) and \(v\) satisfies
	\eqref{eq:train-energy-tube}, and on Remark~\ref{rem:continuation}, which
	ensures that the coordinates exist as long as these conditions hold. In
	\textup{(i)}, the energy norm of \(v\) decays exponentially down to the level
	fixed by the residual, while the layers move by a small multiple of
	\(\varepsilon\). In \textup{(ii)}, once \(v\) is in the channel, every term of
	\eqref{eq:train-motion-error} is \(o(\varepsilon b_*)\), and the motion law
	follows. In \textup{(iii)}, the channel bound and the dominance of
	\(\ell_i\) are propagated together: the dominance makes \(\ell_i\) the
	smallest gap and a nonincreasing function of time, so that the width of the
	channel is nondecreasing and the channel bound is preserved; in turn, the
	channel bound makes the remainders in the gap equations small with respect
	to the leading terms, and this preserves the dominance.

	\begin{proof}
		We prove the three assertions in order. Unless otherwise indicated,
		\(L_*,P_m,b_*\) are evaluated at the current configuration.
		
		\textit{(i) Relaxation.}
		By \eqref{eq:choose-m-final} and \eqref{eq:K-gap-final},
		\[
		\eta^{2m+2}=o(\varepsilon^K)=o(b_*(0)),\qquad
		\eta^2(1+L_*(0))^m
		\le C_{K,m}\eta^2\{1+\log(1/\varepsilon)\}^m=o(1).
		\]
		In particular, \(P_m(0)=1+o(1)\) and
		\(\eta^{2m+2}+P_m(0)^2(1+L_*(0))^{1/2}b_*(0)\to0\).
		
		We fix a sufficiently small \(\kappa_m>0\), and let \(\tau_m\)
		be the first time at which
		\(|\bh(t)-\bh(0)|=\kappa_m\varepsilon\).
		Before \(\tau_m\), every rescaled gap \(L_j=\ell_j/\varepsilon\) changes by at most
		\(2\kappa_m\). Thus
		\begin{equation}\label{eq:entry-comparability}
			\eta^{2m+2}+P_m^2(1+L_*)^{1/2}b_*
			\asymp
			\eta^{2m+2}+P_m(0)^2(1+L_*(0))^{1/2}b_*(0),
		\end{equation}
		with constants independent of \(\varepsilon\).
		This follows because a bounded change in \(L_*\) changes each
		polynomial and exponential factor by at most a fixed factor.
		
		We can then start a continuity argument in the larger neighbourhood
		\(\|v\|_{E,\varepsilon}\le\delta_m\varepsilon^{1/2}\),
		where \(\delta_m\) is admissible in
		Theorem~\ref{thm:train-dynamics}, choosing
		\(\delta_{0,m}\) sufficiently smaller than \(\delta_m\).
		We also choose \(\delta_m\) so small that \(C_A\delta_m<\varsigma_m/2\),
		where \(C_A\) is the constant of Lemma~\ref{lem:max-agmon}, written in the
		form \(\|v\|_\infty\le C_A\varepsilon^{-1/2}\|v\|_{E,\varepsilon}\); in this way
		the bound \(\|v\|_{E,\varepsilon}\le\delta_m\varepsilon^{1/2}\) implies
		\(\|v\|_\infty<\varsigma_m/2\), which is the condition required by
		Remark~\ref{rem:continuation}. Here and in part \textup{(ii)} we fix \(\rho:=\rho_m/2\). At the initial time, \(\bh(0)\in\Omega_\rho\)
		for \(\varepsilon\) small, because
		\(L_*(0)\to\infty\), and \(\|v(0)\|_\infty<\varsigma_m/2\) because
		\(\|v(0)\|_{E,\varepsilon}\le\delta_{0,m}\varepsilon^{1/2}\le\delta_m\varepsilon^{1/2}\).
		Precisely, the bootstrap runs on the maximal interval on which the
		branch of coordinates of Remark~\ref{rem:continuation} exists,
		\(\bh(t)\in\Omega_\rho\), \(\|v\|_{E,\varepsilon}\le\delta_m\varepsilon^{1/2}\) and
		\(t<\tau_m\); by Remark~\ref{rem:continuation} and the choice of
		\(\delta_m\), the branch can end only when one of the other conditions
		fails. We note that the threshold \(\varepsilon_1\) below which the statements of
		Theorem~\ref{thm:general-K-final} hold (see the convention in
		Subsection~\ref{subsec:main-results}) may depend on \(\rho\).
		Set \(Y(t)=\|v(t)\|_{E,\varepsilon}^2\).
		As long as this bootstrap and \(t<\tau_m\) hold,
		\eqref{eq:train-squeezing} and
		\eqref{eq:entry-comparability} give
		\begin{equation}\label{eq:entry-decay}
			Y(t)\le C_me^{-c_mt}Y(0)
			+C_m\varepsilon
			\bigl[\eta^{2m+2}
			+P_m(0)^2(1+L_*(0))^{1/2}b_*(0)\bigr]^2.
		\end{equation}
		The crude velocity bound \eqref{eq:crude-velocity}, the comparability
		\eqref{eq:entry-comparability} and Lemma~\ref{lem:max-agmon} give
		\begin{equation}\label{eq:entry-speed}
			\begin{aligned}
				|\dot{\bh}|\le C_m\Bigl\{
				&\varepsilon
				\bigl[\eta^{2m+2}+(1+L_*(0))^{m}b_*(0)\bigr]+Y\\
				&+\varepsilon^{1/2}
				\bigl[\eta^{2m+2}+P_m(0)^2(1+L_*(0))^{1/2}b_*(0)\bigr]Y^{1/2}
				\Bigr\}.
			\end{aligned}
		\end{equation}
		Here we used
		\(\|v\|_\infty^2\le C\varepsilon^{-1}Y\) and
		\(\|v\|_\lambda\le Y^{1/2}\).
		
		We can then choose
		\begin{equation}\label{eq:explicit-relaxation-time}
			t_{\rm rel}:=
			c_m^{-1}\log\max\left\{
			1,\frac{C_mY(0)}
			{\varepsilon
				[\eta^{2m+2}+P_m(0)^2(1+L_*(0))^{1/2}b_*(0)]^2}
			\right\}.
		\end{equation}
		With a sufficiently large fixed constant inside the logarithm,
		the decaying term in \eqref{eq:entry-decay} at \(t_{\rm rel}\)
		is bounded by the forcing term.
		Since \(Y(0)\le\delta_{0,m}^2\varepsilon\), this proves the first
		bound in \eqref{eq:relaxation-time}. Its logarithmic bound in
		\(\varepsilon\) follows from \(b_*(0)\ge\varepsilon^K\).
		
		We can then apply Young's inequality to the last term of
		\eqref{eq:entry-speed} and integrate using \eqref{eq:entry-decay} and the inequality
		\(\{\eta^{2m+2}+P_m^2(1+L_*)^{1/2}b_*\}^2\le C_m\{\eta^{2m+2}+(1+L_*)^mb_*\}\), which
		holds because \(P_m^4(1+L_*)b_*\le C_m\).
		This gives \eqref{eq:entry-displacement}, initially up to the
		minimum of \(t_{\rm rel}\) and the bootstrap exit time.
		Let us check that its right-hand side is
		\(\varepsilon(C_m\delta_{0,m}^2+o(1))\). Let \(x\) denote the argument of
		the logarithm. Since \(\varepsilon^K\le b_*(0)\le x\le1\) for
		\(\varepsilon\) small, we have
		\(|\log x|\le\min\{K\log(1/\varepsilon),\,\sqrt2L_*(0)\}\), the second
		bound because \(b_*(0)=e^{-\sqrt2L_*(0)}\). Hence
		\[
		\begin{aligned}
			\eta^{2m+2}(1+|\log x|)
			&\le\eta^{2m+2}\bigl(1+K\log(1/\varepsilon)\bigr)\to0,\\
			(1+L_*(0))^mb_*(0)(1+|\log x|)
			&\le(1+L_*(0))^{m}\bigl(1+\sqrt2L_*(0)\bigr)
			e^{-\sqrt2L_*(0)}\to0,
		\end{aligned}
		\]
		because \(\eta=o(\varepsilon^\alpha)\) and \(L_*(0)\to\infty\).
		We then choose \(\delta_{0,m}\) small and then \(\varepsilon\) small
		so that this is less than \(\kappa_m\varepsilon/2\).
		Estimate \eqref{eq:entry-decay} also strictly improves the
		bound defining this neighbourhood. The coordinate theorem (in the form of Remark~\ref{rem:continuation}) therefore excludes an earlier
		exit, and \(t_{\rm rel}<\tau_m\).
		Evaluating \eqref{eq:entry-decay} at \(t_{\rm rel}\) and using
		\eqref{eq:entry-comparability} proves \eqref{eq:entry-channel}.
		If that bound holds initially, one can take \(t_{\rm rel}=0\).
		
		\textit{(ii) Motion and persistence.}
		Until \(t_{\rm rel}+T_\kappa\), every rescaled gap \(L_j\) differs from its
		value at \(t_{\rm rel}\) by at most \(2\kappa\).
		Together with part \textup{(i)}, this gives
		\(b_*(t)\asymp b_*(t_{\rm rel})\asymp b_*(0)\), and the
		comparability in \eqref{eq:entry-comparability} persists.
		We then apply \eqref{eq:train-squeezing} with initial time \(t_{\rm rel}\).
		The entry estimate then gives \eqref{eq:merged-channel}
		throughout the interval on which the coordinates exist and the bound
		\(\|v\|_{E,\varepsilon}\le\delta_m\varepsilon^{1/2}\) holds.
		
		The right-hand side of \eqref{eq:merged-channel}, divided by
		\(\varepsilon^{1/2}\), tends uniformly to zero.
		Hence this estimate strictly improves the bound \(\|v\|_{E,\varepsilon}\le\delta_m\varepsilon^{1/2}\).
		Moreover, \(L_*(t)=L_*(0)+O(1)\to\infty\), so no separation
		threshold is reached during the prescribed displacement.
		The coordinate theorem (Remark~\ref{rem:continuation}) and continuity therefore extend the
		decomposition and \eqref{eq:merged-channel} through every finite
		time before \(t_{\rm rel}+T_\kappa\), and to that endpoint if finite.
		
		In this interval \(P_m=1+o(1)\), and
		\[
		\frac{[\eta^{2m+2}+P_m^2(1+L_*)^{1/2}b_*]^2}{b_*}
		\le C_m\left[
		\frac{\eta^{4m+4}}{b_*}
		+(1+L_*)b_*+\eta^{2m+2}(1+L_*)^{1/2}
		\right]=o(1).
		\]
		Lemma~\ref{lem:max-agmon} and \eqref{eq:merged-channel} yield
		\(\|v\|_\infty\le C_{m,\kappa}
		[\eta^{2m+2}+P_m^2(1+L_*)^{1/2}b_*]\) and the same bound
		for \(\varepsilon^{-1/2}\|v\|_\lambda\).
		Every term in \eqref{eq:train-motion-error} is therefore
		\(o(\varepsilon b_*)\).
		Since \(S_{\eta,m}=S_0+o(1)\),
		\eqref{eq:train-motion-law} gives
		\eqref{eq:general-K-final-law}.
		In particular,
		\(|\dot{\bh}|\le C_{m,\kappa}\varepsilon b_*(t_{\rm rel})\).
		Integration until a component moves by \(\kappa\varepsilon\)
		proves \eqref{eq:persistence-lower}; if \(T_\kappa=+\infty\),
		the bound is automatic.
		
		\textit{(iii) Dominance and continuation to the threshold.}
		In part \textup{(i)}, we choose
		\(\kappa_m\le\log2/(4\sqrt2)\).
		Every gap changes by at most \(2\kappa_m\varepsilon\) during
		relaxation, so \eqref{eq:dominant-gap} implies
		\[
		\frac{b_i(t_{\rm rel})}{b_k(t_{\rm rel})}
		\ge e^{-4\sqrt2\kappa_m}\frac{b_i(0)}{b_k(0)}
		\ge M\qquad(k\ne i).
		\]
		Also \(b_i(t_{\rm rel})=b_*(t_{\rm rel})\ge c_m\varepsilon^K\).
		
		We now use a simultaneous channel and dominance bootstrap.
		Set
		\(\mathcal Q(t)=\langle v,L_{\lambda,m}^{\bh}v\rangle_\lambda\).
		Coercivity gives
		\(\mathcal Q\asymp\|v\|_{E,\varepsilon}^2\), and the proof of
		Theorem~\ref{thm:train-dynamics} gives
		\begin{equation}\label{eq:persistence-Q-inequality}
			\dot{\mathcal Q}+c_m\mathcal Q
			\le C_m\varepsilon
			[\eta^{2m+2}+P_m^2(1+L_*)^{1/2}b_*]^2.
		\end{equation}
		By the entry estimate, choose a fixed \(H>0\), independent of
		\(\varepsilon,\rho\), such that \(H>2C_m/c_m\) and
		\[
		\mathcal Q(t_{\rm rel})
		<\frac H2\varepsilon
		[\eta^{2m+2}
		+P_m(t_{\rm rel})^2(1+L_*(t_{\rm rel}))^{1/2}
		b_*(t_{\rm rel})]^2.
		\]
		We continue while
		\begin{equation}\label{eq:dominance-channel-bootstrap}
			b_i>\frac M2\max_{k\ne i}b_k,\qquad
			L_i>1/\rho,\qquad
			\mathcal Q<H\varepsilon
			[\eta^{2m+2}+P_m^2(1+L_*)^{1/2}b_*]^2,
		\end{equation}
		temporarily imposing also \(b_i>b_i(t_{\rm rel})/2\).
		After decreasing \(\rho_0\), the third inequality and the coercivity
		\eqref{eq:train-coercivity} imply
		\(\|v\|_{E,\varepsilon}<\delta_m\varepsilon^{1/2}\) for \(\varepsilon\) small, so that
		Theorem~\ref{thm:train-dynamics} applies on this interval.
		Initially all these inequalities hold.
		On this interval \(b_*=b_i\), \(L_*=L_i\), and
		\[
		b_*\ge c_m\varepsilon^K/2,\qquad
		1/\rho<L_*\le C_{K,m}\{1+\log(1/\varepsilon)\}.
		\]
		Thus \(P_m=1+o(1)\) uniformly, and the channel bootstrap gives
		\[
		\|v\|_\infty+\varepsilon^{-1/2}\|v\|_\lambda
		\le C_{m,H}
		[\eta^{2m+2}+P_m^2(1+L_*)^{1/2}b_*].
		\]
		
		We then divide \eqref{eq:train-motion-error} by \(\varepsilon b_*\).
		The channel contribution is controlled by
		\begin{equation}\label{eq:persistence-d-error}
			\frac{[\eta^{2m+2}+P_m^2(1+L_*)^{1/2}b_*]^2}{b_*}
			\le 2\frac{\eta^{4m+4}}{b_*}
			+2P_m^4(1+L_*)b_*.
		\end{equation}
		The terms involving
		\(\eta^{2m+2}/b_*\) and \(\eta^2(1+L_*)^m\) tend uniformly to
		zero. All remaining terms are bounded by
		\(C_{m,H}(1+L_*)^{3m+1}e^{-\sqrt2L_*/2}\), up to \(o(1)\).
		For sufficiently small \(\rho_0\), this function decreases for
		\(L_*\ge1/\rho_0\); hence it is bounded by
		\(\vartheta_m(\rho)\).
		Using also \(S_{\eta,m}=S_0+O_m(\eta^2)\), and writing
		\(c_0=16/S_0\), we obtain
		\begin{equation}\label{eq:quantitative-h-law}
			\dot h_j=c_0\varepsilon(b_{j+1}-b_j)
			+O_m((\vartheta_m(\rho)+o(1))\varepsilon b_*).
		\end{equation}
		Consequently, the gap equations are
		\begin{align}
			\dot\ell_1
			&=2c_0\varepsilon(b_2-b_1)
			+O_m((\vartheta_m(\rho)+o(1))\varepsilon b_*),
			\label{eq:left-gap-law}\\
			\dot\ell_j
			&=c_0\varepsilon(b_{j+1}-2b_j+b_{j-1})
			+O_m((\vartheta_m(\rho)+o(1))\varepsilon b_*),
			\quad 2\le j\le N,
			\label{eq:inner-gap-law}\\
			\dot\ell_{N+1}
			&=2c_0\varepsilon(b_N-b_{N+1})
			+O_m((\vartheta_m(\rho)+o(1))\varepsilon b_*).
			\label{eq:right-gap-law}
		\end{align}
		
		We fix \(M_0>4\), then \(\rho_0\)
		small, depending on \(m\), \(N\) and \(M_0\), and finally \(\varepsilon\) small.
		The weakened dominance implies that there is a constant \(c_1>0\) such that
		\begin{equation}\label{eq:dominant-gap-shrink}
			\dot\ell_i\le-c_1\varepsilon b_i<0.
		\end{equation}
		Thus \(b_i\) increases and its auxiliary lower bound cannot fail.
		On the bootstrap interval \(b_k<(2/M)b_i\) for every \(k\ne i\), and the gap equations give
		\[
		\dot\ell_k\ge
		-\{4c_0/M+C_m\vartheta_m(\rho)+o(1)\}\varepsilon b_i,
		\qquad
		\dot\ell_i\le
		-\{c_0-C_m\vartheta_m(\rho)-o(1)\}\varepsilon b_i.
		\]
		Hence \(\dot\ell_k-\dot\ell_i>0\) on the whole interval, so that
		\(b_i/b_k=e^{\sqrt2(\ell_k-\ell_i)/\varepsilon}\) is nondecreasing. In particular
		\(b_i\ge M\max_{k\ne i}b_k\) on the interval, and the weakened dominance
		cannot fail at its endpoint.
		
		To preserve the channel, recall \(P_m=\mathscr P_m(L_*)\).
		For \(L\ge1/\rho_0\),
		\[
		\frac{\mathscr P_m'(L)}{\mathscr P_m(L)}
		\le\frac m{1+L},\qquad
		\frac d{dL}\log\!
		\left(\mathscr P_m(L)^2\sqrt{1+L}e^{-\sqrt2L}\right)
		\le\frac{2m+1/2}{1+L}-\sqrt2<0,
		\]
		after decreasing \(\rho_0\).
		Since \(L_*=L_i\) decreases, the quantity
		\(\eta^{2m+2}+P_m^2(1+L_*)^{1/2}b_*\) is nondecreasing.
		Integrating \eqref{eq:persistence-Q-inequality} therefore gives
		\[
		\begin{aligned}
			\mathcal Q(t)
			&\le e^{-c_m(t-t_{\rm rel})}\mathcal Q(t_{\rm rel})
			+\frac{C_m}{c_m}\varepsilon
			(1-e^{-c_m(t-t_{\rm rel})})
			[\eta^{2m+2}+P_m^2(1+L_*)^{1/2}b_*]^2\\
			&<\frac H2\varepsilon
			[\eta^{2m+2}+P_m^2(1+L_*)^{1/2}b_*]^2.
		\end{aligned}
		\]
		This strictly improves the channel bootstrap.
		Moreover,
		\[
		\eta^{2m+2}+P_m^2(1+L_*)^{1/2}b_*
		\le\eta^{2m+2}
		+\mathscr P_m(1/\rho)^2\sqrt{1+1/\rho}\,e^{-\sqrt2/\rho}.
		\]
		Choosing \(\rho_0\) small and then \(\varepsilon\) small also
		strictly improves the bound \eqref{eq:train-energy-tube}.
		Since \(H\) was chosen from the entry estimate alone, it depends only
		on \(m\) (and on \(N\)), and by the coercivity
		\eqref{eq:train-coercivity} the inequality
		\(\mathcal Q<H\varepsilon[\eta^{2m+2}+P_m^2(1+L_*)^{1/2}b_*]^2\) gives
		\eqref{eq:channel-dominant} with \(C_m^\sharp:=(H/c_m)^{1/2}\).
		While \(L_i>1/\rho\), all gaps exceed \(\varepsilon/\rho\);
		the coordinates therefore remain in \(\Omega_\rho\).
		The coordinate theorem excludes any finite exit except
		\(L_i=1/\rho\). Let us give the details. Let \(t_*\) be the end of
		the maximal interval on which the branch of coordinates exists and all
		the bootstrap inequalities hold, and assume that \(t_*<\infty\) and
		\(L_i(t_*)>1/\rho\). Since \(|\dot{\bh}|\) is bounded on the bootstrap
		interval, \(\bh(t)\) has a limit as \(t\uparrow t_*\), and so has \(v(t)\). At
		\(t_*\) all the gaps are larger than \(\varepsilon/\rho\), by the dominance and
		the monotonicity of \(\ell_i\); the channel bound
		\(\mathcal Q\le\frac H2\varepsilon[\ldots]^2\) proved above, the coercivity and
		Lemma~\ref{lem:max-agmon} give \(\|v(t_*)\|_\infty<\varsigma_m/2\) for
		\(\varepsilon\) small; the dominance and the auxiliary bound on \(b_i\) hold
		with strict inequality, as shown above. Hence
		Remark~\ref{rem:continuation} continues the branch beyond \(t_*\), and by
		continuity all the bootstrap inequalities hold in a right neighbourhood
		of \(t_*\), a contradiction. This closes the bootstraps.
		
		Finally, put \(Y_i=e^{\sqrt2\ell_i/\varepsilon}=b_i^{-1}\).
		By \eqref{eq:dominant-gap-shrink},
		\(\dot Y_i\le-\sqrt2c_1\).
		Continuation up to the threshold therefore forces it to be reached
		in finite time, with
		\[
		T_\rho-t_{\rm rel}
		\le\frac{b_i(t_{\rm rel})^{-1}-e^{\sqrt2/\rho}}{\sqrt2c_1}
		\le\frac{1}{\sqrt2c_1b_i(t_{\rm rel})}
		\le C_{m,K,M,\rho}\varepsilon^{-K}.
		\]
		Dominance ensures that \(\ell_i=\ell_{\min}\), so this is exactly
		the first exit from \(\Omega_\rho\), proving
		\eqref{eq:persistence-upper}. Since \(|\dot{\bh}|\) is bounded on
		\([t_{\rm rel},T_\rho)\), the limits \(\bh(T_\rho)\) and \(v(T_\rho)\) exist,
		\(\bh(T_\rho)\in\partial\Omega_\rho\subset\Omega_{2\rho}\), and the orthogonality
		conditions, \eqref{eq:channel-dominant} and the dominance pass to the limit.
	\end{proof}

	\begin{remark}
		
		The exponent in \eqref{eq:persistence-upper} is determined by the
		initial interaction: if \(b_*(0)\ge\varepsilon^{K_1}\) for some
		\(0<K_1<K\), that is,
		\(\ell_{\min}(0)\le(K_1/\sqrt2)\,\varepsilon\log(1/\varepsilon)\),
		then
		\(T_\rho-t_{\rm rel}\le C_{m,K_1,M,\rho}\,\varepsilon^{-K_1}\).
	
	\end{remark}
\section{\texorpdfstring{Annihilation of a dominant pair of layers}{Annihilation of a dominant pair of layers}}
\label{sec:discrete-relaxation-picture}

In this section we follow the solution after the time \(T_\rho\) of
Theorem~\ref{thm:general-K-final}\textup{(iii)}, at which the dominant gap
has shrunk to \(\varepsilon/\rho\). We first describe what we expect to
happen, then we prove that the two layers which bound the dominant gap
disappear in a time of order one, and finally we show that the solution
falls again into the setting of Theorem~\ref{thm:general-K-final}, now with
fewer layers.

\subsection{The expected cascade}\label{sec5:subsec:cascade}

Let us recall the situation described by
Theorem~\ref{thm:general-K-final}\textup{(iii)}. One gap \(\ell_i\), with
\(1\le i\le N+1\), is dominant in the sense of \eqref{eq:dominant-gap}; the
solution satisfies the bound \eqref{eq:channel-dominant}, the dominance
persists, and \(\ell_i\) decreases until the time \(T_\rho\) at which
\(\ell_i(T_\rho)=\varepsilon/\rho\). If \(2\le i\le N\), at that time the
layers \(h_{i-1}\) and \(h_i\) are at distance \(1/\rho\) in the inner
variable \(y=x/\varepsilon\). Their interaction \(e^{-\sqrt2/\rho}\) is
still small, but it is no longer negligible with respect to the transverse
part of the solution, and the modulation analysis of Section~\ref{section4}
stops. One expects the two transitions to annihilate in a time of order
one, leaving \(N-2\) layers. If \(i=1\), the layer \(h_1\) collides in the
same way with its mirror image \(-h_1\); if \(i=N+1\), the layer \(h_N\)
collides with \(2-h_N\). In these two cases one layer disappears.

If the other layers are far from the collision, they should move very
little during this event, and the solution should then relax towards the
channel of the configuration with \(N-2\) (respectively \(N-1\)) layers.
Iterating, one expects a cascade
\[
N\ \longrightarrow\ N-2\ \longrightarrow\ N-4\ \longrightarrow\ \cdots
\]
in the number of layers, with steps of length one when a layer reaches the
boundary, separated by long intervals of slow motion. This is the picture
established by Chen~\cite{Chen2004} for the continuum equation on the line.

The collision takes place on the inner scale, where the lattice spacing is
\(\eta\to0\). It is therefore governed, on bounded time intervals and up to
a consistency error of order \(\eta^2\), by the continuum equation
\(\Psi_t=\Psi_{yy}-f(\Psi)\) on \(\R\). We exploit this fact by comparison:
the lattice equation \eqref{eq:lattice-flow} is a cooperative system, and
samples of continuum subsolutions are lattice subsolutions up to an error
which we control explicitly. The continuum input is the global stability
theorem of Fife and McLeod~\cite{FifeMcLeod1977}, in the form stated by
Chen~\cite[Proposition~3.1]{Chen2004}.

The section is organised as follows. In
Subsections~\ref{sec5:subsec:tools} and~\ref{sec5:subsec:continuum} we
collect the comparison tools and the continuum results. In
Subsection~\ref{sec5:subsec:reduced} we describe the profile obtained by
removing the colliding pair, and in Subsection~\ref{sec5:subsec:step} we
prove that the solution becomes close to it, in the supremum norm and
away from the surviving layers, after a
time of order one (Theorem~\ref{sec5:thm:step}). In
Subsection~\ref{sec5:subsec:application} we apply this result at the time
\(T_\rho\). When no layer survives, this already gives the convergence to a
constant state (Corollaries~\ref{sec5:cor:step}
and~\ref{sec5:cor:time-to-equilibrium}). When some
layers survive, a bound in the supremum norm is not enough to restart
Theorem~\ref{thm:general-K-final}, which requires a bound of order
\(\varepsilon^{1/2}\) in the energy norm. This last step is carried out in
Subsection~\ref{sec5:subsec:N} (Theorem~\ref{sec5:thm:reentry}).

Throughout this section we use that
\[
f'(s)=3s^2-1\geq-1\qquad\text{for every }s\in\R,
\]
and this is the only global property of \(f'\) needed in the comparison
arguments. We also extend the lattice to all of \(\Z\), setting
\(x_k:=(k-\frac12)\lambda\) for \(k\in\Z\).

\subsection{Comparison tools on the lattice}\label{sec5:subsec:tools}

It is convenient to work with the even and \(2\)-periodic extension of a
lattice function. Let \(\iota:\Z\to\{1,\dots,n\}\) be the \(2n\)-periodic map
defined by
\[
\iota(k):=k\quad\text{if }1\le k\le n,\qquad
\iota(k):=2n+1-k\quad\text{if }n+1\le k\le 2n .
\]
In other words, \(\iota\) is generated by the reflections
\(k\mapsto1-k\) and \(k\mapsto2n+1-k\), which correspond to the reflections
of the nodes \(x_k\) about \(x=0\) and \(x=1\). For \(u\in\R^n\) we set
\(\tilde u_k:=u_{\iota(k)}\), \(k\in\Z\).

\begin{lemma}[Reflected solutions]\label{sec5:lem:reflect}
	If \(u\) solves \eqref{eq:lattice-flow} with the boundary conditions
	\eqref{eqNeumanncondition}, then
	\begin{equation}\label{sec5:eq:infinite}
		\dot{\tilde u}_k=\varepsilon^2(\Dl\tilde u)_k-f(\tilde u_k)
		\qquad\text{for every }k\in\Z .
	\end{equation}
\end{lemma}

\begin{proof}
	For \(2\le k\le n-1\) equation \eqref{sec5:eq:infinite} coincides with
	\eqref{eq:lattice-flow}. For \(k=1\) we have \(\tilde u_0=u_{\iota(0)}=u_1\),
	which is the value \(u_0\) prescribed by \eqref{eqNeumanncondition};
	hence \eqref{sec5:eq:infinite} holds for \(k=1\), and in the same way it
	holds for \(k=n\), since \(\tilde u_{n+1}=u_n=u_{n+1}\). Finally, both sides
	of \eqref{sec5:eq:infinite} are invariant under the two reflections
	\(k\mapsto1-k\) and \(k\mapsto2n+1-k\), and these reflections map
	\(\{1,\dots,n\}\) onto all of \(\Z\). This concludes the proof.
\end{proof}

With a slight abuse of notation, we denote by \(\Dl\) also the second
difference quotient on \(\Z\).

\begin{lemma}[Comparison for linear differential inequalities]
	\label{sec5:lem:comparison}
	Let \(\Lambda\ge0\), let \(t_0<t_1\), and let \(c_k\) be continuous
	functions on \([t_0,t_1]\) with \(c_k\ge-\Lambda\).
	\begin{enumerate}
		\item[(a)] \textup{(Finite sets of nodes.)} Let \(I\subset\Z\) be finite and
		let
		\[
		\partial I:=\{k\in\Z\setminus I:\ k+1\in I\ \text{or}\ k-1\in I\}.
		\]
		Let \(E:[t_0,t_1]\to\R^{I\cup\partial I}\) be continuous, of class \(C^1\)
		on \(I\), and such that
		\[
		\dot E_k\le\varepsilon^2(\Dl E)_k-c_kE_k\quad(k\in I),\qquad
		E(t_0)\le0\ \text{on }I,\qquad E\le0\ \text{on }\partial I\times[t_0,t_1].
		\]
		Then \(E\le0\) on \(I\times[t_0,t_1]\).
		\item[(b)] \textup{(Neumann conditions.)} The same conclusion holds for
		\(E\in C^1([t_0,t_1];\R^n)\) with the values \(E_0:=E_1\),
		\(E_{n+1}:=E_n\), if the differential inequality holds for
		\(1\le k\le n\) and \(E(t_0)\le0\).
	\end{enumerate}
\end{lemma}

\begin{proof}
	We prove (a); the proof of (b) is the same. Let us set
	\(F:=e^{-(\Lambda+1)(t-t_0)}E\). Then
	\[
	\dot F_k\le\varepsilon^2(\Dl F)_k-(c_k+\Lambda+1)F_k ,
	\qquad\text{with } c_k+\Lambda+1\ge1 .
	\]
	Assume by contradiction that \(F\) is positive at some point of
	\(I\times[t_0,t_1]\), fix \(s\) with
	\(0<s<\max_{I\times[t_0,t_1]}F\), and let
	\[
	t_*:=\inf\Bigl\{t\in[t_0,t_1]:\ \max_{k\in I}F_k(t)\ge s\Bigr\}.
	\]
	Since \(F(t_0)\le0\) on \(I\) and \(F\) is continuous, we have \(t_*>t_0\),
	and there is \(k\in I\) with \(F_k(t_*)=s\). By the definition of
	\(t_*\), \(F_j(t_*)\le s\) for every \(j\in I\), and \(F_k(t)<s\) for
	\(t<t_*\); in particular the left derivative satisfies \(\dot F_k(t_*)\ge0\). The neighbours of \(k\)
	either belong to \(I\), where \(F\le s\), or to \(\partial I\), where
	\(F\le0\) (in case (b), the values prescribed by \eqref{eqNeumanncondition} are equal to \(F_1\) or \(F_n\)).
	Hence \((\Dl F)_k(t_*)\le0\), and we get
	\[
	0\le\dot F_k(t_*)\le-(c_k+\Lambda+1)s\le-s<0 ,
	\]
	which is a contradiction.
\end{proof}

\begin{corollary}[Nonlinear comparison]\label{sec5:cor:comparison}
	Let \(w,z\in C^1([t_0,t_1];\R^n)\) satisfy the boundary conditions
	\eqref{eqNeumanncondition}, and assume that
	\[
	\dot w_k\le(\Fop(w))_k,\qquad \dot z_k\ge(\Fop(z))_k\qquad(1\le k\le n),
	\qquad w(t_0)\le z(t_0).
	\]
	Then \(w\le z\) on \([t_0,t_1]\). The same holds on a finite set
	\(I\subset\Z\) for the operator in \eqref{sec5:eq:infinite}, provided
	\(w(t_0)\le z(t_0)\) on \(I\) and \(w\le z\) on \(\partial I\times[t_0,t_1]\).
\end{corollary}

\begin{proof}
	The difference \(E:=w-z\) satisfies
	\[
	\dot E_k\le\varepsilon^2(\Dl E)_k-\bigl(f(w_k)-f(z_k)\bigr)
	=\varepsilon^2(\Dl E)_k-c_kE_k,
	\qquad c_k:=\int_0^1f'(z_k+\theta E_k)\,d\theta\ge-1 .
	\]
	Thus Lemma~\ref{sec5:lem:comparison} applies with \(\Lambda=1\).
\end{proof}

The spatially constant solutions will be used repeatedly as barriers. For
\(a<1\) let \(\zeta_a\) be the solution of \(\zeta'=-f(\zeta)\) with
\(\zeta_a(0)=1-a\). Since \(w=\zeta^2\) solves the logistic equation
\(w'=2w(1-w)\), we have the explicit formula
\begin{equation}\label{sec5:eq:zeta}
	\zeta_a(t)^2=\frac1{1+\bigl((1-a)^{-2}-1\bigr)e^{-2t}}\qquad(a<1).
\end{equation}
For \(a\in(0,1)\) the function \(\zeta_a\) increases to \(1\), for \(a<0\) it
decreases to \(1\), and \(a<b\) implies \(\zeta_a>\zeta_b\). Since \(f\) is odd,
the functions \(\pm\zeta_a(t)\), regarded as constant in space, solve
\eqref{eq:lattice-flow}, \eqref{sec5:eq:infinite} and
\(\Psi_t=\Psi_{yy}-f(\Psi)\).

\begin{lemma}[Rates for the constant solutions]\label{sec5:lem:zeta-rates}
	For \(a\in(0,\frac1{20}]\) and \(t\ge0\) we have
	\[
	1-ae^{-t}\le\zeta_a(t)\le1\qquad\text{and}\qquad
	1\le\zeta_{-a}(t)\le1+ae^{-2t}.
	\]
\end{lemma}

\begin{proof}
	Let \(g:=1-\zeta_a\), so that \(0\le g\le a\). Since
	\(-f(\zeta)=\zeta(1-\zeta)(1+\zeta)\), we have
	\[
	g'=-\zeta_a(1+\zeta_a)\,g\le-g,
	\]
	because \(\zeta_a\ge\frac{19}{20}\) gives
	\(\zeta_a(1+\zeta_a)\ge\frac{19}{20}\cdot\frac{39}{20}>1\). Hence
	\(g(t)\le ae^{-t}\). In the same way, \(g:=\zeta_{-a}-1\ge0\) satisfies
	\(g'=-\zeta_{-a}(1+\zeta_{-a})g\le-2g\), since \(\zeta_{-a}\ge1\), and thus
	\(g(t)\le ae^{-2t}\).
\end{proof}

The next lemma shows that a disturbance which is initially absent from a
region of size \(R\varepsilon\) enters it only with a factor \(e^{-R}\), on
bounded time intervals and uniformly with respect to \(\eta\le1\).

\begin{lemma}[Exponential localization]
	\label{sec5:lem:localization}
	Let \(\eta\le1\), \(T,\Gamma,R>0\), let \(p=x_j\) for some \(j\in\Z\), and
	let \(I:=\{k\in\Z:\ |x_k-p|\le R\varepsilon\}\). Let \(E\) be as in
	Lemma~\ref{sec5:lem:comparison}\textup{(a)} on \([0,T]\), with
	\(c_k\ge-1\), and assume that \(E(0)\le0\) on \(I\) and \(E\le\Gamma\) on
	\(\partial I\times[0,T]\). Then, setting \(K_0:=1+\cosh1\),
	\[
	E_j(t)\le2\Gamma e^{K_0t}e^{-R}\qquad(0\le t\le T).
	\]
\end{lemma}

\begin{proof}
	We compare \(E\) with the barrier
	\[
	B_k(t):=\Gamma e^{K_0t}\,\frac{\cosh\bigl((x_k-p)/\varepsilon\bigr)}{\cosh R}.
	\]
	Writing \(a:=(x_k-p)/\varepsilon\) and using
	\(\cosh(a+\eta)+\cosh(a-\eta)=2\cosh a\cosh\eta\), we get
	\[
	\varepsilon^2(\Dl B)_k
	=\frac{\varepsilon^2}{\lambda^2}\,\Gamma e^{K_0t}\,
	\frac{\cosh(a+\eta)-2\cosh a+\cosh(a-\eta)}{\cosh R}
	=\frac{2(\cosh\eta-1)}{\eta^2}\,B_k .
	\]
	Since
	\[
	\frac{2(\cosh x-1)}{x^2}=\sum_{r\ge0}\frac{2x^{2r}}{(2r+2)!}
	\le\sum_{r\ge0}\frac{x^{2r}}{(2r)!}=\cosh x ,
	\]
	and \(\eta\le1\), we deduce \(\varepsilon^2(\Dl B)_k\le(\cosh1)B_k\).
	Therefore, using \(c_k\ge-1\),
	\[
	\dot B_k-\varepsilon^2(\Dl B)_k+c_kB_k\ge(K_0-\cosh1-1)B_k=0 ,
	\]
	so that \(D:=E-B\) satisfies \(\dot D_k\le\varepsilon^2(\Dl D)_k-c_kD_k\)
	for \(k\in I\). Moreover \(D(0)\le E(0)\le0\) on \(I\), and on \(\partial I\)
	we have \(|x_k-p|>R\varepsilon\), hence \(B_k\ge\Gamma\ge E_k\). By
	Lemma~\ref{sec5:lem:comparison}\textup{(a)}, \(E\le B\) on
	\(I\times[0,T]\), and in particular
	\[
	E_j(t)\le B_j(t)=\frac{\Gamma e^{K_0t}}{\cosh R}\le2\Gamma e^{K_0t}e^{-R}.
	\qedhere
	\]
\end{proof}

Finally, we show that sampling a continuum subsolution on the lattice gives
a lattice subsolution, after a correction of order \(\eta^2\) which grows at
most exponentially in time.

\begin{lemma}[Sampled continuum subsolutions]\label{sec5:lem:sampling}
	Let \(T>0\) and let \(w\in C^1([0,T];C^4_b(\R))\) satisfy
	\(w_t\le w_{yy}-f(w)\) on \([0,T]\times\R\), with
	\(\sup_{[0,T]\times\R}|\partial_y^4w|\le A_4\). Let \(a\in\R\) and set
	\[
	z_k(t):=w\Bigl(t,\frac{x_k-a}\varepsilon\Bigr)-\chi(t),
	\qquad
	\chi(t):=\frac{\eta^2A_4}{12}\,(e^t-1).
	\]
	Then \(\dot z_k\le\varepsilon^2(\Dl z)_k-f(z_k)\) for every \(k\in\Z\) and
	\(t\in[0,T]\).
\end{lemma}

\begin{proof}
	Let us fix \(k\) and write \(w_k(t):=w(t,y)\) with
	\(y=(x_k-a)/\varepsilon\). The neighbouring nodes \(x_{k\pm1}\)
	correspond to the points \(y\pm\eta\). By Taylor's formula and the
	intermediate value theorem there is \(\vartheta\in[y-\eta,y+\eta]\) such that
	\[
	\varepsilon^2(\Dl w)_k=\frac{w(t,y+\eta)-2w(t,y)+w(t,y-\eta)}{\eta^2}
	=w_{yy}(t,y)+\frac{\eta^2}{12}\,\partial_y^4w(t,\vartheta),
	\]
	and therefore
	\[
	\dot w_k-\varepsilon^2(\Dl w)_k+f(w_k)\le\frac{\eta^2A_4}{12}.
	\]
	Since \(\chi\ge0\) and \(f'\ge-1\),
	\[
	f(w_k-\chi)-f(w_k)=-\chi\int_0^1f'(w_k-\theta\chi)\,d\theta\le\chi .
	\]
	Summing up, and recalling that \(\dot\chi=\chi+\eta^2A_4/12\), we obtain
	\[
	\dot z_k-\varepsilon^2(\Dl z)_k+f(z_k)
	\le\frac{\eta^2A_4}{12}-\dot\chi+\chi=0 .
	\qedhere
	\]
\end{proof}

\subsection{Continuum input}\label{sec5:subsec:continuum}

Let us recall that \(q(y)=\tanh(y/\sqrt2)\). The function \(q\) is odd and
increasing, \(0<q'\le1/\sqrt2\), \(q'\) is even and decreasing in \(|y|\), and
\begin{equation}\label{sec5:eq:tanh}
	|q(z)-\operatorname{sgn}z|=\frac2{e^{\sqrt2|z|}+1}\le2e^{-\sqrt2|z|}
	\qquad(z\in\R\setminus\{0\}),
\end{equation}
and the final bound \(|q(z)-\operatorname{sgn}z|\le2e^{-\sqrt2|z|}\) also holds
for \(z=0\), with the convention \(\operatorname{sgn}0=0\).
For \(\ell\ge0\) we define the profiles
\begin{equation}\label{sec5:eq:Phi}
	\Phi_\ell(y):=1-q\bigl(y+\tfrac\ell2\bigr)+q\bigl(y-\tfrac\ell2\bigr),
	\qquad
	\Psi_L(y):=\Phi_L\bigl(y-\tfrac L2\bigr)=1-q(y)+q(y-L).
\end{equation}
The function \(\Phi_\ell\) is smooth and even, and \(-1\le\Phi_\ell\le1\),
because \(0\le q(y+\ell/2)-q(y-\ell/2)\le2\). It describes a well of the
phase \(-1\), of width \(\ell\), inside the phase \(+1\).

\begin{lemma}[The continuum solution]\label{sec5:lem:Psi}
	Let \(L\ge0\) and \(\varkappa\in[0,\tfrac1{20}]\). There is a unique bounded
	classical solution \(\Psi=\Psi^{L,\varkappa}\) of
	\(\Psi_t=\Psi_{yy}-f(\Psi)\) in \((0,\infty)\times\R\) with
	\(\Psi(0)=\Psi_L-\varkappa\). For every \(T>0\) and \(a\in\N\) we have
	\(\sup_{[0,T]\times\R}|\partial_y^a\Psi|<\infty\) and
	\(\Psi\in C^1([0,T];BUC^4(\R))\); in particular
	\(\Psi\in C^1([0,T];C^4_b(\R))\). Moreover
	\[
	-1-\varkappa\le\Psi(t,y)\le\zeta_\varkappa(t)\le1 .
	\]
\end{lemma}

\begin{proof}
	For \(a\ge0\) we denote by \(BUC^a(\R)\) the space of functions whose
	derivatives up to order \(a\) are bounded and uniformly continuous. The
	initial datum belongs to \(BUC^a(\R)\) for every \(a\), since all the
	derivatives of \(q\) are bounded and those of positive order decay at
	infinity. The heat semigroup is a strongly continuous contraction
	semigroup on each \(BUC^a(\R)\) and commutes with \(\partial_y\)
	\cite{Henry1981,Lunardi1995}; hence the variation-of-constants formula and
	the contraction principle give a unique local solution in
	\(C([0,t_1];BUC^a(\R))\). Since the datum belongs to \(BUC^{a+2}(\R)\), which is the
	domain of \(\partial_y^2\) in \(BUC^a(\R)\), and
	\(f(\Psi)\in C([0,t_1];BUC^{a+2}(\R))\), this solution is a strict solution, that
	is, \(\Psi\in C^1([0,t_1];BUC^a(\R))\cap C([0,t_1];BUC^{a+2}(\R))\)
	\cite{Lunardi1995}; in particular it is a classical solution.

	Let us prove the two-sided bound. If \(w\) is a bounded subsolution and \(z\)
	a bounded solution with \(w(0)\le z(0)\), then \(E:=w-z\) satisfies
	\(E_t\le E_{yy}-cE\) with \(c:=\int_0^1f'(z+\theta E)\,d\theta\) bounded, and
	the maximum principle for bounded functions on \(\R\)
	\cite[Ch.~2]{Friedman1964} gives \(E\le0\). We apply this to the
	subsolution \(-1-\varkappa\), for which \(-f(-1-\varkappa)\ge0\), and to the
	solution \(\zeta_\varkappa\), for which \(\zeta_\varkappa(0)=1-\varkappa\ge\Psi(0)\).
	This gives \(-1-\varkappa\le\Psi\le\zeta_\varkappa\).

	In particular \(\|\Psi\|_\infty\le2\). Differentiating the integral
	equation \(a\) times and applying Gronwall's inequality, we bound
	\(\|\partial_y^a\Psi(t)\|_\infty\) on \([0,T]\) by induction on \(a\). This
	excludes blow-up, so that the solution is global. Finally,
	\(\Psi_t=\Psi_{yy}-f(\Psi)\in C([0,T];BUC^a(\R))\) for every \(a\), which
	gives \(\Psi\in C^1([0,T];BUC^4(\R))\).
\end{proof}

We now recall the global stability result of Fife and McLeod, in the form
stated by Chen. We stress that we use the statement of
\cite[Proposition~3.1]{Chen2004}, where it is attributed to
\cite{FifeMcLeod1977}; in the original paper the convergence results are
stated for a single front and for a pair of fronts moving apart, and the
case of a well of the phase \(-1\) inside the phase \(+1\), for a balanced
potential, which is the one needed below, does not appear in this form. For \(A>0\) let \(X(0,A)\) be the set of continuous
functions \(\phi_0:\R\to[-2,2]\) such that \(|\phi_0|\ge\frac12\) on
\(\R\setminus(-A,A)\).

\begin{proposition}[{Fife--McLeod~\cite{FifeMcLeod1977}; see
		\cite[Proposition~3.1]{Chen2004}}]\label{sec5:prop:FM}
	There are \(\gamma_{\rm FM}>0\) and a positive function \(K_{\rm FM}\in C([0,\infty))\),
	depending only on \(f\), such that the following holds. If
	\(\phi_0\in X(0,A)\) for some \(A>0\) and
	\(\phi_0(-A),\phi_0(A)>0\), then the solution of
	\(\phi_t=\phi_{yy}-f(\phi)\) with \(\phi(0)=\phi_0\) satisfies
	\[
	\|\phi(t,\cdot)-1\|_{L^\infty(\R)}\le K_{\rm FM}(A)\,e^{-\gamma_{\rm FM}t}
	\qquad(t\ge0).
	\]
\end{proposition}

In \cite{Chen2004} the equation \((3.5)\) is printed as
\(\phi_t=\phi_{yy}+f(\phi)\). With the sign convention of
\cite[(1.1)]{Chen2004}, which is ours, the equation is
\(\phi_t=\phi_{yy}-f(\phi)\), as the proof of \cite[Lemma~3.1]{Chen2004}
confirms. The function \(f(u)=u^3-u\) satisfies the assumption \((F)\) of
\cite{Chen2004}.

The first consequence is that a well of the phase \(-1\) of any fixed width
disappears in a time of order one.

\begin{proposition}[Annihilation of one pair]\label{sec5:prop:annihilation}
	Let \(L\ge0\), \(\varkappa\in[0,\frac1{20}]\) and \(\Psi=\Psi^{L,\varkappa}\),
	and set \(A_L:=L/2+q^{-1}(\frac{11}{20})\). Then
	\[
	\sup_{y\in\R}|\Psi(t,y)-1|\le K_{\rm FM}(A_L)\,e^{-\gamma_{\rm FM}t}\qquad(t\ge0).
	\]
	In particular, for every \(\delta\in(0,1)\) we have
	\(\inf_y\Psi(t,\cdot)\ge1-\delta\) for every \(t\ge T_\Psi\), where
	\[
	T_\Psi:=\max\Bigl\{0,\ \frac1{\gamma_{\rm FM}}\log\frac{K_{\rm FM}(A_L)}\delta\Bigr\}.
	\]
\end{proposition}

\begin{proof}
	We centre the well at the origin: the function
	\(\hat\Psi(t,y):=\Psi(t,y+L/2)\) solves the same equation, with
	\(\hat\Psi(0)=\Phi_L-\varkappa\), which is continuous with values in
	\([-1-\varkappa,1]\subset[-2,2]\). For \(y\ge A_L\), since \(1-q\ge0\),
	\[
	\Phi_L(y)\ge q\bigl(y-\tfrac L2\bigr)\ge q\bigl(q^{-1}(\tfrac{11}{20})\bigr)
	=\tfrac{11}{20},
	\]
	and by evenness the same holds for \(y\le-A_L\). Hence
	\(\hat\Psi(0)\ge\frac{11}{20}-\frac1{20}=\frac12\) on
	\(\R\setminus(-A_L,A_L)\), that is, \(\hat\Psi(0)\in X(0,A_L)\),
	with positive values at \(\pm A_L\). The conclusion follows from
	Proposition~\ref{sec5:prop:FM}.
\end{proof}

\subsection{The profile without the colliding pair}\label{sec5:subsec:reduced}

We use the notation of Section~\ref{sectionconstruction}: the reflected
centres \((\xi_\nu)_{\nu\in\Z}\), the orientations \(\sigma_\nu=(-1)^{\nu+1}\)
and the step function \(s_{\bh}\). Formula \eqref{eq:reflected-train} with
\(Q_{\eta,0}=q\) defines the uncorrected profile
\(\mathcal W_{\lambda,0}^{\bh}\) for every ordered \(\bh\in(0,1)^N\). We denote by
\(W_{\lambda,0}^{\bh}:=\mathcal S_\lambda\mathcal W_{\lambda,0}^{\bh}\) the corresponding
lattice function, and we
write \(\mathcal W_{\lambda,0}^{\bh}\) as
\[
\mathcal W_{\lambda,0}^{\bh}=s_{\bh}+\sum_{\nu\in\Z}a_\nu,\qquad
a_\nu(x):=\sigma_\nu\Bigl[q\Bigl(\frac{x-\xi_\nu}\varepsilon\Bigr)
-\operatorname{sgn}(x-\xi_\nu)\Bigr].
\]
Let us recall that consecutive centres are at the distances
\(\ldots,\ell_1,\ell_2,\ldots,\ell_{N+1},\ell_N,\ldots,\ell_2,\ell_1,\ldots\),
where \(\ell_1=2h_1\), \(\ell_j=h_j-h_{j-1}\) and \(\ell_{N+1}=2(1-h_N)\), and
that every half-open interval of length \(2\) contains exactly \(2N\)
centres.

Throughout this subsection and the next one we fix
\(i\in\{1,\dots,N+1\}\), \(L\ge1\) and \(R\ge\max\{16,16L\}\), and we assume
\begin{equation}\label{sec5:eq:Q1}
	\ell_i=\varepsilon L,\qquad \ell_k\ge\varepsilon R\quad(k\ne i).
	\tag{Q1}
\end{equation}
Let \(\mathcal P\subset\Z\) be the set of the indices \(\nu\) such that
\(\xi_\nu\) is at distance \(\varepsilon L\) from a neighbouring centre. The
centres \(\xi_\nu\), \(\nu\in\mathcal P\), are the colliding layers and their
images:
\[
\{\pm h_{i-1},\pm h_i\}+2\Z\ \text{ if }2\le i\le N,\qquad
\{\pm h_1\}+2\Z\ \text{ if }i=1,\qquad
\{\pm h_N\}+2\Z\ \text{ if }i=N+1 .
\]
They come in pairs \((\xi_\nu,\xi_{\nu+1})\) with
\(\xi_{\nu+1}-\xi_\nu=\varepsilon L\), which we call \emph{colliding pairs};
all the other consecutive centres are at distance at least \(\varepsilon R\).
Since \(\sigma_{\nu+1}=-\sigma_\nu\), the step function \(s_{\bh}\) takes the
same value on the two sides of a colliding pair. This value is the same for
all the colliding pairs, since \(s_{\bh}\) is even and \(2\)-periodic, and it is
equal to \((-1)^{i+1}\), since \(s_{\bh}=-1\) on \((0,h_1)\). We call it the
\emph{outer phase} and we denote it by \(s_{\rm ext}\).

\begin{definition}[Reduced profile]\label{sec5:def:reduced}
	Let \(s^\natural\) be the step function which coincides with \(s_{\bh}\)
	outside the intervals \([\xi_\nu,\xi_{\nu+1}]\) of the colliding pairs and
	is equal, on each of them, to the outer phase \(s_{\rm ext}\). We set
	\[
	\mathcal W^\natural:=s^\natural+\sum_{\nu\notin\mathcal P}a_\nu ,
	\]
	and we denote by \(N'\) the number of layers which remain, that
	is, \(N'=N-2\) if \(2\le i\le N\) and \(N'=N-1\) if
	\(i\in\{1,N+1\}\).
\end{definition}

The function \(\mathcal W^\natural\) is the uncorrected profile of the
surviving layers, up to a sign. Indeed, let \(\bh'\in(0,1)^{N'}\)
be the vector of the remaining positions. The step functions \(s^\natural\)
and \(s_{\bh'}\) have the same jumps, equal to \(2\sigma_\nu\), at the
remaining centres. If \(i\ge2\), the colliding pairs do not meet
\((-h_1,h_1)\), so that \(s^\natural=-1=s_{\bh'}\) near \(0\), and
therefore
\[
\mathcal W^\natural=\mathcal W_{\lambda,0}^{\bh'}\qquad(i\ge2).
\]
If \(i=1\), then \(s^\natural=+1\) near \(0\), so that \(s^\natural=-s_{\bh'}\),
the orientations of the remaining centres are the opposite of those of
\(\bh'\), and
\[
\mathcal W^\natural=-\mathcal W_{\lambda,0}^{\bh'}\qquad(i=1):
\]
in this case the phase near \(x=0\) has changed. If \(N'=0\), then
\(\mathcal W^\natural\) is the constant \(s_{\rm ext}\), that is, \(-1\) if \(i\ge2\) and \(+1\) if \(i=1\).

The next lemma collects the elementary properties of the two profiles that
we need: near a surviving layer both look like a single front, near a
colliding pair \(\mathcal W_{\lambda,0}^{\bh}\) looks like the well
\(\Psi_L\) and \(\mathcal W^\natural\) like the outer phase, and far from all
the centres both are exponentially close to the step function.

\begin{lemma}[Local forms]\label{sec5:lem:local}
	Assume \eqref{sec5:eq:Q1} and \(\varepsilon\le1\).
	\begin{enumerate}
		\item[(i)] For \(x\in\R\) and \(d>0\),
		\[
		\sum_{\nu:\,|x-\xi_\nu|\ge d}|a_\nu(x)|\le9N\,e^{-\sqrt2d/\varepsilon}.
		\]
		\item[(ii)] \textup{(Surviving layers.)} If \(\nu\notin\mathcal P\) and
		\(x\in(\xi_{\nu-1},\xi_{\nu+1})\), then
		\[
		\mathcal W_{\lambda,0}^{\bh}(x)=\sigma_\nu q\Bigl(\frac{x-\xi_\nu}\varepsilon\Bigr)
		+\sum_{\mu\ne\nu}a_\mu(x),\qquad
		\mathcal W^\natural(x)=\sigma_\nu q\Bigl(\frac{x-\xi_\nu}\varepsilon\Bigr)
		+\sum_{\mu\notin\mathcal P\cup\{\nu\}}a_\mu(x).
		\]
		\item[(iii)] \textup{(Colliding pairs.)} If \((\xi_\nu,\xi_{\nu+1})\) is a
		colliding pair and
		\(x\in(\xi_{\nu-1},\xi_{\nu+2})\), then
		\[
		\mathcal W_{\lambda,0}^{\bh}(x)=s_{\rm ext}\,\Psi_L\Bigl(\frac{x-\xi_\nu}\varepsilon\Bigr)
		+\sum_{\mu\notin\{\nu,\nu+1\}}a_\mu(x),\qquad
		\mathcal W^\natural(x)=s_{\rm ext}+\sum_{\mu\notin\mathcal P}a_\mu(x).
		\]
		\item[(iv)] \textup{(Plateaus.)} If \(|x-\xi_\mu|\ge d\) for every \(\mu\),
		with \(d>\varepsilon L/2\), then \(s^\natural(x)=s_{\bh}(x)\) and
		\[
		|\mathcal W_{\lambda,0}^{\bh}(x)-s_{\bh}(x)|\le9N\,e^{-\sqrt2d/\varepsilon},
		\qquad
		|\mathcal W^\natural(x)-s_{\bh}(x)|\le9N\,e^{-\sqrt2d/\varepsilon}.
		\]
		\item[(v)] \(\|\mathcal W_{\lambda,0}^{\bh}\|_{L^\infty(\R)}\le
		1+9N\,e^{-\sqrt2R/2}\).
	\end{enumerate}
\end{lemma}

\begin{proof}
	(i) By \eqref{sec5:eq:tanh} we have
	\(|a_\nu(x)|\le2e^{-\sqrt2|x-\xi_\nu|/\varepsilon}\). For \(j\ge0\), the set
	\(\{\xi:\ d+2j\le|x-\xi|<d+2j+2\}\) is the union of two half-open intervals
	of length \(2\), and therefore it contains at most \(4N\) centres. Hence,
	since \(\varepsilon\le1\),
	\[
	\sum_{\nu:\,|x-\xi_\nu|\ge d}|a_\nu(x)|
	\le8N\sum_{j\ge0}e^{-\sqrt2(d+2j)/\varepsilon}
	\le\frac{8N}{1-e^{-2\sqrt2}}\,e^{-\sqrt2d/\varepsilon}
	\le9N\,e^{-\sqrt2d/\varepsilon}.
	\]

	(ii) On \((\xi_{\nu-1},\xi_{\nu+1})\) the step function \(s_{\bh}\) equals
	\(-\sigma_\nu\) to the left of \(\xi_\nu\) and \(\sigma_\nu\) to the right,
	so that
	\[
	s_{\bh}(x)+a_\nu(x)=\sigma_\nu q\Bigl(\frac{x-\xi_\nu}\varepsilon\Bigr).
	\]
	This gives the first identity. Since \(\nu\notin\mathcal P\), no colliding
	pair meets \((\xi_{\nu-1},\xi_{\nu+1})\), hence \(s^\natural=s_{\bh}\) there,
	and the second identity follows in the same way.

	(iii) On \((\xi_{\nu-1},\xi_{\nu+2})\) the step function \(s_{\bh}\) takes
	the values \(s_{\rm ext}\), \(-s_{\rm ext}\), \(s_{\rm ext}\) on the three subintervals, so that
	\(\sigma_\nu=-s_{\rm ext}\) and \(\sigma_{\nu+1}=s_{\rm ext}\). Let us set
	\(q_0:=q((x-\xi_\nu)/\varepsilon)\) and \(q_1:=q((x-\xi_{\nu+1})/\varepsilon)\).
	For \(x\in(\xi_{\nu-1},\xi_\nu)\) we have
	\[
	s_{\bh}+a_\nu+a_{\nu+1}=s_{\rm ext}-s_{\rm ext}(q_0+1)+s_{\rm ext}(q_1+1)=s_{\rm ext}\,(1-q_0+q_1)
	=s_{\rm ext}\,\Psi_L\Bigl(\frac{x-\xi_\nu}\varepsilon\Bigr),
	\]
	and the same computation holds on the other two subintervals; the
	identity extends to the centres by continuity. Moreover \(s^\natural=s_{\rm ext}\)
	on \((\xi_{\nu-1},\xi_{\nu+2})\), which gives the second identity.

	(iv) Every point of the interval of a colliding pair is at distance at
	most \(\varepsilon L/2\) from one of its endpoints. Hence \(x\) does not
	belong to any such interval and \(s^\natural(x)=s_{\bh}(x)\). The two
	differences are sums of terms \(a_\mu(x)\) over centres at distance at
	least \(d\) from \(x\), and (i) applies.

	(v) Let \(\xi_\nu\) be a centre nearest to \(x\). If \(\nu\notin\mathcal P\),
	then \(x\in(\xi_{\nu-1},\xi_{\nu+1})\) and every other centre is at distance
	at least \(\varepsilon R/2\) from \(x\); hence (ii), (i) and \(|q|\le1\)
	give the bound. If \(\nu\in\mathcal P\), let \((\xi_{\nu'},\xi_{\nu'+1})\) be
	its colliding pair. Then \(x\in(\xi_{\nu'-1},\xi_{\nu'+2})\), the centres
	other than \(\xi_{\nu'},\xi_{\nu'+1}\) are at distance at least
	\(\varepsilon R/2\) from \(x\), and we conclude by (iii), (i) and
	\(|\Psi_L|\le1\).
\end{proof}

\subsection{One step of the cascade}\label{sec5:subsec:step}

We now prove that a lattice solution which, at some time, is close in the
supremum norm to an \(N\)-layer profile with one gap equal to
\(\varepsilon L\) becomes, after a time of order one, close to the reduced
profile away from the surviving layers, that is, near the colliding pair
and on the plateaus, and stays close to it on any prescribed bounded time
interval. Near the surviving layers we do not need any information in the
supremum norm: when some layers survive, their behaviour is described in
Subsection~\ref{sec5:subsec:N} in the energy norm, which is the norm
needed to apply Theorem~\ref{thm:general-K-final} again. When no layer
survives, the result gives the convergence to a constant phase.

\begin{theorem}[One step of the cascade]\label{sec5:thm:step}
	
	Let \(N\ge1\), \(i\in\{1,\dots,N+1\}\), \(L\ge1\) and \(\delta\in(0,1)\). There is \(T>0\), depending only on \(L\) and on
	\(\delta\), with the following property: for every \(\widehat T\ge T\) there are
	\(R_0\ge\max\{16,16L\}\) and \(\eta_0\in(0,1]\), depending only on
	\(N,i,L,\delta,\widehat T\), such that the following holds. Let
	\(\varepsilon\in(0,1]\) and \(\eta\le\eta_0\), let \(u\) solve
	\eqref{eq:lattice-flow} on \([t_0,\infty)\), and assume that \(\bh\)
	satisfies \eqref{sec5:eq:Q1} for some \(R\ge R_0\) and that
	\begin{equation}\label{sec5:eq:Q2}
		\norminf{u(t_0)-W_{\lambda,0}^{\bh}}
		\le\frac1{60} .
		\tag{Q2}
	\end{equation}
	Then
	\begin{equation}\label{sec5:eq:step-conclusion}
	|u_k(t)-\mathcal W^\natural(x_k)|\le\delta
	\qquad\text{for }t_0+T\le t\le t_0+\widehat T
	\end{equation}
	and for every node \(x_k\in(0,1)\) whose distance from every surviving
	centre \(\xi_\nu\), \(\nu\notin\mathcal P\), is at least \(\varepsilon R/8\).
	If \(N'=0\), there are no surviving centres, and
	\(\norminf{u(t)-\mathcal S_\lambda\mathcal W^\natural}\le\delta\) for
	every \(t\ge t_0+T\).
	
\end{theorem}

Since \(f\) is odd, \(-u\) solves \eqref{eq:lattice-flow} whenever \(u\)
does. Hence Theorem~\ref{sec5:thm:step} also applies to a solution which at
the time \(t_0\) is close to \(-W_{\lambda,0}^{\bh}\):
it suffices to apply it to \(-u\), and the conclusion then holds with
\(\mathcal W^\natural\) replaced by \(-\mathcal W^\natural\).

Before giving the proof, let us explain its structure. The upper
bound for \(u\) is a lower bound for \(-u\), which is close to the profile
with the opposite sign. We therefore prove a lower bound for a solution
\(w\) which is close to \(\theta\,W_{\lambda,0}^{\bh}\),
with \(\theta\in\{-1,1\}\), and we apply it to \(w=u\), \(\theta=1\), and to
\(w=-u\), \(\theta=-1\). We work with the reflected
solution \(\tilde w\) of Lemma~\ref{sec5:lem:reflect}, so that the
boundary plays no special role, and we bound \(\tilde w\) from below by
two kinds of subsolutions: the constant solutions \(\zeta_a\) on the
plateaus where the profile is close to \(+1\) (Step~1), and the sampled
continuum solution \(\Psi^{L,\varkappa}\) near each colliding pair, when the
profile is close to \(+1\) outside the pair (Step~2). The two bounds are glued together by
Lemma~\ref{sec5:lem:localization}: the plateau bound of Step~1 provides
the boundary values for Step~2. On the regions where the profile is close
to \(-1\) the a priori bound of Step~0 suffices.

\begin{proof}
	We may assume \(t_0=0\). Let \(\theta\in\{-1,1\}\) and let
	\(w:=\theta u\). Since \(f\) is odd, \(w\) solves \eqref{eq:lattice-flow},
	and \eqref{sec5:eq:Q2} gives
	\begin{equation}\label{sec5:eq:Q2-sign}
		\norminf{w(0)-\theta\,W_{\lambda,0}^{\bh}}
		=\norminf{u(0)-W_{\lambda,0}^{\bh}}\le\frac1{60}.
	\end{equation}
	Let \(\tilde w\) be the reflected solution of
	Lemma~\ref{sec5:lem:reflect} associated with \(w\), and let us write
	\[
	\mathcal V:=\theta\,\mathcal W_{\lambda,0}^{\bh},\qquad
	\mathcal V^\natural:=\theta\,\mathcal W^\natural,\qquad
	S:=\theta\,s_{\bh}.
	\]
	By Lemma~\ref{lem:reflected-profile-symmetry}, whose proof only uses the
	symmetry of the reflected centres and therefore applies to every ordered
	\(\bh\), the functions \(\mathcal W_{\lambda,0}^{\bh}\) and \(s_{\bh}\) are even
	about \(0\) and \(1\) and \(2\)-periodic. The same holds for
	\(\mathcal W^\natural\), which is equal to \(\pm\mathcal W_{\lambda,0}^{\bh'}\) or to a
	constant. Moreover \(x_{1-k}=-x_k\) and \(x_{2n+1-k}=2-x_k\). Hence
	\eqref{sec5:eq:Q2-sign} holds for \(\tilde w(0)\) at every node of
	\(\Z\), that is, \(|\tilde w_k(0)-\mathcal V(x_k)|\le\frac1{60}\) for every
	\(k\in\Z\). We shall prove the lower bound
	\begin{equation}\label{sec5:eq:lower}
		\tilde w_k(t)\ge\mathcal V^\natural(x_k)-\delta
		\qquad(T\le t\le \widehat T),
	\end{equation}
	for every \(k\in\Z\) such that \(|x_k-\xi_\nu|\ge\varepsilon R/8\) for
	every \(\nu\notin\mathcal P\); we call these nodes \emph{admissible}.

	\emph{Choice of the constants.} Let us set
	\[
	\varkappa':=\tfrac1{30},\qquad
	\varkappa_H:=\tfrac1{20},\qquad \Psi:=\Psi^{L,\varkappa_H},
	\]
	so that \(\varkappa'<\varkappa_H\). By
	Proposition~\ref{sec5:prop:annihilation}, applied with \(\delta/4\), there
	is \(T_\Psi\) such that \(\inf_y\Psi(t,\cdot)\ge1-\delta/4\) for
	\(t\ge T_\Psi\). Let \(T_+\) be such that \(\zeta_{\varkappa'}(t)\ge1-\delta/4\)
	for \(t\ge T_+\), and let \(T_-:=\max\{0,\frac12\log(2\varkappa'/\delta)\}\),
	so that \(\varkappa'e^{-2t}\le\delta/2\) for \(t\ge T_-\). We define
	\[
	T:=\max\{T_\Psi,T_+,T_-\},
	\]
	which depends only on \(L\) and \(\delta\). Given \(\widehat T\ge T\), we set
	\[
	A_4:=\sup_{[0,\widehat T]\times\R}|\partial_y^4\Psi|,
	\qquad
	\varpi:=\min_{[0,\widehat T]}\bigl(\zeta_{\varkappa'}-\zeta_{\varkappa_H}\bigr)>0,
	\]
	\(\chi(t):=\eta^2A_4(e^t-1)/12\) and \(e_R:=6e^{K_0\widehat T}e^{-R/16}\), and we
	choose \(R_0\) and \(\eta_0\) so large and so small, respectively, that for
	\(R\ge R_0\) and \(\eta\le\eta_0\)
	\begin{align*}
		&\text{(C1)}\quad R\ge\max\{16,16L\};\qquad
		\text{(C2)}\quad 9N\,e^{-\sqrt2R/16}\le\min\{\tfrac1{60},\delta/4\};\\
		&\text{(C3)}\quad e_R\le
		\min\{\varpi/2,\ \delta/4\};\qquad
		\text{(C4)}\quad \chi(\widehat T)\le\delta/4 .
	\end{align*}
	We shall use several times that \(\lambda=\varepsilon\eta\le\varepsilon\le
	\varepsilon R/16\) and that \(\varepsilon L/2\le\varepsilon R/32\).

	\emph{Step 0: a priori bounds.} By Lemma~\ref{sec5:lem:local}\textup{(v)}
	and (C2) we have \(|\mathcal V|\le1+\frac1{60}\), hence
	\(|w(0)|\le1+\frac1{30}=1+\varkappa'\) by \eqref{sec5:eq:Q2-sign}. The
	constant solutions \(\pm\zeta_{-\varkappa'}\) start at \(\pm(1+\varkappa')\);
	by Corollary~\ref{sec5:cor:comparison} and
	Lemma~\ref{sec5:lem:zeta-rates} we get
	\begin{equation}\label{sec5:eq:global}
		|\tilde w_k(t)|\le\zeta_{-\varkappa'}(t)\le1+\varkappa'e^{-2t}\le2
		\qquad(k\in\Z,\ t\ge0).
	\end{equation}

	\emph{Step 1: plateaus with phase \(+1\).} Let \(p=x_j\), \(j\in\Z\), be a
	node such that
	\[
	|p-\xi_\mu|\ge\varepsilon R/8\quad\text{for every }\mu,\qquad S(p)=+1,
	\]
	and let \(I:=\{k:\ |x_k-p|\le\varepsilon R/16\}\). Every node of \(I\) is at
	distance at least \(\varepsilon R/16\) from all the centres. Hence \(S=+1\)
	on \(I\), and by Lemma~\ref{sec5:lem:local}\textup{(iv)}, with
	\(d=\varepsilon R/16>\varepsilon L/2\), and (C2) we have
	\(\mathcal V(x_k)\ge1-\frac1{60}\) on \(I\). By \eqref{sec5:eq:Q2-sign},
	\[
	\tilde w_k(0)\ge1-\tfrac1{30}=\zeta_{\varkappa'}(0)\qquad(k\in I).
	\]
	The difference \(E_k:=\zeta_{\varkappa'}(t)-\tilde w_k(t)\) satisfies
	\(\dot E_k=\varepsilon^2(\Dl E)_k-c_kE_k\) with \(c_k\ge-1\), \(E(0)\le0\)
	on \(I\), and \(E\le3\) everywhere, by \eqref{sec5:eq:global}.
	Lemma~\ref{sec5:lem:localization}, applied with radius \(R/16\) and
	\(\Gamma=3\), gives \(E_j(t)\le6e^{K_0t}e^{-R/16}\le e_R\), that is,
	\begin{equation}\label{sec5:eq:farfield}
		\tilde w_j(t)\ge\zeta_{\varkappa'}(t)-e_R\qquad(0\le t\le \widehat T).
	\end{equation}

	\emph{Step 2: colliding pairs in the case \(\theta s_{\rm ext}=+1\).} Let us assume that
	\(\theta s_{\rm ext}=+1\). Let \((\xi_\nu,\xi_{\nu+1})\) be a colliding pair, let \(\bar x\) be its midpoint and let
	\(I:=\{k:\ |x_k-\bar x|\le\varepsilon R/4\}\). Every node of
	\(I\cup\partial I\) is at distance at most
	\(\varepsilon R/4+\lambda\le5\varepsilon R/16\) from \(\bar x\). Since the
	other centres are at distance at least \(\varepsilon R\) from \(\xi_\nu\)
	and \(\xi_{\nu+1}\), every node of \(I\cup\partial I\) is at distance at
	least \(\varepsilon R/2\) from them. On the other hand, a node of
	\(\partial I\) is at distance larger than
	\(\varepsilon R/4-\varepsilon L/2\ge3\varepsilon R/16\) from \(\xi_\nu\)
	and \(\xi_{\nu+1}\), and it lies outside the pair, where \(S=\theta s_{\rm ext}=+1\);
	therefore every node of \(\partial I\) is a node as in Step~1. We compare
	\(\tilde w\) with
	\[
	z_k(t):=\Psi\Bigl(t,\frac{x_k-\xi_\nu}\varepsilon\Bigr)-\chi(t).
	\]
	By Lemmas~\ref{sec5:lem:Psi} and~\ref{sec5:lem:sampling}, \(z\) is a
	subsolution of \eqref{sec5:eq:infinite} on \([0,\widehat T]\). Let us check the
	initial and boundary conditions. For \(k\in I\),
	Lemma~\ref{sec5:lem:local}\textup{(iii)} and (i), together with (C2), give
	\[
	\mathcal V(x_k)\ge\Psi_L\Bigl(\frac{x_k-\xi_\nu}\varepsilon\Bigr)-\tfrac1{60},
	\qquad\text{hence}\qquad
	\tilde w_k(0)\ge\Psi_L\Bigl(\frac{x_k-\xi_\nu}\varepsilon\Bigr)-\tfrac1{30}
	\ge z_k(0),
	\]
	since \(\frac1{30}\le\varkappa_H\). For \(k\in\partial I\), by
	\eqref{sec5:eq:farfield}, (C3) and Lemma~\ref{sec5:lem:Psi},
	\[
	\tilde w_k\ge\zeta_{\varkappa'}-\frac\varpi2>\zeta_{\varkappa_H}\ge\Psi\ge z_k .
	\]
	Corollary~\ref{sec5:cor:comparison} on the set \(I\) gives
	\(\tilde w_k\ge z_k\) on \(I\times[0,\widehat T]\).

	\emph{Step 3: conclusion.} Let \(T\le t\le \widehat T\), let \(k\in\Z\) be an
	admissible node, and let \(\xi_\mu\) be a centre nearest to \(x_k\). We
	prove \eqref{sec5:eq:lower} by distinguishing two cases; since \(x_k\)
	is admissible, either \(|x_k-\xi_\mu|\ge\varepsilon R/8\), or
	\(|x_k-\xi_\mu|<\varepsilon R/8\) and \(\mu\in\mathcal P\).

	(a) If \(|x_k-\xi_\mu|\ge\varepsilon R/8\), then
	Lemma~\ref{sec5:lem:local}\textup{(iv)} and (C2) give
	\(\mathcal V^\natural(x_k)\le S(x_k)+\delta/4\). If \(S(x_k)=+1\), Step~1 and
	\(t\ge T_+\) give \(\tilde w_k\ge1-\delta/4-e_R\ge1-\delta/2\). If
	\(S(x_k)=-1\), \eqref{sec5:eq:global} and \(t\ge T_-\) give
	\(\tilde w_k\ge-1-\delta/2\). In both cases \eqref{sec5:eq:lower} holds.

	(b) If \(|x_k-\xi_\mu|<\varepsilon R/8\) and \(\mu\in\mathcal P\), let
	\((\xi_\nu,\xi_{\nu+1})\) be the colliding pair containing \(\xi_\mu\), with
	midpoint \(\bar x\). Then
	\(|x_k-\bar x|<\varepsilon R/8+\varepsilon L/2\le\varepsilon R/4\), and
	Lemma~\ref{sec5:lem:local}\textup{(iii)}, (i) and (C2) give
	\(\mathcal V^\natural(x_k)\le\theta s_{\rm ext}+\delta/4\). If \(\theta s_{\rm ext}=+1\),
	Step~2, \(t\ge T_\Psi\) and (C4) give
	\(\tilde w_k\ge1-\delta/4-\chi(\widehat T)\ge1-\delta/2\). If \(\theta s_{\rm ext}=-1\),
	\eqref{sec5:eq:global} gives \(\tilde w_k\ge-1-\delta/2\).

	We have thus proved \eqref{sec5:eq:lower} for both values of
	\(\theta\). For \(\theta=1\) it gives
	\(u_k(t)\ge\mathcal W^\natural(x_k)-\delta\); for \(\theta=-1\) it gives
	\(-u_k(t)\ge-\mathcal W^\natural(x_k)-\delta\), that is,
	\(u_k(t)\le\mathcal W^\natural(x_k)+\delta\), at every admissible node
	\(x_k\in(0,1)\), where \(\tilde w_k=w_k\). This proves
	\eqref{sec5:eq:step-conclusion}.

	\emph{Step 4: the case \(N'=0\).} In this case every node is
	admissible and \(\mathcal W^\natural\) is a constant \(c\in\{-1,1\}\), so that we have proved
	that \(\norminf{u(T)-c}\le\delta<1\). Let us assume \(c=1\), the other case
	being symmetric. Then \(\zeta_\delta(0)\le u(T)\le\zeta_{-\delta}(0)\), and by
	Corollary~\ref{sec5:cor:comparison}
	\[
	1-\delta\le\zeta_\delta(t-T)\le u(t)\le\zeta_{-\delta}(t-T)\le1+\delta
	\qquad(t\ge T),
	\]
	where we used the monotonicity of \(\zeta_{\pm\delta}\). This concludes the
	proof.
\end{proof}

\begin{remark}[Parameters]
	The time \(T\) depends on \(L\) through \(T_\Psi\), that is, through
	\(K_{\rm FM}(A_L)\), and on \(\delta\), but not on \(\varepsilon\) or
	\(\lambda\). Uniformity in \(\eta\) comes from
	Lemma~\ref{sec5:lem:localization}, which holds for every \(\eta\le1\), and
	from (C4), which requires \(\eta\) to be small. The argument therefore does
	not apply at a fixed ratio \(\eta>3\), in agreement with the
	pinned states of Section~\ref{section6}.
\end{remark}

\subsection{The state at the threshold and the annihilation of the pair}\label{sec5:subsec:application}

We now go back to the setting of Theorem~\ref{thm:general-K-final}, in which
\(u=W_{\lambda,m}^{\bh}+v\) and the profile is close to the phase \(-1\)
near \(x=0\), as in Section~\ref{sectionconstruction}; for the phase
\(+1\) it suffices to apply the results below to \(-u\). Since
Theorem~\ref{sec5:thm:step} is formulated for the uncorrected profile, we
first compare the two profiles.

\begin{lemma}\label{sec5:lem:Wm-W0}
	For \(0<\eta\le1\) and every ordered \(\bh\) with \(L_*\ge1\),
	\[
	\|\mathcal W_{\lambda,m}^{\bh}-\mathcal W_{\lambda,0}^{\bh}\|_{L^\infty(\R)}\le
	C_m\eta^2 .
	\]
\end{lemma}

\begin{proof}
	In \eqref{eq:reflected-train} the step function and the sign terms are
	the same for the two profiles, and therefore, by \eqref{eq:Qm},
	\[
	\mathcal W_{\lambda,m}^{\bh}(x)-\mathcal W_{\lambda,0}^{\bh}(x)
	=\sum_{\nu\in\Z}\sigma_\nu\sum_{r=1}^m\eta^{2r}
	q_r\Bigl(\frac{x-\xi_\nu}\varepsilon\Bigr).
	\]
	By \eqref{eq:qr-tail} and the continuity of \(q_r\) on \([-1,1]\), we have
	\(|q_r(y)|\le C_me^{-\beta|y|}\) on \(\R\). By \eqref{eq:spacing}, on each
	side of \(x\) the \(k\)-th nearest centre is at scaled distance at least
	\((k-1)L_*\ge k-1\) from \(x\), so that
	\[
	\sum_{\nu\in\Z}e^{-\beta|x-\xi_\nu|/\varepsilon}\le\frac2{1-e^{-\beta}} .
	\]
	Since \(\eta\le1\), the claim follows.
\end{proof}

From now on we assume that the hypotheses of
Theorem~\ref{thm:general-K-final} hold, with the dominance condition
\eqref{eq:dominant-gap} for some index \(i\in\{1,\dots,N+1\}\) and some
\(M\ge M_0\), and we denote by \(T_\rho\) the threshold time of
Theorem~\ref{thm:general-K-final}\textup{(iii)}, so that
\(\ell_i(T_\rho)=\varepsilon/\rho\). The next lemma describes the solution at
this time. Part (i) says that, on the inner scale, the other gaps are not
only larger than \(\ell_i\), but tend to infinity; this is the reason why no
condition on \(M\) other than \(M\ge M_0\) will be needed below.

\begin{lemma}[The state at the threshold]\label{sec5:lem:state}
	After possibly increasing \(M_0\) and decreasing \(\rho_0\), the following
	holds for \(M\ge M_0\), \(0<\rho\le\rho_0\) and \(\varepsilon\) small
	enough. Let \(\bh:=\bh(T_\rho)\).
	\begin{enumerate}
		\item[(i)] \(\ell_i(T_\rho)=\varepsilon/\rho\), and
		\[
		D_\varepsilon:=\frac1\varepsilon\min_{k\ne i}\ell_k(T_\rho)
		\ \ge\ \frac12L_*(0)-\kappa_m ,
		\]
		where \(\kappa_m\) is the constant of
		Theorem~\ref{thm:general-K-final}\textup{(i)}; in particular \(D_\varepsilon\to\infty\) as \(\varepsilon\to0\), in the
		sense of the convention of Subsection~\ref{subsec:main-results}, since
		\(L_*(0)\to\infty\).
		\item[(ii)] There is \(\varkappa_1(\varepsilon)\) with
		\[
		\limsup_{\varepsilon\to0}\varkappa_1(\varepsilon)\le\bar\varkappa(\rho)
		:=C_m\,(1+1/\rho)^{1/2}e^{-\sqrt2/\rho},
		\]
		where \(C_m\) depends only on \(m\) (and on \(N\)), such that
		\[
		\|v(T_\rho)\|_{E,\varepsilon}\le\varkappa_1(\varepsilon)\,\varepsilon^{1/2},
		\qquad \norminf{v(T_\rho)}\le\varkappa_1(\varepsilon).
		\]
		Moreover
		\begin{equation}\label{sec5:eq:state-W0}
			\norminf{u(T_\rho)-W_{\lambda,0}^{\bh}}
			\le\varkappa_2(\varepsilon):=\varkappa_1(\varepsilon)+C_m\eta^2,
			\qquad
			\limsup_{\varepsilon\to0}\varkappa_2(\varepsilon)\le\bar\varkappa(\rho).
		\end{equation}
	\end{enumerate}
\end{lemma}

\begin{proof}
	By Theorem~\ref{thm:general-K-final}\textup{(iii)(b)}, \(|\dot\bh|\) is
	bounded on \([t_{\rm rel},T_\rho)\). Hence \(\bh(t)\) has a limit as
	\(t\uparrow T_\rho\), which is \(\bh(T_\rho)\), and all the inequalities
	which we prove on \([t_{\rm rel},T_\rho)\) pass to the limit.

	(i) The first assertion is \eqref{eq:persistence-upper}. Let us recall
	that, by Theorem~\ref{thm:general-K-final}\textup{(iii)(b)}, on
	\([t_{\rm rel},T_\rho)\) we have \(b_*=b_i\) and \(b_k\le(2/M)b_i\) for
	\(k\ne i\). Since \(\ell_1=2h_1\), \(\ell_k=h_k-h_{k-1}\) and \(\ell_{N+1}=2(1-h_N)\), the law
	of motion in Theorem~\ref{thm:general-K-final}\textup{(iii)(b)} gives the gap
	equations
	\eqref{eq:left-gap-law}--\eqref{eq:right-gap-law}, with remainders bounded by
	\(E_\rho\,\varepsilon b_i\), where \(E_\rho:=2C_m(\vartheta_m(\rho)+o(1))\). Let
	\(k\ne i\). In the equation for \(\dot\ell_k\) the interactions of the
	neighbouring gaps appear with a positive sign, and \(b_k\) appears with a
	coefficient not smaller than \(-2c_0\), where \(c_0:=16/S_0\); therefore
	\[
	\dot\ell_k\ge-2c_0\varepsilon b_k-E_\rho\varepsilon b_i
	\ge-\Bigl(\frac{4c_0}M+E_\rho\Bigr)\varepsilon b_i=:-A\,\varepsilon b_i .
	\]
	In the equation for \(\dot\ell_i\), the interaction \(b_i\) appears with the
	coefficient \(-2c_0\), and the neighbouring interactions, which are at most
	\((2/M)b_i\), with a total coefficient at most \(2c_0\); thus
	\[
	\dot\ell_i\le-\Bigl(2c_0-\frac{4c_0}M-E_\rho\Bigr)\varepsilon b_i
	\le-\Bigl(c_0-E_\rho\Bigr)\varepsilon b_i=:-B\,\varepsilon b_i ,
	\]
	where we assumed \(M\ge4\). If \(M_0\ge64\), and \(\rho_0\) and \(\varepsilon\)
	are so small that \(E_\rho\le c_0/16\), then \(A\le c_0/8\le B/2\), and
	therefore
	\[
	\dot\ell_k\ge-A\,\varepsilon b_i\ge\frac AB\,\dot\ell_i\ge\frac12\,\dot\ell_i
	\qquad\text{on }[t_{\rm rel},T_\rho),
	\]
	where in the last inequality we used \(\dot\ell_i<0\). Integrating over
	\([t_{\rm rel},T_\rho]\), we get
	\[
	\ell_k(T_\rho)\ge\ell_k(t_{\rm rel})-\frac12\bigl(\ell_i(t_{\rm rel})-\ell_i(T_\rho)\bigr)
	\ge\ell_k(t_{\rm rel})-\frac12\,\ell_i(t_{\rm rel})\ge\frac12\,\ell_i(t_{\rm rel}),
	\]
	since, by Theorem~\ref{thm:general-K-final}\textup{(iii)(b)} and
	continuity, \(b_i(t_{\rm rel})\ge(M/2)b_k(t_{\rm rel})\ge b_k(t_{\rm rel})\),
	which implies \(\ell_k(t_{\rm rel})\ge\ell_i(t_{\rm rel})\). Finally, by
	Theorem~\ref{thm:general-K-final}\textup{(i)}, every layer moves by
	at most \(\kappa_m\varepsilon\), and hence every gap changes by at most
	\(2\kappa_m\varepsilon\), during the relaxation, so that
	\(\ell_i(t_{\rm rel})\ge\ell_i(0)-2\kappa_m\varepsilon
	\ge\varepsilon(L_*(0)-2\kappa_m)\). This proves (i).

	(ii) By Theorem~\ref{thm:general-K-final}\textup{(iii)(a)}, the bound
	\eqref{eq:channel-dominant} holds on \([t_{\rm rel},T_\rho)\) with a
	constant \(C_m^\sharp\) which depends neither on \(\rho\) nor on \(M\),
	and by continuity it holds at \(T_\rho\). At the time \(T_\rho\) we have \(L_*=1/\rho\), \(b_*=e^{-\sqrt2/\rho}\), and
	\(P_m=\mathscr P_m(1/\rho)\to1\) as \(\eta\to0\). This gives the bound in
	the energy norm, and the bound in the supremum norm follows from
	Lemma~\ref{lem:max-agmon}. Finally, since
	\(u-W_{\lambda,0}^{\bh}
	=\mathcal S_\lambda(\mathcal W_{\lambda,m}^{\bh}-\mathcal W_{\lambda,0}^{\bh})+v\),
	\eqref{sec5:eq:state-W0} follows from Lemma~\ref{sec5:lem:Wm-W0}, which applies
	because \(\rho\le\rho_0\le1\). We
	stress that the independence of \(C_m^\sharp\) of \(\rho\) is what makes
	\(\bar\varkappa(\rho)\) tend to zero as \(\rho\to0\).
\end{proof}

We can now combine Theorem~\ref{sec5:thm:step} with
Theorem~\ref{thm:general-K-final}.

\begin{corollary}[The case in which no layer survives]\label{sec5:cor:step}
	
	Assume the hypotheses of Theorem~\ref{thm:general-K-final}, with
	\eqref{eq:dominant-gap} for some \(M\ge M_0\) and some index \(i\), and
	assume that no layer survives the collision, that is, \(N=2\) and \(i=2\),
	or \(N=1\). Let \(\rho\in(0,\rho_1]\), where \(\rho_1\in(0,\min\{\rho_0,1\}]\)
	is such that \(\bar\varkappa(\rho)<\frac1{60}\) for \(\rho\le\rho_1\), and let
	\(T_\rho\) be the threshold time. Let \(\delta\in(0,1)\) and let \(T\) be
	given by Theorem~\ref{sec5:thm:step} with \(L=1/\rho\). Then, for
	\(\varepsilon\) small enough,
	\[
	\norminf{u(t)-s_{\rm ext}}\le\delta
	\qquad\text{for every }t\ge T_\rho+T,
	\]
	where \(s_{\rm ext}=(-1)^{i+1}\) is the outer phase, that is, \(s_{\rm ext}=-1\) if
	\(i=2\) and \(s_{\rm ext}=+1\) if \(N=1\) and \(i=1\). Moreover
	\(T_\rho+T\le t_{\rm rel}+C_{m,K,M,\rho}\,\varepsilon^{-K}+T\).
	
\end{corollary}

\begin{proof}
	The number \(\rho_1\) exists because \(\bar\varkappa(\rho)\to0\) as
	\(\rho\to0\). Let \(R_0\) and \(\eta_0\) be given by
	Theorem~\ref{sec5:thm:step} with \(L=1/\rho\), \(\delta\) and \(\widehat T:=T\). By
	Lemma~\ref{sec5:lem:state}\textup{(i)}, at the time \(T_\rho\) the vector
	\(\bh(T_\rho)\) satisfies \eqref{sec5:eq:Q1} with \(L=1/\rho\ge1\) and
	\(R=D_\varepsilon\), and \(D_\varepsilon\ge R_0\) for \(\varepsilon\) small,
	since \(D_\varepsilon\to\infty\). By \eqref{sec5:eq:state-W0},
	\eqref{sec5:eq:Q2} holds at \(t_0=T_\rho\), because
	\(\varkappa_2(\varepsilon)<\frac1{60}\) for \(\varepsilon\) small. Finally,
	\(\eta\le\eta_0\) for \(\varepsilon\) small, since \(\eta=o(\varepsilon^\alpha)\).
	Since \(N'=0\), we have \(\mathcal W^\natural\equiv s_{\rm ext}\), and Theorem~\ref{sec5:thm:step} gives the bound for
	every \(t\ge T_\rho+T\), and the bound on \(T_\rho\) is
	\eqref{eq:persistence-upper}.
\end{proof}

When the two layers are the only ones, the dominance condition is
automatically satisfied as soon as the two boundary gaps are of order one,
and we obtain the convergence to the outer phase.

\begin{corollary}[Annihilation of a dominant pair for \(N=2\)]
	\label{sec5:cor:time-to-equilibrium}
	Let \(N=2\) and \(s_{\rm ext}\in\{-1,1\}\). Assume the hypotheses of
	Theorem~\ref{thm:general-K-final} for \(-s_{\rm ext}u\), and assume that
	\(\ell_1(0),\ell_3(0)\ge c_*\) for some \(c_*>0\) independent of
	\(\varepsilon\). Let \(\rho\in(0,\rho_1]\), where
	\(\rho_1\in(0,\min\{\rho_0,1\}]\) is such that
	\(\bar\varkappa(\rho)<\frac1{60}\) for \(\rho\le\rho_1\), and let \(T_\rho\)
	be the first time at which \(\ell_2=\varepsilon/\rho\) (for \(\varepsilon\)
	small this coincides with the time \(T_\rho\) of
	Theorem~\ref{thm:general-K-final}, since \(\ell_2\) is the smallest gap
	from \(t_{\rm rel}\) on and \(\ell_2(0)\ge\varepsilon L_*(0)\gg\varepsilon/\rho\)). Then for every
	\(\delta\in(0,1)\) there is \(C_\delta=C_\delta(\rho)\), independent of
	\(\varepsilon\) and \(\lambda\), such that, for \(\varepsilon\) small enough,
	\[
	\norminf{u(t)-s_{\rm ext}}\le\delta\qquad\text{for every }t\ge T_\rho+C_\delta .
	\]
	In particular, the first entrance time
	\(\tau_\delta:=\inf\{t\ge0:\ \norminf{u(t)-s_{\rm ext}}\le\delta\}\) satisfies
	\(\tau_\delta\le t_{\rm rel}+C_{m,K,\rho}\,\varepsilon^{-K}+C_\delta\).
\end{corollary}

\begin{proof}
	Since \(f\) is odd, \(U:=-s_{\rm ext}u\) solves \eqref{eq:lattice-flow}. By
	assumption \(b_1(0),b_3(0)\le e^{-\sqrt2c_*/\varepsilon}\), whereas
	\(b_*(0)\ge\varepsilon^K\) by \eqref{eq:K-gap-final}. Hence, for \(\varepsilon\)
	small, \(b_2(0)=b_*(0)\ge2M_0\max\{b_1(0),b_3(0)\}\), that is,
	\eqref{eq:dominant-gap} holds with \(i=2\) and \(M=M_0\), and \(\ell_2\) is
	the smallest gap up to \(T_\rho\). In this case no layer survives, and
	Corollary~\ref{sec5:cor:step}, applied to \(U\) with
	\(i=2\) and \(M=M_0\), gives
	\(\norminf{U(t)-\mathcal S_\lambda\mathcal W^\natural}\le\delta\) for
	\(t\ge T_\rho+T\), and \(\mathcal W^\natural\equiv-1\) by
	Definition~\ref{sec5:def:reduced}. Thus
	\(\norminf{u(t)-s_{\rm ext}}=\norminf{U(t)+1}\le\delta\), and we can take
	\(C_\delta:=T\). The bound on \(\tau_\delta\) follows from
	\eqref{eq:persistence-upper} with \(M=M_0\).
\end{proof}

For \(N=1\) the single layer collides with one of its images and, by
Corollary~\ref{sec5:cor:step}, the solution approaches the constant state
\(+1\) if \(i=1\) and \(-1\) if \(i=2\), in the convention of
Section~\ref{sectionconstruction}.

\subsection{Return to a neighbourhood of the profiles with fewer layers}\label{sec5:subsec:N}

When some layers survive the collision, Theorem~\ref{sec5:thm:step}
tells us that the pair disappears, but it gives no information near the
surviving layers. In order to apply Theorem~\ref{thm:general-K-final} again
we need a bound of order \(\varepsilon^{1/2}\) in the energy norm, as
in \eqref{eq:fixed-tube-final}, and such a bound could not follow from a bound in
the supremum norm anyway, since a defect of fixed size on an interval of length of
order one has norm \(\|\cdot\|_\lambda\) of order one. On the other hand,
before the collision the solution satisfies an energy bound of the right
order, and the collision only affects a region of size of order
\(\varepsilon\). The idea of the proof is to keep the information on the
energy which is available at the time \(T_\rho\). To this end we compare the
solution with the solution \(\underline U\) whose initial datum is obtained
by removing the colliding pair. On bounded time intervals,
\(\underline U\) stays close to the profiles with fewer layers, in the energy
norm, by the modulation estimates of Section~\ref{section4}. The difference
between the two solutions is nonnegative, solves a linear equation, is
initially concentrated near the pair and remains so; as soon as the pair
has disappeared, it decays exponentially in the norm \(\|\cdot\|_\lambda\).

\medskip
\noindent\emph{Notation.} Throughout this subsection the hypotheses of
Theorem~\ref{thm:general-K-final}\textup{(iii)} hold, \(M\ge M_0\) is fixed,
\(\rho\le\min\{\rho_0,\frac14\}\), and we set
\[
t_0:=T_\rho,\qquad \bh:=\bh(T_\rho),\qquad v:=v(T_\rho),\qquad
L:=\frac1\rho\ \ (\ge4).
\]
Let \((\xi_\nu)\) and \(s_{\bh}\) be as in Section~\ref{sectionconstruction}.
Since \(\xi_0=-h_1\) and \(\xi_{N+1}=2-h_N\), we have
\(\ell_i=\xi_i-\xi_{i-1}\) for \(1\le i\le N+1\). We set
\[
s:=(-1)^i,\qquad \bar x_0:=\tfrac12(\xi_{i-1}+\xi_i)\in[0,1],\qquad
\mathcal A:=\{\pm\bar x_0+2k:\ k\in\Z\}.
\]
Thus \(s=-s_{\rm ext}\) is the value of \(s_{\bh}\) on the dominant gap
\((\xi_{i-1},\xi_i)\), and \(\mathcal A\) is the set of the midpoints of this
gap and of its images under the reflections about \(0\) and \(1\); note that
\(\bar x_0=0\) if \(i=1\) and \(\bar x_0=1\) if \(i=N+1\). The surviving
layers are described by \(N'\), \(\bh'_0\in\R^{N'}\) and a sign
\(s'\in\{-1,1\}\), defined by
\[
(N',\bh'_0,s'):=
\begin{cases}
	\bigl(N-2,\ (h_1,\dots,h_{i-2},h_{i+1},\dots,h_N),\ 1\bigr)&\text{if }2\le i\le N,\\
	\bigl(N-1,\ (h_2,\dots,h_N),\ -1\bigr)&\text{if }i=1,\\
	\bigl(N-1,\ (h_1,\dots,h_{N-1}),\ 1\bigr)&\text{if }i=N+1,
\end{cases}
\]
and we assume that \(N'\ge1\). The sign \(s'\) is \(-1\) only when the first
layer disappears: in that case the phase near \(x=0\) changes from \(-1\) to
\(+1\). Finally, with \(Q=Q_{\eta,m}\), we set
\[
\Theta_L(y):=Q\bigl(y+\tfrac L2\bigr)-Q\bigl(y-\tfrac L2\bigr),
\qquad
\mathcal B(x):=\sum_{a\in\mathcal A}\Theta_L\Bigl(\frac{x-a}\varepsilon\Bigr).
\]
The function \(\Theta_L\) is even, because \(Q\) is odd; it is a bump of
height close to \(2\) and width \(L\), and \(\mathcal B\) is the sum of its
copies centred at the points of \(\mathcal A\).

\begin{lemma}[Removing a pair]\label{sec5:lem:remove}
	With the notation above,
	\begin{equation}\label{sec5:eq:remove}
		\mathcal W_{\lambda,m}^{\bh}=s'\,\mathcal W_{\lambda,m}^{\bh'_0}+s\,\mathcal B
		\qquad\text{on }\R .
	\end{equation}
\end{lemma}

\begin{proof}
	Let \(\mathcal N\subset\Z\) be the set of the indices \(\nu\) such that
	\(\xi_\nu\) is an endpoint of the gap \((\xi_{i-1},\xi_i)\) or of one of its
	images. These gaps are the intervals
	\((a-\varepsilon L/2,a+\varepsilon L/2)\), \(a\in\mathcal A\), and on each of
	them \(s_{\bh}=s\), by symmetry. Hence the jump of \(s_{\bh}\) is \(2s\) at
	their left endpoints and \(-2s\) at their right endpoints, that is,
	\(\sigma_\nu=s\) at a left endpoint and \(\sigma_\nu=-s\) at a right one. As
	a consequence,
	\[
	\sum_{\nu\in\mathcal N}\sigma_\nu\Bigl[Q\Bigl(\frac{x-\xi_\nu}\varepsilon\Bigr)
	-\operatorname{sgn}(x-\xi_\nu)\Bigr]
	=s\,\mathcal B(x)-s\sum_{a\in\mathcal A}
	\Bigl[\operatorname{sgn}\bigl(x-a+\tfrac{\varepsilon L}2\bigr)
	-\operatorname{sgn}\bigl(x-a-\tfrac{\varepsilon L}2\bigr)\Bigr],
	\]
	and the last sum is equal to \(2\) on the gaps of the family and to \(0\)
	outside their closures. By \eqref{eq:reflected-train} we obtain, for every
	\(x\) which is not a centre,
	\[
	\mathcal W_{\lambda,m}^{\bh}-s\,\mathcal B
	=s^\flat+\sum_{\nu\notin\mathcal N}\sigma_\nu
	\Bigl[Q\Bigl(\frac{x-\xi_\nu}\varepsilon\Bigr)
	-\operatorname{sgn}(x-\xi_\nu)\Bigr],
	\]
	where \(s^\flat\) is the \(2\)-periodic step function which coincides with
	\(s_{\bh}\) outside the gaps of the family and is equal to \(-s\) on them.
	It remains to identify the right-hand side. The centres \(\xi_\nu\) with
	\(\nu\notin\mathcal N\) are exactly the reflected centres of \(\bh'_0\).
	They keep their orientations \(\sigma_\nu\), which still alternate, since
	two consecutive centres have been removed at each place, and \(s^\flat\)
	has a jump \(2\sigma_\nu\) at each of them and no other jump. If \(i\ge2\),
	the first remaining centre in \((0,1)\) has orientation \(+1\) (it is
	\(h_1\) if \(i>2\) and \(h_3\) if \(i=2\)) and \(s^\flat=-1\) near \(0\), so
	that the right-hand side is \(\mathcal W_{\lambda,m}^{\bh'_0}\). If \(i=1\),
	the first remaining centre is \(h_2\), with orientation \(-1\), and
	\(s^\flat=-s=1\) near \(0\); since \(-\mathcal W_{\lambda,m}^{\bh'_0}\) is given
	by \eqref{eq:reflected-train} with the opposite step function and the
	opposite orientations, the right-hand side is
	\(-\mathcal W_{\lambda,m}^{\bh'_0}\). We have thus proved
	\eqref{sec5:eq:remove} outside the centres; since both sides are
	continuous, it holds on \(\R\).
\end{proof}

We shall also need to compare profiles with nearby positions in the energy
norm. Since a shift of the positions by an amount of order \(\varepsilon\)
changes the profile by a quantity of order one on a region of size
\(\varepsilon\), the natural bound is the following.

\begin{lemma}[Energy norm of the tangents]\label{sec5:lem:tangent-energy}
	Fix \(m\). For \(0<\rho\le\rho_m\), \(0<\eta\le\eta_m\) and
	\(\bh\in\Omega_\rho\),
	\begin{equation}\label{sec5:eq:tangent-energy}
		\|T_j^{\bh}\|_{E,\varepsilon}\le C_m\varepsilon^{-1/2}\qquad(1\le j\le N).
	\end{equation}
	Consequently, if the segment joining \(\bg\) and \(\bg'\) is contained in
	\(\Omega_\rho\), then
	\[
	\|W_{\lambda,m}^{\bg}-W_{\lambda,m}^{\bg'}\|_{E,\varepsilon}
	\le C_m\varepsilon^{-1/2}|\bg-\bg'| .
	\]
\end{lemma}

\begin{proof}
	By \eqref{eq:train-tangent-bounds} we have
	\(\|T_j\|_\lambda\le C_m\varepsilon^{-1/2}\), so we only need to estimate
	the discrete derivative. Since
	\(D_\lambda^+T_{j,k}=\lambda^{-1}\int_{x_k}^{x_{k+1}}\mathcal T_j'(x)\,dx\),
	the Cauchy--Schwarz inequality gives
	\[
	\lambda\sum_{k=1}^{n-1}|D_\lambda^+T_{j,k}|^2\le\int_0^1|\mathcal T_j'|^2\,dx .
	\]
	By \eqref{eq:tangent-formula},
	\(|\mathcal T_j'(x)|\le\varepsilon^{-2}\sum_\nu g((x-\xi_\nu)/\varepsilon)\)
	with \(g:=|Q''|\), and by \eqref{eq:Qm-tail} with \(a=2\), together with the
	boundedness of \(Q''\) on \([-1,1]\), we have
	\(g(y)\le C_mP(|y|)e^{-\sqrt2|y|}\), where \(P=\mathscr P_m\). By
	\eqref{eq:tail-sum-bounded} the sum over \(\nu\) is bounded by \(C_m\); hence,
	since every interval of length \(2\) contains \(2N\) centres,
	\[
	\int_0^1|\mathcal T_j'|^2\,dx\le C_m\varepsilon^{-4}\int_0^1\sum_\nu
	g\Bigl(\frac{x-\xi_\nu}\varepsilon\Bigr)\,dx
	\le C_m\varepsilon^{-4}\cdot2N\varepsilon\int_\R g\,dy
	\le C_m\varepsilon^{-3}.
	\]
	Therefore \(\varepsilon^2\lambda\sum_k|D_\lambda^+T_{j,k}|^2\le C_m\varepsilon^{-1}\),
	and \eqref{sec5:eq:tangent-energy} follows. The second assertion follows by
	integrating along the segment:
	\[
	W_{\lambda,m}^{\bg}-W_{\lambda,m}^{\bg'}
	=\int_0^1\sum_{j}(g_j-g'_j)\,T_j^{\bg'+\theta(\bg-\bg')}\,d\theta .
	\qedhere
	\]
\end{proof}

The next lemma is a version of Theorem~\ref{thm:train-dynamics} on a
bounded time interval, for configurations whose gaps are all large on the
inner scale. The point is that the constants do not depend on the length
\(T\) of the interval, which enters only through the quantity \(\bar\omega\).

\begin{lemma}[Persistence on bounded time intervals]\label{sec5:lem:bounded-time}
	Fix \(m\) and \(N'\ge1\). There are \(\varkappa^\ast_m>0\) and \(C_m\) with the
	following property. For every \(T>0\) there are \(D_T\ge1\) and
	\(\eta_T\in(0,1]\) such that, if \(\eta\le\eta_T\), if
	\(\bg_0\in\R^{N'}\) is ordered with \(L_*(\bg_0)\ge D\ge D_T\), and if \(z\)
	is a solution of \eqref{eq:lattice-flow} on \([t_0,t_0+T]\) with
	\[
	\|z(t_0)-W_{\lambda,m}^{\bg_0}\|_{E,\varepsilon}\le\varkappa\,\varepsilon^{1/2},
	\qquad\varkappa\le\varkappa^\ast_m,
	\]
	then for every \(t\in[t_0,t_0+T]\)
	\[
	z(t)=W_{\lambda,m}^{\bg(t)}+w(t),\qquad
	\langle w(t),T_j^{\bg(t)}\rangle_\lambda=0\quad(1\le j\le N'),
	\]
	with \(\bg\) of class \(C^1\), and
	\begin{equation}\label{sec5:eq:bounded-time}
		|\bg(t)-\bg_0|\le C_m(\varkappa+\bar\omega)\varepsilon,\qquad
		\|w(t)\|_{E,\varepsilon}\le C_m(\varkappa+\bar\omega)\varepsilon^{1/2},\qquad
		\norminf{w(t)}\le C_m(\varkappa+\bar\omega),
	\end{equation}
	where \(\bar\omega=\bar\omega(T,D,\eta)\) tends to \(0\) as \(D\to\infty\) and
	\(\eta\to0\), for every fixed \(T\).
\end{lemma}

\begin{proof}
	Let \(\rho':=\rho_m/2\), with \(\rho_m\) so small that
	Theorems~\ref{thm:train-tube} and~\ref{thm:train-dynamics} apply on
	\(\Omega_{\rho'}\), and let \(\delta_m\) be an admissible value of the
	parameter \(\delta\) in Theorem~\ref{thm:train-dynamics}. In this proof
	\(C\) denotes a constant depending only on \(m\) and \(N'\). We take
	\(D_T\ge3+2/\rho_m\); then every \(\bg\) with \(|\bg-\bg_0|\le\varepsilon\) has
	\(L_*(\bg)\ge D-2\) and belongs to \(\Omega_{\rho'}\). Let us set
	\[
	\omega_\ast:=\eta^{2m+2}+\sup_{\ell\ge D-2}
	\bigl\{\mathscr P_m(\ell)^2(1+\ell)^{1/2}+(1+\ell)^m\bigr\}e^{-\sqrt2\ell},
	\qquad\bar\omega:=(1+T)\,\omega_\ast .
	\]
	Clearly \(\omega_\ast\to0\) as \(D\to\infty\) and \(\eta\to0\), and we may assume
	\(\omega_\ast\le1\).

	\emph{Initial coordinates.} By Lemma~\ref{lem:max-agmon},
	\(\norminf{z(t_0)-W_{\lambda,m}^{\bg_0}}\le C\varkappa\), which is smaller than
	\(\varsigma_m\) if \(\varkappa^\ast_m\) is small. Theorem~\ref{thm:train-tube} gives
	\(\bg(t_0)\) and \(w(t_0)\) with \(|\bg(t_0)-\bg_0|\le C\varkappa\varepsilon\), and,
	by Lemma~\ref{sec5:lem:tangent-energy},
	\[
	\|w(t_0)\|_{E,\varepsilon}\le\varkappa\varepsilon^{1/2}
	+\|W_{\lambda,m}^{\bg_0}-W_{\lambda,m}^{\bg(t_0)}\|_{E,\varepsilon}
	\le C\varkappa\,\varepsilon^{1/2}.
	\]

	\emph{Continuity argument.} Let \(\tau\) be the supremum of the times
	\(t\in[t_0,t_0+T]\) such that on \([t_0,t]\) the decomposition exists, with
	\(C^1\) coordinates, and
	\[
	|\bg-\bg_0|\le\varepsilon,\qquad
	\|w\|_{E,\varepsilon}\le\delta_m\varepsilon^{1/2}.
	\]
	On \([t_0,\tau)\) Theorem~\ref{thm:train-dynamics} applies, and the quantity
	\(\Xi_t\) defined there is bounded by \(\omega_\ast\), since all the gaps are at
	least \(\varepsilon(D-2)\) and the functions in the definition of
	\(\omega_\ast\) are nonincreasing for large arguments (property \textup{(M)}).
	Hence \eqref{eq:train-squeezing} gives
	\begin{equation}\label{sec5:eq:bt-decay}
		\|w(t)\|_{E,\varepsilon}^2\le C e^{-c_m(t-t_0)}\varkappa^2\varepsilon
		+C\varepsilon\,\omega_\ast^2 .
	\end{equation}
	We now estimate the velocity. By \eqref{eq:crude-velocity}, using
	Lemma~\ref{lem:max-agmon} to bound \(\norminf{w}^2\le C\varepsilon^{-1}
	\|w\|_{E,\varepsilon}^2\) and \eqref{sec5:eq:bt-decay},
	\[
	|\dot{\bg}|\le C\varepsilon\bigl\{\omega_\ast+e^{-c_m(t-t_0)}\varkappa^2
	+\omega_\ast^2+\omega_\ast(\varkappa+\omega_\ast)\bigr\}.
	\]
	Integrating over \([t_0,t]\), and using \(\varkappa,\omega_\ast\le1\), we get
	\(|\bg(t)-\bg(t_0)|\le C\varepsilon\{\varkappa^2+(1+T)\omega_\ast\}\), and therefore
	\(|\bg(t)-\bg_0|\le C\varepsilon(\varkappa+\bar\omega)\). If \(\varkappa^\ast_m\) is small,
	\(D_T\) is large and \(\eta_T\) is small, depending on \(T\), the right-hand
	sides of this inequality and of \eqref{sec5:eq:bt-decay} are smaller than
	\(\varepsilon/2\) and \(\delta_m^2\varepsilon/4\), respectively, and
	\(\norminf{w}\le C(\varkappa+\bar\omega)<\varsigma_m/2\). By
	Remark~\ref{rem:continuation} the decomposition extends beyond \(\tau\) if
	\(\tau<t_0+T\), and by continuity the two inequalities which define \(\tau\)
	still hold in a right neighbourhood of \(\tau\). Hence \(\tau=t_0+T\), and
	\eqref{sec5:eq:bounded-time} holds. Note that the constant \(C_m\) in
	\eqref{sec5:eq:bounded-time} does not depend on \(T\).
\end{proof}

We are now in a position to state and prove the main result of this
section.

\begin{theorem}[Annihilation of a dominant pair and re-entry]
	\label{sec5:thm:reentry}
	Assume the hypotheses of Theorem~\ref{thm:general-K-final}\textup{(iii)},
	with \(M\ge M_0\) and \(\rho_0\) as in Lemma~\ref{sec5:lem:state}, and let \(N'\ge1\), \(\bh'_0\) and \(s'\) be defined as
	above. For every \(\delta_*\in(0,\delta_{0,m}(N')]\), where
	\(\delta_{0,m}(N')\) is the constant of Theorem~\ref{thm:general-K-final} for
	\(N'\) layers, there is \(\rho_*\in(0,\min\{\rho_0,\frac14\}]\), depending only on
	\(\delta_*\), \(m\), \(N\) and \(M\), such
	that, for every \(\rho\in(0,\rho_*]\), there is \(T_*=T_*(\rho,\delta_*)\),
	independent of \(\varepsilon\) and \(\lambda\), with the following property.
	For \(\varepsilon\) small enough there are a time
	\(t_2\in[T_\rho,T_\rho+T_*]\) and a vector \(\bh''\in\R^{N'}\) such that
	\begin{equation}\label{sec5:eq:reentry}
		s'u(t_2)=W_{\lambda,m}^{\bh''}+v'',\qquad
		\langle v'',T_j^{\bh''}\rangle_\lambda=0\quad(1\le j\le N'),
	\end{equation}
	and
	\begin{equation}\label{sec5:eq:reentry-bounds}
		\|v''\|_{E,\varepsilon}\le\delta_*\,\varepsilon^{1/2},\qquad
		|\bh''-\bh'_0|\le\delta_*\,\varepsilon .
	\end{equation}
	In particular \(L_*(\bh'')\ge D_\varepsilon-2\to\infty\). Consequently, if
	\(b_*(\bh'')\ge\varepsilon^{K'}\) for some \(K'>0\) with
	\((2m+2)\alpha>K'\), then the solution \(s'u\), with \(t_2\) as initial
	time, satisfies the hypotheses of Theorem~\ref{thm:general-K-final} with
	\(N'\) layers and with \(K'\) in place of \(K\).
\end{theorem}

\begin{proof}
	We write \(W:=W_{\lambda,m}^{\bh}\) and \(W':=s'W_{\lambda,m}^{\bh'_0}\), and
	we denote by \(B\) the sample of \(\mathcal B\), so that \(W=W'+sB\) by
	Lemma~\ref{sec5:lem:remove}. Let \(U:=su\); since \(f\) is odd, \(U\) solves
	\eqref{eq:lattice-flow}, and
	\begin{equation}\label{sec5:eq:U0}
		U(t_0)=sW'+B+sv .
	\end{equation}
	In this way the colliding pair always appears as a positive bump \(B\) on
	top of the profile \(sW'\), whose phase near the points of \(\mathcal A\) is
	\(-1\). In the following, \(C\) denotes a constant depending only on \(m\),
	\(N\) and \(M\), and \(o(1)\) a quantity which tends to \(0\) as
	\(\varepsilon\to0\), for fixed \(\rho\). We also recall from
	Lemma~\ref{sec5:lem:state} the numbers \(\varkappa_1(\varepsilon)\) and
	\(D_\varepsilon\). The points of \(\mathcal A\) are at mutual distance at least
	\(D_\varepsilon\varepsilon\), and every centre which is not an endpoint of a
	gap of the family is at distance at least \(D_\varepsilon\varepsilon\) from
	\(\mathcal A\), because these distances are bounded from below by gaps
	\(\ell_k\) with \(k\ne i\).

	\emph{Step 0: choice of the constants.} We choose the parameters in the
	following order. Let \(C_*\ge1\) be larger than the constants \(C\) which
	appear in Steps~2,~3,~5 and~6 below; we stress that they depend
	only on \(m\), \(N\) and \(M\). We fix \(\delta_2>0\) with
	\(C_*\delta_2\le\min\{\delta_*/8,\varsigma_m/4\}\). Then we choose \(\rho_*\le\min\{\rho_0,\frac14\}\) so
	small that, for \(\rho\le\rho_*\),
	\begin{equation}\label{sec5:eq:rho-star}
		\bar\varkappa(\rho)<\tfrac1{120},\qquad
		\bar\varkappa_4(\rho)<\varkappa^\ast_m,\qquad
		C_*\bar\varkappa_4(\rho)\le\min\Bigl\{\frac{\delta_*}8,\frac{\varsigma_m}4,
		\frac1{12}\Bigr\},
	\end{equation}
	where \(\bar\varkappa_4(\rho)\to0\) is the function
	defined in \eqref{sec5:eq:kappa4} below. We fix \(\rho\le\rho_*\). Next we let
	\(T_c\) be the time given by Theorem~\ref{sec5:thm:step} with \(L=1/\rho\)
	and \(\delta=\frac1{12}\), we choose \(T_{\rm dec}\) as in Step~5 and we set
	\(T_{\max}:=T_c+T_{\rm dec}+1\). All these choices are made before letting
	\(\varepsilon\to0\); only at the end do we take \(\varepsilon\) so small that
	\(D_\varepsilon\) is larger, and \(\eta\) smaller, than the thresholds of
	Theorem~\ref{sec5:thm:step} and of Lemma~\ref{sec5:lem:bounded-time}
	relative to the horizon \(T_{\max}\), and that all the quantities denoted
	by \(o(1)\) are small. The quantities which depend on \(T_{\max}\) are
	only two: the quantity \(\bar\omega=(1+T_{\max})\,\omega_\ast(D_\varepsilon,\eta)\) of
	Lemma~\ref{sec5:lem:bounded-time}, and the bound
	\(\varepsilon^{-1}\lambda\sum_{k\notin\mathcal K}Z_k^2\le
	Ce^{2K_0T_{\max}+4L-D_\varepsilon/2}\) of Step~4\textup{(d)}; for fixed \(T_{\max}\)
	and \(L\) both tend to zero as \(\varepsilon\to0\), since \(D_\varepsilon\to\infty\)
	and \(\eta\to0\). On the other hand, the constant \(C\) which determines
	\(T_{\rm dec}\) in Step~5 comes from \(\|Z(t_0)\|_\lambda^2\le CL\varepsilon\) and from
	the growth \(e^{2T_c}\), and does not depend on \(T_{\max}\). Finally, the
	constants \(\varsigma_m\), \(\varkappa^\ast_m\) and \(\rho_m\) of
	Theorem~\ref{thm:train-tube} and Lemma~\ref{sec5:lem:bounded-time} are
	those relative to \(N'\) layers.

	\emph{Step 1: two properties of the bump.} Let us write \(P=\mathscr P_m\).
	Since \(Q'=q'+\sum_{r=1}^m\eta^{2r}q_r'\), with \(q'>0\) and \(q_r'\)
	bounded, \(Q\) is increasing on \([-3L,3L]\) for \(\eta\) small, depending
	on \(L\). Hence
	\[
	\Theta_L\ge0\qquad\text{on }[-2L,2L].
	\]
	Moreover, by \eqref{eq:Qm-tail}, since \(L\ge4\), for \(|y|\ge L-1\) we have
	\begin{equation}\label{sec5:eq:Theta-tail}
		|\Theta_L(y)|+|\Theta_L'(y)|\le C\,P(|y|)\,e^{-\sqrt2(|y|-L/2)} .
	\end{equation}
	Here we used that \(P(2y+1)\le2^mP(y)\) for \(y\ge0\).
	Finally, since \(|Q|\le1+C\eta^2\) on \(\R\) by \eqref{eq:Qm} and
	\eqref{eq:qr-tail}, we have \(|\Theta_L|\le2+C\eta^2\).

	\emph{Step 2: the auxiliary datum.} Let \(\phi_0\in C^\infty(\R)\) be even,
	with \(0\le\phi_0\le1\), \(\phi_0=1\) on \([-1,1]\), \(\phi_0=0\) outside
	\([-2,2]\) and \(|\phi_0'|\le2\), and let \(\phi\) be the sample of
	\[
	\sum_{a\in\mathcal A}\phi_0\Bigl(\frac{x-a}{L\varepsilon}\Bigr);
	\]
	the supports of the terms are disjoint for \(\varepsilon\) small, since
	\(D_\varepsilon>4L\). We remove the pair from the initial datum by setting
	\[
	\varkappa_3:=\max\bigl\{(sv_k+B_k)^-:\ \phi_k>0\bigr\},\qquad
	\underline U^0:=U(t_0)-\phi\,\bigl(U(t_0)-sW'+\varkappa_3\bigr).
	\]
	By \eqref{sec5:eq:U0} we have \(U(t_0)-sW'=sv+B\), so that
	\(\phi\,(U(t_0)-sW'+\varkappa_3)\ge0\), and therefore
	\begin{equation}\label{sec5:eq:order0}
		\underline U^0\le U(t_0),\qquad
		\underline U^0-sW'=(1-\phi)(sv+B)-\varkappa_3\phi .
	\end{equation}
	Let us estimate \(\varkappa_3\). If \(\phi_k>0\), then \(|x_k-a|\le2L\varepsilon\)
	for exactly one \(a\in\mathcal A\); the corresponding term of \(\mathcal B\)
	is nonnegative by Step~1, while the other terms are \(o(1)\) by
	\eqref{sec5:eq:Theta-tail} and the geometric summation \textup{(G)}. Hence
	\(\varkappa_3\le\norminf v+o(1)\le\varkappa_1+o(1)\).

	Next we estimate \(\underline U^0-sW'\) in the energy norm, term by term.
	For the first term, by the discrete product rule
	\(D_\lambda^+(\phi z)_k=\phi_{k+1}D_\lambda^+z_k+z_kD_\lambda^+\phi_k\) and
	the bound \(\varepsilon|D_\lambda^+\phi|\le2/L\le2\),
	\[
	\|(1-\phi)v\|_{E,\varepsilon}\le C\|v\|_{E,\varepsilon}\le C\varkappa_1\varepsilon^{1/2}.
	\]
	For the last term, at most three points of \(\mathcal A\) are at distance
	less than \(2L\varepsilon\) from \([0,1]\), and each term of \(\phi\) is
	supported on at most \(4L/\eta+1\) nodes; therefore
	\[
	\|\phi\|_\lambda^2\le CL\varepsilon,\qquad
	\varepsilon^2\lambda\sum_k|D_\lambda^+\phi_k|^2\le\frac{C\varepsilon}L ,
	\qquad\text{so that}\qquad
	\|\varkappa_3\phi\|_{E,\varepsilon}\le CL^{1/2}\varkappa_3\,\varepsilon^{1/2}.
	\]
	For the middle term, \((1-\phi)B\) vanishes at the nodes with
	\(\operatorname{dist}(x_k,\mathcal A)\le L\varepsilon\); at the other nodes, and
	on the bonds joining them, \eqref{sec5:eq:Theta-tail} together with the
	sampling property \textup{(S)} and \textup{(G)} gives the bound below. On
	a bond between a node where \(\phi=1\) and a node where \(\phi<1\) we use
	the product rule
	\(D_\lambda^+((1-\phi)B)_k=(1-\phi_{k+1})D_\lambda^+B_k-B_kD_\lambda^+\phi_k\),
	together with \(\varepsilon|D_\lambda^+\phi|\le2/L\) and
	\eqref{sec5:eq:Theta-tail}, which applies there since such a bond lies at
	distance at least \(L\varepsilon-\lambda\ge(L-1)\varepsilon\) from
	\(\mathcal A\). We obtain
	\[
	\|(1-\phi)B\|_{E,\varepsilon}^2\le C\varepsilon
	\int_{|y|\ge L-1}P(|y|)^2e^{-2\sqrt2(|y|-L/2)}\,dy
	\le C\varepsilon P(L)^2e^{-\sqrt2L}.
	\]
	Collecting the three estimates and using \(\varkappa_3\le\varkappa_1+o(1)\),
	we have proved that
	\begin{equation}\label{sec5:eq:kappa4}
		\|\underline U^0-sW'\|_{E,\varepsilon}\le\varkappa_4\,\varepsilon^{1/2},
		\qquad
		\varkappa_4:=C\bigl\{\varkappa_1+P(L)e^{-L/\sqrt2}
		+L^{1/2}(\varkappa_1+o(1))\bigr\}.
	\end{equation}
	By Lemma~\ref{sec5:lem:state}\textup{(ii)}, and since \(P(L)\to1\) as
	\(\eta\to0\),
	\[
	\limsup_{\varepsilon\to0}\varkappa_4\le\bar\varkappa_4(\rho):=
	C\bigl\{(1+L^{1/2})\,\bar\varkappa(\rho)+e^{-L/\sqrt2}\bigr\},
	\qquad L=\frac1\rho ,
	\]
	and \(\bar\varkappa_4(\rho)\to0\) as \(\rho\to0\). Finally,
	\(-2\le\underline U^0\le2\), because at each node \(\underline U^0\) is a
	convex combination of \(U(t_0)\) and of \(sW'-\varkappa_3\), and both lie in
	\([-2,2]\). Indeed, \(|U(t_0)|\le\|\mathcal W_{\lambda,0}^{\bh}\|_\infty+\varkappa_2
	\le1+9Ne^{-\sqrt2D_\varepsilon/2}+\varkappa_2\le\frac32\) by
	\eqref{sec5:eq:state-W0} and Lemma~\ref{sec5:lem:local}\textup{(v)},
	and \(|sW'|=|W_{\lambda,m}^{\bh'_0}|\le1+C\eta^2+o(1)\) by
	Lemma~\ref{sec5:lem:Wm-W0} and by Lemma~\ref{sec5:lem:local}\textup{(i)} and
	\textup{(ii)}, whose proofs do not use the colliding pair, applied to \(\bh'_0\), whose gaps are all
	larger than \(D_\varepsilon\varepsilon\); since \(\varkappa_3\le\varkappa_1+o(1)\),
	we get \(|sW'-\varkappa_3|\le2\) for \(\varepsilon\) small.

	\emph{Step 3: the auxiliary solution.} Let \(\underline U\) be the solution
	of \eqref{eq:lattice-flow} with \(\underline U(t_0)=\underline U^0\). By
	\eqref{sec5:eq:order0} and Corollary~\ref{sec5:cor:comparison},
	\begin{equation}\label{sec5:eq:order}
		\underline U(t)\le U(t)\qquad(t\ge t_0).
	\end{equation}
	Comparing with the constant solutions \(\pm\zeta_{-1}\), which start at
	\(\pm2\) and stay in \([-2,2]\), we also get \(-2\le\underline U\le U\le2\).
	Since \(f\) is odd, the function \(ss'\underline U\) is a solution as well,
	and
	\[
	ss'\underline U^0-W_{\lambda,m}^{\bh'_0}=ss'\bigl(\underline U^0-sW'\bigr).
	\]
	Moreover \(L_*(\bh'_0)\ge D_\varepsilon\), since every gap of \(\bh'_0\)
	contains a gap \(\ell_k\) with \(k\ne i\). By \eqref{sec5:eq:kappa4},
	\eqref{sec5:eq:rho-star} and Lemma~\ref{sec5:lem:bounded-time}, applied with
	\(N'\) layers, \(z=ss'\underline U\), \(\bg_0=\bh'_0\), \(D=D_\varepsilon\) and
	\(T=T_{\max}\), for \(\varepsilon\) small we have, on \([t_0,t_0+T_{\max}]\),
	\begin{equation}\label{sec5:eq:aux}
		ss'\underline U(t)=W_{\lambda,m}^{\bg(t)}+w(t),\qquad
		|\bg(t)-\bh'_0|\le C(\varkappa_4+o(1))\varepsilon,\qquad
		\|w(t)\|_{E,\varepsilon}\le C(\varkappa_4+o(1))\varepsilon^{1/2},
	\end{equation}
	with \(w(t)\) orthogonal to the tangents and
	\(\norminf{w(t)}\le C(\varkappa_4+o(1))\).

	\emph{Step 4: the difference of the two solutions.} Let
	\(Z:=U-\underline U\). By \eqref{sec5:eq:order} and Step~3 we have
	\(0\le Z\le4\), and
	\begin{equation}\label{sec5:eq:Z}
		\dot Z_k=\varepsilon^2(\Dl Z)_k-c_kZ_k,\qquad
		c_k:=\int_0^1f'(\underline U_k+\theta Z_k)\,d\theta\ge-1 .
	\end{equation}
	The initial datum \(Z(t_0)=\phi\,(U(t_0)-sW'+\varkappa_3)=\phi\,(B+sv+\varkappa_3)\)
	vanishes at the nodes with \(\operatorname{dist}(x_k,\mathcal A)>2L\varepsilon\).
	Moreover \(0\le B+sv+\varkappa_3\le2+C\eta^2+o(1)+2\varkappa_1\le4\) on the
	support of \(\phi\), by Step~1, so that
	\(\|Z(t_0)\|_\lambda^2\le16\|\phi\|_\lambda^2\le CL\varepsilon\). Multiplying
	\eqref{sec5:eq:Z} by \(\lambda Z_k\), summing over \(k\) and using
	Lemma~\ref{lem:sbp}, we get the energy identity
	\begin{equation}\label{sec5:eq:Z-energy}
		\frac d{dt}\|Z\|_\lambda^2+2\varepsilon^2\lambda\sum_{k=1}^{n-1}
		|D_\lambda^+Z_k|^2=-2\lambda\sum_{k=1}^nc_kZ_k^2 .
	\end{equation}

	\emph{(a) A crude bound.} Since \(c_k\ge-1\), \eqref{sec5:eq:Z-energy} gives
	\[
	\|Z(t)\|_\lambda^2\le e^{2(t-t_0)}\|Z(t_0)\|_\lambda^2
	\le CL\varepsilon\,e^{2(t-t_0)} .
	\]

	\emph{(b) Localization.} The reflected function \(\tilde Z\) satisfies
	\eqref{sec5:eq:Z} on \(\Z\). Let \(x_j\) be a node with
	\(d_j:=\operatorname{dist}(x_j,\mathcal A)/\varepsilon>2L+1\), and let
	\(I:=\{k:\ |x_k-x_j|\le(d_j-2L-1)\varepsilon\}\). Then \(\tilde Z(t_0)=0\) on
	\(I\), and \(\tilde Z\le4\) everywhere. Lemma~\ref{sec5:lem:localization},
	with \(\Gamma=4\) and \(R=d_j-2L-1\), gives
	\begin{equation}\label{sec5:eq:Z-local}
		Z_j(t)\le8\,e^{K_0(t-t_0)}e^{2L+1}e^{-d_j}
		\qquad(t_0\le t\le t_0+T_{\max}).
	\end{equation}

	\emph{(c) The pair disappears.} We apply Theorem~\ref{sec5:thm:step} to
	\(u\) at the time \(t_0=T_\rho\), with \(L=1/\rho\),
	\(\delta=\frac1{12}\) and horizon \(T_{\max}\). Its assumptions are
	satisfied for \(\varepsilon\) small: \eqref{sec5:eq:Q1} holds with
	\(R=D_\varepsilon\) by Lemma~\ref{sec5:lem:state}\textup{(i)}, and
	\eqref{sec5:eq:Q2} holds by \eqref{sec5:eq:state-W0} and the first condition
	in \eqref{sec5:eq:rho-star}. Let \(x_k\) be a node with
	\(\operatorname{dist}(x_k,\mathcal A)\le D_\varepsilon\varepsilon/4\), say
	\(|x_k-a|\le D_\varepsilon\varepsilon/4\) with \(a\in\mathcal A\). The point
	\(a\) is the midpoint of a colliding pair, whose outer phase is \(-s\), and
	the surviving centres are at distance at least \(D_\varepsilon\varepsilon/2\)
	from \(x_k\), which is larger than \(\varepsilon R/8\) with \(R=D_\varepsilon\).
	Hence \(x_k\) is admissible in the sense of Theorem~\ref{sec5:thm:step}, and
	\eqref{sec5:eq:step-conclusion} gives
	\[
	|U_k(t)-s\,\mathcal W^\natural(x_k)|\le\frac1{12}
	\qquad(t_0+T_c\le t\le t_0+T_{\max}).
	\]
	By
	Lemma~\ref{sec5:lem:local}\textup{(iii)} and (i),
	\[
	s\,\mathcal W^\natural(x_k)\le-1+9N\,e^{-\sqrt2D_\varepsilon/2}=-1+o(1).
	\]
	Hence, for \(\varepsilon\) small,
	\begin{equation}\label{sec5:eq:pair-gone}
		U_k(t)\le-\frac56\qquad\text{for }t_0+T_c\le t\le t_0+T_{\max}
		\text{ and }\operatorname{dist}(x_k,\mathcal A)\le\tfrac14D_\varepsilon\varepsilon .
	\end{equation}

	\emph{(d) Decay.} Let \(t_1:=t_0+T_c\), and let \(\mathcal K\) be the set of
	the nodes \(k\in\{1,\dots,n\}\) with
	\(\operatorname{dist}(x_k,\mathcal A)\le\frac14D_\varepsilon\varepsilon\). We
	claim that \(c_k\ge1\) on \(\mathcal K\) for \(t\in[t_1,t_0+T_{\max}]\).
	Indeed, let \(k\in\mathcal K\). By \eqref{sec5:eq:order} and
	\eqref{sec5:eq:pair-gone}, \(\underline U_k(t)\le U_k(t)\le-\frac56\) for
	\(t\in[t_1,t_0+T_{\max}]\), so that every value
	\(\underline U_k+\theta Z_k\), \(\theta\in[0,1]\), lies between \(\underline U_k\)
	and \(U_k\) and is therefore at most \(-\frac56\). Since \(f'(\sigma)=3\sigma^2-1\ge
	3(\frac56)^2-1=\frac{13}{12}\) for \(\sigma\le-\frac56\), we obtain \(c_k\ge\frac{13}{12}\ge1\),
	as claimed. Note that no lower bound on \(\underline U_k\) is needed here. Splitting
	the sum in \eqref{sec5:eq:Z-energy} into the nodes of \(\mathcal K\) and the
	other ones, and using \(c_k\ge-1\) on the latter, we obtain
	\[
	\frac d{dt}\|Z\|_\lambda^2+2\varepsilon^2\lambda\sum_k|D_\lambda^+Z_k|^2
	+2\|Z\|_\lambda^2\le4\lambda\sum_{k\notin\mathcal K}Z_k^2 .
	\]
	The right-hand side is small by \eqref{sec5:eq:Z-local}. Indeed, the
	function \(x\mapsto\operatorname{dist}(x,\mathcal A)\) is piecewise affine
	on \([0,1]\), with slopes \(\pm1\) and a bounded number of pieces, so that
	for every \(r\ge0\) at most \(C\) nodes satisfy \(r\le d_k<r+\eta\).
	Therefore
	\[
	\lambda\sum_{k\notin\mathcal K}Z_k^2
	\le C e^{2K_0T_{\max}}e^{4L}\,\varepsilon\,\eta
	\sum_{j\ge0}e^{-2(D_\varepsilon/4+j\eta)}
	\le C e^{2K_0T_{\max}}e^{4L}e^{-D_\varepsilon/2}\,\varepsilon
	=o(1)\,\varepsilon ,
	\]
	where we used that \(\eta\sum_{j\ge0}e^{-2j\eta}\le C\) for \(\eta\le1\). By
	(a), \(\|Z(t_1)\|_\lambda^2\le CL\varepsilon e^{2T_c}\). Integrating the
	differential inequality, we conclude that for \(t\in[t_1,t_0+T_{\max}]\)
	\begin{equation}\label{sec5:eq:Z-decay}
		\|Z(t)\|_\lambda^2\le CLe^{2T_c}e^{-2(t-t_1)}\varepsilon+o(1)\varepsilon,
		\qquad
		2\varepsilon^2\int_t^{t+1}\lambda\sum_k|D_\lambda^+Z_k|^2\,d\tau
		\le\|Z(t)\|_\lambda^2+o(1)\varepsilon ,
	\end{equation}
	the second inequality holding for \(t+1\le t_0+T_{\max}\).

	\emph{Step 5: choice of the time.} We choose \(T_{\rm dec}=T_{\rm dec}(\rho,\delta_2)\) such
	that \(CLe^{2T_c}e^{-2T_{\rm dec}}\le\delta_2^2\), where \(C\) is the constant in
	\eqref{sec5:eq:Z-decay}. Then, by \eqref{sec5:eq:Z-decay}, for \(\varepsilon\)
	small we have \(\|Z(t)\|_\lambda^2\le2\delta_2^2\varepsilon\) on
	\([t_1+T_{\rm dec},t_1+T_{\rm dec}+1]\), and the second inequality in
	\eqref{sec5:eq:Z-decay}, with \(t=t_1+T_{\rm dec}\), shows that there is \(t_2\) in
	this interval with
	\(\varepsilon^2\lambda\sum_k|D_\lambda^+Z_k(t_2)|^2\le2\delta_2^2\varepsilon\).
	Hence
	\begin{equation}\label{sec5:eq:Z-final}
		\|Z(t_2)\|_{E,\varepsilon}\le2\delta_2\,\varepsilon^{1/2},
		\qquad\norminf{Z(t_2)}\le C\delta_2 ,
	\end{equation}
	the second bound following from Lemma~\ref{lem:max-agmon}. Note that
	\(t_2\le t_0+T_c+T_{\rm dec}+1=t_0+T_{\max}\).

	\emph{Step 6: re-entry.} Since \(s'u=ss'U=ss'\underline U+ss'Z\), by
	\eqref{sec5:eq:aux} and \eqref{sec5:eq:Z-final} we have
	\[
	\|s'u(t_2)-W_{\lambda,m}^{\bg(t_2)}\|_{E,\varepsilon}
	\le C(\varkappa_4+\delta_2+o(1))\varepsilon^{1/2},
	\qquad
	\norminf{s'u(t_2)-W_{\lambda,m}^{\bg(t_2)}}\le C(\varkappa_4+\delta_2+o(1)).
	\]
	By Step~0 the right-hand side of the second inequality is smaller than
	\(\varsigma_m\) for \(\varepsilon\) small. Theorem~\ref{thm:train-tube}, applied
	with \(N'\) layers and \(\bh_0=\bg(t_2)\), gives \(\bh''\) and \(v''\)
	satisfying \eqref{sec5:eq:reentry}, with
	\(|\bh''-\bg(t_2)|\le C(\varkappa_4+\delta_2+o(1))\varepsilon\). By
	Lemma~\ref{sec5:lem:tangent-energy},
	\[
	\|v''\|_{E,\varepsilon}\le
	\|s'u(t_2)-W_{\lambda,m}^{\bg(t_2)}\|_{E,\varepsilon}
	+\|W_{\lambda,m}^{\bg(t_2)}-W_{\lambda,m}^{\bh''}\|_{E,\varepsilon}
	\le C(\varkappa_4+\delta_2+o(1))\varepsilon^{1/2},
	\]
	and \(|\bh''-\bh'_0|\le C(\varkappa_4+\delta_2+o(1))\varepsilon\) by
	\eqref{sec5:eq:aux}. By the choice of \(\delta_2\) and \(\rho_*\) in Step~0,
	the right-hand sides are bounded by
	\((\delta_*/8+\delta_*/8+o(1))\varepsilon^{1/2}\) and
	\((\delta_*/8+\delta_*/8+o(1))\varepsilon\), respectively; this proves
	\eqref{sec5:eq:reentry-bounds} for \(\varepsilon\) small, with
	\(T_*:=T_{\max}\), which depends only on \(\rho\) and \(\delta_*\). The gaps
	of \(\bh''\) differ from those of \(\bh'_0\) by at most \(2\delta_*\varepsilon\), and
	therefore \(L_*(\bh'')\ge D_\varepsilon-2\delta_*\). The last assertion of the theorem
	is a restatement of the hypotheses of Theorem~\ref{thm:general-K-final},
	since \(\delta_*\le\delta_{0,m}(N')\).
\end{proof}

\begin{remark}[What is not covered]\label{sec5:rem:scope}
	Theorem~\ref{sec5:thm:reentry} only requires the dominance
	\eqref{eq:dominant-gap} with a fixed ratio \(M\), and the time needed to
	return close to the profiles with \(N'\) layers does not depend on \(\varepsilon\). To restart
	Theorem~\ref{thm:general-K-final} one still needs the algebraic lower bound
	\(b_*(\bh'')\ge\varepsilon^{K'}\), that is, a smallest gap of order at most
	\(\varepsilon\log(1/\varepsilon)\); interactions between layers at distance
	of order one are smaller than every power of \(\varepsilon\), and are outside
	the scope of Theorem~\ref{thm:general-K-final}. The cascade can therefore
	be followed as long as each new configuration has a dominant gap and an
	algebraic interaction whose exponent \(K'\) satisfies \((2m+2)\alpha>K'\);
	since \(m\) is fixed at the beginning, the number of steps must be fixed in
	advance; the reason is that at each step the smallness of \(\varepsilon\)
	required depends on the constants of that step (\(\rho\), \(M\),
	\(\delta_*\), \(K'\)), and a common threshold exists only for finitely many
	steps. Simultaneous collisions, clusters of three or more layers, and
	configurations without a dominant gap are not treated; for the continuum
	equation on the line they are described in \cite[Section~7]{Chen2004}.

	For the reader's convenience we also record the gaps of \(\bh'_0\). Writing
	\(\ell_k=\ell_k(T_\rho)\), the removal of the first layer (\(i=1\)) produces
	the new first gap \(\ell_1+2\ell_2\), and the removal of the last one
	(\(i=N+1\)) the new last gap \(\ell_{N+1}+2\ell_N\). For an interior pair
	with \(3\le i\le N-1\) the new gap is \(\ell_{i-1}+\ell_i+\ell_{i+1}\), while
	for \(i=2\) the new first gap is \(\ell_1+2\ell_2+2\ell_3\) and for \(i=N\)
	the new last gap is \(\ell_{N+1}+2\ell_N+2\ell_{N-1}\). All the other gaps
	are unchanged. In all cases \(L_*(\bh'_0)\ge D_\varepsilon\).
\end{remark}

	\section{Stable pinned patterns at a fixed ratio between lattice spacing and layer width}\label{section6}
	We now turn to the regime in which the lattice spacing is comparable
	to the width of the layers, so that \(\eta=\lambda/\eps\) need not tend
	to zero.
	For the nearest-neighbour discrete Allen--Cahn equation with the
	symmetric quartic potential and Neumann boundary conditions,
	we give a self-contained proof of an explicit pinning theorem under the sufficient condition
	\(\eta>3\).
	Every prescribed nodal sign pattern determines a rectangle \(K_s\) containing
	exactly one equilibrium. This rectangle is positively invariant, and
	every solution starting in it retains its nodal signs and converges
	exponentially to that equilibrium, at a rate independent of the
	number of nodes.
	
	In particular, for every fixed \(\eta>3\), for instance \(\lambda=4\eps\),
	there are stable stationary configurations with exactly two layers
	separated by
	\[
	c\eps\log(1/\eps)+O(\eps)
	\]
	for any prescribed \(c>0\).
	These configurations show that the condition
	\(\lambda=O(\eps)\), even when combined with a logarithmic
	separation of the layers, does not suffice to recover the attractive motion
	predicted by the continuum Carr--Pego law. They do not show that the
	algebraic condition \(\eta=o(\eps^\alpha)\) of the previous sections is
	necessary: they only concern ratios \(\eta\) bounded away from zero.
	
	\subsection{Equation and scope}
	
	Set
	\[
	d:=\frac{\eps^2}{\lambda^2}=\eta^{-2}.
	\]
	The discrete Allen--Cahn equation takes the form
	\begin{equation}\label{eq:ode}
		\dot u_i=G_i(u)
		:=
		d(u_{i+1}-2u_i+u_{i-1})-f(u_i),
		\qquad 1\leq i\leq n,
	\end{equation}
	with the Neumann conditions
	\[
	u_0=u_1,
	\qquad
	u_{n+1}=u_n.
	\]
	Here, as before,
	\[
	V(s)=\frac14(1-s^2)^2,
	\qquad
	f(s)=V'(s)=s^3-s.
	\]
	For \(u\in\R^n\), define
	\[
	\mathcal H_d(u)
	:=
	\frac d2\sum_{i=1}^{n-1}(u_{i+1}-u_i)^2
	+
	\sum_{i=1}^n V(u_i),
	\]
	with the convention that an empty sum is zero.
	Direct differentiation, including at the boundary nodes, gives
	\[
	G(u)=-\nabla\mathcal H_d(u),
	\]
	where the gradient is taken with respect to the Euclidean
	inner product on \(\R^n\).
	The corresponding weighted energy is
	\[
	E_{\eps,\lambda}(u)=\lambda\mathcal H_d(u).
	\]
	Consequently, every solution satisfies
	\begin{equation}\label{eq:energy}
		\frac{d}{dt}E_{\eps,\lambda}(u(t))
		=
		-\norm{\dot u(t)}_\lambda^2.
	\end{equation}
	
	The results below concern a different parameter regime from the
	vanishing-ratio regime considered in the preceding sections.
	They provide an explicit obstruction to extending the attractive
	motion law to arbitrary fixed positive values of
	\(\lambda/\eps\).
	Pinning and propagation failure in discrete systems are classical
	phenomena; see, for example, Keener~\cite{Keener1987}.
	For the present equation the existence of \(2^n\) stable
	equilibria, one for each sign pattern, when the coupling constant \(d=\eta^{-2}\) is small
	is known. Elliott and Stuart \cite[Theorem~3.2]{ElliottStuart1993}
	obtained it by the implicit function theorem, without an estimate of
	the admissible range of \(d\); their result concerns a fixed number
	of nodes and Dirichlet boundary conditions, and does not provide a
	range of \(d\) which is uniform with respect to the number of nodes. MacKay and
	Sepulchre~\cite{MacKaySepulchre1995} continued the equilibria of the
	uncoupled system for general networks of bistable units and gave an
	explicit lower bound for the critical coupling; for a chain with
	nearest-neighbour diffusive coupling their bound
	\cite[formula~(4.6)]{MacKaySepulchre1995}, written for our
	nonlinearity with the normalisation we use for \(d\) (their chain is
	infinite), reads \(d<1/(6\sqrt3)\approx0.096\). For \(n=10\) the
	bifurcation diagram of these equilibria, with the same
	boundary conditions, was studied in \cite{SanderWanner2016}, where the
	branches of about \(94\%\) of the \(1024\) stable patterns were validated
	by computer-assisted methods. In the opposite
	direction, \cite[Theorem~1.2]{GrantVanVleck1995} shows that, if
	\(\eta\leq\sqrt2\), in a nonconstant equilibrium a local minimum and a
	local maximum are separated by at least
	\(\lfloor\pi/\arccos(1-\eta^2/2)\rfloor-1\) nodes; for small
	\(\eta\) this distance is approximately \(\pi\varepsilon\).
	The theorem below is therefore not new as far as existence and linear
	stability are concerned. Its range \(d<1/9\) is slightly larger than
	the bound of \cite{MacKaySepulchre1995} quoted above, which holds for
	general networks, whereas our argument uses the specific cubic
	nonlinearity; see Remark~\ref{rem:threshold}. We include it because its
	proof is elementary and gives more than linear stability: an explicit
	positively invariant rectangle around each equilibrium, uniqueness in the
	rectangle, and a contraction rate independent of \(n\). The existence of
	the pinned configurations with logarithmic separation of
	Corollary~\ref{cor:log} only uses the existence and the stability of an
	equilibrium with a prescribed sign pattern, and therefore it could also
	be deduced from the bound of \cite{MacKaySepulchre1995}, which is
	uniform with respect to the number of nodes (after extending a finite
	pattern by reflection and periodicity); the
	invariant rectangles are used to show that also the nonstationary
	solutions starting near these equilibria keep their two layers
	(Remark~\ref{rem:nonstationary}).
	The quantitative existence, stability, and separation estimates
	used here are established directly below.
	
	The distinction between the mesh assumptions is essential:
	\(\lambda=O(\eps)\) only requires that \(\eta\) remain bounded
	above and therefore allows both \(\eta\to0\) and fixed positive
	ratios.
	The pinning theorem applies whenever
	\[
	\eta>3,
	\qquad\text{equivalently}\qquad
	0<d<\frac19 .
	\]
	This is a sufficient condition, and no optimality of the
	threshold is claimed (see Remark~\ref{rem:threshold}).
	
	\subsection{An explicit pinning theorem}
	Set a constant 
	\begin{equation}\label{eq:constants}
		a= 1-\frac1\eta,\qquad \gamma:=3a^2-1.
	\end{equation}
	For any $s=(s_1,\dots,s_n)\in\{-1,1\}^n$ let
	\begin{equation}\label{eq:box}
		K_s=\{u\in\R^n:\ a\le s_i u_i\le1\text{ for every }i\}.
	\end{equation}
	
	\begin{theorem}[Uniform stability of every sign pattern]\label{thm:pinning}
		Suppose $0<d<1/9$, equivalently $\eta>3$. Then:
		\begin{enumerate}
			\item Every $K_s$ is positively invariant under \eqref{eq:ode}, and every
			solution with initial data in $K_s$ exists for all $t\ge0$.
			\item There is exactly one equilibrium $U^s$ in $K_s$.
			\item If $u(0),v(0)\in K_s$, then
			\begin{equation}\label{eq:contraction}
				\norm{u(t)-v(t)}_\lambda
				\le e^{-\gamma t}\norm{u(0)-v(0)}_\lambda\qquad(t\ge0).
			\end{equation}
			In particular, every solution in $K_s$ converges to $U^s$ at this rate.
			\item Every eigenvalue of $DG(U^s)$ is real and at most $-\gamma$.
			The equilibrium is locally exponentially asymptotically stable also as
			an equilibrium in the full space $\R^n$.
		\end{enumerate}
		Consequently there are at least $2^n$ distinct stable equilibria.
	\end{theorem}
	
	\begin{proof}
		We first verify all inward-pointing inequalities. If $u\in K_s$,
		then every coordinate, including a reflected neighbour, lies in $[-1,1]$.
		On a face $u_i=a$ with $s_i=1$,
		\begin{align*}
			G_i(u)&\ge -2d(1+a)+a-a^3\\
			&=\bigg(2-\frac1\eta\bigg)\frac1\eta\bigg(1-\frac3\eta\bigg)
			=\frac{(2\eta-1)(\eta-3)}{\eta^3}=:c_\eta>0,
		\end{align*}
		where we used \(d=\eta^{-2}\), \(a=1-1/\eta\) and \(\eta>3\). Note also
		that \(\gamma=3a^2-1>0\), since \(a>2/3>1/\sqrt3\).
		On the opposite face $u_i=1$ we have $G_i(u)\le0$.
		Similarly, on the faces $u_i=-1$ and $u_i=-a$ with $s_i=-1$,
		we have respectively $G_i(u)\ge0$ and $G_i(u)\le-c_\eta$.
		These bounds also hold for $n=1$ with the Neumann conditions.
		These are the hypotheses of Lemma~\ref{lem:box} for the rectangle
		\(K_s\) and the vector field \(G\). Hence \(K_s\) is positively
		invariant, and the solutions starting in it are global.
		
		The continuous function $\mathcal H_d$ has a minimizer $U$ on the compact
		rectangle \(K_s\). We check that its full gradient vanishes, even if $U$ is on a face.
		At an interior coordinate, constrained minimality gives
		$\partial_i\mathcal H_d(U)=0$. At a lower endpoint of a coordinate
		interval, it gives $\partial_i\mathcal H_d(U)\ge0$, while the inward
		inequality gives $-\partial_i\mathcal H_d(U)=G_i(U)\ge0$.
		At an upper endpoint the two inequalities are reversed. Thus in every
		case $\partial_i\mathcal H_d(U)=0$, proving existence of an equilibrium.
		
		For $w\in K_s$ and $z\in\R^n$ the Hessian satisfies
		\begin{equation}\label{eq:hessian}
			D^2\mathcal H_d(w)[z,z]
			=d\sum_{i=1}^{n-1}(z_{i+1}-z_i)^2
			+\sum_{i=1}^n(3w_i^2-1)z_i^2
			\ge\gamma\norm{z}_2^2.
		\end{equation}
		The rectangle \(K_s\) is convex. Integrating \eqref{eq:hessian} on the line segment
		between two equilibria in $K_s$ shows that their squared distance,
		multiplied by $\gamma$, is at most zero. Therefore, they are equal.
		
		Let $z=u-v$ for two solutions in \(K_s\). Discrete summation by parts
		with the Neumann conditions gives
		\begin{align*}
			\frac12\frac d{dt}\norm{z}_\lambda^2
			&=-d\lambda\sum_{i=1}^{n-1}(z_{i+1}-z_i)^2
			-\lambda\sum_{i=1}^n(f(u_i)-f(v_i))(u_i-v_i)\\
			&\le-\gamma\norm{z}_\lambda^2.
		\end{align*}
		Indeed, the segment joining $u_i$ and $v_i$ lies entirely in either
		$[a,1]$ or $[-1,-a]$, where $f'\ge\gamma$.
		Integration proves \eqref{eq:contraction}; take $v(t)=U^s$ for convergence.
		
		Since $DG(U^s)=-D^2\mathcal H_d(U^s)$ is symmetric,
		\eqref{eq:hessian} proves its spectral assertion. To justify local
		stability without invoking a linearized stability theorem, one can choose
		$b\in(1/\sqrt3,a)$ and $0<r_0<a-b$. If
		$\norm{w-U^s}_2\le r_0$, then every point on the segment from $U^s$
		to $w$ has coordinate absolute values at least $b$.
		The same Hessian calculation, with $3b^2-1>0$ in place of $\gamma$,
		therefore gives
		\[
		\frac12\frac d{dt}\norm{u-U^s}_2^2
		\le -(3b^2-1)\norm{u-U^s}_2^2
		\]
		as long as the solution is in that ball. Starting strictly inside it,
		this inequality prevents exit and proves exponential convergence.
		Finally the $2^n$ rectangles \(K_s\) have mutually distinct sign patterns and are
		pairwise disjoint, so their equilibria are distinct.
	\end{proof}
	
	\begin{remark}[Meaning of pinning]\label{rem:pinning}
		Within $K_s$, the bonds whose endpoints have opposite signs cannot change.
		A zero of a piecewise affine interpolant may move \emph{within} such a
		bond while a nonstationary solution relaxes. The theorem does not say
		that all such zeros are constant in time. For the equilibrium $U^s$
		they are constant. Uniqueness in Theorem~\ref{thm:pinning} is only
		uniqueness within a specified rectangle \(K_s\), not global uniqueness.
	\end{remark}

	\begin{remark}[On the threshold]\label{rem:threshold}
		The choice \(a=1-1/\eta\) in \eqref{eq:constants} is made for
		simplicity. The proof only uses that \(a\in(1/\sqrt3,1)\), so that
		\(\gamma>0\), and that the inward inequality
		\(-2d(1+a)+a-a^3>0\) holds, that is, \(d<a(1-a)/2\). Since
		\(a\mapsto a(1-a)/2\) is decreasing on \((1/2,1)\), optimizing in \(a\)
		gives the condition \(d<(\sqrt3-1)/6\approx0.122\), that is,
		\(\eta>2.86\) approximately.
	\end{remark}
	
	\subsection{Stationary layers with logarithmic separation}
	For $u\in\R^n$ define $I_nu$ on $[0,1]$ by affine interpolation between
	consecutive $x_i$, with constant extensions on $[0,x_1]$ and $[x_n,1]$.
	In this section, the positions of the layers of \(u\) are the zeros of this
	interpolant.
	
	\begin{corollary}[Pinned logarithmic gaps]\label{cor:log}
		Fix $\eta>3$ and $c>0$. There is a sequence of stationary solutions with
		\[
		\lambda_n=\frac1n=\eta\,\eps_n,\qquad\eps_n=\frac1{\eta n},
		\]
		having exactly two layers, at $h_{1,n}<h_{2,n}$, and satisfying
		\begin{equation}\label{eq:loggap}
			h_{1,n},h_{2,n}\longrightarrow\frac12,\qquad
			\ell_{2,n}:=h_{2,n}-h_{1,n}
			=c\eps_n\log(1/\eps_n)+O(\eps_n).
		\end{equation}
		They have the uniform spectral stability bound of
		Theorem~\ref{thm:pinning}. In particular, their layers never annihilate.
	\end{corollary}
	
	\begin{proof}
		For all sufficiently large $n$, set
		\[
		k_n=\left\lfloor\frac c\eta\log(1/\eps_n)\right\rfloor,
		\qquad r_n=\left\lfloor\frac{n-k_n}{2}\right\rfloor.
		\]
		Since $k_n\to\infty$ and $k_n/n\to0$, we have
		$1\le r_n$ and $r_n+k_n\le n-1$. Prescribe $s_i=1$ on
		$r_n+1\le i\le r_n+k_n$ and $s_i=-1$ elsewhere.
		Here $d=\eta^{-2}<1/9$, so Theorem~\ref{thm:pinning} supplies an equilibrium
		$U^{s,n}\in K_s$.
		Only the bonds $(r_n,r_n+1)$ and $(r_n+k_n,r_n+k_n+1)$ have
		opposite signs at their endpoints. Each contains exactly one zero of
		$I_nU^{s,n}$; all other segments have a strict constant sign.
		For some $\theta_{1,n},\theta_{2,n}\in(0,1)$, the two zeros are
		\[
		h_{1,n}=x_{r_n}+\theta_{1,n}\lambda_n,
		\qquad h_{2,n}=x_{r_n+k_n}+\theta_{2,n}\lambda_n.
		\]
		Consequently $|\ell_{2,n}-k_n\lambda_n|<\lambda_n$ and
		\[
		\left|k_n\lambda_n-c\eps_n\log(1/\eps_n)\right|
		\le\eta\,\eps_n,
		\]
		because \(k_n\lambda_n=\eta\eps_nk_n\) and
		\(\frac c\eta\log(1/\eps_n)-1<k_n\le\frac c\eta\log(1/\eps_n)\).
		In particular the absolute error in \eqref{eq:loggap} is at most
		$2\eta\eps_n$. The definitions of $r_n$ and $k_n$ show that both zeros
		converge to $1/2$. The remaining assertions follow from the theorem
		and stationarity.
	\end{proof}
	
	\begin{remark}\label{rem:nonstationary}
		Every solution starting in the same rectangle \(K_s\) keeps exactly these two
		sign-changing bonds for all positive times and converges to $U^{s,n}$.
		Its interpolated gap lies between $(k_n-1)\lambda_n$ and
		$(k_n+1)\lambda_n$. Thus absence of annihilation is also valid for
		these nonstationary data, not merely for the equilibrium itself.
	\end{remark}
	
	\begin{remark}[failure of the Carr--Pego law at a fixed ratio]\label{rem:obstruction}
		
		The equilibria of Corollary~\ref{cor:log} show that the motion law
		\eqref{eq:intro-law} fails when
		\(\eta\) is merely bounded. At a fixed ratio \(\eta>3\) the
		modulation coordinates of Sections~\ref{sectionconstruction}
		and~\ref{section4} are not available, so we take as positions of
		the layers the zeros \(h_{1,n}<h_{2,n}\) of the interpolant
		\(I_nU^{s,n}\); since the solution is stationary, any other notion
		of position is also constant in time, and what follows holds for
		every notion of position which differs from these zeros by
		\(O(\varepsilon_n)\). Define the reflected gaps and the
		corresponding interactions by
		\[
		\ell_{1,n}=2h_{1,n},\quad
		\ell_{3,n}=2(1-h_{2,n}),\qquad
		b_{j,n}=\exp(-\sqrt{2}\, \ell_{j,n}/\eps_n).
		\]
		By \eqref{eq:loggap},
		\(b_{2,n}=\eps_n^{\sqrt{2}c}\exp(O(1))\), where the last factor is
		bounded above and below by positive constants, while
		\(\ell_{1,n},\ell_{3,n}\to1\), so that \(b_{1,n}/b_{2,n}\to0\) and
		\(b_{3,n}/b_{2,n}\to0\). The continuum law would predict that the
		two layers attract each other with velocity
		\begin{equation}\label{eq:impossible}
			\dot h_{1,n}=C_0\eps_n(b_{2,n}-b_{1,n})
			+o(\eps_n b_{2,n}),\qquad C_0=\frac{16}{S_0},
		\end{equation}
		which is strictly positive for large \(n\), whereas
		\(\dot h_{1,n}=0\). Hence \eqref{eq:impossible} fails along this
		sequence, for every choice of the constant \(C_0>0\). Note that
		this happens on the same interaction scale on which
		Theorem~\ref{thm:main-introduction} applies when
		\(\eta=o(\eps^\alpha)\): given \(K>0\), choosing
		\(0<c<K/\sqrt{2}\) we have
		\(b_{2,n}/\eps_n^K=\eps_n^{\sqrt{2}c-K}\exp(O(1))\to\infty\), that
		is, \(b_{2,n}\ge\eps_n^K\) for large \(n\). By the preceding
		remark, also every solution starting in the rectangle \(K_s\)
		containing \(U^{s,n}\) keeps its two layers in the two bonds where
		the sign changes, for all times: its two layers never annihilate.
	
	\end{remark}

\appendix
\section{\texorpdfstring{Bernoulli functions and Euler--Maclaurin formulas}{Bernoulli functions and Euler--Maclaurin formulas}}\label{app:EM}
In this appendix we prove Lemma~\ref{lem:two-approx}, which is used in Section~\ref{sec:all-orders}. We recall that \((\mathcal D_\eta z)(y)=\eta^{-2}(z(y+\eta)-2z(y)+z(y-\eta))\).

	In order to prove some preliminary lemmas, we briefly introduce what Bernoulli functions are and some of their properties.
	\begin{definition}
		The Bernoulli polynomials $B_n$, $n\ge0$, are defined recursively by
		\begin{equation}\label{eq:Bdef}
			B_0=1,\qquad B_n'=nB_{n-1},\qquad \int_0^1B_n(x)\,dx=0\quad(n\ge1).
		\end{equation}
		Given $B_{n-1}$, the second condition determines $B_n$ up to an additive constant
		and the third fixes that constant, so \eqref{eq:Bdef} determines every $B_n$
		uniquely. The first ones are
		\[
		B_1(x)=x-\tfrac12,\quad B_2(x)=x^2-x+\tfrac16,\quad
		B_3(x)=x^3-\tfrac32x^2+\tfrac12x,\quad
		B_4(x)=x^4-2x^3+x^2-\tfrac1{30}.
		\]
		
		For $n\ge0$ we define the one-periodic Bernoulli function
		\[
		\tB_n(x):=B_n\bigl(x-\lfloor x\rfloor\bigr),\qquad x\in\R,
		\]
		that is, $B_n$ on $[0,1)$ repeated with period $1$. In particular
		\[
		\tB_1(x)=x-\lfloor x\rfloor-\tfrac12
		\]
		is the sawtooth function.
	\end{definition}
	We state here some properties of the periodic Bernoulli functions.
	\begin{proposition}[properties of $\tB_n$]\label{prop:periodic}
		\leavevmode
		\begin{enumerate}
			\item[\textup{(B1)}] \emph{Periodicity and mean zero.} $\tB_n(x+1)=\tB_n(x)$, and
			
			$\int_x^{x+1}\tB_n=0$ for every $x\in\R$ and $n\ge1$.
			\item[\textup{(B2)}] \emph{The sawtooth.} $\tB_1$ is affine with slope $1$ on each
			$[k,k+1)$ and jumps by $-1$ at every integer, where its left and right
			limits are $\tfrac12$ and $-\tfrac12$.
			\item[\textup{(B3)}] \emph{Continuity.} For $n\ge2$, $\tB_n$ is continuous and
			Lipschitz; more precisely $\tB_n\in C^{n-2}(\R)$.
			\item[\textup{(B4)}] \emph{Derivative.} For $n\ge2$, $\tB_n$ is absolutely
			continuous and $\tB_n'=n\tB_{n-1}$ almost everywhere (everywhere if $n\ge3$).
			\item[\textup{(B5)}] \emph{Parity.} $\tB_n(-x)=(-1)^n\tB_n(x)$ for $x\notin\Z$.
		\end{enumerate}
	\end{proposition}
	\begin{proof}
		Properties \textup{(B1)}--\textup{(B4)} follow from \eqref{eq:Bdef}, since
		\(B_n(1)-B_n(0)=n\int_0^1B_{n-1}=0\) for \(n\ge2\). Property \textup{(B5)} follows
		from the uniqueness in \eqref{eq:Bdef}, applied to \((-1)^nB_n(1-x)\).
	\end{proof}
	\begin{lemma}[two elementary approximation formulas]\label{lem:two-approx}
		For every integer \(r\geq0\) and \(z\in C^{2r+4}(\R)\),
		\begin{equation}\label{eq:centered-expansion}
			\mathcal D_\eta z
			=\sum_{\ell=0}^{r}\frac{2\eta^{2\ell}}{(2\ell+2)!}
			z^{(2\ell+2)}+\eta^{2r+2}\mathcal R_{r,\eta}z,
		\end{equation}
		where \[
		\mathcal R_{r,\eta}z(y):=\frac1{(2r+3)!}\int_0^1(1-\tau)^{2r+3}
		\bigl[z^{(2r+4)}(y+\tau\eta)+z^{(2r+4)}(y-\tau\eta)\bigr]\,d\tau
		\]
		and, for each integer \(a\geq0\) for which
		\(z\in C^{2r+4+a}(\R)\),
		\[
		|\partial_y^a\mathcal R_{r,\eta}z(y)|
		\leq C_{r,a}\sup_{|s-y|\leq\eta}|z^{(2r+4+a)}(s)|.
		\]
		Furthermore, if \(g\in W^{r,1}(\R)\), \(r\geq1\), then, uniformly in
		\(\theta\in\R\),
		\begin{equation}\label{eq:shifted-trapezoid}
			\left|\eta\sum_{k\in\Z}g(\eta(k+\theta))-\int_\R g(y)\,dy\right|
			\leq C_r\eta^r\|g^{(r)}\|_{L^1(\R)}.
		\end{equation}
		If instead \(g\) is periodic of period \(\mathfrak p>0\),
		\(g\in W^{r,1}_{\rm per}(0,\mathfrak p)\), and \(\mathfrak p=M\eta\) for some
		integer \(M\ge1\), then, uniformly in \(\theta\in\R\),
		\begin{equation}\label{eq:periodic-trapezoid}
			\left|\eta\sum_{k=0}^{M-1}g(\eta(k+\theta))
			-\int_0^{\mathfrak p} g(y)\,dy\right|
			\leq C_r\eta^r\|g^{(r)}\|_{L^1(0,\mathfrak p)}.
		\end{equation}
		In \eqref{eq:shifted-trapezoid} and \eqref{eq:periodic-trapezoid} the step
		\(\eta>0\) is arbitrary; it need not be the ratio \(\lambda/\varepsilon\).
	\end{lemma}
	
	\begin{proof}
		Taylor's formula with integral remainder, applied at \(y\) to
		\(z(y+\eta)+z(y-\eta)-2z(y)\), gives
		\eqref{eq:centered-expansion}, as the odd Taylor terms cancel.  For
		\eqref{eq:shifted-trapezoid}, what we want to prove is the following  precise Euler--Maclaurin remainder
		\begin{equation}\label{eq:EMexact}
			\eta\sum_{k\in\Z}g(\eta(k+\theta))-\int_\R g
			=\frac{(-1)^{r+1}\eta^r}{r!}
			\int_\R \widetilde B_r(y/\eta-\theta)g^{(r)}(y)\,dy,
		\end{equation}
		first for \(g\in C_c^\infty(\R)\) and then by density to all $W^{r,1}(\mathbb R)$.  Here \(\widetilde B_r\) is the bounded
		one-periodic Bernoulli function. 
		For simplicity, having fixed $\theta\in\R$, we put $ y_k:=\eta(k+\theta)$ for $k\in\Z$ and $ \psi(y):=y/\eta-\theta$.
		Then $\psi(y_k)=k$, and $\lfloor\psi(y)\rfloor=k$ on $[y_k,y_{k+1})$. By (B2), 
		\begin{equation}\label{eq:B1cell}
			\tB_1(\psi(y))=\frac{y-y_k}{\eta}-\frac12\qquad(y_k\le y<y_{k+1}).
		\end{equation}
		For $n\ge1$, the function $y\mapsto\tB_{n+1}(\psi(y))$ is absolutely continuous by
		(B4), and the chain rule gives
		\begin{equation}\label{eq:chain}
			\frac{d}{dy}\tB_{n+1}(\psi(y))=\frac{n+1}{\eta}\,\tB_n(\psi(y))
			\quad\text{for a.e. }y.
		\end{equation}
		We divide the proof of the remainder into three steps.\\
		\textit{Step 1: the case $r=1$ (cellwise integration by parts).}
		Because $\tB_1\circ\psi$ jumps at every node, we work cell by cell. On
		$[y_k,y_{k+1}]$, we use \eqref{eq:B1cell} and integrate by
		parts:
		\[
		\int_{y_k}^{y_{k+1}}\tB_1(\psi(y))\,g'(y)\,dy
		=\Bigl[\Bigl(\frac{y-y_k}{\eta}-\frac12\Bigr)g(y)\Bigr]_{y_k}^{y_{k+1}}
		-\frac1\eta\int_{y_k}^{y_{k+1}}g(y)\,dy .
		\]
		The bracket equals $\tfrac12g(y_{k+1})+\tfrac12g(y_k)$. Then we sum over $k\in\Z$: only
		finitely many terms are nonzero because $g$ has compact support, so there is no
		exterior boundary term, and every node is the right end of one cell and the left
		end of the next, so
		$\sum_k\tfrac12\bigl(g(y_k)+g(y_{k+1})\bigr)=\sum_kg(y_k)$. Multiplying by $\eta$,
		\begin{equation}\label{eq:r1}
			\eta\sum_{k\in\Z}g(y_k)-\int_\R g=\eta\int_\R\tB_1(\psi(y))\,g'(y)\,dy .
		\end{equation}
		This is \eqref{eq:EMexact} for $r=1$.\\
		
		\textit{Step 2: raising the order.}
		Let $n\ge1$ and $g\in C_c^\infty(\R)$. By \eqref{eq:chain},
		$\tB_n(\psi)=\frac{\eta}{n+1}\,\frac{d}{dy}\tB_{n+1}(\psi)$ almost everywhere, and
		$\tB_{n+1}\circ\psi$ is absolutely continuous. Integrating by parts on $\R$, with no
		boundary terms because $g^{(n)}$ has compact support,
		\begin{equation}\label{eq:step}
			\int_\R\tB_n(\psi)\,g^{(n)}\,dy
			=\frac{\eta}{n+1}\int_\R\bigl(\tB_{n+1}\circ\psi\bigr)'\,g^{(n)}\,dy
			=-\frac{\eta}{n+1}\int_\R\tB_{n+1}(\psi)\,g^{(n+1)}\,dy .
		\end{equation}
		
		Applying \eqref{eq:step} for $n=1,\dots,r-1$, gives
		\[
		\int_\R\tB_1(\psi)\,g'\,dy=\frac{(-\eta)^{r-1}}{r!}\int_\R\tB_r(\psi)\,g^{(r)}\,dy .
		\]
		Inserting this in \eqref{eq:r1} gives \eqref{eq:EMexact}, since
		$(-1)^{r-1}=(-1)^{r+1}$.\\
		
		\textit{Step 3: the bound for smooth $g$.}
		From \eqref{eq:EMexact},
		\[
		\Bigl|\eta\sum_{k\in\Z}g(y_k)-\int_\R g\Bigr|
		\le\frac{\|\tB_r\|_\infty}{r!}\,\eta^r\|g^{(r)}\|_{L^1(\R)}
		=C_r\eta^r\|g^{(r)}\|_{L^1(\R)} ,
		\]
		with \(C_r:=\|\tB_r\|_\infty/r!\). The phase $\theta$ enters only through
		$\psi$, and $\sup_y|\tB_r(\psi(y))|=\|\tB_r\|_\infty$ for every $\theta$, so the
		bound is uniform in $\theta$.
		Density
		of \(C_c^\infty\) in \(W^{r,1}(\R)\), together with the continuous
		representative of a one-dimensional \(W^{1,1}\) function, proves the stated
		version.  In fact, passage to the lattice sum is justified by
		\(\eta\sum_k|g(\eta(k+\theta))|\leq
		\|g\|_1+\eta\|g'\|_1\), obtained by integration on each cell.
		
		\textit{Step 4: the periodic case.} Let \(g\) be smooth and
		\(\mathfrak p\)-periodic, with \(\mathfrak p=M\eta\), and let us integrate over
		the \(M\) cells \([y_k,y_{k+1}]\), \(0\le k\le M-1\), whose union is
		\([y_0,y_0+\mathfrak p]\). The computation of Step~1 gives
		\[
		\int_{y_0}^{y_0+\mathfrak p}\tB_1(\psi(y))\,g'(y)\,dy
		=\sum_{k=0}^{M-1}\frac{g(y_k)+g(y_{k+1})}2
		-\frac1\eta\int_{y_0}^{y_0+\mathfrak p}g(y)\,dy .
		\]
		Since \(y_M=y_0+\mathfrak p\), we have \(g(y_M)=g(y_0)\), so that the sum
		equals \(\sum_{k=0}^{M-1}g(y_k)\); moreover the last integral equals
		\(\int_0^{\mathfrak p}g\) by periodicity. Next, since
		\(\psi(y+\mathfrak p)=\psi(y)+M\) and \(M\) is an integer, every function
		\(\tB_{n+1}\circ\psi\) is \(\mathfrak p\)-periodic, and so is \(g^{(n)}\).
		Hence the integration by parts \eqref{eq:step}, performed on
		\([y_0,y_0+\mathfrak p]\), has no boundary terms, because the two endpoint
		contributions coincide. Arguing as in Steps~2 and~3 we obtain
		\[
		\eta\sum_{k=0}^{M-1}g(y_k)-\int_0^{\mathfrak p}g
		=\frac{(-1)^{r+1}\eta^r}{r!}
		\int_{y_0}^{y_0+\mathfrak p}\tB_r(\psi(y))\,g^{(r)}(y)\,dy ,
		\]
		which gives \eqref{eq:periodic-trapezoid} for smooth periodic \(g\), with
		the same constant \(C_r\). The general case follows by density of smooth
		periodic functions in \(W^{r,1}_{\rm per}(0,\mathfrak p)\), since both sides of
		\eqref{eq:periodic-trapezoid} are continuous with respect to the
		\(W^{r,1}(0,\mathfrak p)\) norm (the point values are controlled by
		\(\eta\sum_{k=0}^{M-1}|g(y_k)|\le\|g\|_{L^1(0,\mathfrak p)}+\eta\|g'\|_{L^1(0,\mathfrak p)}\)).
	\end{proof}

\section{\texorpdfstring{Products of tails}{Products of tails}}\label{app:tails}
In this appendix we collect the estimates on products of tails of the corrected profile \(Q_{\eta,m}\) of Proposition~\ref{prop:high-order-kink}, and some elementary properties of the polynomial \(\mathscr P_m\), which are used throughout Sections~\ref{sec:all-orders}--\ref{sec:discrete-relaxation-picture}.

	As we have proven in Proposition \ref{prop:high-order-kink}, the tail $Q_{\eta,m}(y)-1$ has exponential decay together with its derivatives. We now consider products where one variable is large while the other is small (see \eqref{eq:tail-product-pointwise}--\eqref{eq:tail-product-L2}).
	\begin{lemma}\label{lem:tail-products}
		For \(\sigma\in\{-1,1\}\), \(a\in\mathbb N_0\), and \(s\geq0\), set
		\begin{equation}\label{eq:one-sided-tail}
			p_{\sigma,a}(s):=\frac{d^a}{ds^a}
			\bigl(Q_{\eta,m}(\sigma s)-\sigma\bigr).
		\end{equation}
		These functions are smooth up to \(s=0\).  For every fixed pair
		\(a,b\), every \(L\geq \underline L_m\), every
		\(\sigma,\tau\in\{-1,1\}\), and \(0\leq y\leq L\),
		\begin{align}
			|p_{\sigma,a}(y)p_{\tau,b}(L-y)|
			&\leq C_m\mathscr P_m(L)^2e^{-\sqrt2L},
			\label{eq:tail-product-pointwise}\\
			\int_0^L|p_{\sigma,a}(y)p_{\tau,b}(L-y)|^2\,dy
			&\leq C_m(1+L)\mathscr P_m(L)^4e^{-2\sqrt2L}.
			\label{eq:tail-product-L2}
		\end{align}
		Furthermore, let
		\(r\in\{2,3\}\), let \(I\subset\mathbb R\) be an interval and choose centres
		\(c_1,\ldots,c_r\in\mathbb R\), not necessarily distinct. Put
		\(d_\nu(y)=|y-c_\nu|\), \(S(y)=\sum_{\nu=1}^r d_\nu(y)\), and
		\(S_*:=\inf_I S\). Then, for fixed signs \(\sigma_\nu\) and derivative
		orders \(a_\nu\),
		\begin{equation}\label{eq:general-tail}
			\int_I\prod_{\nu=1}^r
			|p_{\sigma_\nu,a_\nu}(d_\nu(y))|\,dy
			\leq C_{m,\boldsymbol a}
			(1+S_*)^{3m+1}e^{-\sqrt2S_*}.
		\end{equation}
		In particular, if \(L\geq\underline L_m\) and
		\begin{equation}\label{eq:distance-sublevel}
			S_*\geq\frac32L,
		\end{equation}
		then
		\begin{equation}\label{eq:three-tail}
			\int_I\prod_{\nu=1}^r
			|p_{\sigma_\nu,a_\nu}(d_\nu(y))|\,dy
			\leq C_{m,\boldsymbol a}
			(1+L)^{3m+1}\mathscr P_m(L)^3e^{-3\sqrt2 L/2}.
		\end{equation}
	\end{lemma}
	
	\begin{proof}
		For \(s\geq1\), \eqref{eq:Qm-tail} and its differentiated versions give
		\[
		|p_{\sigma,a}(s)|\leq C_{m,a}\mathscr P_m(s)e^{-\sqrt{2}s}.
		\]
		The same estimate on \(0\leq s\leq1\) follows, after enlarging the
		constant, from the smoothness and oddness of \(Q_{\eta,m}\) and its uniform
		bounded-core estimates.  This also covers \(a=0\) at \(s=0\).
		Since \(\mathscr P_m(s)\leq\mathscr P_m(L)\) for
		\(0\leq s\leq L\), multiplication of the estimates at \(s=y\) and
		\(s=L-y\) proves \eqref{eq:tail-product-pointwise}; integration proves
		\eqref{eq:tail-product-L2}.
		
		For the multi-tail estimate, \(\eta\leq1\) and
		\(d_\nu\leq S\) imply
		\[
		\prod_{\nu=1}^r\mathscr P_m(d_\nu)
		\leq C_m(1+S)^{rm}\leq C_m(1+S)^{3m}.
		\]
		We first verify the needed measure estimate.  Write
		\(c_-:=\min_\nu c_\nu\) and \(c_+:=\max_\nu c_\nu\).  Since the two extreme
		centres alone contribute \(c_+-c_-\), one has
		\(c_+-c_-\leq S_*\).  Outside \([c_-,c_+]\), the function \(S\) has slope
		\(-r\) on the left and \(r\) on the right, so that \(S(y)\geq c_+-c_-+rd\) if \(y\) is at
		distance \(d\) from \([c_-,c_+]\). Hence the set \(\{S<S_*+t\}\) is contained in an
		interval of length \((1-\frac2r)(c_+-c_-)+\frac2r(S_*+t)\), and, since \(r\geq2\),
		\begin{equation}\label{eq:distance-sublevel-measure}
			\bigl|\{y\in I:S(y)<S_*+t\}\bigr|
			\leq S_*+\frac{2t}{r}\leq S_*+t
			\qquad(t\geq0).
		\end{equation}
		Now we decompose \(I\) into
		\(E_n=\{S_*+n\leq S<S_*+n+1\}\), \(n\in\mathbb N_0\).
		By \eqref{eq:distance-sublevel-measure},
		\[
		\int_I\prod_{\nu=1}^r
		|p_{\sigma_\nu,a_\nu}(d_\nu(y))|\,dy
		\leq C_{m,\boldsymbol a}
		\sum_{n=0}^\infty(2+S_*+n)^{3m+1}e^{-\sqrt2(S_*+n)}.
		\]
		The series is at most
		\(C_m(1+S_*)^{3m+1}e^{-\sqrt2 S_*}\), which proves \eqref{eq:general-tail};
		note that the argument does not use that the centres are distinct.
		After increasing \(\underline L_m\), the function
		\(s\mapsto(1+s)^{3m+1}e^{-\sqrt2s}\) is decreasing for
		\(s\geq3\underline L_m/2\); hence \(S_*\geq3L/2\) gives
		\[
		(1+S_*)^{3m+1}e^{-\sqrt2 S_*}
		\leq C_m(1+L)^{3m+1}e^{-3\sqrt2 L/2}.
		\]
		Since \(\mathscr P_m(L)\geq1\), this proves \eqref{eq:three-tail}.
	\end{proof}
	\begin{remark}\label{rem:tail-props}
		For our future purposes, it is useful to study some further properties of $\mathscr P_m(s)=\sum_{r=0}^m\{\eta^2(1+s)\}^r$, which in the following we denote with $P(s)$. First, we note that $P$ is nondecreasing on \([0,\infty)\), and for
		\(s,t\ge0\)
		\begin{equation}\label{eq:polynomial-tail-shift}
			P(s+t)\le P(s)(1+t)^m,\qquad P(s)\le C_m(1+s)^m, \qquad P'(s)\le\frac{m}{1+s}P(s) .
		\end{equation}
		Consequently, for fixed \(a\ge1\) and \(c>0\),
		\begin{equation}\label{eq:polynomial-tail-integral}
			\int_s^\infty P(t)^ae^{-ct}\,dt\le C_{m,a,c}\,P(s)^ae^{-cs}\qquad(s\ge0).
		\end{equation}
		Both assertions follow termwise from \(1+s+t\le(1+s)(1+t)\) and \(\eta\le1\); for
		\eqref{eq:polynomial-tail-integral} we substitute \(t=s+\tau\) and integrate
		\((1+\tau)^{ma}e^{-c\tau}\).
		Furthermore, 
		
		\emph{(G) Geometric summation.} If \(0\le t_0\le t_1\le\cdots\) and \(t_{k+1}-t_k\ge1\),
		then for fixed \(a\ge0\), \(c>0\),
		\[
		\sum_{k\ge0}P(t_k)^ae^{-ct_k}\le C_{m,a,c}\,P(t_0)^ae^{-ct_0}.
		\]
		Indeed \(u_k:=t_k-t_0\ge k\), and
		\(P(t_k)^ae^{-ct_k}\le P(t_0)^ae^{-ct_0}(1+u_k)^{ma}e^{-cu_k}\le
		C\,P(t_0)^ae^{-ct_0}e^{-ck/2}\). The same bound holds with an additional factor
		\((1+t_k)^b\), \(b\ge0\), on the left and \((1+t_0)^b\) on the right, because
		\(1+t_k\le(1+t_0)(1+u_k)\).
		
		\emph{(M) Monotonicity.} For fixed \(k,a\ge0\), \(c>0\), the function
		\(s\mapsto(1+s)^kP(s)^ae^{-cs}\) has logarithmic derivative at most
		\(\frac{k+am}{1+s}-c\), so it is nonincreasing for \(s\ge \underline L_m\), uniformly in
		\(\eta\le1\), once \(\underline L_m\) is large. Only finitely many such functions occur below. We
		fix \(\underline L_m\ge1\) so large that all of them are nonincreasing on \([\underline L_m,\infty)\), that
		Lemmas~\ref{lem:two-layer-force} and~\ref{lem:tail-products} apply for \(L\ge \underline L_m\), and
		we take \(\rho_m\le1/\underline L_m\). Then \(L_*\ge \underline L_m\), and any such function evaluated at a gap
		\(L_j\) is bounded by its value at \(L_*\).
		
		\emph{(S) Sampling.} Let \(g(y)=\prod_{\nu=1}^r P(|y-z_\nu|)^{a_\nu}e^{-b_\nu|y-z_\nu|}\)
		with fixed \(r,a_\nu,b_\nu\). If \(|y-y'|\le\eta\le1\), then \(g(y)\le C\,g(y')\), because
		\(P(s+t)\le P(s)(1+t)^m\) and \(e^{b|y'-y|}\le e^b\). Hence, for the cell \(J\) of length
		\(\eta\) around a sample point \(y_k\), \(\eta\,g(y_k)\le C\int_Jg\). In the variable $x$,
		\(\lambda\sum_ig\bigl((x_i-c)/\varepsilon\bigr)\le C\varepsilon\int_{J'}g\), where \(J'\) is
		the union of the intervals \([(x_i-c)/\varepsilon-\eta/2,(x_i-c)/\varepsilon+\eta/2]\)
		over the nodes \(x_i\) of the sum.
		
	\end{remark}

\section*{Acknowledgments}
The authors are   members of the {\it Gruppo Nazionale per l'Analisi Matematica, la Probabilit\`a
e le loro Applicazioni} (GNAMPA) of the Istituto Nazionale di Alta Matematica (INdAM).  F.S. thanks the  Scuola Superiore Meridionale in Naples for its kind hospitality during the preparation of this work. We also thank C. Kuehn for a useful discussion on the topic.

\medskip

\noindent\textbf{Competing interests.} The authors declare no competing interests.

\medskip 

\noindent\textbf{Data availability.} There are no data sets associated with this paper.

\medskip 

\noindent\textbf{Author contibutions.} The authors contributed equally to the manuscript.

\medskip 

\noindent\textbf{AI statement.} AI-assisted tools were used exclusively for  editing purposes and a final check of the manuscript. The authors take full responsibility for its content.

\end{document}